%% file: main.tex
\documentclass[11pt,openany]{book}

\usepackage[margin=1.15in]{geometry}
\usepackage{amsmath,amssymb,amsthm,mathtools}
\usepackage{enumitem}
\usepackage{hyperref}
\usepackage{array,booktabs}

\newcommand*{\WorkTitle}{Mathematical Foundations of Statistical Distances and Divergences}
\newcommand*{\AuthorName}{Zhengqi Lin}
\newcommand*{\AuthorAffiliation}{Rutgers University}
\newcommand*{\AuthorEmail}{zhengqi.lin@rutgers.edu}
\ifdefined\pdfinfoomitdate
\fi

\hypersetup{
    pdftitle={\WorkTitle},
    pdfauthor={\AuthorName},
    pdfsubject={Graduate lecture notes on statistical distances and divergences},
    pdfkeywords={probability metrics, statistical divergences, optimal transport, kernel methods, statistical experiments},
    pdfdisplaydoctitle=true,
    pdflang={en},
    colorlinks=true,
    linkcolor=blue,
    citecolor=blue,
    urlcolor=blue
}

\makeatletter
\renewcommand*{\l@section}{\@dottedtocline{1}{1.5em}{2.9em}}
\renewcommand*{\l@subsection}{\@dottedtocline{2}{4.4em}{3.4em}}
\makeatother

\newtheorem{theorem}{Theorem}[chapter]
\newtheorem{lemma}[theorem]{Lemma}
\newtheorem{proposition}[theorem]{Proposition}
\newtheorem{corollary}[theorem]{Corollary}
\theoremstyle{definition}
\newtheorem{definition}[theorem]{Definition}
\newtheorem{example}[theorem]{Example}
\newtheorem{counterexample}[theorem]{Counterexample}
\newtheorem{exercise}{Exercise}[chapter]
\theoremstyle{remark}
\newtheorem{remark}[theorem]{Remark}
\newtheorem{warning}[theorem]{Warning}
\newtheorem{historicalnote}[theorem]{Historical Note}
\newtheorem{furtherreading}[theorem]{Further Reading}
\newtheorem{openquestion}[theorem]{Open Question}

\newcommand{\Pcal}{\mathcal P}
\newcommand{\Fcal}{\mathcal F}
\newcommand{\Hcal}{\mathcal H}
\newcommand{\Ecal}{\mathcal E}
\newcommand{\E}{\mathbb E}
\newcommand{\TV}{\operatorname{TV}}
\newcommand{\MMD}{\operatorname{MMD}}
\newcommand{\KL}{\operatorname{KL}}
\newcommand{\JS}{\operatorname{JS}}

\title{\WorkTitle}
\author{\AuthorName\\\AuthorAffiliation\\\texttt{\AuthorEmail}}
\date{}

\begin{document}
\pagestyle{plain}
\frontmatter
\maketitle

\chapter*{Preface}
\addcontentsline{toc}{chapter}{Preface}

I began preparing these notes during my PhD studies at Rutgers University
(September 2020 to May 2024) and recently edited the text for public release.
They draw on research and reading in probability metrics, statistical
divergences, optimal transport, kernel methods, and decision theory. The aim is to
explain what each comparison controls and why. The emphasis is
on probability laws. Experiments, channels, and Markov operators
show how comparisons between laws enter decision problems and
propagate through statistical systems. Conditional laws and
weighted comparisons appear in selected examples; a general
theory of integrated distances between kernels is not developed here.

The intended reader is a graduate student or researcher with
background in measure-theoretic probability, linear algebra,
basic analysis, and mathematical statistics. No prior knowledge
of optimal transport, reproducing kernel Hilbert spaces, or Le Cam
theory is assumed. The text gives proofs for core results and
identifies external results or proof outlines where more machinery
is needed. Chapter~\ref{chap:introduction} gives a reading
guide, and Chapter~\ref{chap:preliminaries} establishes the notation.

\paragraph{Exercises, solutions, and corrections.}
These are my lecture notes, and I provide both the exercises and
their solutions. Despite careful checking, errors or omissions
may remain in the notes, exercises, or solutions. If you notice
a mistake or have a suggested correction, please email me at
\href{mailto:\AuthorEmail}{\texttt{\AuthorEmail}}.
You can also email me to request a copy of the separate solutions
manual.

\tableofcontents

\mainmatter

\input{chapters/chapter_01_introduction}
\input{chapters/chapter_02_preliminaries}
\input{chapters/chapter_03_six_mechanisms}
\input{chapters/chapter_04_classical_probability_metrics}
\input{chapters/chapter_05_f_divergences}
\input{chapters/chapter_06_ipm_rkhs_mmd_energy}
\input{chapters/chapter_07_optimal_transport}
\input{chapters/chapter_08_experiment_channel_operator}
\input{chapters/chapter_09_estimation_concentration_computation}
\input{chapters/chapter_10_applications}
\input{chapters/conclusion}

\backmatter
\bibliographystyle{plain}
\bibliography{references}

\end{document}

%% file: chapters/chapter_01_introduction.tex
\chapter{Orientation: Statistical Distances as Mechanisms}
\label{chap:introduction}

Consider \(P=\delta_0\) and \(Q_\varepsilon=\delta_\varepsilon\)
on the real line for \(\varepsilon>0\). The only coupling moves
one unit of mass by \(\varepsilon\), so \(W_p(P,Q_\varepsilon)
=\varepsilon\) for \(1\leq p<\infty\). The event \(\{0\}\)
has probabilities one and zero, so \(\TV(P,Q_\varepsilon)=1\).
And \(\KL(P\|Q_\varepsilon)=+\infty\), because
\(P\not\ll Q_\varepsilon\). As \(\varepsilon\) tends to zero,
the transport distance vanishes but the other two discrepancies
do not. None of these answers is a mistake: the comparisons ask
different questions. This chapter explains how to identify the
question a discrepancy can answer.

\section{Why the Subject Looks Fragmented}

The two Dirac laws also illustrate why weak convergence need not
give convergence in total variation. Other comparisons can fail to
make distinctions that matter: maximum mean discrepancy (MMD) can
vanish on distinct laws when the kernel is not characteristic. A
channel can preserve information for one decision problem but not
another. A small one-step kernel error can still accumulate over
many transitions (Section~\ref{sec:applications-dynamic-evaluation}).

\begin{warning}
We use \emph{discrepancy} for numerical comparisons that need not
be metrics. A preorder, such as exact comparison by garbling, is
a relation rather than a number. A Dobrushin coefficient describes
how one operator acts on differences of laws; it is not a distance
between two operators.
\end{warning}

\section{The Mechanism-First Habit}

When a new comparison appears, ask how it is constructed:
\begin{enumerate}[leftmargin=*]
    \item Does it take a supremum over test functions?
    \item Does it integrate a convex function of a density ratio, with a possible singular contribution?
    \item Does it minimize a cost over couplings?
    \item Does it embed probability laws into another space and then take a norm?
    \item Does it compare statistical experiments through randomization?
    \item Does it measure contraction or perturbation under an operator?
\end{enumerate}

These questions predict the proof tools. Witness discrepancies
use linearity and separation by functions; density-ratio divergences
use convexity and Radon--Nikodym calculus. Coupling arguments use
gluing and lower semicontinuity, and embedding arguments use norm
geometry. Experiment comparisons use randomized simulation and
decision risks, while operator bounds often use contraction and
telescoping. The mechanisms overlap: MMD is both an embedding
norm and an integral probability metric. Chapter~\ref{chap:six-mechanisms}
develops the taxonomy and its limits.

\section{Structured Statistical Systems}

When laws are indexed by clients, tasks, or states, a mixture
comparison can erase differences between corresponding rows.
Section~\ref{sec:conditional-law-conventions} explains what changes
when those rows are conditional versions. Chapter~\ref{chap:experiment-channel-operator}
changes the object of comparison to an experiment or an operator.
In each case, the law-level definitions remain useful, but the
question determines what must be retained before averaging or
composing the laws.

\section{Reading Guide}

The chapters move from the mechanisms of comparison to their
statistical and decision-theoretic uses:
\begin{enumerate}[leftmargin=*]
    \item Chapters~\ref{chap:preliminaries} and \ref{chap:six-mechanisms} establish notation and the mechanism taxonomy.
    \item Chapters~\ref{chap:classical-probability-metrics}--\ref{chap:optimal-transport} develop the law-level families, from weak metrics and \(f\)-divergences to kernel and transport discrepancies.
    \item Chapter~\ref{chap:experiment-channel-operator} compares experiments and studies how channels and operators transform discrepancies.
    \item Chapter~\ref{chap:estimation-computation} distinguishes population discrepancies, estimators, tests, and computational approximations.
    \item Chapter~\ref{chap:applications} applies these distinctions to testing, robustness, model evaluation, and dynamic problems. It is not a systematic treatment of any one of those fields. The conclusion draws together the criteria for choosing a discrepancy.
\end{enumerate}

For a first pass, read Chapters~\ref{chap:preliminaries}--\ref{chap:classical-probability-metrics}
in order. Then start with the family you need: transport
readers can proceed to Chapter~\ref{chap:optimal-transport};
inference readers can pair Chapter~\ref{chap:ipm-rkhs-mmd-energy}
with Chapter~\ref{chap:estimation-computation}. The classification
exercise below can be revisited after reading the taxonomy.

\begin{furtherreading}
For orientation, see Gibbs and Su for probability metrics
\cite{gibbs_su_2002}, Sason and Verd\'u for divergence inequalities
\cite{sason_verdu_2016}, Muandet et al.\ for kernel mean embeddings
\cite{muandet_fukumizu_sriperumbudur_scholkopf_2017}, Peyr\'e and
Cuturi for computational optimal transport \cite{peyre_cuturi_2019},
Panaretos and Zemel for Wasserstein statistics \cite{panaretos_zemel_2019},
and Mariucci for Le Cam comparison \cite{mariucci_2016}.
\end{furtherreading}

\section{Exercises}

\begin{exercise}[Classify by mechanism]
\label{ex:orientation:classify-by-mechanism}
For each object below, identify a natural mechanism and any
overlapping interpretation: total variation, KL divergence,
Wasserstein distance, MMD, Le Cam deficiency, and a Dobrushin
coefficient.
\end{exercise}

\begin{exercise}[Choose what to control]
\label{ex:orientation:choose-what-to-control}
For the two Dirac laws at the start of the chapter, compare the
change in the expected value of a \(1\)-Lipschitz loss with the
change in the probability of \(\{0\}\). Which comparison reflects
each task, and why can the conclusions differ?
\end{exercise}

\begin{exercise}[Population object versus procedure]
\label{ex:orientation:population-object-versus-procedure}
Explain the difference between a population discrepancy \(D(P,Q)\),
an estimator \(\widehat D\), a test statistic and its calibration
rule, and a computational surrogate. Give one example where
confusing these objects would be misleading.
\end{exercise}

\begin{exercise}[Structured systems]
\label{ex:orientation:structured-systems}
For two clients with equal weights, give two different assignments
of client laws with the same pooled law. What information is lost
by pooling?
\end{exercise}

%% file: chapters/chapter_02_preliminaries.tex
\chapter{Mathematical Preliminaries and Notation}
\label{chap:preliminaries}

This chapter supplies the notation used throughout these notes. It is not a substitute for a course in measure-theoretic probability. The goal is narrower: make sure that the objects being compared are not confused with one another.

\section{Spaces and probability laws}

Most objects in these notes live on measurable spaces, sometimes with additional topology or geometry. We write \((Y,\mathcal A)\) for a generic measurable space and write \(P,Q,R\) for probability laws on it. The set of all probability laws on \(Y\) is denoted by \(\Pcal(Y)\) when the sigma-field is clear.

\begin{definition}[Measurable, Borel, Polish, and standard Borel spaces]
A \emph{measurable space} is a pair \((Y,\mathcal A)\), where \(\mathcal A\) is a sigma-field of subsets of \(Y\). If \(Y\) is a topological space, its \emph{Borel sigma-field} is denoted by \(\mathcal B(Y)\), and a probability law on \((Y,\mathcal B(Y))\) is called a Borel probability law. A \emph{Polish space} is a separable topological space whose topology is generated by a complete metric. A \emph{standard Borel space} is a measurable space isomorphic by a measurable bijection with measurable inverse to a Polish space equipped with its Borel sigma-field.
\end{definition}

The hierarchy matters. A measurable space is enough to define probability laws, total variation, absolute continuity, \(f\)-divergences, and stochastic kernels. A topology is needed to speak about weak convergence. A metric is needed for Lipschitz test functions, Prokhorov distance, and Wasserstein distances. Polish and standard Borel assumptions are often used to avoid pathologies in weak convergence, regular conditional probabilities, and measurable selection.

\begin{warning}[Do not silently add topology]
On an arbitrary measurable space, there is no canonical weak topology. One can still ask whether a family of laws is measurable by testing its probabilities of measurable events. The weak topology requires a topology on \(Y\); a standard Borel structure by itself does not choose that topology.
\end{warning}

\begin{definition}[Pushforward law]
Let \(T:(Y,\mathcal A)\to(Z,\mathcal C)\) be measurable and let \(P\in\Pcal(Y)\). The \emph{pushforward} of \(P\) by \(T\) is the probability law \(T_\#P\in\Pcal(Z)\) defined by
\[
    (T_\#P)(C)=P(T^{-1}(C)),
    \qquad C\in\mathcal C.
\]
Equivalently, some texts write \(P\circ T^{-1}\).
\end{definition}

\begin{proposition}[Pushforward integration identity]
\label{prop:pushforward-integration}
If \(g:Z\to\mathbb R\) is bounded measurable, or if \(g\geq0\) is measurable, then
\[
    \int_Z g(z)\,(T_\#P)(dz)
    =
    \int_Y g(T(y))\,P(dy).
\]
\end{proposition}

\begin{proof}
For \(g=\mathbf 1_C\), the identity is exactly the definition of \(T_\#P\). Linearity gives the result for nonnegative simple functions. Monotone convergence gives it for nonnegative measurable \(g\). A bounded measurable \(g\) is the difference of its positive and negative parts.
\end{proof}

When \(Y\) is a metric space with finite-valued metric \(d\), \(\Pcal_p(Y)\) denotes Borel laws with finite \(p\)-th moment:
\[
    \int_Y d(y,y_0)^p\,P(dy)<\infty.
\]
Here \(1\leq p<\infty\) unless stated otherwise.

\begin{proposition}[Base-point independence of finite moments]
\label{prop:moment-basepoint-independence}
Let \((Y,d)\) be a metric space with finite-valued metric, let \(1\leq p<\infty\), and let \(P\) be a Borel probability law on \(Y\). If
\[
    \int_Y d(y,y_0)^p\,P(dy)<\infty
\]
for one point \(y_0\in Y\), then the same condition holds for every \(y_1\in Y\). Therefore \(\Pcal_p(Y)\) does not depend on the chosen base point.
\end{proposition}

\begin{proof}
By the triangle inequality,
\[
    d(y,y_1)
    \leq
    d(y,y_0)+d(y_0,y_1).
\]
For \(p\geq1\), the elementary inequality
\[
    (a+b)^p\leq 2^{p-1}(a^p+b^p),
    \qquad a,b\geq0,
\]
gives
\[
    d(y,y_1)^p
    \leq
    2^{p-1}d(y,y_0)^p
    +
    2^{p-1}d(y_0,y_1)^p.
\]
Integrating with respect to \(P\) proves finiteness at \(y_1\).
\end{proof}

For transport costs, \(d(y,z)^p\) must be measurable for the product sigma-field on which couplings are defined. This holds on a separable metric space: the product has a countable base of open rectangles, so its Borel sigma-field is the product of the Borel sigma-fields, and \(d\) is continuous. The transport results in these notes generally use a Polish metric setting.

The class \(\Pcal_p(Y)\) is a common domain on which \(W_p\) is a finite metric in that setting. In particular, the product coupling has finite cost for two laws in \(\Pcal_p(Y)\): use \(d(y,z)\leq d(y,y_0)+d(z,y_0)\) and the power bound above. On the larger class of all laws the transport formula gives a possibly infinite cost, but particular pairs outside \(\Pcal_p(Y)\) may still have finite cost. For example, a Cauchy law and its translate by \(a\) admit the coupling \(Z=Y+a\), of cost \(|a|^p\), although neither law has finite \(p\)-th moment. On the finite-moment domain, \(W_p\)-convergence controls weak convergence and moments; see Chapter~\ref{chap:classical-probability-metrics}.

The space \(X\) is reserved for inputs or indices: covariates, states, clients, tasks, time points, demographic groups, or conditioning variables. This distinction becomes important when we study conditional laws \(x\mapsto P_x\) and stochastic kernels \(K(x,\cdot)\).

\begin{example}[Two different roles for spaces]
In a two-sample problem comparing image distributions, \(Y\) might be the image space. In a federated problem, \(X\) might be the set of clients and \(Y\) the space of local observations. In a Markov decision process, \(X\) might be the state-action space and \(Y\) the next-state space.
\end{example}

\begin{example}[Finite and Euclidean spaces]
If \(Y=\{1,\ldots,n\}\), the default sigma-field is usually the power set, and a probability law is a vector in the simplex. If \(Y=\mathbb R^d\), the default sigma-field is \(\mathcal B(\mathbb R^d)\), and measurable maps, weak convergence, density ratios, and Wasserstein distances all use this Borel structure unless a different sigma-field is explicitly stated.
\end{example}

\section{Metrics, divergences, and discrepancies}

A metric \(d_0\) on a set satisfies nonnegativity, symmetry, the triangle inequality, and identity of indiscernibles. Many statistical quantities fail at least one of these properties.

\begin{definition}[Discrepancy vocabulary]
In these notes:
\begin{itemize}[leftmargin=*]
    \item a \emph{metric} satisfies all metric axioms;
    \item a \emph{pseudometric} may assign zero to distinct objects;
    \item a \emph{divergence} is usually nonnegative and zero at equality but need not be symmetric or triangular;
    \item a \emph{preorder} compares objects by an order relation, not by a number;
    \item a \emph{contraction coefficient} measures how an operator shrinks or expands discrepancies.
\end{itemize}
\end{definition}

\begin{warning}
Do not assume that a quantity called a ``distance'' in a paper is a metric. KL divergence is not symmetric and has no triangle inequality. Blackwell comparison is a preorder. A Dobrushin coefficient is a stability constant for a kernel.
\end{warning}

\section{Stochastic kernels}

Let \((X,\mathcal A)\) and \((Y,\mathcal B)\) be measurable spaces. A stochastic kernel is the measure-theoretic form of a conditional probability law.

\begin{definition}[Stochastic kernel]
A \emph{stochastic kernel} \(K\) from \(X\) to \(Y\) is a map
\[
    K:X\times\mathcal B\to[0,1]
\]
such that:
\begin{enumerate}[label=(\roman*)]
    \item for every fixed \(x\in X\), the set function \(A\mapsto K(x,A)\) is a probability measure on \((Y,\mathcal B)\);
    \item for every fixed \(A\in\mathcal B\), the function \(x\mapsto K(x,A)\) is \(\mathcal A\)-measurable.
\end{enumerate}
We write \(K_x\) or \(K(x,\cdot)\) for the output law at input \(x\).
\end{definition}

The first condition says that each input produces a probability law. The second condition is not cosmetic: it is what makes \(x\mapsto K_x\) an admissible conditional system rather than an arbitrary family of probability measures.

On any measurable output space \((Y,\mathcal B)\), give \(\Pcal(Y)\) its \emph{evaluation sigma-field}, generated by \(P\mapsto P(A)\) for \(A\in\mathcal B\). Then \(x\mapsto K_x\) is measurable precisely when \(x\mapsto K_x(A)\) is measurable for every \(A\). No topology is needed for this equivalence.

If \(Y\) has a Polish topology and \(\mathcal B=\mathcal B(Y)\), the evaluation sigma-field is also the Borel sigma-field for the weak topology on \(\Pcal(Y)\). To see one inclusion, \(P\mapsto P(F)\) is Borel for every nonempty closed \(F\): it is the limit of \(P f_n\) for the continuous cutoffs \(f_n(y)=\max\{1-n d(y,F),0\}\). Evaluation on the empty set is constant. Complements and countable disjoint unions preserve Borel evaluation because they give differences from one and countable sums, respectively. The \(\pi\)-\(\lambda\) theorem then extends Borel evaluation from closed sets to all Borel sets.

For the other inclusion, \(P\mapsto Pf\) for bounded continuous \(f\) is measurable in the evaluation sigma-field by simple-function approximation. Finite intersections of inverse images of open intervals under such maps form a base for the weak topology. Since the weak law space is separable and metrizable \cite[Theorem~6.8]{billingsley_1999_convergence}, each weakly open set is a countable union of those basic sets. Hence the entire weak Borel sigma-field is contained in the evaluation sigma-field. In particular, if \(D\) is a Borel function on \(\Pcal(Y)^2\) with the product weak topology, then \(x\mapsto D(K_x,L_x)\) is measurable for kernels \(K,L\) on Polish outputs. The product Borel sigma-field is generated by measurable rectangles because the weak law space is second countable.

If \(P\) is a probability law on \(X\), define its forward image \(PK\) by
\[
    (PK)(A)=\int_X K(x,A)\,P(dx).
\]
This is a probability law: its total mass is one, and countable additivity follows by applying monotone convergence to the sums of \(K(x,A_j)\) for disjoint sets \(A_j\).

For a bounded measurable \(f:Y\to\mathbb R\) or a nonnegative measurable \(f:Y\to[0,\infty]\), define the backward action by
\[
    Kf(x)=\int_Y f(y)\,K(x,dy),
\]
allowing \(+\infty\) in the nonnegative case. For a real-valued measurable \(f\) of either sign, this formula also defines a finite value at every row with \(K|f|(x)<\infty\). On that measurable set, \(Kf=Kf^+-Kf^-\) is measurable. Measurability of \(f\) alone is not enough: if \(K_x\) is standard Cauchy on \(\mathbb R\) and \(f(y)=y\), both \(Kf^+(x)\) and \(Kf^-(x)\) are infinite, so \(Kf(x)\) is undefined.

\begin{proposition}[Forward-backward identity]
\label{prop:kernel-forward-backward}
Let \(K\) be a stochastic kernel from \(X\) to \(Y\), and let \(P\in\Pcal(X)\). If \(f:Y\to\mathbb R\) is bounded measurable or \(f:Y\to[0,\infty]\) is measurable, then \(Kf\) is measurable and
\[
    \int_Y f(y)\,(PK)(dy)
    =
    \int_X Kf(x)\,P(dx).
\]
If \(f:Y\to\mathbb R\) is integrable under \(PK\), then \(Kf\) is defined on a set of full \(P\)-measure and the same identity holds for any measurable extension off that set.
\end{proposition}

\begin{proof}
For \(f=\mathbf 1_A\), the identity is exactly the definition of \(PK\):
\[
    \int_Y \mathbf 1_A(y)\,(PK)(dy)
    =
    (PK)(A)
    =
    \int_X K(x,A)\,P(dx).
\]
Linearity gives the result for nonnegative simple functions. If \(f\geq0\) is measurable, choose nonnegative simple functions \(f_n\uparrow f\), including at points where \(f=+\infty\). Monotone convergence gives both measurability of \(Kf=\lim_n Kf_n\) and the displayed identity. If \(f\) is integrable under \(PK\), the nonnegative case gives \(\int_X K|f|\,dP=\int_Y |f|\,d(PK)<\infty\). Thus \(K|f|<\infty\) \(P\)-almost everywhere. Apply the identity to \(f^+\) and \(f^-\) and subtract their finite integrals. This covers bounded \(f\) as well.
\end{proof}

\begin{definition}[Deterministic kernel]
If \(T:X\to Y\) is measurable, the associated deterministic kernel is
\[
    K_T(x,A)=\mathbf 1_A(T(x)).
\]
Then \(PK_T=T_\# P\), the pushforward law of \(P\) under \(T\), and
\[
    K_Tf(x)=f(T(x)).
\]
\end{definition}

Thus ordinary measurable maps are special stochastic kernels. General kernels add randomization after the input is known.

\begin{definition}[Composition of kernels]
Let \(K\) be a stochastic kernel from \(X\) to \(Y\), and let \(M\) be a stochastic kernel from \(Y\) to \(Z\). Their composition \(KM\) is the stochastic kernel from \(X\) to \(Z\) defined by
\[
    (KM)(x,C)
    =
    \int_Y M(y,C)\,K(x,dy),
    \qquad C\in\mathcal C,
\]
where \((Z,\mathcal C)\) is the output measurable space.
\end{definition}

The order convention is the same as row-vector matrix multiplication: \(K\) acts first, then \(M\). This convention is used later for randomizations, channels, Markov transitions, and integrated discrepancies.

\begin{proposition}[Composition and associativity]
\label{prop:kernel-composition-associativity}
With \(K:X\to Y\) and \(M:Y\to Z\) as above, \(KM\) is a stochastic kernel. For every \(P\in\Pcal(X)\) and every bounded real-valued or nonnegative extended-valued measurable function \(f\) on \(Z\),
\[
    P(KM)=(PK)M,
    \qquad
    (KM)f=K(Mf).
\]
\end{proposition}

\begin{proof}
For fixed \(x\), the map \(C\mapsto (KM)(x,C)\) is the forward image \(K_xM\), a probability measure by the countable-additivity argument for forward images above. For fixed \(C\), the map \(y\mapsto M(y,C)\) is bounded measurable, so \(x\mapsto (KM)(x,C)\) is measurable by Proposition~\ref{prop:kernel-forward-backward} applied to \(K\). Thus \(KM\) is a stochastic kernel.

For \(C\in\mathcal C\),
\[
    P(KM)(C)
    =
    \int_X\int_Y M(y,C)\,K(x,dy)\,P(dx).
\]
The right side is also \(((PK)M)(C)\) by the definition of \(PK\) and Proposition~\ref{prop:kernel-forward-backward}. This proves the forward identity. For the backward identity, apply the same proposition to input law \(K_x\), kernel \(M\), and function \(f\). It gives \(\int_Z f\,d(K_xM)=\int_Y Mf\,dK_x\) at every \(x\). In the nonnegative case the right side remains defined even when \(Mf\) takes the value \(+\infty\).
\end{proof}

\begin{example}[Finite kernel as a matrix]
If \(X=\{1,2\}\) and \(Y=\{a,b,c\}\), a stochastic kernel is a row-stochastic matrix
\[
    K=
    \begin{pmatrix}
    K(1,a) & K(1,b) & K(1,c)\\
    K(2,a) & K(2,b) & K(2,c)
    \end{pmatrix}.
\]
If \(P=(P(1),P(2))\), then \(PK\) is the usual row-vector matrix product.
\end{example}

\begin{example}[Finite composition]
If \(K\) is an \(m\times n\) row-stochastic matrix and \(M\) is an \(n\times r\) row-stochastic matrix, then \(KM\) is the usual matrix product. The entry
\[
    (KM)_{i\ell}
    =
    \sum_{j=1}^n K_{ij}M_{j\ell}
\]
is the probability of ending at output state \(\ell\) after first sampling an intermediate state \(j\) according to row \(i\) of \(K\), and then sampling from row \(j\) of \(M\).
\end{example}

\begin{warning}[A family of laws is not automatically a kernel]
It is not enough to assign a probability law \(K_x\in\Pcal(Y)\) to each \(x\). The assignment must be measurable in \(x\). This issue is invisible in finite spaces but becomes central for conditional laws, integrated discrepancies, and measurable selection arguments.
\end{warning}

\begin{remark}[Terminology across fields]
The same mathematical object appears under several names. In statistics it may be a randomization or decision rule; in information theory, a channel; in Markov-chain theory, a transition kernel; in reinforcement learning, a transition model or randomized policy. The notation differs, but the two actions \(P\mapsto PK\) and \(f\mapsto Kf\) are the common core.
\end{remark}

\section{Positive-definite kernels}

The word kernel has another meaning in RKHS theory. In this subsection \(k\) is not a stochastic kernel; it is a function that behaves like an inner product after a possible nonlinear feature map.

\begin{definition}[Positive-definite kernel]
Let \(Y\) be a set. A function \(k:Y\times Y\to\mathbb R\) is \emph{positive definite} if it is symmetric and, for every finite collection \(y_1,\ldots,y_n\in Y\) and coefficients \(a_1,\ldots,a_n\in\mathbb R\),
\[
    \sum_{i,j=1}^n a_i a_j k(y_i,y_j)\geq0.
\]
Equivalently, every finite Gram matrix \((k(y_i,y_j))_{i,j}\) is positive semidefinite.
\end{definition}

\begin{example}[Finite-dimensional feature map]
If \(\Phi:Y\to\mathbb R^d\) and
\[
    k(y,z)=\langle \Phi(y),\Phi(z)\rangle_{\mathbb R^d},
\]
then \(k\) is positive definite because
\[
    \sum_{i,j=1}^n a_i a_j k(y_i,y_j)
    =
    \left\|\sum_{i=1}^n a_i\Phi(y_i)\right\|_{\mathbb R^d}^2
    \geq0.
\]
This example explains the name: positive-definite kernels are inner products in explicit or implicit feature spaces.
\end{example}

\begin{theorem}[Moore--Aronszajn theorem]
\label{thm:moore-aronszajn-prelim}
For every positive-definite kernel \(k\) on \(Y\), there exists a Hilbert space \(\Hcal_k\) of functions on \(Y\) such that:
\begin{enumerate}[label=(\roman*)]
    \item \(k(\cdot,y)\in\Hcal_k\) for every \(y\in Y\);
    \item the \emph{reproducing property}
    \[
        f(y)=\langle f,k(\cdot,y)\rangle_{\Hcal_k}
    \]
    holds for every \(f\in\Hcal_k\) and \(y\in Y\);
    \item the linear span of \(\{k(\cdot,y):y\in Y\}\) is dense in \(\Hcal_k\).
\end{enumerate}
The space \(\Hcal_k\) is unique up to the natural Hilbert-space isometry preserving the functions \(k(\cdot,y)\). It is called the reproducing kernel Hilbert space associated with \(k\).
\end{theorem}

We use Theorem~\ref{thm:moore-aronszajn-prelim} as a structural fact rather than proving it here. The construction starts from finite linear combinations of sections \(k(\cdot,y)\), defines their inner product by the Gram formula, quotients out zero-norm combinations, and completes the resulting pre-Hilbert space.

\begin{definition}[Canonical feature map]
The \emph{canonical feature map} associated with \(k\) is
\[
    \Phi_k:Y\to\Hcal_k,
    \qquad
    \Phi_k(y)=k(\cdot,y).
\]
It satisfies
\[
    k(y,z)=\langle \Phi_k(y),\Phi_k(z)\rangle_{\Hcal_k}.
\]
\end{definition}

\begin{remark}[Point evaluations are continuous]
The reproducing property and Cauchy--Schwarz give
\[
    |f(y)|
    =
    |\langle f,k(\cdot,y)\rangle_{\Hcal_k}|
    \leq
    \|f\|_{\Hcal_k}\sqrt{k(y,y)}.
\]
Thus evaluation at \(y\) is continuous. It is called reproducing because the inner product with the single section \(k(\cdot,y)\) recovers the value \(f(y)\).
\end{remark}

\begin{proposition}[Mean embeddings represent RKHS expectations]
\label{prop:prelim-mean-embedding-expectation}
Let \(k\) be positive definite and jointly measurable on the product of a measurable space \(Y\) with itself. For a probability law \(P\) assume
\begin{equation}
    \int_Y \sqrt{k(y,y)}\,P(dy)<\infty.
    \label{eq:rkhs-mean-moment}
\end{equation}
Then every \(f\in\Hcal_k\) is measurable and \(P\)-integrable. The \emph{kernel mean embedding} is the unique \(m_P\in\Hcal_k\) satisfying
\[
    \int_Y f(y)\,P(dy)
    =
    \langle f,m_P\rangle_{\Hcal_k}.
\]
\end{proposition}

\begin{proof}
Each kernel section is measurable by joint measurability. For any \(f\in\Hcal_k\), approximate it in Hilbert norm by a sequence from the finite span of sections. Continuity of evaluation gives pointwise convergence on \(Y\), so \(f\) is measurable. The diagonal bound now gives
\[
    |Pf|\leq \int |f(y)|\,P(dy)
    \leq \|f\|_{\Hcal_k}\int \sqrt{k(y,y)}\,P(dy).
\]
Thus \(f\mapsto Pf\) is a bounded linear functional. The Riesz representation theorem gives its unique representing vector.
\end{proof}

\paragraph{When the mean is a Bochner integral.}
If \(\Phi_k\) is also strongly \(P\)-measurable, meaning a norm limit of measurable finite-valued simple maps \(P\)-almost surely, then \eqref{eq:rkhs-mean-moment} gives the Bochner integral of \(\Phi_k\). Taking its inner product with any \(f\in\Hcal_k\) gives \(Pf\), so it equals the Riesz mean above. A bounded diagonal guarantees the norm moment, not strong measurability. If \(\Hcal_k\) is separable, the measurable scalar evaluations and diagonal make \(\|\Phi_k(y)-v\|\) measurable for each \(v\). Approximating by a nearest vector among the first \(n\) points of a countable dense set, taking the first index in a tie, then gives strongly measurable features. A continuous kernel on a separable metric space also has separable RKHS: \(\|\Phi_k(y)-\Phi_k(z)\|^2=k(y,y)+k(z,z)-2k(y,z)\) gives continuity of the feature map and the images of a countable dense set span a dense subspace.

Throughout these notes the mean defaults to the Riesz vector; claims about Bochner integrals or Hilbert-valued random variables specify strong measurability separately. Chapter~\ref{chap:ipm-rkhs-mmd-energy} gives an example where the two existence statements differ.

\begin{example}[Linear kernel]
On \(Y=\mathbb R^d\), \(v\mapsto[y\mapsto\langle v,y\rangle]\) identifies \(\mathbb R^d\) isometrically with the RKHS of the linear kernel \(k(y,z)=\langle y,z\rangle\). Under this identification the canonical feature at \(y\) is the vector \(y\). For laws with finite first moment the mean embedding is
\[
    m_P=\E_P Y.
\]
Consequently, the linear kernel is not characteristic on the class of laws with finite first moment: distinct laws with the same mean have zero MMD.
\end{example}

\begin{warning}[Two meanings of kernel]
Uppercase \(K,L,M\) denote stochastic kernels. Lowercase \(k\) denotes a positive-definite RKHS kernel. Confusing these two meanings is one of the easiest ways to misread the MMD and Markov-kernel sections.
\end{warning}

\begin{warning}[Positive definite does not mean characteristic]
Positive definiteness gives an RKHS and Hilbert-space geometry. It does not by itself imply that \(P\mapsto m_P\) is injective. Whether an RKHS kernel distinguishes all laws in a class is the characteristic-kernel question studied in Chapter~\ref{chap:ipm-rkhs-mmd-energy}.
\end{warning}

For background on RKHS kernel methods and kernel mean embeddings, see Hofmann, Scholkopf, and Smola \cite{hofmann_scholkopf_smola_2008}, Sriperumbudur et al.\ \cite{sriperumbudur_gretton_fukumizu_scholkopf_lanckriet_2010}, and Muandet et al.\ \cite[Section~3.1, Lemma~3.1]{muandet_fukumizu_sriperumbudur_scholkopf_2017} for the bounded-functional construction.

\section{Couplings, density ratios, and witnesses}

This section fixes three pieces of notation that reappear throughout the text. Couplings support optimal transport, density ratios support \(f\)-divergences, and witness classes support IPMs. They are different mathematical mechanisms, not three presentations of the same object.

\begin{definition}[Coupling]
Let \(P,Q\in\Pcal(Y)\) on a common measurable space \((Y,\mathcal A)\). A \emph{coupling} of \(P\) and \(Q\) is a probability law \(\pi\) on \((Y\times Y,\mathcal A\otimes\mathcal A)\) such that
\[
    \pi(A\times Y)=P(A),
    \qquad
    \pi(Y\times A)=Q(A),
    \qquad A\in\mathcal A.
\]
The set of all couplings is denoted by \(\Pi(P,Q)\).
\end{definition}

Equivalently, if \((Y_1,Y_2)\sim\pi\), then \(Y_1\sim P\) and \(Y_2\sim Q\). A coupling specifies how the two marginals are paired; it does not require the laws to have densities.

\begin{proposition}[Elementary coupling facts]
\label{prop:prelim-coupling-facts}
For any \(P,Q\in\Pcal(Y)\), the set \(\Pi(P,Q)\) is nonempty and convex. If \(P=Q\), then the diagonal law \((y\mapsto(y,y))_\#P\) is a coupling of \(P\) with itself.
\end{proposition}

\begin{proof}
The product law \(P\otimes Q\) has first marginal \(P\) and second marginal \(Q\), so \(\Pi(P,Q)\neq\varnothing\). If \(\pi_0,\pi_1\in\Pi(P,Q)\) and \(0\leq t\leq1\), then \(t\pi_0+(1-t)\pi_1\) is a probability law whose first marginal is
\[
    tP+(1-t)P=P
\]
and whose second marginal is \(Q\). Hence the coupling set is convex.

For \(P=Q\), let \(\Delta:Y\to Y\times Y\) be \(\Delta(y)=(y,y)\). The pushforward \(\Delta_\#P\) is a probability law on \(Y\times Y\). Its first and second coordinate marginals are both \(P\), because each coordinate projection composed with \(\Delta\) is the identity map on \(Y\).
\end{proof}

\begin{example}[Finite coupling matrix]
If \(Y=\{1,\ldots,n\}\), \(P=(p_i)\), and \(Q=(q_j)\), then a coupling is a nonnegative matrix \(\Pi=(\Pi_{ij})\) satisfying
\[
    \sum_{j=1}^n \Pi_{ij}=p_i,
    \qquad
    \sum_{i=1}^n \Pi_{ij}=q_j.
\]
The independent coupling is \(\Pi_{ij}=p_iq_j\). If \(P=Q\), the diagonal coupling has \(\Pi_{ii}=p_i\) and \(\Pi_{ij}=0\) for \(i\neq j\).
\end{example}

\begin{definition}[Absolute continuity and density ratio]
For probability laws \(P,Q\) on a common measurable space, \(P\ll Q\) means that \(Q(A)=0\) implies \(P(A)=0\). In that case the Radon--Nikodym derivative \(dP/dQ\) is a nonnegative measurable function, unique \(Q\)-almost surely, satisfying
\[
    P(A)=\int_A \frac{dP}{dQ}\,dQ,
    \qquad A\in\mathcal A.
\]
The derivative \(dP/dQ\) is also called the likelihood ratio or density ratio of \(P\) relative to \(Q\).
\end{definition}

If both laws are dominated by a \(\sigma\)-finite measure \(\eta\) (for example \(\eta=P+Q\)), the Radon--Nikodym theorem supplies densities
\[
    P(dy)=p(y)\eta(dy),
    \qquad
    Q(dy)=q(y)\eta(dy).
\]
The arguments below also work with a non-\(\sigma\)-finite reference if the indicated densities already exist. In either case take finite versions of \(p,q\) outside an \(\eta\)-null set. Then \(P\ll Q\) holds exactly when \(p=0\) \(\eta\)-a.e. on \(\{q=0\}\): necessity follows by testing that set, and sufficiency follows because any \(Q\)-null set has \(q=0\) \(\eta\)-a.e. on it. In this case, integrating \(p/q\) on \(\{q>0\}\) against \(Q\) recovers \(P\), so \(dP/dQ=p/q\) there, \(Q\)-a.e. Without \(P\ll Q\), that ratio does not account for the \(P\)-mass on \(\{q=0\}\).

Domination alone does not supply a density. Lebesgue probability on \([0,1]\) is absolutely continuous with respect to counting measure because the latter has no nonempty null sets. But a nonnegative function with finite counting integral can be positive at only countably many points, so it cannot represent Lebesgue probability.

\begin{proposition}[Finite density-ratio identity]
\label{prop:prelim-finite-density-ratio}
Let \(Y=\{1,\ldots,n\}\), \(P=(p_i)\), and \(Q=(q_i)\). Then \(P\ll Q\) if and only if \(q_i=0\) implies \(p_i=0\). In that case, for every function \(h:Y\to\mathbb R\),
\[
    \sum_{i=1}^n h(i)p_i
    =
    \sum_{i:q_i>0} h(i)\frac{p_i}{q_i}q_i.
\]
\end{proposition}

\begin{proof}
If \(q_i=0\) and \(p_i>0\), then \(Q(\{i\})=0\) but \(P(\{i\})>0\), so \(P\not\ll Q\). Conversely, if \(q_i=0\) implies \(p_i=0\), then every set with \(Q\)-mass zero consists only of indices with \(q_i=0\), hence has \(P\)-mass zero. The displayed identity follows by writing \(p_i=(p_i/q_i)q_i\) on the indices with \(q_i>0\); indices with \(q_i=0\) also have \(p_i=0\) and contribute nothing.
\end{proof}

\begin{warning}[Density ratios are directional]
The statement \(P\ll Q\) is not symmetric. If \(P\ll Q\), the ratio \(dP/dQ\) exists, but \(dQ/dP\) may not. This is why \(\KL(P\|Q)\) and \(\KL(Q\|P)\) can behave very differently.
\end{warning}

\begin{definition}[Witness class and IPM]
Let \(\Fcal\) be a nonempty class of measurable real-valued functions, and let \(\mathcal C\subseteq\Pcal(Y)\) be a class on which every \(f\in\Fcal\) is integrable: \(\int |f|\,dP<\infty\) for every \(P\in\mathcal C\). We write
\[
    Pf=\int_Y f\,dP.
\]
The integral probability metric (IPM) associated with \(\Fcal\) is
\[
    \gamma_{\Fcal}(P,Q)=\sup_{f\in\Fcal}|Pf-Qf|.
\]
Each difference is real, but the supremum may be \(+\infty\).
\end{definition}

The functions in \(\Fcal\) are called witnesses because a function \(f\) with \(Pf\neq Qf\) witnesses a difference between the two laws.

\begin{proposition}[Basic IPM properties]
\label{prop:prelim-ipm-basic}
Under the assumptions above, \(\gamma_{\Fcal}\) is a possibly extended pseudometric: it is nonnegative, symmetric, satisfies the triangle inequality, and vanishes on the diagonal. It is an ordinary metric on \(\mathcal C\) if and only if it is finite for every pair in \(\mathcal C\) and \(\Fcal\) separates laws in \(\mathcal C\), meaning that for every distinct \(P,Q\in\mathcal C\) there is \(f\in\Fcal\) with \(Pf\neq Qf\). If only separation holds, the result is an extended metric.
\end{proposition}

\begin{proof}
Nonnegativity and symmetry follow from the absolute value. Also \(\gamma_{\Fcal}(P,P)=0\). For the triangle inequality, let \(P,Q,R\) be laws and \(f\in\Fcal\). Then
\[
    |Pf-Rf|
    \leq
    |Pf-Qf|+|Qf-Rf|
    \leq
    \gamma_{\Fcal}(P,Q)+\gamma_{\Fcal}(Q,R).
\]
Taking the supremum over \(f\in\Fcal\) gives the triangle inequality, also when the right side is infinite. Finally, \(\gamma_{\Fcal}(P,Q)=0\) holds exactly when \(Pf=Qf\) for every \(f\in\Fcal\). This proves the separation criterion; pairwise finiteness is the additional requirement for an ordinary metric.
\end{proof}

\begin{example}[Too few witnesses]
If \(\Fcal=\{1\}\) contains only the constant-one function, then \(\gamma_{\Fcal}(P,Q)=0\) for all probability laws \(P,Q\), because both integrate the constant-one function to one. This is a pseudometric but not a useful metric. Richness of the witness class is therefore a mathematical assumption, not a decorative detail.
\end{example}

Separation and finiteness are independent requirements. On \(Y=\{0,1\}\), take \(\Fcal=\{n\mathbf 1_{\{1\}}:n=1,2,\ldots\}\). For any two distinct laws, \(P(\{1\})\neq Q(\{1\})\), so the class separates them but
\[
    \gamma_{\Fcal}(P,Q)=\sup_{n\geq1}n|P(\{1\})-Q(\{1\})|=+\infty.
\]
Each witness is bounded; what fails here is a bound uniform over the class.

Couplings, density ratios, and witnesses correspond to three later chapters: Chapter~\ref{chap:optimal-transport} optimizes over couplings, Chapter~\ref{chap:f-divergences} applies convex functions to density ratios, and Chapter~\ref{chap:ipm-rkhs-mmd-energy} optimizes expectation differences over witness classes. Standard references for these viewpoints include Peyre and Cuturi \cite{peyre_cuturi_2019}, Sason and Verdu \cite{sason_verdu_2016}, and Sriperumbudur et al.\ \cite{sriperumbudur_gretton_fukumizu_scholkopf_lanckriet_2010}.

\section{Experiments and conditional systems}
\label{sec:conditional-law-conventions}

A statistical experiment specifies an observation measurable space \((Y,\mathcal B)\) and a law \(P_\theta\) on that space for each \(\theta\in\Theta\). We write
\[
    \Ecal=\{P_\theta:\theta\in\Theta\}.
\]
as shorthand for the indexed family, not for an unordered set of its values. To compare experiments the two families use the same parameter indexing, but their observation spaces can differ. A randomization between experiments is a stochastic kernel used to simulate one observation system from another.

A specified stochastic kernel gives a probability row at every input.
A conditional law derived from a joint probability \(P\) on standard
Borel \(X\times Y\) instead gives a kernel \(K\) through
\[
    P(A\times B)=\int_A K(x,B)\,P_X(dx)
    \qquad(A\in\mathcal B(X),\ B\in\mathcal B(Y)),
\]
where \(P_X\) is the input marginal. Existence is the regular conditional
distribution theorem \cite[Section~4.1.3]{durrett_2019_probability}.
For uniqueness, two such kernels agree \(P_X\)-a.e.\ on each event of a
countable generating algebra of \(\mathcal B(Y)\). Removing the union
of the exceptional sets gives equality of the entire probability row
outside a single \(P_X\)-null set.

In examples involving two kernels, let \(\mu\) be an input probability
and \(D\) a nonnegative discrepancy between output laws. Write
\[
    I_D(K,L;\mu)=\int_X D(K(x,\cdot),L(x,\cdot))\,\mu(dx).
\]
For \(1\leq p<\infty\),
\[
    d_{D,p,\mu}(K,L)
    =
    \left(\int_X D(K(x,\cdot),L(x,\cdot))^p\,\mu(dx)\right)^{1/p}.
\]

\begin{warning}
A measurable nonnegative integrand defines an extended integral;
finiteness is a separate condition. For a separating \(D\), zero
integrated discrepancy implies equality \(\mu\)-a.e., not everywhere.
If \(K,L\) are conditional versions from joint laws \(P,Q\), then
\(\mu\ll P_X\) and \(\mu\ll Q_X\) suffice to make the integrated
comparison independent of the versions. A literal supremum over all
input points does not generally have this invariance. When \(\mu\)
charges every nonempty open set and the two row maps are continuous
for a metric \(D\), their row distance is continuous, so a.e.\ equality
does imply equality everywhere. Full support alone is not enough.
\end{warning}

\section{Exercises}

\begin{exercise}[Object classification]
\label{ex:prelim:object-classification}
Classify \(P\), \(K\), \(K(x,\cdot)\) at fixed \(x\), \(k\), \(k(y,z)\) at fixed \(y,z\), \(\mathcal E=(P_\theta)_{\theta\in\Theta}\), \(\KL(P\|Q)\), and \(\alpha_{\TV}(K)\). Distinguish functions from their values and laws from families of laws.
\end{exercise}

\begin{exercise}[Base-point independence; proof; medium]
\label{ex:prelim:base-point-independence}
Let \((Y,d)\) be a metric space, let \(p\geq1\), and let \(P\in\Pcal(Y)\). Prove that if \(\int d(y,y_0)^p\,P(dy)<\infty\) for one \(y_0\in Y\), then \(\int d(y,y_1)^p\,P(dy)<\infty\) for every \(y_1\in Y\).
\end{exercise}

\begin{exercise}[Pushforward identity; proof; medium]
\label{ex:prelim:pushforward-identity}
Let \(T:(Y,\mathcal A)\to(Z,\mathcal C)\) be measurable. Prove that \(T_\#P\) is a probability law on \(Z\), and prove
\[
    \int_Z g\,d(T_\#P)=\int_Y g\circ T\,dP
\]
for bounded measurable \(g\).
\end{exercise}

\begin{exercise}[Which assumptions are needed?]
\label{ex:prelim:which-assumptions-are-needed}
For each task, state whether a measurable space, topological space, metric space, or Polish space is the natural minimum assumption in these notes:
\begin{enumerate}[label=(\roman*)]
    \item defining total variation;
    \item defining weak convergence;
    \item defining the possibly infinite transport cost and choosing a common domain for the finite metric \(W_p\);
    \item making \(x\mapsto K_x\) measurable for the evaluation sigma-field, versus using the weak Borel structure on the law space.
\end{enumerate}
\end{exercise}

\begin{exercise}[Finite-feature kernels; proof; medium]
\label{ex:prelim:finite-feature-kernels}
Let \(\Phi:Y\to\mathbb R^d\) and define
\[
    k(y,z)=\langle \Phi(y),\Phi(z)\rangle_{\mathbb R^d}.
\]
Prove that \(k\) is positive definite.
\end{exercise}

\begin{exercise}[A small Gram matrix; computation; easy-medium]
\label{ex:prelim:a-small-gram-matrix}
Let \(Y=\mathbb R\), let \(k(y,z)=yz+1\), and take \(y_1=-1\), \(y_2=0\), \(y_3=2\). Write the \(3\times3\) Gram matrix \((k(y_i,y_j))_{i,j}\). Verify that it is positive semidefinite by identifying an explicit feature map.
\end{exercise}

\begin{exercise}[Linear-kernel MMD; concept and computation; medium]
\label{ex:prelim:linear-kernel-mmd}
Anticipating Chapter~\ref{chap:ipm-rkhs-mmd-energy}, define the RKHS mean-embedding distance associated with \(k\) by
\[
    \MMD_k(P,Q)=\|m_P-m_Q\|_{\Hcal_k}.
\]
For probability laws on \(\mathbb R\) with finite first moments, use the linear kernel \(k(y,z)=yz\). Show that
\[
    \MMD_k(P,Q)=\left|\E_P Y-\E_Q Y\right|.
\]
Give two distinct probability laws with zero linear-kernel MMD.
\end{exercise}

\begin{exercise}[Coupling set; proof; easy-medium]
\label{ex:prelim:coupling-set}
Let \(P,Q\in\Pcal(Y)\) on a measurable space. Prove directly that \(\Pi(P,Q)\) is nonempty and convex.
\end{exercise}

\begin{exercise}[Diagonal coupling; proof; easy-medium]
\label{ex:prelim:diagonal-coupling}
Let \(P\in\Pcal(Y)\) and let \(\Delta(y)=(y,y)\). Prove that \(\Delta_\#P\in\Pi(P,P)\). If \(Y=\{1,2,3\}\) and \(P=(1/2,1/3,1/6)\), write the corresponding coupling matrix.
\end{exercise}

\begin{exercise}[Finite density ratio; computation; medium]
\label{ex:prelim:finite-density-ratio}
Let \(Y=\{1,2,3\}\), \(P=(1/2,1/2,0)\), and \(Q=(1/4,3/4,0)\). Verify that \(P\ll Q\) and compute \(dP/dQ\) on the support of \(Q\). Then change \(P\) to \(P'=(1/2,1/4,1/4)\) and explain why \(P'\not\ll Q\).
\end{exercise}

\begin{exercise}[IPM pseudometric and nonseparation; proof; medium]
\label{ex:prelim:ipm-pseudometric-and-nonseparation}
On a class of laws integrating every witness in a nonempty \(\Fcal\), prove the triangle inequality even if the supremum can be infinite. Then take \(\Fcal=\{1,y\}\) on \(Y=\mathbb R\) and construct two distinct finite-first-moment laws with \(\gamma_{\Fcal}=0\).
\end{exercise}

\begin{exercise}[Finite kernel action]
\label{ex:prelim:finite-kernel-action}
Let \(X=\{1,2\}\), \(Y=\{a,b\}\),
\[
    P=(1/4,3/4),
    \qquad
    K=
    \begin{pmatrix}
    1 & 0\\
    1/3 & 2/3
    \end{pmatrix}.
\]
Compute \(PK\).
\end{exercise}

\begin{exercise}[Backward action]
\label{ex:prelim:backward-action}
For the same finite kernel \(K\), let \(f(a)=2\) and \(f(b)=-1\). Compute \(Kf(1)\) and \(Kf(2)\). Verify the identity
\[
    (PK)f=P(Kf).
\]
Now let \(M\) be the one-row kernel whose output is standard Cauchy on \(\mathbb R\), and let \(g(y)=y\). Explain why \(Mg\) is undefined and \(Mg^+=+\infty\), where \(g^+(y)=\max(y,0)\). If a deterministic kernel \(K_0\) sends an input to that sole row of \(M\), evaluate \((K_0M)g^+\) and \(K_0(Mg^+)\).
\end{exercise}

\begin{exercise}[Finite kernel composition]
\label{ex:prelim:finite-kernel-composition}
Let \(Y=\{a,b\}\), \(Z=\{0,1\}\), and
\[
    M=
    \begin{pmatrix}
    3/4 & 1/4\\
    1/5 & 4/5
    \end{pmatrix},
\]
where rows are indexed by \(a,b\) and columns by \(0,1\). Compute the composed kernel \(KM\) using the \(K\) from the finite-kernel-action exercise.
\end{exercise}

\begin{exercise}[Deterministic kernel]
\label{ex:prelim:deterministic-kernel}
Let \(T:\mathbb R\to\mathbb R\) be \(T(x)=x^2\), and let \(K_T(x,A)=\mathbf 1_A(T(x))\). Show that \(K_T\) is a stochastic kernel and that \(PK_T=T_\#P\).
\end{exercise}

\begin{exercise}[Why domination matters]
\label{ex:prelim:why-domination-matters}
Let \(P=\delta_0\) and \(Q=\delta_1\) on \(\mathbb R\). Explain why \(dP/dQ\) does not exist even though both laws have densities against \(P+Q\). Then let \(\eta\) be counting measure on the Borel sets of \([0,1]\) and let \(U\) be Lebesgue probability. Prove that \(U\ll\eta\) but \(U\) has no density against \(\eta\). Hint: if \(u\geq0\) has finite counting integral, examine \(\{u\geq1/n\}\).
\end{exercise}

\begin{exercise}[Almost-everywhere equality]
\label{ex:prelim:almost-everywhere-equality}
Let \(X=[0,1]\), let \(\mu\) be Lebesgue measure, and suppose two kernels \(K,L\) differ only at \(x=0\). If \(D\) is bounded, what is \(I_D(K,L;\mu)\)? What does this show about integrated discrepancies?
\end{exercise}

%% file: chapters/chapter_03_six_mechanisms.tex
\chapter{Six Mechanisms for Comparing Probability Laws}
\label{chap:six-mechanisms}

\section{Purpose of the Chapter}

This chapter explains the organizing idea behind these notes: most statistical discrepancies between probability laws are not isolated formulas. They arise from a small number of mathematical mechanisms. Once the mechanism is known, many properties become predictable: whether the object is symmetric, whether a triangle inequality is plausible, what topology it induces, how it can be estimated, and what algorithms are natural.

The chapter is deliberately elementary and explicit. We assume familiarity with measure theory, probability, linear algebra, and basic convex analysis, but not with optimal transport, reproducing kernel Hilbert spaces, or Le Cam theory.

\begin{remark}[Why there are six mechanisms]
The number six is an organizing choice, not an exhaustive
classification theorem. For example, the univariate
Kolmogorov distance compares expectations of half-line
indicators; Sadhanala et al.\ \cite{sadhanala_wang_tibshirani_2019}
develop a higher-order extension on the real line.
The Cram\'er distance takes a norm of a CDF difference
\cite[Section~4.1, Definition~3]{rowland_etal_2018_categorical}.
These comparisons illustrate why the witness and embedding
viewpoints can both be useful on ordered spaces.
\end{remark}

\begin{historicalnote}[Why a taxonomy is useful]
Probability metrics, information divergences, optimal transport distances, kernel tests, and statistical-experiment distances were not developed as one unified theory. They grew out of different problems: convergence of probability laws, information and coding, mass transportation, nonparametric testing, decision-theoretic comparison, and stability of Markov processes. The point of this chapter is not to erase those histories. It is to give a common mathematical language that makes later comparisons possible.
\end{historicalnote}

\begin{remark}[See also]
This chapter is a map. Chapters~\ref{chap:ipm-rkhs-mmd-energy} and~\ref{chap:optimal-transport} develop two of the mechanisms in detail. Later chapters will treat classical probability metrics, $f$-divergences, experiment comparison, estimation and computation, applications, and conditional laws, stochastic kernels, channels, and statistical systems.
\end{remark}

\section{The Basic Problem}

Let $P$ and $Q$ be probability measures on a measurable space $Y$. A statistical distance, divergence, or discrepancy is a numerical object intended to quantify how different $P$ and $Q$ are. Different fields use different words:
\begin{itemize}
    \item probability theory often emphasizes metrics that encode convergence;
    \item statistics often emphasizes tests, losses, and risks;
    \item information theory often emphasizes divergences and data processing;
    \item optimal transport emphasizes couplings and geometry;
    \item machine learning emphasizes estimators, kernels, and computation;
    \item decision theory compares entire experiments rather than individual laws.
\end{itemize}

\begin{warning}[Terminology]
Not every useful discrepancy is a metric. A metric must be nonnegative, symmetric, satisfy the triangle inequality, and vanish only when the two objects are equal. Kullback-Leibler divergence is not symmetric and does not satisfy the triangle inequality. Le Cam deficiency is not a distance between two single probability laws. A Dobrushin coefficient is a contraction constant for a stochastic kernel. These objects are useful, but calling all of them ``distances'' hides important structure.
\end{warning}

\section{Mechanism I: Supremum over Test Functions}

\subsection{Definition and First Intuition}

The most direct way to compare $P$ and $Q$ is to ask whether they assign similar expectations to a class of test functions.

\begin{definition}[Integral probability metric]
Let $\Fcal$ be a nonempty class of measurable real-valued functions on $Y$. Work on a class of laws $\mathcal C$ for which every $f\in\Fcal$ is integrable. For $P,Q\in\mathcal C$, the integral probability metric induced by $\Fcal$ is
\[
    \gamma_{\Fcal}(P,Q)
    =
    \sup_{f\in\Fcal}|Pf-Qf|.
\]
All the differences are real, but the supremum may be infinite.
\end{definition}

The class $\Fcal$ determines what differences the discrepancy can see. Enlarging the witness class can only increase the discrepancy, but an estimator then has to control more witnesses. How difficult that is depends on the class and the sampling model, not merely on the number of witnesses.

\begin{example}[Three witness classes]
The same formula gives different classical discrepancies:
\begin{enumerate}[label=(\roman*)]
    \item If $\Fcal$ is the unit ball of bounded measurable functions, $\gamma_{\Fcal}$ gives total variation up to a conventional factor.
    \item If $\Fcal$ is a bounded-Lipschitz ball on a Polish metric space, $\gamma_{\Fcal}$ metrizes weak convergence under standard assumptions.
    \item If $\Fcal$ is the unit ball of a reproducing kernel Hilbert space, $\gamma_{\Fcal}$ is maximum mean discrepancy on the domain where the mean embeddings exist.
\end{enumerate}
\end{example}

\begin{example}[Distribution-function discrepancies]
On $Y=\mathbb R$, the Kolmogorov distance compares
\[
    \sup_t |P((-\infty,t])-Q((-\infty,t])|.
\]
This is an IPM over indicator functions of half-lines. With a fixed reference measure \(\eta\), a Cramer--von Mises-type loss instead integrates \((F_P-F_Q)^2\) against \(\eta\). Its root is an \(L^2(\eta)\) distance between distribution functions on the finite-valued domain discussed in Chapter~\ref{chap:classical-probability-metrics}. The squared loss need not satisfy the triangle inequality, and a data-dependent reference is a different construction.
\end{example}

\subsection{Why the Triangle Inequality Is Automatic}

The proof is short but important because it illustrates how mechanism controls properties.

\begin{lemma}[IPM triangle inequality]
Under the integrability assumptions above, $\gamma_{\Fcal}$ satisfies the triangle inequality on $\mathcal C$, also for extended values.
\end{lemma}

\begin{proof}
For each $f\in\Fcal$,
\[
    |Pf-Rf|
    \leq |Pf-Qf|+|Qf-Rf|
    \leq \gamma_{\Fcal}(P,Q)+\gamma_{\Fcal}(Q,R).
\]
Taking the supremum over $f\in\Fcal$ gives the result.
\end{proof}

\begin{remark}[What is not automatic]
To obtain an ordinary metric, two further requirements are separate: all pairwise suprema must be finite, and $\Fcal$ must separate laws in $\mathcal C$. A class of constants cannot separate any pair. The scaled-indicator example in Chapter~\ref{chap:preliminaries} shows that even a separating class of individually bounded witnesses can give an infinite supremum.
\end{remark}

\subsection{Duality and Estimation}

The IPM mechanism is functional analytic. It pairs a signed measure $P-Q$ with test functions:
\[
    Pf-Qf = \int f\,d(P-Q).
\]
Taking an absolute value is equivalent to allowing both signs of every witness:
\[
    \gamma_{\Fcal}(P,Q)
    =
    \sup_{f\in\Fcal\cup(-\Fcal)}\int f\,d(P-Q),
    \qquad -\Fcal=\{-f:f\in\Fcal\}.
\]
Thus the IPM is the support function of the symmetrized witness class evaluated at $P-Q$. The original class alone suffices if it is already symmetric under sign change. This viewpoint underlies total variation duality, bounded-Lipschitz metrics, Kantorovich-Rubinstein duality for $W_1$ on the finite-first-moment domain, and RKHS representations of MMD \cite{sriperumbudur_fukumizu_lanckriet_2009_ipm,sriperumbudur_gretton_fukumizu_scholkopf_lanckriet_2010,gretton_borgwardt_rasch_scholkopf_smola_2012}.

For the plug-in estimator based on empirical laws $P_n,Q_m$, the triangle inequality gives, whenever the two quantities on the left are finite,
\[
    |\gamma_{\Fcal}(P_n,Q_m)-\gamma_{\Fcal}(P,Q)|
    \leq \gamma_{\Fcal}(P_n,P)+\gamma_{\Fcal}(Q_m,Q).
\]
The right side contains one empirical-process supremum per sample. To turn such a bound into an ordinary probability statement, check measurability of the suprema. The choice of witness class then determines which tools are useful, such as VC theory, Rademacher complexity, or RKHS concentration.

\section{Mechanism II: Convex Density-Ratio Integrals}

\subsection{Definition}

A second mechanism penalizes a density ratio rather than evaluating the signed difference $P-Q$ against witnesses. It starts with a ratio when $P\ll Q$ but also assigns a cost to mass that has no counterpart under $Q$.

\begin{definition}[$f$-divergence]
Let $f:[0,\infty)\to(-\infty,\infty]$ be convex and lower semicontinuous, with $f(1)=0$. If $P\ll Q$, the $f$-divergence from $P$ to $Q$ is
\[
    D_f(P\|Q)
    =
    \int f\!\left(\frac{dP}{dQ}\right)\,dQ,
\]
where a zero ratio is evaluated using $f(0)=\lim_{t\downarrow0}f(t)$. For arbitrary $P,Q$, Definition~\ref{def:f-divergence-perspective} gives the full convention: for densities $p,q$ relative to a common dominating measure such as $P+Q$, the integrand on $\{q=0<p\}$ is $p f_\infty$, where $f_\infty=\lim_{t\to\infty}f(t)/t$. It is zero wherever $p=q=0$.
\end{definition}

Examples include Kullback-Leibler divergence, reverse Kullback-Leibler divergence, chi-square divergence, total variation in an $f$-divergence form, Hellinger-type divergences, and Jensen-Shannon-type quantities \cite{sason_verdu_2016,sason_2018,nielsen_2019_js}. Renyi divergences are closely related through power integrals of density ratios, but the logarithm means they should be handled as a related information-divergence family rather than identified naively with ordinary $f$-divergences \cite{van_erven_harremoes_2014}.

\subsection{Why Convexity Matters}

Convexity is the central mathematical ingredient. It explains nonnegativity, data processing, and variational representations.

\begin{lemma}[Nonnegativity by Jensen]
For the generator above, assume $P\ll Q$. Then $D_f(P\|Q)\geq 0$.
\end{lemma}

\begin{proof}
Let $Z=dP/dQ$. A proper closed convex function has an affine minorant $at+b$ (see Chapter~\ref{chap:f-divergences}). Thus the negative part of $f(Z)$ is bounded by $|a|Z+|b|$ and is $Q$-integrable. Since $P$ and $Q$ are probability measures,
\[
    \int Z\,dQ = P(Y)=1.
\]
By Jensen's inequality,
\[
    D_f(P\|Q)
    =
    \int f(Z)\,dQ
    \geq
    f\!\left(\int Z\,dQ\right)
    =
    f(1)
    =
    0.
\]
\end{proof}

\begin{warning}[Support mismatch]
The direction of a support mismatch matters. For $P=(1,0)$ and $Q=(1/2,1/2)$, forward KL is $\log 2$, but reverse KL is infinite. The second outcome has zero ratio and positive $Q$-mass, so it incurs the reverse-KL generator's endpoint cost $f(0)=+\infty$, even though $P\ll Q$.
\end{warning}

\subsection{Variational Form}

Extend $f$ by $+\infty$ on negative arguments and let $f^*(u)=\sup_{t\ge0}\{ut-f(t)\}$ be its Fenchel conjugate. For $P\ll Q$, Fenchel--Young gives a lower bound for every bounded measurable real-valued $\varphi$ with $f^*(\varphi)$ integrable under $Q$:
\[
    \int \varphi\,dP - \int f^*(\varphi)\,dQ
    \le D_f(P\|Q).
\]
Indeed, apply $\varphi Z-f^*(\varphi)\le f(Z)$ at $Z=dP/dQ$ and integrate. A restricted function class is not guaranteed to recover equality, and equality of a supremum is distinct from its attainment. This lower-bound template underlies variational divergence estimation \cite[Section~2.1]{nguyen_wainwright_jordan_2010} and adversarial objectives \cite[Section~2.2]{nowozin_cseke_tomioka_2016}.

\begin{remark}[Contrast with IPMs]
An IPM pairs the same witness with $P$ and $Q$ and takes an absolute difference. The bound above instead pairs $\varphi$ with $P$ and the generally different $f^*(\varphi)$ with $Q$. The mechanisms can overlap: total variation has both an IPM and an $f$-divergence representation.
\end{remark}

\section{Mechanism III: Infimum over Couplings}

\subsection{Transport Plans}

Optimal transport compares $P$ and $Q$ by asking how costly it is to move mass distributed according to $P$ into mass distributed according to $Q$.

\begin{definition}[Coupling]
A coupling of $P$ and $Q$ is a probability measure $\pi$ on $Y\times Y$ whose first marginal is $P$ and second marginal is $Q$. The set of all such couplings is denoted by $\Pi(P,Q)$.
\end{definition}

\begin{definition}[Wasserstein distance]
Let $(Y,d)$ be a Polish metric space, let $1\leq p<\infty$, and take $P,Q\in\Pcal_p(Y)$. The Wasserstein-$p$ distance is
\[
    W_p(P,Q)
    =
    \left(
        \inf_{\pi\in\Pi(P,Q)}
        \int d(y,z)^p\,\pi(dy,dz)
    \right)^{1/p}.
\]
\end{definition}

\subsection{Why the Triangle Inequality Uses Gluing}

Unlike the IPM triangle inequality, the Wasserstein triangle inequality uses the geometry of couplings.

\begin{theorem}[Proof mechanism for the Wasserstein triangle inequality]
The triangle inequality for $W_p$ follows from the gluing lemma for couplings and the triangle inequality of the ground metric $d$.
\end{theorem}

\begin{proof}[Proof sketch]
For $P,Q,R\in\Pcal_p(Y)$ and $\eta>0$, choose couplings $\pi_{PQ}\in\Pi(P,Q)$ and $\pi_{QR}\in\Pi(Q,R)$ with rooted costs at most $W_p(P,Q)+\eta$ and $W_p(Q,R)+\eta$, respectively. The gluing lemma constructs a joint law on $(Y_1,Y_2,Y_3)$ whose $(Y_1,Y_2)$ marginal is $\pi_{PQ}$ and whose $(Y_2,Y_3)$ marginal is $\pi_{QR}$. Since $(Y_1,Y_3)$ is a coupling of $P,R$, Minkowski's inequality gives
\[
    W_p(P,R)\leq \|d(Y_1,Y_3)\|_{L^p}
    \leq W_p(P,Q)+W_p(Q,R)+2\eta.
\]
Let $\eta\downarrow0$ to get the triangle inequality.
\end{proof}

\begin{warning}[Moment assumptions are structural]
Finite $p$-th moments give a common domain for the metric; they are not necessary for every pair to have finite transport cost. The translated Cauchy example in Chapter~\ref{chap:preliminaries} illustrates the distinction. On $\Pcal_p(Y)$, the topology also controls moments, not just weak convergence; see Chapter~\ref{chap:classical-probability-metrics} and \cite[Section~1.2]{panaretos_zemel_2019}.
\end{warning}

\begin{counterexample}[Why finite moments cannot be ignored]
Let $Q=\delta_0$ on $\mathbb R$ and let $P$ be a probability law with infinite first moment. Then $P$ is a valid probability law, but
\[
    W_1(P,Q)=\int |x|\,P(dx)=\infty.
\]
Thus Wasserstein-$1$ is not a finite metric on all probability laws on an unbounded space.
\end{counterexample}

\subsection{Regularized and Generalized Coupling Problems}

Many modern discrepancies modify the coupling problem:
\begin{itemize}
    \item entropic optimal transport adds entropy regularization and leads to Sinkhorn algorithms \cite{cuturi_2013,altschuler_weed_rigollet_2017};
    \item Sinkhorn divergences debias entropic OT and interpolate between transport-like and kernel-like behavior \cite{feydy_sejourne_vialard_amari_trouvan_carlier_peyre_2019,genevay_chizat_bach_cuturi_peyre_2019};
    \item unbalanced OT relaxes exact mass preservation \cite{chizat_peyre_schmitzer_vialard_2018,liero_mielke_savare_2018};
    \item Gromov-Wasserstein compares metric-measure structures rather than measures on a common ground space \cite{chowdhury_needham_2020}.
\end{itemize}

\begin{remark}[Computation versus target]
Regularization and projection often make OT computable at scale, but they may change the mathematical object being estimated. This distinction matters when interpreting statistical guarantees.
\end{remark}

\section{Mechanism IV: Embedding Then Norm}

\subsection{Kernel Mean Embeddings}

Another strategy maps a probability law into a feature space and compares the embedded points.

\begin{definition}[Finite feature-mean discrepancy]
Let $\Phi:Y\to\mathbb R^r$ be measurable and assume $\int \|\Phi(y)\|\,P(dy)<\infty$ for the laws under consideration. Define the feature mean
\[
    m_\Phi(P)=\int \Phi(y)\,P(dy)\in\mathbb R^r
\]
and the feature-mean discrepancy
\[
    \delta_\Phi(P,Q)=\|m_\Phi(P)-m_\Phi(Q)\|_2.
\]
\end{definition}

\begin{proposition}[Embedding then norm gives a pseudometric]
\label{prop:six-mechanisms-feature-pseudometric}
On any class of probability laws for which the feature means are finite, $\delta_\Phi$ is a pseudometric. It is a metric on a subclass $\mathcal C$ exactly when the map $P\mapsto m_\Phi(P)$ is injective on $\mathcal C$.
\end{proposition}

\begin{proof}
Nonnegativity, symmetry, and the triangle inequality follow from the corresponding norm properties in $\mathbb R^r$:
\[
    \|m_\Phi(P)-m_\Phi(R)\|_2
    \leq
    \|m_\Phi(P)-m_\Phi(Q)\|_2+\|m_\Phi(Q)-m_\Phi(R)\|_2.
\]
Also $\delta_\Phi(P,P)=0$. Finally, $\delta_\Phi(P,Q)=0$ if and only if $m_\Phi(P)=m_\Phi(Q)$, so identity of indiscernibles holds on $\mathcal C$ exactly when the feature-mean map is injective there.
\end{proof}

\begin{example}[A non-injective feature map]
Let $Y=\{-1,1\}$ and let $\Phi(y)=y^2$. Then $\Phi(y)=1$ for both points, so
\[
    m_\Phi(P)=1
\]
for every probability law $P$ on $Y$. Hence $\delta_\Phi(P,Q)=0$ for all $P,Q$, even though distinct Bernoulli laws on $\{-1,1\}$ are different. The failure is not the norm; it is the loss of information in the embedding.
\end{example}

\begin{definition}[Kernel mean embedding]
Let \(k:Y\times Y\to\mathbb R\) be a jointly measurable positive-definite kernel. On laws \(P\) satisfying the diagonal moment condition \eqref{eq:rkhs-mean-moment}, the kernel mean embedding \(m_P\in\Hcal_k\) is characterized by
\[
    Pf=\langle f,m_P\rangle_{\Hcal_k},\qquad f\in\Hcal_k .
\]
This is the Riesz mean of Proposition~\ref{prop:prelim-mean-embedding-expectation}; it equals the Bochner integral of the canonical feature map if that map is also strongly \(P\)-measurable. For two laws in this domain the maximum mean discrepancy is
\[
    \MMD_k(P,Q)=\|m_P-m_Q\|_{\Hcal_k}.
\]
\end{definition}

\begin{remark}[Same object, two mechanisms]
MMD is both an embedding-then-norm discrepancy and an IPM:
\[
    \MMD_k(P,Q)
    =
    \sup_{\|f\|_{\Hcal_k}\leq 1}|Pf-Qf|.
\]
The two views emphasize different things. The IPM view emphasizes witnesses; the embedding view emphasizes Hilbert geometry and computation.
\end{remark}

\subsection{Injectivity}

The key question is whether $P\mapsto m_P$ is injective.

\begin{definition}[Characteristic kernel, informal]
A jointly measurable positive-definite kernel is characteristic on a class of probability measures in its mean-embedding domain if \(m_P=m_Q\) implies \(P=Q\) for laws in that class.
\end{definition}

MMD is a metric on a class in its domain exactly when the kernel is characteristic there. Otherwise some distinct laws have zero population MMD, so a population comparison based on this discrepancy alone does not separate those alternatives \cite{sriperumbudur_fukumizu_lanckriet_2010_hilbert,muandet_fukumizu_sriperumbudur_scholkopf_2017}. Even on a class where MMD is a metric, its convergence need not be weak convergence; see Theorem~\ref{thm:characteristic-kernel-criteria} and the noncompact example in Chapter~\ref{chap:ipm-rkhs-mmd-energy}.

\subsection{Energy Distance}

The unrooted energy functional \(\mathcal E_\rho\) is built from pairwise expectations of a measurable semimetric \(\rho\). For negative type and laws with finite first \(\rho\)-moment, it equals \(2\MMD_{k_\rho}^{\,2}\) for a distance-induced kernel \(k_\rho\) (Theorem~\ref{thm:energy-mmd-equivalence}). Thus its root, not the unrooted functional, inherits the Hilbert triangle inequality \cite{sejdinovic_sriperumbudur_gretton_fukumizu_2013,lyons_2013}.

\begin{warning}[Negative type versus strong negative type]
Negative type gives the squared Hilbert representation. Strong negative type additionally makes the energy functional separate laws on the stated moment class. This separation alone does not identify the topology induced by its root.
\end{warning}

\section{Mechanism V: Randomization of Experiments}

\subsection{From Laws to Experiments}

An individual law $P$ describes one data-generating distribution. A statistical experiment describes a family of laws
\[
    \Ecal=\{P_\theta:\theta\in\Theta\}.
\]
Two experiments may be close even if no single pair of laws is the whole story. The question is whether observations from one experiment can be randomized to simulate observations from another experiment without much loss of decision-theoretic information.

\begin{definition}[Deficiency, informal]
The deficiency of experiment $\Ecal$ relative to experiment $\Fcal$ measures how well a Markov randomization can transform observations from $\Ecal$ into approximate observations from $\Fcal$, uniformly over the parameter $\theta$.
\end{definition}

In finite spaces this mechanism is just matrix multiplication. Let
\[
    \Ecal=\{p_\theta\in\Delta_m:\theta\in\Theta\},
    \qquad
    \mathcal F=\{q_\theta\in\Delta_n:\theta\in\Theta\},
\]
where probability laws are written as row vectors. A \emph{garbling} from the observation space of $\Ecal$ to the observation space of $\mathcal F$ is a row-stochastic matrix $T\in\mathbb R_+^{m\times n}$ satisfying $T\mathbf 1_n=\mathbf 1_m$. The transformed experiment is
\[
    \Ecal T=\{p_\theta T:\theta\in\Theta\}.
\]
Exact randomization asks whether
\[
    q_\theta=p_\theta T
    \qquad\text{for all }\theta\in\Theta.
\]
Approximate randomization replaces equality by uniform small discrepancy, often total variation, over $\theta$.

\begin{proposition}[Decision rules transfer through exact garbling]
\label{prop:six-mechanisms-finite-garbling-transfer}
Consider finite experiments $\Ecal=\{p_\theta\}$ and $\mathcal F=\{q_\theta\}$ with a common finite parameter set. Suppose $q_\theta=p_\theta T$ for all $\theta$, where $T$ is row-stochastic. Then every randomized decision rule for $\mathcal F$ can be implemented after observing $\Ecal$, with exactly the same distribution of actions under every $\theta$.
\end{proposition}

\begin{proof}
Let $A$ be the finite action set and let $D\in\mathbb R_+^{n\times |A|}$ be the row-stochastic matrix representing a randomized decision rule for observations from $\mathcal F$. If observations come instead from $\Ecal$, first apply the garbling $T$ and then apply $D$. The composed decision rule is the row-stochastic matrix $TD$. Under parameter $\theta$, the induced action law is
\[
    p_\theta(TD)=(p_\theta T)D=q_\theta D.
\]
Thus the action distribution, and hence the risk for any loss depending on $\theta$ and the action, is identical.
\end{proof}

\begin{example}[A noisy binary experiment as a garbling]
Let $\Theta=\{0,1\}$ and let the perfect binary experiment observe $X=\theta$ with probability one:
\[
    p_0=(1,0),\qquad p_1=(0,1).
\]
For $\alpha\in[0,1/2]$, define the binary symmetric channel
\[
    T_\alpha=
    \begin{pmatrix}
    1-\alpha & \alpha\\
    \alpha & 1-\alpha
    \end{pmatrix}.
\]
Then the noisy experiment $\mathcal F_\alpha=\{p_\theta T_\alpha:\theta=0,1\}$ is a garbling of the perfect experiment. The experiment has lost information unless $\alpha=0$, but it is still a family-level comparison: the relevant object is the simultaneous transformation of both $p_0$ and $p_1$.
\end{example}

Symmetrizing deficiency gives the Le Cam distance between experiments. This framework compares statistical information and decision risks, not just geometric separation between two fixed distributions \cite{mariucci_2016,mariucci_2015_density_gwn,ray_schmidt_hieber_2016}.

\begin{historicalnote}
The randomization viewpoint is closely related to Blackwell's comparison of experiments and the idea of garbling. The same mathematical object may be called a Markov kernel in probability, a channel in information theory, a privacy mechanism in privacy, or a randomized decision rule in statistics \cite{buscemi_2012}.
\end{historicalnote}

\begin{warning}
Le Cam deficiency should not be presented as another scalar distance between two probability measures. Its objects are experiments, and its mathematical content is uniform simulation by stochastic kernels.
\end{warning}

\section{Mechanism VI: Operator Contractions}

\subsection{Kernels Acting on Laws}

A stochastic kernel $K$ maps an input point $x$ to a probability law $K(x,\cdot)$ and maps an input law $P$ to an output law $PK$. For dynamics, it is not enough to know that two one-step laws are close. One must know whether applying a kernel contracts or amplifies discrepancies.

\begin{definition}[Contraction coefficient, template]
Given a discrepancy $D$, a contraction coefficient of a kernel $K$ has the abstract form
\[
    \tau_D(K)
    =
    \sup_{P\neq Q}
    \frac{D(PK,QK)}{D(P,Q)},
\]
with the supremum restricted to pairs for which the expression is meaningful.
\end{definition}

For a kernel on a Polish metric space \((Y,d)\) with rows in \(\Pcal_1(Y)\), a pointwise Lipschitz-type coefficient is
\[
    \tau(K)
    =
    \sup_{y\neq z}
    \frac{W_1(K(y,\cdot),K(z,\cdot))}{d(y,z)}.
\]
The supremum is zero if there are no distinct pairs. When finite, this coefficient is the sharp \(W_1\) operator bound on laws with finite first moments; see Chapter~\ref{chap:experiment-channel-operator}.
A coefficient less than one indicates contraction in the chosen discrepancy.
A coefficient equal to or greater than one does not automatically imply instability; it only says that this particular worst-case one-step bound does not prove contraction.

\begin{proposition}[Iterating a contraction]
\label{prop:six-mechanisms-contraction-iteration}
Let $D$ be finite on pairs of laws in a class stable under the action of a kernel $K$. Suppose there is $\alpha\geq0$ such that
\[
    D(PK,QK)\leq \alpha D(P,Q)
\]
for all admissible $P,Q$. Then, for every integer $n\geq1$,
\[
    D(PK^n,QK^n)\leq \alpha^n D(P,Q).
\]
\end{proposition}

\begin{proof}
The case $n=1$ is the assumed contraction inequality. If the bound holds for $n$, then
\[
    D(PK^{n+1},QK^{n+1})
    =
    D((PK^n)K,(QK^n)K)
    \leq
    \alpha D(PK^n,QK^n)
    \leq
    \alpha^{n+1}D(P,Q).
\]
This proves the claim by induction.
\end{proof}

\begin{example}[Two-state total-variation contraction]
Let
\[
    K=
    \begin{pmatrix}
    1-a & a\\
    b & 1-b
    \end{pmatrix},
    \qquad 0\leq a,b\leq1.
\]
For laws $P=(t,1-t)$ and $Q=(s,1-s)$,
\[
    PK-QK
    =
    (t-s)(1-a-b,\;a+b-1).
\]
Hence
\[
    \TV(PK,QK)=|1-a-b|\,\TV(P,Q).
\]
The total-variation contraction coefficient is therefore $|1-a-b|$. The coefficient is small when the two rows of $K$ are similar and equals one for deterministic identity or deterministic flip dynamics.
\end{example}

\subsection{Why This Matters for Dynamics}

Suppose two transition kernels differ by a small one-step amount. Long-run behavior may still differ greatly unless the dynamics are stable. Perturbation results for Markov chains combine a one-step discrepancy with contraction, drift, or ergodicity assumptions \cite{rudolf_schweizer_2018,gaubert_qu_2013}.

\begin{remark}[Connection to conditional laws and kernels]
If a discrepancy $D$ is integrated over inputs,
\[
    I_D(K,L;\mu)=\int D(K(x,\cdot),L(x,\cdot))\,\mu(dx),
\]
then it controls an average one-step discrepancy under $\mu$. It does not automatically control future visitation laws, invariant distributions, or dynamic programming errors. Those require additional compatibility with kernel composition and stability.
\end{remark}

\section{Comparing the Six Mechanisms}

\begin{center}
\begin{tabular}{p{0.2\textwidth}p{0.23\textwidth}p{0.22\textwidth}p{0.22\textwidth}}
\toprule
Mechanism & Basic object & Main proof tool & Typical statistical issue \\
\midrule
Test-function supremum & Witness class $\Fcal$ & Linearity and separation & Complexity of $\Fcal$ \\
Density-ratio integral & $dP/dQ$ & Convexity and Jensen/Fenchel duality & Density-ratio estimation \\
Coupling infimum & Transport plan $\pi$ & Gluing and lower semicontinuity & Dimension-sensitive empirical rates \\
Embedding then norm & Feature mean $m_P$ & Hilbert geometry & Choice of characteristic kernel \\
Experiment randomization & Markov simulation & Decision-theoretic comparison & Model-specific construction \\
Operator contraction & Markov action on laws & Norm/contraction bounds & Stability over time \\
\bottomrule
\end{tabular}
\end{center}

\section{Reading Across the Mechanisms}

Use the first four rows of the table to ask how a comparison between two laws is built. The rows can overlap: Chapter~\ref{chap:optimal-transport} derives a witness formula from the coupling problem for \(W_1\), and Chapter~\ref{chap:ipm-rkhs-mmd-energy} obtains MMD both from RKHS witnesses and from a norm of two mean embeddings. Neither overlap identifies the complete families.

Use the last two rows to ask a different question about a statistical system: can one experiment simulate another, or does a given kernel reduce a discrepancy? Chapter~\ref{chap:experiment-channel-operator} distinguishes these questions before applying law-level comparisons to decision problems and Markov chains.

\section{Exercises}

The exercises are arranged to test different skills: direct proof, counterexample construction, finite-dimensional computation, conceptual classification, and synthesis across mechanisms.

\begin{exercise}[IPM pseudometric; proof; medium]
\label{ex:mechanisms:ipm-pseudometric}
Let $\Fcal$ be a nonempty class of bounded measurable functions, without assuming a uniform bound over the class. Prove that $\gamma_{\Fcal}$ is nonnegative, symmetric, and satisfies the triangle inequality. What condition ensures it separates laws, and what additional condition makes it an ordinary metric? Give a simple sufficient bound for the latter condition.
\end{exercise}

\begin{exercise}[A non-separating witness class; intuition; easy]
\label{ex:mechanisms:a-non-separating-witness-class}
Let $Y=\mathbb R$ and let $\Fcal$ be the set of constant functions with absolute value at most one. Compute $\gamma_{\Fcal}(P,Q)$ for arbitrary probability laws $P,Q$.
\end{exercise}

\begin{exercise}[Jensen proof; proof; medium]
\label{ex:mechanisms:jensen-proof}
Give a complete proof of nonnegativity of $D_f(P\|Q)$ for $P\ll Q$. Justify the negative-part integral and identify where the assumptions $f(1)=0$ and convexity are used.
\end{exercise}

\begin{exercise}[Support mismatch; counterexample; easy]
\label{ex:mechanisms:support-mismatch}
Find probability laws $P,Q$ on a two-point space such that $\KL(P\|Q)=\infty$ but $\TV(P,Q)<\infty$.
\end{exercise}

\begin{exercise}[Coupling construction; computation; medium]
\label{ex:mechanisms:coupling-construction}
For probability laws $P=(p_1,\ldots,p_m)$ and $Q=(q_1,\ldots,q_m)$ on a finite metric space $\{y_1,\ldots,y_m\}$ with distance matrix $c_{ij}=d(y_i,y_j)$, write the Wasserstein-$1$ distance as a finite-dimensional linear program.
\end{exercise}

\begin{exercise}[MMD as an IPM; proof; medium]
\label{ex:mechanisms:mmd-as-an-ipm}
For a jointly measurable positive-definite kernel, let both laws satisfy \eqref{eq:rkhs-mean-moment}. Use the mean-embedding representation to prove
\[
    \MMD_k(P,Q)=\sup_{\|f\|_{\Hcal_k}\leq1}|Pf-Qf|.
\]
\end{exercise}

\begin{exercise}[Feature means need not separate laws; counterexample; easy]
\label{ex:mechanisms:feature-means-need-not-separate-laws}
Let $Y=\{-1,1\}$ and $\Phi(y)=y^2$. Compute $\delta_\Phi(P,Q)$ for arbitrary laws $P,Q$ on $Y$. Explain why this does not contradict Proposition~\ref{prop:six-mechanisms-feature-pseudometric}.
\end{exercise}

\begin{exercise}[Classifying discrepancies by mechanism; synthesis; medium]
\label{ex:mechanisms:classifying-discrepancies-by-mechanism}
Classify each of the following by its primary mechanism and, when relevant, a secondary mechanism: total variation, bounded-Lipschitz distance, KL divergence, Wasserstein-$1$, MMD, energy distance, Le Cam deficiency, and a Dobrushin coefficient.
\end{exercise}

\begin{exercise}[Finite garbling; computation; medium]
\label{ex:mechanisms:finite-garbling}
Let
\[
    p_0=(1,0),\qquad p_1=(0,1),
    \qquad
    T_\alpha=
    \begin{pmatrix}
    1-\alpha & \alpha\\
    \alpha & 1-\alpha
    \end{pmatrix}.
\]
Compute the two laws in the garbled experiment $\{p_\theta T_\alpha:\theta=0,1\}$. Then let $D$ be an arbitrary row-stochastic decision matrix and verify
\[
    p_\theta(T_\alpha D)=(p_\theta T_\alpha)D.
\]
\end{exercise}

\begin{exercise}[Contraction; finite-state computation; hard]
\label{ex:mechanisms:contraction}
Let $K$ be a finite-state Markov kernel. Express the total-variation contraction coefficient in terms of the rows of the transition matrix. Explain why a coefficient below one implies decay of one-step discrepancies.
\end{exercise}

\begin{exercise}[Two-state contraction; computation; medium]
\label{ex:mechanisms:two-state-contraction}
For
\[
    K=
    \begin{pmatrix}
    1-a & a\\
    b & 1-b
    \end{pmatrix},
\]
compute $\TV(PK,QK)$ in terms of $\TV(P,Q)$ for arbitrary laws $P,Q$ on $\{0,1\}$. For which values of $a,b$ is the coefficient zero? For which values is it one?
\end{exercise}

\begin{exercise}[Challenge: integrated one-step error; synthesis; hard]
\label{ex:mechanisms:challenge-integrated-one-step-error}
Let $K,L$ be stochastic kernels from a finite input set $X$ to a finite output set $Y$, and let $\mu$ be a probability law on $X$. Define
\[
    I_{\TV}(K,L;\mu)
    =
    \sum_{x\in X}\mu(x)\TV(K(x,\cdot),L(x,\cdot)).
\]
Show that $I_{\TV}(K,L;\mu)=0$ implies $K(x,\cdot)=L(x,\cdot)$ for $\mu$-almost every $x$. Explain why this does not imply equality for every $x$ unless $\mu$ has full support.
\end{exercise}

\section{Further Reading}

\begin{furtherreading}
The best reading order depends on the mechanism.

\emph{Orientation and probability metrics.} Gibbs and Su \cite{gibbs_su_2002} is a useful entry point because it compares many probability metrics by properties and inequalities rather than by application area. It is appropriate early reading for students who want intuition before specializing.

\emph{Test functions, IPMs, and kernels.} Sriperumbudur et al.\ \cite{sriperumbudur_fukumizu_lanckriet_2009_ipm,sriperumbudur_gretton_fukumizu_scholkopf_lanckriet_2010} connect IPMs, Hilbert embeddings, and probability metrics. Gretton et al.\ \cite{gretton_borgwardt_rasch_scholkopf_smola_2012} is the standard entry point for MMD as a two-sample testing statistic. Muandet et al.\ \cite{muandet_fukumizu_sriperumbudur_scholkopf_2017} is the broader research guide for kernel mean embeddings. Hofmann et al.\ \cite{hofmann_scholkopf_smola_2008} is useful background for RKHS methods in machine learning.

\emph{Convex divergences and density ratios.} Sason and Verdu \cite{sason_verdu_2016} survey inequalities among $f$-divergences and related information measures. Nguyen, Wainwright, and Jordan \cite{nguyen_wainwright_jordan_2010} is the natural source for variational divergence estimation by convex risk minimization, while Nowozin et al.\ \cite{nowozin_cseke_tomioka_2016} explains how this variational viewpoint enters generative modeling.

\emph{Couplings and optimal transport.} Peyre and Cuturi \cite{peyre_cuturi_2019} is the recommended computational OT reference. Panaretos and Zemel \cite{panaretos_zemel_2019} is more statistical and is a better source for Wasserstein inference, testing, and empirical behavior. Ramdas et al.\ \cite{ramdas_garcia_cuturi_2015} connects Wasserstein distances to nonparametric testing.

\emph{Experiment comparison and operators.} Mariucci \cite{mariucci_2016} gives an accessible modern overview of Le Cam comparison and asymptotic equivalence. Buscemi \cite{buscemi_2012} is useful for seeing the same randomization idea in comparison of statistical models. Rudolf and Schweizer \cite{rudolf_schweizer_2018} and Gaubert and Qu \cite{gaubert_qu_2013} are useful for contraction and perturbation viewpoints on kernels and operators.
\end{furtherreading}

\section{Research Directions}

The taxonomy in this chapter suggests research questions rather than a single research program.

\begin{itemize}
    \item \textbf{Mature directions.} Classical probability metrics, $f$-divergences, Wasserstein distances, MMD, and Le Cam comparison each have mature internal theories. A good research problem in these areas usually starts by identifying which assumptions are being weakened: topology, moment conditions, domination, computational access, or sample model.
    \item \textbf{Rapidly developing directions.} Regularized OT, scalable kernel tests, distribution shift detection, robust learning, and federated statistical inference all require balancing statistical target, computation, and communication. These topics are active because the best mathematical discrepancy is often not the easiest one to estimate or compute.
    \item \textbf{Operator directions.} Bounds on a single update and bounds on a long sequence of updates answer different questions. The relevant discrepancy must match the class of laws propagated by the operator and the stability assumptions available.
    \item \textbf{Speculative directions.} Large-model evaluation, multimodal distribution comparison, fairness auditing across heterogeneous groups, and privacy-preserving federated testing may benefit from this taxonomy, but the right mathematical objects are not yet settled. In such settings, the first task is often to decide which mechanism matches the available data and the operational goal.
\end{itemize}

\begin{remark}[How to use these directions]
When reading a new paper, first identify the mechanism, then ask which assumptions carry the proof. Does the argument use only nonnegativity and triangle inequality? Does it use convexity? Coupling gluing? Hilbert geometry? Randomization? Operator contraction? This habit prevents false generalizations.
\end{remark}

\section{What to Remember}

The main lesson is that a discrepancy's formula is less informative than its generating mechanism. Test-function suprema rely on linearity and separation. Density-ratio divergences rely on convexity and absolute continuity. Coupling discrepancies rely on transport plans and ground geometry. Embedding discrepancies rely on injective feature representations. Experiment distances rely on randomization and decision-theoretic simulation. Operator coefficients rely on stability of stochastic dynamics.

The mechanism predicts which proof tools are available, not which
guarantee holds automatically. For example, a coupling can prove
closeness of two laws while saying nothing about calibration of an
empirical test or stability after a Markov update.

%% file: chapters/chapter_04_classical_probability_metrics.tex
\chapter{Classical Probability Metrics and Modes of Convergence}
\label{chap:classical-probability-metrics}

This chapter develops the classical topology behind probability metrics and prepares the later chapters on $f$-divergences, MMD, and optimal transport. We slow down and ask a basic question: what does it mean for probability laws to be close?

There is not one answer. Total variation asks for uniform agreement on all measurable events. Weak convergence asks only for agreement on bounded continuous test functions. Wasserstein convergence asks for weak convergence plus control of moments. Distribution-function distances ask for agreement after representing laws by cumulative distribution functions. These choices are not cosmetic; they determine which theorems are true, which estimators are useful, and which kernel-level generalizations are plausible.

\section{Why convergence mode matters}

Suppose $P_n$ and $P$ are probability laws. Saying that $P_n$ is close to $P$ is incomplete until we say what observations are allowed. If we can test every measurable set, we get total variation. If we only test bounded continuous functions, we get weak convergence. If we charge mass for moving through the metric space, we get Wasserstein-type convergence.

\begin{example}[Weak convergence can ignore small tail mass]
Let
\[
    P_n=(1-1/n)\delta_0+(1/n)\delta_n
\]
on $\mathbb R$. Then $P_n\Rightarrow \delta_0$, because bounded continuous functions cannot see a vanishing amount of mass at a point going to infinity. But $W_1(P_n,\delta_0)=1$, since the mass $1/n$ travels distance $n$.
\end{example}

\begin{example}[Empirical laws and continuous laws]
If $P$ is nonatomic on $\mathbb R$ and $\widehat P_n$ is the empirical law from $n$ samples, then $\widehat P_n$ is almost surely singular with respect to $P$. Hence total variation is not a useful raw plug-in discrepancy between $\widehat P_n$ and $P$ without smoothing or binning. In contrast, weak metrics and Wasserstein metrics can converge for empirical laws under suitable assumptions.
\end{example}

\section{Total variation}

\begin{definition}[Total variation]
For probability laws $P,Q$ on a measurable space $(Y,\mathcal A)$,
\[
    \TV(P,Q)=\sup_{A\in\mathcal A}|P(A)-Q(A)|.
\]
\end{definition}

Total variation asks for the largest possible difference in event probabilities. It is defined on an arbitrary measurable space; no topology or metric is needed. The convention in these notes is the probability convention
\[
    0\leq \TV(P,Q)\leq1.
\]
Some books write \(\|P-Q\|_{\mathrm{TV}}=|P-Q|(Y)\), the total mass of the variation measure of the signed measure \(P-Q\). Under that convention,
\[
    |P-Q|(Y)=2\TV(P,Q).
\]
This factor of two is harmless mathematically but important in deficiency, Dobrushin, and Markov-chain formulas.

\begin{theorem}[Equivalent formulas for total variation]
\label{thm:tv-equivalent-formulas}
Let \(P,Q\in\Pcal(Y)\) and let \(\lambda\) be a \(\sigma\)-finite measure dominating both laws, for instance \(\lambda=P+Q\). Write \(P(dy)=p(y)\lambda(dy)\) and \(Q(dy)=q(y)\lambda(dy)\). Then
\[
    \TV(P,Q)
    =
    \frac12\int_Y |p-q|\,d\lambda
    =
    1-\int_Y \min\{p,q\}\,d\lambda.
\]
Moreover, with both suprema over real-valued measurable functions on \(Y\),
\[
    \TV(P,Q)
    =
    \sup_{0\leq f\leq1}|Pf-Qf|
    =
    \frac12\sup_{\|f\|_\infty\leq1}|Pf-Qf|.
\]
\end{theorem}

\begin{proof}
Let \(h=p-q\). For any measurable \(A\),
\[
    P(A)-Q(A)=\int_A h\,d\lambda.
\]
The largest positive value is obtained by taking \(A_+=\{h\geq0\}\), up to null sets, because including points where \(h<0\) can only decrease the integral and excluding points where \(h>0\) can only decrease it. Hence
\[
    \sup_A (P(A)-Q(A))
    =
    \int_{\{h\geq0\}} h\,d\lambda.
\]
Since \(P(Y)=Q(Y)=1\), we have \(\int h\,d\lambda=0\), so the total positive excess equals the total negative deficit:
\[
    \int_{\{h\geq0\}} h\,d\lambda
    =
    \frac12\int |h|\,d\lambda.
\]
The same argument applied to \(Q-P\) gives the absolute-value event supremum. This proves the density formula.

For the overlap formula, use
\[
    |p-q|=p+q-2\min\{p,q\}.
\]
Integrating and using \(\int p\,d\lambda=\int q\,d\lambda=1\) gives
\[
    \frac12\int |p-q|\,d\lambda
    =
    1-\int\min\{p,q\}\,d\lambda.
\]

If \(0\leq f\leq1\), then
\[
    |Pf-Qf|
    =
    \left|\int f h\,d\lambda\right|
    \leq
    \int_{\{h\geq0\}}h\,d\lambda
    =
    \TV(P,Q).
\]
Taking \(f=1_{\{h\geq0\}}\) gives equality. Finally, for \(\|g\|_\infty\leq1\),
\[
    |Pg-Qg|
    \leq
    \int |g||h|\,d\lambda
    \leq
    \int |h|\,d\lambda
    =
    2\TV(P,Q).
\]
Taking \(g=\operatorname{sign}(h)\) gives equality in the last display.
\end{proof}

The theorem explains why total variation sits at an intersection of mechanisms: it is an event-supremum metric, a bounded-witness IPM, and half the total mass of the signed variation measure \cite[Section~2]{gibbs_su_2002}. Under the probability convention here, its \(f\)-divergence generator is \(f(t)=|t-1|/2\). Sason and Verd\'u use \(f(t)=|t-1|\) for their doubled convention \cite[Section~II, item~6]{sason_verdu_2016}.

\begin{example}[Mutually singular laws]
If \(P=\delta_0\) and \(Q=\delta_1\) on \(\mathbb R\), then \(\TV(P,Q)=1\). The event \(A=\{0\}\) has \(P(A)=1\) and \(Q(A)=0\). Equivalently, the laws have no overlap: \(\int\min\{p,q\}\,d(P+Q)=0\).
\end{example}

\begin{theorem}[Maximal coupling characterization]
\label{thm:tv-maximal-coupling}
Let \(P,Q\) be probability laws on a standard Borel space \(Y\). Then
\[
    \TV(P,Q)
    =
    \inf_{\pi\in\Pi(P,Q)} \pi\{(y,z):y\neq z\}.
\]
Moreover, the infimum is attained by a maximal coupling.
\end{theorem}

\begin{proof}
The diagonal is product-measurable: under a standard Borel isomorphism, it is the inverse image of the closed diagonal of a Polish space. For any coupling \((X,Z)\) of \(P\) and \(Q\) and any measurable set \(A\),
\[
    P(A)-Q(A)
    =
    \Pr\{X\in A\}-\Pr\{Z\in A\}
    \leq
    \Pr\{X\in A,\ Z\notin A\}
    \leq
    \Pr\{X\neq Z\}.
\]
Swapping \(X\) and \(Z\) gives the same bound for \(Q(A)-P(A)\). Taking the supremum over \(A\) gives
\[
    \TV(P,Q)\leq \Pr\{X\neq Z\}.
\]

It remains to construct a coupling attaining equality. Let \(\lambda=P+Q\), with densities \(p,q\), and define the common subprobability measure
\[
    R(dy)=\min\{p(y),q(y)\}\lambda(dy).
\]
Write \(t=\TV(P,Q)\), so \(R(Y)=1-t\), and let \(\Delta(y)=(y,y)\). If \(t=0\), then \(P=Q\) and \(\Delta_\#P\) is the desired diagonal coupling. If \(t>0\), define the residual probability laws
\[
    P_0=\frac{P-R}{t},
    \qquad
    Q_0=\frac{Q-R}{t}.
\]
The plan is
\[
    \pi=\Delta_\#R+t(P_0\otimes Q_0).
\]
Here \(\Delta_\#R\) is the pushforward of a finite measure, not a normalized law. The first marginal is \(R+tP_0=P\) and the second is \(R+tQ_0=Q\). The residual laws give full mass to the disjoint measurable sets \(\{p>q\}\) and \(\{q>p\}\), respectively. Thus the product part is off the diagonal and the common part lies on it, giving \(\pi\{y\neq z\}=t\). If \(t=1\), the common part is the zero measure and the same formula gives \(P\otimes Q\); no zero-mass measure is normalized.
\end{proof}

\begin{remark}[Why the coupling formula matters]
The maximal-coupling theorem gives a probabilistic interpretation: total variation is the smallest possible mismatch probability after optimally coupling two random variables with the prescribed laws. This interpretation is central in Markov-chain coupling, statistical experiment comparison, and Dobrushin contraction arguments.
\end{remark}

\begin{remark}[Setwise convergence versus total variation]
Setwise convergence means $P_n(A)\to P(A)$ for every fixed measurable set $A$. Total variation convergence means
\[
    \sup_A |P_n(A)-P(A)|\to 0.
\]
The supremum makes total variation much stronger. Pointwise convergence over sets does not automatically imply uniform convergence over all sets.
\end{remark}

\begin{proposition}[TV convergence implies setwise convergence]
\label{prop:tv-implies-setwise}
If \(\TV(P_n,P)\to0\), then \(P_n(A)\to P(A)\) for every measurable set \(A\). The converse fails on general measurable spaces.
\end{proposition}

\begin{proof}
For every fixed \(A\),
\[
    |P_n(A)-P(A)|\leq \TV(P_n,P),
\]
which proves the implication. For failure of the converse, let \(P\) be Lebesgue measure on \([0,1]\) and define
\[
    P_n(dx)=\bigl(1+\sin(2\pi n x)\bigr)\,dx.
\]
These are probability laws because the density is nonnegative and integrates to one. For every measurable \(A\),
\[
    P_n(A)-P(A)=\int_A \sin(2\pi n x)\,dx\to0
\]
by the Riemann--Lebesgue lemma, since \(1_A\in L^1([0,1])\). Thus \(P_n\) converges setwise to \(P\). But
\[
    \TV(P_n,P)
    =
    \frac12\int_0^1 |\sin(2\pi n x)|\,dx
    =
    \frac1\pi,
\]
so total variation convergence fails. The essential point is that setwise convergence controls each fixed event separately, whereas TV asks for a single uniform bound over all events.
\end{proof}

\section{Weak convergence, bounded-Lipschitz distance, and Dudley metrics}

Let $(Y,d)$ be a metric space with its Borel sigma-field. Weak convergence is defined by bounded continuous test functions:
\[
    P_n\Rightarrow P
    \quad\Longleftrightarrow\quad
    \int f\,dP_n\to \int f\,dP
    \quad\text{for all } f\in C_b(Y).
\]
This definition is qualitative: it says which test functions converge, but not how far apart two laws are. Bounded-Lipschitz metrics turn the same idea into a numerical discrepancy.

\begin{definition}[Bounded-Lipschitz norm and Dudley metric]
\label{def:bounded-lipschitz}
For a real-valued function $f$ on $(Y,d)$, define
\[
    \operatorname{Lip}(f)
    =
    \sup_{y\neq z}\frac{|f(y)-f(z)|}{d(y,z)}
\]
with value \(0\) if there are no distinct points and \(+\infty\) if \(f\) is not Lipschitz. The bounded-Lipschitz norm is
\[
    \|f\|_{\mathrm{BL}}
    =
    \|f\|_\infty+\operatorname{Lip}(f).
\]
For probability laws $P,Q$ on $Y$, define
\[
    d_{\mathrm{BL}}(P,Q)
    =
    \sup_{\|f\|_{\mathrm{BL}}\leq 1}|Pf-Qf|.
\]
\end{definition}

This is an integral probability metric: the witness class is the unit ball of the bounded-Lipschitz norm. The boundedness part prevents tail mass from being seen too strongly. The Lipschitz part prevents the witness from oscillating too rapidly at small metric scales.

\begin{proposition}[Elementary metric properties]
On any metric space \((Y,d)\), \(d_{\mathrm{BL}}\) is a metric on the Borel probability laws.
\end{proposition}

\begin{proof}
Nonnegativity and symmetry are immediate from the absolute value. For the triangle inequality, let $P,Q,R\in\Pcal(Y)$. For every $f$ with $\|f\|_{\mathrm{BL}}\leq1$,
\[
    |Pf-Rf|
    \leq
    |Pf-Qf|+|Qf-Rf|
    \leq
    d_{\mathrm{BL}}(P,Q)+d_{\mathrm{BL}}(Q,R).
\]
Taking the supremum over the same witness class gives the triangle inequality. For separation, \(d_{\mathrm{BL}}(P,Q)=0\) gives equal integrals for all bounded Lipschitz functions by rescaling. For each nonempty closed \(F\), the bounded Lipschitz cutoffs \(\max\{1-jd(y,F),0\}\) converge pointwise to \(\mathbf 1_F\). Bounded convergence gives \(P(F)=Q(F)\), also true for the empty set. The closed sets form a generating \(\pi\)-system, so the laws agree. Finiteness follows from \(\|f\|_\infty\leq1\) on the witness ball.
\end{proof}

\begin{remark}[Weak-metric terminology]
Several closely related metrics appear under the names Fortet-Mourier, bounded-Lipschitz, and Dudley metric. One convention uses $\|f\|_\infty+\operatorname{Lip}(f)\leq 1$; another uses separate bounds $\|f\|_\infty\leq 1$ and $\operatorname{Lip}(f)\leq 1$. These choices are equivalent up to constants because
\[
    \{f:\|f\|_\infty+\operatorname{Lip}(f)\leq1\}
    \subseteq
    \{f:\|f\|_\infty\leq1,\operatorname{Lip}(f)\leq1\}
    \subseteq
    \{f:\|f\|_\infty+\operatorname{Lip}(f)\leq2\}.
\]
Thus they generate the same topology. The constants are not important for weak convergence, but they matter if one reports numerical distances.
\end{remark}

\begin{theorem}[Bounded-Lipschitz metricization of weak convergence]
\label{thm:bl-weak}
Let $(Y,d)$ be a Polish metric space. For $P_n,P\in\Pcal(Y)$,
\[
    d_{\mathrm{BL}}(P_n,P)\to0
    \quad\Longleftrightarrow\quad
    P_n\Rightarrow P .
\]
\end{theorem}

The Dudley/bounded-Lipschitz convention and its comparison with Prokhorov distance are discussed in \cite[Section~5]{sriperumbudur_gretton_fukumizu_scholkopf_lanckriet_2010}. The proof below uses the two Prokhorov results given in the next section.

\begin{proof}[Proof sketch]
First suppose $d_{\mathrm{BL}}(P_n,P)\to0$. To prove weak convergence it is enough, by the portmanteau theorem, to show the closed-set inequality
\[
    \limsup_n P_n(F)\leq P(F)
\]
for every closed set $F$. The empty set is immediate. For nonempty $F$, fix $\eta>0$, write $F^\eta=\{y:d(y,F)<\eta\}$, and define the Lipschitz cutoff
\[
    \varphi_\eta(y)=\max\left\{1-\frac{d(y,F)}{\eta},0\right\}.
\]
Then $1_F\leq \varphi_\eta\leq 1_{F^\eta}$, $\|\varphi_\eta\|_\infty\leq1$, and $\operatorname{Lip}(\varphi_\eta)\leq 1/\eta$. After rescaling by its bounded-Lipschitz norm, convergence in $d_{\mathrm{BL}}$ implies $P_n\varphi_\eta\to P\varphi_\eta$. Hence
\[
    \limsup_n P_n(F)
    \leq
    P\varphi_\eta
    \leq
    P(F^\eta).
\]
Letting $\eta\downarrow0$ and using continuity from above for the decreasing neighborhoods of the closed set gives the desired inequality.

Conversely, suppose $P_n\Rightarrow P$. By Theorem~\ref{thm:prokhorov-weak}, $d_{\mathrm{Pr}}(P_n,P)\to0$. For small $\varepsilon>d_{\mathrm{Pr}}(P_n,P)$, the coupling characterization gives a coupling $(X_n,X)$ of $P_n$ and $P$ such that
\[
    \Pr\{d(X_n,X)>\varepsilon\}\leq \varepsilon.
\]
If $\|f\|_{\mathrm{BL}}\leq1$, then $\|f\|_\infty\leq1$ and $\operatorname{Lip}(f)\leq1$, so
\[
    |P_nf-Pf|
    \leq
    \E |f(X_n)-f(X)|
    \leq
    \varepsilon +2\varepsilon
    =
    3\varepsilon.
\]
Taking the supremum over such $f$ and then letting $\varepsilon\downarrow d_{\mathrm{Pr}}(P_n,P)$ shows $d_{\mathrm{BL}}(P_n,P)\to0$. The constant is not important; the point is that Prokhorov coupling control implies bounded-Lipschitz witness control.
\end{proof}

\begin{example}[Weak but not total variation convergence]
Let $P_n=\delta_{1/n}$ and $P=\delta_0$ on $\mathbb R$. Then $P_n\Rightarrow P$, and $d_{\mathrm{BL}}(P_n,P)\to 0$. But
\[
    \TV(P_n,P)=1
\]
for all $n$, because the set $\{0\}$ has probabilities $0$ and $1$ under $P_n$ and $P$.
\end{example}

\begin{example}[Exact bounded-Lipschitz distance between two point masses]
Let $a,b\in Y$ and write $r=d(a,b)$. Then, under the convention
\[
    d_{\mathrm{BL}}(P,Q)=\sup_{\|f\|_\infty+\operatorname{Lip}(f)\leq1}|Pf-Qf|,
\]
one has
\[
    d_{\mathrm{BL}}(\delta_a,\delta_b)
    =
    \frac{2r}{2+r}.
\]
The formula shows the bounded nature of the metric: as $r\to\infty$, the value tends to $2$, while Wasserstein distance between the same point masses equals $r$.
\end{example}

\section{Prokhorov distance and tightness}

The Prokhorov metric is another classical weak-convergence metric. It is less directly computational than bounded-Lipschitz distance, but it exposes the role of tightness.

\begin{definition}[Prokhorov distance]
Let $(Y,d)$ be a metric space and let $P,Q$ be Borel probability laws. For $A\subseteq Y$ and $\varepsilon>0$, write
\[
    A^\varepsilon=\{y\in Y:\ d(y,A)<\varepsilon\}.
\]
Take $d(y,\varnothing)=+\infty$, so $\varnothing^\varepsilon=\varnothing$.
The Prokhorov distance is
\[
    d_{\mathrm{Pr}}(P,Q)
    =
    \inf\left\{
        \varepsilon>0:
        P(A)\leq Q(A^\varepsilon)+\varepsilon
        \text{ and }
        Q(A)\leq P(A^\varepsilon)+\varepsilon
        \text{ for all Borel }A
    \right\}.
\]
\end{definition}

The definition says that sets under one law can be matched by slightly enlarged sets under the other law, up to small probability error. The two inequalities make the distance symmetric. Some sources write only one inequality in the definition and then prove that the resulting infimum is symmetric; the present convention builds the symmetry into the displayed formula.

The admissible radii form an upward-closed set containing $1$. If $r>d_{\mathrm{Pr}}(P,Q)$ and $s>d_{\mathrm{Pr}}(Q,R)$, then
\[
    P(A)\leq Q(A^r)+r\leq R((A^r)^s)+r+s\leq R(A^{r+s})+r+s.
\]
The reverse inequality follows by interchanging $P$ and $R$ and using the radii in reverse order. Taking the two infima proves the triangle inequality. If $d_{\mathrm{Pr}}(P,Q)=0$, the inequalities on a closed set $F$ converge to $P(F)=Q(F)$ as the positive radius decreases to zero. Closed sets determine Borel probability laws by the $\pi$-$\lambda$ theorem. Conversely the distance is zero for identical laws, so this is a metric.

\begin{example}[Dirac masses]
Let $a,b$ be two points in a metric space and let $r=d(a,b)$. Then
\[
    d_{\mathrm{Pr}}(\delta_a,\delta_b)=\min\{r,1\}.
\]
Indeed, if $\varepsilon>r$, then every set containing $a$ has $\varepsilon$-enlargement containing $b$, and similarly with $a,b$ interchanged. If $\varepsilon<r$, take $A=\{a\}$. Then $\delta_a(A)=1$, while $\delta_b(A^\varepsilon)=0$, so the defining inequality can hold only when $\varepsilon\geq 1$. Taking the infimum gives the formula.
\end{example}

A family $\mathcal C$ of probability laws is \emph{tight} if for every $\eta>0$ there is a compact $C\subseteq Y$ with $P(C)\geq1-\eta$ for all $P\in\mathcal C$.

\begin{theorem}[Prokhorov metric and weak convergence]
\label{thm:prokhorov-weak}
Let $(Y,d)$ be a Polish metric space and let $P_n,P\in\Pcal(Y)$. Then
\[
    d_{\mathrm{Pr}}(P_n,P)\to0
    \quad\Longleftrightarrow\quad
    P_n\Rightarrow P .
\]
Moreover, a family $\mathcal C\subseteq\Pcal(Y)$ is relatively compact for weak convergence if and only if it is tight.
\end{theorem}

\begin{proof}
We prove the convergence equivalence first. Suppose $d_{\mathrm{Pr}}(P_n,P)\to0$. For a closed set $F$ and any fixed $\eta>0$, the definition gives, for all large $n$,
\[
    P_n(F)\leq P(F^\eta)+\eta .
\]
Letting $n\to\infty$ along a limsup and then sending $\eta\downarrow0$ gives
\[
    \limsup_n P_n(F)\leq P(F),
\]
because the open neighborhoods $F^\eta$ decrease to $F$ as $\eta\downarrow0$. The portmanteau theorem then gives weak convergence \cite[Theorem~2.1]{billingsley_1999_convergence}.

Conversely, let $P_n\Rightarrow P$ and fix $\eta>0$. By separability, take a countable dense set and center one open ball of radius in $(\eta/4,\eta/2)$ at each point. Choose the radii so that all the boundaries have $P$-mass zero; at each center only countably many spheres can have positive mass. The balls cover $Y$. Take finitely many whose union has $P$-mass greater than $1-\eta/2$, make their cells $B_1,\ldots,B_m$ disjoint by removing all earlier balls from each ball, and let $B_0$ be the complement. The cells are $P$-continuity sets because their boundaries are contained in the union of the ball boundaries. Therefore $P_n(B_j)\to P(B_j)$ for every $j$. Put
\[
    e_n=\sum_{j=0}^m |P_n(B_j)-P(B_j)|.
\]
For any Borel set $A$, each $B_j$ with $j\geq1$ that meets $A$ lies wholly in $A^\eta$, since its diameter is less than $\eta$. Estimating the terms on the partition gives, uniformly in $A$,
\[
    P_n(A)\leq P(A^\eta)+P(B_0)+e_n,\qquad
    P(A)\leq P_n(A^\eta)+P(B_0)+e_n.
\]
As $P(B_0)<\eta/2$ and $e_n\to0$, both errors are eventually less than $\eta$. This proves convergence in $d_{\mathrm{Pr}}$ without first assuming uniform tightness of the sequence.

The compactness assertion is the separate classical Prokhorov theorem, quoted here in the Polish case \cite[Theorems~5.1 and~5.2]{billingsley_1999_convergence}.
\end{proof}

\begin{theorem}[Coupling characterization]
\label{thm:prokhorov-strassen}
Let $(Y,d)$ be a Polish metric space, let $P,Q\in\Pcal(Y)$, and let $\varepsilon\geq0$. Then $d_{\mathrm{Pr}}(P,Q)\leq\varepsilon$ if and only if there is a coupling $(X,Y')$ with laws $P$ and $Q$ such that
\[
    \Pr\{d(X,Y')>\varepsilon\}\leq \varepsilon .
\]
\end{theorem}

\begin{proof}
Suppose such a coupling exists. If $X\in A$ and $d(X,Y')\leq\varepsilon$, then $Y'\in A^r$ for every $r>\varepsilon$. For any such radius and Borel set $A$,
\[
    P(A)
    =
    \Pr\{X\in A\}
    \leq
    \Pr\{Y'\in A^r\}
    +
    \Pr\{d(X,Y')>\varepsilon\}
    \leq
    Q(A^r)+\varepsilon .
\]
The same bound with $P,Q$ interchanged shows that every $r>\varepsilon$ is admissible in the definition. Hence $d_{\mathrm{Pr}}(P,Q)\leq\varepsilon$.

For the converse, choose $r_j\downarrow\varepsilon$ with $r_j>\varepsilon$. The strict-radius Strassen--Dudley theorem supplies $\pi_j\in\Pi(P,Q)$ with $\pi_j\{d>r_j\}<r_j$, since $r_j>d_{\mathrm{Pr}}(P,Q)$ \cite[Theorem~6.9]{billingsley_1999_convergence}. These couplings are uniformly tight. Indeed, by tightness of $P,Q$ on $Y$, the compact product of two marginal compact sets of mass at least $1-\delta/2$ has $\pi_j$-mass at least $1-\delta$ for every $j$. Here marginal tightness is the one-law case of the compactness theorem above. Prokhorov compactness on the Polish product then gives a weakly convergent subsequence. Its limit $\pi$ is still a coupling, because coordinate projections are continuous.

For $s>\varepsilon$, the set $G_s=\{(x,y):d(x,y)>s\}$ is open. Portmanteau on the convergent subsequence gives
\[
    \pi(G_s)\leq\liminf_j\pi_j(G_s)\leq\varepsilon,
\]
where $G_s\subseteq G_{r_j}$ for all sufficiently large $j$. Taking $s\downarrow\varepsilon$ and using continuity from below gives $\pi\{d>\varepsilon\}\leq\varepsilon$. This includes $\varepsilon=0$.
\end{proof}

The strict inequality defining $A^\varepsilon$ matters at the endpoint. With $P=\delta_0$, $Q=\delta_{1/2}$, $A=\{0\}$, and $\varepsilon=1/2$, the coupling has no mass with displacement larger than $\varepsilon$. Yet $P(A)=1$ and $Q(A^\varepsilon)=0$. The coupling need not make the open-enlargement inequalities hold at radius $\varepsilon$ itself.

\begin{remark}[Why Prokhorov is useful even if rarely computed]
Many statistical and probabilistic arguments do not compute $d_{\mathrm{Pr}}$ numerically. They use it as a theorem-friendly way to encode weak convergence and tightness. Bounded-Lipschitz distance is often more convenient for witness-based estimates; Prokhorov distance is often more convenient for compactness and existence arguments.
\end{remark}

\begin{remark}[Relation to Wasserstein on bounded spaces]
On a bounded Polish metric space, the coupling characterization gives comparison inequalities between Prokhorov and Wasserstein distance. In the Wasserstein-$1$ convention of Gibbs and Su \cite[Theorem~2]{gibbs_su_2002},
\[
    d_{\mathrm{Pr}}(P,Q)^2
    \leq
    W_1(P,Q)
    \leq
    (\operatorname{diam}(Y)+1)d_{\mathrm{Pr}}(P,Q).
\]
The right inequality uses the coupling characterization of Prokhorov distance, while the left uses Markov's inequality. On unbounded spaces no uniform upper bound of this kind is possible; the escaping-tail example at the beginning of the chapter is the standard warning.
\end{remark}

\section{Wasserstein topology}

For a Polish metric space \((Y,d)\) and \(1\leq p<\infty\), let \(\Pcal_p(Y)\) denote the laws with finite \(p\)-th moment, as in Chapter~\ref{chap:preliminaries}. The Wasserstein distance is
\[
    W_p(P,Q)
    =
    \left(
        \inf_{\pi\in\Pi(P,Q)}
        \int d(y,z)^p\,\pi(dy,dz)
    \right)^{1/p}.
\]
This definition uses the coupling mechanism, but its topology is best understood as weak convergence plus quantitative tail control.

\begin{definition}[\(W_p\)-convergence]
Let \(P_n,P\in\Pcal_p(Y)\). We say \(P_n\to P\) in \(W_p\) if
\[
    W_p(P_n,P)\to0.
\]
For a fixed base point \(y_0\in Y\), \(p\)-moment convergence means
\[
    \int d(y,y_0)^p\,P_n(dy)
    \to
    \int d(y,y_0)^p\,P(dy).
\]
Chapter~\ref{chap:preliminaries} shows that finite-moment membership does not depend on \(y_0\). The next theorem shows that in the presence of weak convergence, moment convergence at one base point implies moment convergence at every base point.
\end{definition}

\begin{theorem}[Wasserstein topology]
\label{thm:wasserstein-topology}
Let \((Y,d)\) be a Polish metric space, let \(1\leq p<\infty\), and let \(P_n,P\in\Pcal_p(Y)\). Then
\[
    W_p(P_n,P)\to0
\]
if and only if
\[
    P_n\Rightarrow P
    \quad\text{and}\quad
    \int d(y,y_0)^p\,P_n(dy)
    \to
    \int d(y,y_0)^p\,P(dy)
\]
for one, equivalently every, \(y_0\in Y\).

Equivalently, \(P_n\Rightarrow P\) and the \(p\)-moment tails are asymptotically negligible:
\[
    \lim_{R\to\infty}\limsup_{n\to\infty}
    \int_{\{d(y,y_0)>R\}} d(y,y_0)^p\,P_n(dy)
    =
    0.
\]
\end{theorem}

Weak convergence controls bounded continuous witnesses. \(W_p\)-convergence also controls the \(p\)-th moment of the distance from a fixed point, so a small amount of escaping mass can obstruct it. For the Polish-space statement, see \cite[Definition~6.8 and Theorem~6.9]{villani_2009_optimal_transport}; the proof here uses the Prokhorov coupling from the preceding section.

\begin{proof}
\emph{Transport convergence implies weak convergence and moment convergence.}
Choose \(\pi_n\in\Pi(P_n,P)\) with
\[
    a_n=\left(\int d(y,z)^p\,\pi_n(dy,dz)\right)^{1/p}
    \leq W_p(P_n,P)+1/n .
\]
For \(\|f\|_{\mathrm{BL}}\leq1\),
\[
    |P_nf-Pf|\leq\int d(y,z)\,\pi_n(dy,dz)\leq a_n.
\]
Thus \(a_n\to0\) gives weak convergence by Theorem~\ref{thm:bl-weak}. Write \(r(y)=d(y,y_0)\). The reverse triangle inequality for \(L^p(\pi_n)\) norms gives
\[
    \left|\left(\int r^p\,dP_n\right)^{1/p}
           -\left(\int r^p\,dP\right)^{1/p}\right|
    \leq \|r(y)-r(z)\|_{L^p(\pi_n)}\leq a_n.
\]
Taking \(p\)-th powers after the norms converge proves moment convergence at every base point. The comparisons are within each individual coupling; no common realization across \(n\) is needed.

\emph{Under weak convergence, moments and tails are equivalent.}
Put \(g=r^p\). For \(T>0\), \(g\wedge T\) is bounded and continuous. If the moments converge, then
\[
    \int (g-T)_+\,dP_n
    =\int g\,dP_n-\int(g\wedge T)\,dP_n
    \longrightarrow \int (g-T)_+\,dP.
\]
On \(\{g>2T\}\), one has \(g\leq 2(g-T)_+\). Hence the limsup of the \(P_n\) tail integrals beyond \(2T\) in \(g\) is at most \(2\int(g-T)_+\,dP\), which tends to zero by integrability. This is the stated radial tail condition. Conversely, use
\[
    0\leq\int g\,dP_n-\int(g\wedge T)\,dP_n
    \leq\int_{\{g>T\}}g\,dP_n
\]
and the same bound for \(P\). First let \(n\to\infty\) in the integrals of \(g\wedge T\), then let \(T\to\infty\), to recover moment convergence.

\emph{Weak convergence and tail control imply transport convergence.}
By Theorems~\ref{thm:prokhorov-weak} and~\ref{thm:prokhorov-strassen}, there are couplings \(\pi_n\in\Pi(P_n,P)\) and numbers \(\varepsilon_n\downarrow0\) with \(\pi_n\{d(y,z)>\varepsilon_n\}\leq\varepsilon_n\); for example, choose \(\varepsilon_n=\sup_{k\geq n}d_{\mathrm{Pr}}(P_k,P)+1/n\).
For \(R>0\) and \(B_R=\{r\leq R\}\), the cost on \(B_R\times B_R\) is bounded by \(\varepsilon_n^p\) on the good event and by \((2R)^p\) otherwise. Outside that product, \(d(y,z)\leq2\max\{r(y),r(z)\}\) and the larger radius is greater than \(R\). Therefore
\[
    \int d(y,z)^p\,d\pi_n
    \leq \varepsilon_n^p+(2R)^p\varepsilon_n
    +2^p\left(\int_{\{r>R\}} r^p\,dP_n+\int_{\{r>R\}} r^p\,dP\right).
\]
The first two terms vanish for fixed \(R\). Now let \(R\to\infty\) in the limsup, using the tail condition and \(P\in\Pcal_p(Y)\). Taking the infimum over couplings gives \(W_p(P_n,P)\to0\).
\end{proof}

\begin{corollary}[Bounded metrics]
\label{cor:bounded-metric-wasserstein}
Under the hypotheses of Theorem~\ref{thm:wasserstein-topology}, if \(d\) is bounded, then \(W_p\)-convergence and weak convergence are equivalent on \(\Pcal(Y)\).
\end{corollary}

\begin{proof}
If \(d\leq D\), then \(d(\cdot,y_0)^p\) is bounded and continuous. Hence weak convergence implies convergence of the \(p\)-th moment around \(y_0\). Theorem~\ref{thm:wasserstein-topology} then gives \(W_p\)-convergence. The reverse implication is part of the theorem.
\end{proof}

\begin{example}[Dirac masses]
For \(a,b\in Y\),
\[
    W_p(\delta_a,\delta_b)=d(a,b).
\]
There is only one coupling: all mass must be placed on \((a,b)\). Thus the transport cost is \(d(a,b)^p\), and the \(p\)-th root is \(d(a,b)\). In contrast, bounded-Lipschitz and Prokhorov distances between two point masses are bounded even when \(d(a,b)\) is large.
\end{example}

\begin{example}[Weak convergence without Wasserstein convergence]
Let
\[
    P_n=(1-1/n)\delta_0+(1/n)\delta_n
\]
on \(\mathbb R\). Then \(P_n\Rightarrow\delta_0\), but
\[
    W_p(P_n,\delta_0)^p
    =
    (1/n)n^p
    =
    n^{p-1}.
\]
Thus \(W_1(P_n,\delta_0)=1\), and \(W_p(P_n,\delta_0)\to\infty\) for \(p>1\). Weak convergence sees the vanishing mass \(1/n\); Wasserstein distance also sees how far that mass travels.
\end{example}

\begin{remark}[$W_1$ as an IPM]
For $p=1$, Kantorovich-Rubinstein duality gives
\[
    W_1(P,Q)=\sup_{\operatorname{Lip}(f)\leq 1}|Pf-Qf|
\]
under the usual finite-first-moment assumptions and normalization conventions. This does not turn all optimal transport into ordinary bounded-Lipschitz theory. On unbounded spaces these witnesses can be unbounded, and for $p>1$ the primary mechanism is coupling geometry.
\end{remark}

\begin{warning}[Moment control is structural]
Moment assumptions are not a technical nuisance. They are exactly what prevents small amounts of mass from escaping to infinity with nonnegligible transport cost. This is why empirical Wasserstein theory in Chapter~\ref{chap:estimation-computation} depends on tails, dimension, and moment order.
\end{warning}

\section{Distribution-function distances}

On the real line, a probability law can be represented by its cumulative distribution function $F_P(t)=P((-\infty,t])$. This gives order-specific metrics.

\begin{definition}[Kolmogorov distance]
\[
    d_K(P,Q)=\sup_{t\in\mathbb R}|F_P(t)-F_Q(t)|.
\]
\end{definition}

The Kolmogorov distance is a metric since half-lines determine probability laws and the supremum norm gives the triangle inequality. It can be stronger than weak convergence: \(d_K(\delta_{1/n},\delta_0)=1\), by testing at \(t=0\). A higher-order extension for \emph{univariate} two-sample testing is developed by Sadhanala et al.\ \cite[Section~2]{sadhanala_wang_tibshirani_2019}.

For a fixed nonnegative Borel reference measure \(\rho\) on \(\mathbb R\), distinguish the squared CDF loss and its root:
\[
    L_\rho(P,Q)=\int |F_P(t)-F_Q(t)|^2\,\rho(dt),
    \qquad d_\rho(P,Q)=L_\rho(P,Q)^{1/2}.
\]
For a common finite domain, fix a reference law \(P_*\) and admit laws for which \(F_P-F_{P_*}\in L^2(\rho)\). The root is then the \(L^2\) distance between these centered CDFs. It satisfies the triangle inequality and is a metric if \(\rho\) charges each nonempty open interval: a nonzero CDF difference at some point stays bounded away from zero on a short interval to its right, by right continuity. A reference concentrated at \(2\), for example, cannot distinguish \(\delta_0\) from \(\delta_1\).

For Lebesgue reference, the rooted CDF distance is the Cr\'amer distance. It is finite on first-moment laws: with \(P_*=\delta_0\), the bound \(|F_P-F_{\delta_0}|^2\leq |F_P-F_{\delta_0}|\) yields
\[
    \int_{\mathbb R} |F_P-F_{\delta_0}|^2\,dt
    \leq \int_{-\infty}^0 F_P(t)\,dt
          +\int_0^\infty (1-F_P(t))\,dt
    =\int_{\mathbb R}|y|\,P(dy).
\]
The last identity follows by integrating the positive and negative tails. The squared loss \(L_\rho\) need not be a metric even with Lebesgue reference. For \(P_u=(1-u)\delta_0+u\delta_1\), \(u\in[0,1]\), it equals \((u-v)^2\) for \(P_u,P_v\). At parameters \(0,1/2,1\), the triangle inequality would require \(1\leq1/4+1/4\).

A motivating application uses the \emph{rooted} Lebesgue-weighted distance. In particular, for return laws on a common finite grid in a finite discounted Markov decision process with bounded rewards and a fixed policy, the distributional Bellman update followed by Rowland et al.'s categorical projection is a \(\sqrt{\gamma}\)-contraction in the supremum of the Cr\'amer distances over state-action pairs, with discount \(0\leq\gamma<1\) \cite[Section~4.2, Proposition~2]{rowland_etal_2018_categorical}. This result concerns that projected update, not arbitrary weighted CDF losses or policy optimization.

\begin{warning}
Distribution-function metrics rely on an order, coordinates, or a chosen transform. Applying them to projections or rectangles gives different multivariate comparisons. In Cr\'amer--von Mises-type statistics, if the weight depends on the compared pair, the fixed-\(L^2(\rho)\) triangle proof does not apply.
\end{warning}

\section{Comparison map}

On a common metric space, total variation convergence implies setwise convergence, which implies weak convergence by uniform simple-function approximation of each bounded continuous test function. The oscillating densities and moving point masses above show why the reverse arrows fail. Wasserstein convergence belongs on a separate branch: it implies weak convergence, but on unbounded spaces it need not imply, or follow from, TV convergence. The escaping-tail sequence above has TV tending to zero with \(W_1\) fixed at one, while the moving point masses have \(W_p\) tending to zero with TV fixed at one.

\begin{center}
\small
\begin{tabular}{p{0.19\textwidth}p{0.24\textwidth}p{0.22\textwidth}p{0.23\textwidth}}
\toprule
Discrepancy & What it observes & Convergence mode & Main warning \\
\midrule
Total variation & all measurable events & uniform set convergence & too strong for raw continuous samples \\
BL/Fortet-Mourier/Dudley & bounded Lipschitz functions & weak on Polish spaces & convention-dependent constants \\
Prokhorov & enlarged sets and tightness & weak on Polish spaces & open-radius boundary convention \\
Wasserstein-$p$ & couplings with moment cost & weak plus $p$-moment on $\Pcal_p(Y)$ & sensitive to tails and dimension \\
Kolmogorov & half-lines on $\mathbb R$ & order-specific CDF control & not coordinate-free \\
Cr\'amer-type & fixed-weight CDF norm & convergence on its $L^2$ domain & squared loss is not a metric in general \\
\bottomrule
\end{tabular}
\end{center}

\paragraph{Averaging over inputs.}
For two kernels, averaging measurable row distances as in
Section~\ref{sec:conditional-law-conventions} preserves finiteness
for bounded total variation, bounded Lipschitz, and Prokhorov
distances. Finite row moments do not by themselves guarantee a finite
average Wasserstein cost. Chapter~\ref{chap:optimal-transport} gives
an example distinguishing these requirements.

\section{Exercises}

\begin{exercise}[Total variation on a finite space]
\label{ex:prob-metrics:total-variation-on-a-finite-space}
Let $Y=\{1,\ldots,m\}$ and let $P,Q$ have probability vectors $p,q$. Prove that
\[
    \TV(P,Q)=\frac12\sum_{i=1}^m |p_i-q_i|.
\]
\end{exercise}

\begin{exercise}[Weak convergence without TV convergence]
\label{ex:prob-metrics:weak-convergence-without-tv-convergence}
Show that $\delta_{1/n}\Rightarrow \delta_0$ on $\mathbb R$, but $\TV(\delta_{1/n},\delta_0)=1$ for all $n$.
\end{exercise}

\begin{exercise}[Bounded-Lipschitz distance between Dirac masses]
\label{ex:prob-metrics:bounded-lipschitz-distance-between-dirac-masses}
Let $a,b$ be two points in a metric space and write $r=d(a,b)$. Prove that, under the convention used in Definition~\ref{def:bounded-lipschitz},
\[
    d_{\mathrm{BL}}(\delta_a,\delta_b)=\frac{2r}{2+r}.
\]
Here the convention is the constraint
\(\|f\|_\infty+\operatorname{Lip}(f)\leq 1\).
\end{exercise}

\begin{exercise}[Closed-set Lipschitz approximation]
\label{ex:prob-metrics:closed-set-lipschitz-approximation}
Let $F$ be a closed subset of a metric space $(Y,d)$ and define
\[
    \varphi_\eta(y)=\max\left\{1-\frac{d(y,F)}{\eta},0\right\}.
\]
Show that $1_F\leq \varphi_\eta\leq 1_{F^\eta}$, that $\|\varphi_\eta\|_\infty\leq1$, and that $\operatorname{Lip}(\varphi_\eta)\leq1/\eta$.
\end{exercise}

\begin{exercise}[Tail escape and Wasserstein]
\label{ex:prob-metrics:tail-escape-and-wasserstein}
For
\[
    P_n=(1-1/n)\delta_0+(1/n)\delta_n
\]
on $\mathbb R$, prove that $P_n\Rightarrow \delta_0$ but $W_1(P_n,\delta_0)=1$.
\end{exercise}

\begin{exercise}[TV dominates bounded IPMs]
\label{ex:prob-metrics:tv-dominates-bounded-ipms}
Let $\Fcal$ be a class of measurable functions with $\|f\|_\infty\leq 1$ for all $f\in\Fcal$. Prove that
\[
    \sup_{f\in\Fcal}|Pf-Qf|\leq 2\TV(P,Q).
\]
\end{exercise}

\begin{exercise}[Finite spaces collapse many topologies]
\label{ex:prob-metrics:finite-spaces-collapse-many-topologies}
On a finite set $Y$ with the discrete topology and power-set sigma-field, show that weak convergence, setwise convergence, and total variation convergence are equivalent.
\end{exercise}

\begin{exercise}[Prokhorov distance between Dirac masses]
\label{ex:prob-metrics:prokhorov-distance-between-dirac-masses}
Let $(Y,d)$ be a metric space and let $a,b\in Y$. Prove that
\[
    d_{\mathrm{Pr}}(\delta_a,\delta_b)=\min\{d(a,b),1\}.
\]
\end{exercise}

\begin{exercise}[From coupling to Prokhorov inequality]
\label{ex:prob-metrics:from-coupling-to-prokhorov-inequality}
Let $P,Q$ be Borel probability laws on a Polish metric space. Suppose there is a coupling $(X,Y')$ of $P,Q$ and $\varepsilon\geq0$ such that
\[
    \Pr\{d(X,Y')>\varepsilon\}\leq \varepsilon.
\]
For every $r>\varepsilon$ and every Borel set $A$, prove that
\[
    P(A)\leq Q(A^r)+\varepsilon
    \qquad\text{and}\qquad
    Q(A)\leq P(A^r)+\varepsilon .
\]
Deduce $d_{\mathrm{Pr}}(P,Q)\leq\varepsilon$. Explain what fails at the open radius $r=\varepsilon$ in the example $P=\delta_0$, $Q=\delta_{1/2}$, and $\varepsilon=1/2$ on $\mathbb R$.
\end{exercise}

\begin{exercise}[Integrated weak metrics]
\label{ex:prob-metrics:integrated-weak-metrics}
Let \(\mu\) be a probability law on the inputs and \(d_0\) a metric on the relevant output laws. Suppose the row-distance functions in the following integrals are measurable and
\[
    \int_X d_0(K_n(x,\cdot),K(x,\cdot))\,\mu(dx)\to 0.
\]
Show that a subsequence has $d_0(K_{n_j}(x,\cdot),K(x,\cdot))\to 0$ for $\mu$-almost every $x$.
\end{exercise}

\begin{exercise}[TV dual formula in dominated form]
\label{ex:prob-metrics:tv-dual-formula-in-dominated-form}
Let \(P,Q\ll\lambda\) with densities \(p,q\). Prove that
\[
    \sup_{0\leq f\leq1}|Pf-Qf|
    =
    \frac12\int |p-q|\,d\lambda.
\]
Identify a maximizing function.
\end{exercise}

\begin{exercise}[Mismatch probability lower bound]
\label{ex:prob-metrics:mismatch-probability-lower-bound}
Let \((X,Z)\) be any coupling of \(P\) and \(Q\) on a standard Borel space. Prove that
\[
    \TV(P,Q)\leq \Pr\{X\neq Z\}.
\]
Explain why this lower bound is sharp in view of Theorem~\ref{thm:tv-maximal-coupling}.
\end{exercise}

\begin{exercise}[Finite maximal coupling]
\label{ex:prob-metrics:finite-maximal-coupling}
Let \(Y=\{1,2,3\}\), \(P=(1/2,1/3,1/6)\), and \(Q=(1/3,1/3,1/3)\). Compute \(\TV(P,Q)\), the common part \(R_i=\min\{P_i,Q_i\}\), and the residual laws. Write the maximal coupling as a matrix and check its marginals. What does the same construction give when \(P=Q\), or when \(P=\delta_1\) and \(Q=\delta_3\)?
\end{exercise}

\begin{exercise}[Wasserstein distance between Dirac masses]
\label{ex:prob-metrics:wasserstein-distance-between-dirac-masses}
Let \((Y,d)\) be a metric space and \(a,b\in Y\). Prove that
\[
    W_p(\delta_a,\delta_b)=d(a,b)
\]
for every \(p\geq1\).
\end{exercise}

\begin{exercise}[\(W_p\)-convergence implies moment convergence]
\label{ex:prob-metrics:w-p-convergence-implies-moment-convergence}
Let \((Y,d)\) be Polish, \(1\leq p<\infty\), and \(P_n,P\in\Pcal_p(Y)\). If \(W_p(P_n,P)\to0\), prove for every \(y_0\in Y\) that
\[
    \int d(y,y_0)^p\,P_n(dy)
    \to
    \int d(y,y_0)^p\,P(dy).
\]
Compare the two moment norms under a separate coupling for each \(n\). Give an example showing why moment convergence at one base point without weak convergence need not imply moment convergence at another.
\end{exercise}

\begin{exercise}[Weak implies Wasserstein on bounded spaces]
\label{ex:prob-metrics:weak-implies-wasserstein-on-bounded-spaces}
Assume \((Y,d)\) is Polish and \(d\leq D<\infty\). Use Theorem~\ref{thm:wasserstein-topology} to prove that \(P_n\Rightarrow P\) implies \(W_p(P_n,P)\to0\).
\end{exercise}

\begin{exercise}[Tail escape for general \(p\)]
\label{ex:prob-metrics:tail-escape-for-general-p}
For
\[
    P_n=(1-1/n)\delta_0+(1/n)\delta_n
\]
on \(\mathbb R\), compute \(W_p(P_n,\delta_0)\) for every \(p\geq1\). Explain why this sequence converges weakly to \(\delta_0\) but not in \(W_p\).
\end{exercise}

\section{Further reading}

Gibbs and Su \cite{gibbs_su_2002} compare probability metrics and inequalities. Panaretos and Zemel \cite{panaretos_zemel_2019} survey statistical aspects of Wasserstein distances, including topology and empirical behavior. Peyr\'e and Cuturi \cite{peyre_cuturi_2019} provide computational optimal transport background. Fournier and Guillin \cite{fournier_guillin_2015} and Weed and Bach \cite{weed_bach_2019} study empirical Wasserstein rates. Rowland et al.\ \cite[Section~4]{rowland_etal_2018_categorical} illustrate the role of a CDF distance in categorical policy evaluation.

%% file: chapters/chapter_05_f_divergences.tex
\chapter[Convex Divergences]{Convex Divergences and Information-Theoretic Distances}
\label{chap:f-divergences}

\section{Purpose of the Chapter}

This chapter treats $f$-divergences as convex density-ratio functionals. We slow down the argument and explain why density ratios, support mismatch, convexity, and variational formulas are the central ideas.

The guiding picture is
\[
    \text{compare laws}
    \quad\Longrightarrow\quad
    \text{compare likelihood ratios}.
\]
This is fundamentally different from Chapter~\ref{chap:ipm-rkhs-mmd-energy}, where laws are compared by witness expectations, and from Chapter~\ref{chap:optimal-transport}, where laws are compared by couplings.

The philosophical point is that likelihood ratios are the natural coordinates for dominated statistical comparison. Once $P\ll Q$, the ratio $dP/dQ$ says how much more or less likely each observation is under $P$ than under $Q$. An $f$-divergence then asks how costly that change of likelihood should be. Convexity makes large departures expensive and guarantees that averaging through a channel cannot increase information.

\begin{remark}[See also]
Chapter~\ref{chap:six-mechanisms} introduced convex density-ratio integrals as one of the six comparison mechanisms. This chapter gives the details behind that mechanism. Later chapters use the same ideas for density-ratio estimation, generative modeling, privacy, and robustness.
\end{remark}

\section{Density Ratios}

\subsection{Absolute Continuity}

\begin{definition}[Absolute continuity]
Let $P$ and $Q$ be probability measures on a measurable space $(Y,\mathcal A)$. We write $P\ll Q$ if
\[
    Q(A)=0 \quad\Longrightarrow\quad P(A)=0
\]
for every measurable set $A$.
\end{definition}

If $P\ll Q$, then the Radon-Nikodym theorem gives a measurable function $r=dP/dQ$ such that
\[
    P(A)=\int_A r\,dQ
\]
for every measurable $A$. The function $r$ is the likelihood ratio or density ratio of $P$ relative to $Q$.

\begin{example}[Finite sample space]
Let $Y=\{1,2,3\}$ and suppose
\[
    P=(1/2,1/4,1/4),
    \qquad
    Q=(1/3,1/3,1/3).
\]
Then $P\ll Q$ and
\[
    \frac{dP}{dQ}
    =
    \left(\frac{3}{2},\frac{3}{4},\frac{3}{4}\right).
\]
An $f$-divergence averages a convex penalty applied to these three ratios, using $Q$ as the averaging distribution.
\end{example}

\begin{warning}[Support mismatch]
If $Q(A)=0$ but $P(A)>0$, then $P\not\ll Q$ and there is no global Radon--Nikodym derivative $dP/dQ$. One may still take the density of the absolutely continuous part of $P$. The remaining mass and any zero values of the density are handled separately below.
\end{warning}

\begin{remark}[Density ratios versus signed differences]
An IPM studies the signed measure $P-Q$ by integrating test functions against it. An $f$-divergence studies the multiplicative ratio $dP/dQ$. These are related but not interchangeable. Signed differences are natural for linear testing. Ratios are natural for likelihood, information, support mismatch, and change of measure.
\end{remark}

\section{General \texorpdfstring{$f$}{f}-Divergences}

The dominated formula is the easiest to remember, but the correct general definition is a perspective construction. This matters whenever \(P\) and \(Q\) have different supports.

Let \(f:[0,\infty)\to(-\infty,\infty]\) be convex and lower semicontinuous, with \(f(1)=0\). Extend it by \(+\infty\) on \((-\infty,0)\) when taking a convex conjugate. The two endpoint quantities are
\[
    f(0)=\lim_{t\downarrow0}f(t),
    \qquad
    f_\infty=\lim_{t\to\infty}\frac{f(t)}{t}.
\]
The first equality follows from convexity and lower semicontinuity at zero; the second limit exists because the secant slopes \(f(t)/(t-1)\) are nondecreasing for \(t>1\). Either endpoint can be \(+\infty\). The value \(f(0)\) prices mass present only under \(Q\), while the recession coefficient \(f_\infty\) prices mass present only under \(P\). Some sources write \(f^\star(0)=f_\infty\) for the right limit at zero of the adjoint generator \(f^\star(t)=t f(1/t)\), \(t>0\). This adjoint is not the Fenchel conjugate \(f^*\).

\begin{definition}[Perspective convention]
\label{def:f-divergence-perspective}
For \(u,v\geq0\), define
\[
    \widetilde f(u,v)
    =
    \begin{cases}
        v f(u/v), & v>0,\\
        u f_\infty, & v=0,\ u>0,\\
        0, & u=v=0,
    \end{cases}
\]
where the first branch includes \(u=0\). The origin has its own branch; no product of zero and infinity is needed.
\end{definition}

To see why the perspective is closed and convex, let \(A_f\) consist of the pairs \((a,b)\in\mathbb R^2\) with \(at+b\le f(t)\) for all \(t\ge0\). By the finite-dimensional Fenchel--Moreau theorem, the proper closed convex function \(f\) is the supremum of these affine minorants. In particular \(A_f\) is nonempty. For \(v>0\) this representation gives
\begin{equation}
    \widetilde f(u,v)=\sup_{(a,b)\in A_f}(au+bv).
    \label{eq:f-divergence-perspective-affine}
\end{equation}
The formula also holds for \(v=0\): every minorant has slope \(a\le f_\infty\), by taking the limit at infinity. Conversely, if \(a<f_\infty\), then \(f(t)-at\) tends to \(+\infty\) as \(t\to\infty\), and an existing affine minorant bounds it below on each bounded interval. Thus \((a,b)\in A_f\) for some \(b\), and the supremum of the slopes is \(f_\infty\). At \((0,0)\) the supremum is zero. This argument does not require a finite supporting slope at \(1\).

\paragraph{Why use minorants?}
For the closed convex generator \(f(t)=-\sqrt{t-1}\) on \(t\ge1\), extended by \(+\infty\) below \(1\), no affine minorant touches the graph at \(1\). A line through \((1,0)\) with slope \(a\) takes the value \(a h\) at \(1+h\), strictly above \(-\sqrt h\) for small enough \(h>0\). The supremum of the minorants still recovers \(f(1)=0\).

\begin{definition}[\(f\)-divergence, common-dominating-measure form]
Let \(P\) and \(Q\) be probability measures on a common measurable space. Let \(\lambda\) be any \(\sigma\)-finite measure dominating both \(P\) and \(Q\), and write
\[
    p=\frac{dP}{d\lambda},
    \qquad
    q=\frac{dQ}{d\lambda}.
\]
The \(f\)-divergence from \(P\) to \(Q\) is
\[
    D_f(P\|Q)
    =
    \int \widetilde f(p(y),q(y))\,\lambda(dy).
\]
\end{definition}

The choice \(\lambda=P+Q\) is always available. The negative part of the integrand is integrable: for any \((a,b)\in A_f\) it is bounded by \(|a|p+|b|q\). The integral is therefore defined even if some contributions are negative or \(+\infty\). For the two endpoints in the usual finite-on-\((0,\infty)\) convention, see \cite[Section II, Definition 3]{sason_verdu_2016} and \cite[Section 2, Definition 3]{sason_2018}.

\begin{proposition}[Singular-part formula]
\label{prop:f-divergence-singular-part}
Let \(P=P_{\mathrm{ac}}+P_\perp\) be the Lebesgue decomposition of \(P\) with respect to \(Q\), and put \(r=dP_{\mathrm{ac}}/dQ\). Then
\[
    D_f(P\|Q)=\int f(r)\,dQ+s_f(P_\perp(Y)),
    \qquad
    s_f(m)=
    \begin{cases}
        0, & m=0,\\
        m f_\infty, & m>0.
    \end{cases}
\]
In particular, \(D_f\) is independent of \(\lambda\). When \(P\ll Q\), only the integral remains, with \(r=dP/dQ\), which may vanish on a set of positive \(Q\)-measure.
\end{proposition}

\begin{proof}
For any common dominating measure \(\lambda\), the restrictions of \(P\) to \(\{q>0\}\) and \(\{q=0\}\) give \(P_{\mathrm{ac}}\) and \(P_\perp\), respectively. Indeed, on \(\{q>0\}\) the first restriction has \(Q\)-density \(p/q\); the second is carried by a \(Q\)-null set. The contribution on \(\{q>0\}\) is thus \(\int f(r)\,dQ\). On \(\{q=0,p>0\}\) the integrand is \(p f_\infty\), which integrates to \(P_\perp(Y)f_\infty\) if that mass is positive. If the mass is zero, \(\{q=0,p>0\}\) is \(\lambda\)-null and contributes zero even when \(f_\infty=+\infty\). The remaining set has \(p=q=0\) and contributes zero. Both terms depend only on the Lebesgue decomposition, not on the chosen \(\lambda\).
\end{proof}

Say that \(f\) is \emph{strictly convex at \(1\)} when its graph at \(1\) lies strictly below every chord between two points of its effective domain lying strictly on opposite sides of \(1\).

\begin{proposition}[Basic properties]
\label{prop:f-divergence-basic-properties}
Under the convention above:
\begin{enumerate}[label=(\roman*)]
    \item \(D_f(P\|Q)\geq0\), and \(D_f(P\|P)=0\).
    \item If \(P\ll Q\), \(f\) is strictly convex at \(1\), and \(D_f(P\|Q)=0\), then \(P=Q\).
    \item If \(g(t)=f(t)+c(t-1)\) for a constant \(c\), then \(D_g(P\|Q)=D_f(P\|Q)\).
    \item The map \((P,Q)\mapsto D_f(P\|Q)\) is jointly convex.
\end{enumerate}
\end{proposition}

\begin{proof}
For (i), integrate the lower bound \(\widetilde f(p,q)\ge ap+bq\) for each \((a,b)\in A_f\). Since both measures have mass one, \(D_f(P\|Q)\ge a+b\). The supremum of these bounds is \(f(1)=0\). For the diagonal, the perspective is zero at \((p,p)\), including \(p=0\).

For (ii), write \(r=dP/dQ\) so that \(\int r\,dQ=1\). If \(r\) is not almost surely \(1\), then \(B=\{r<1\}\) and its complement have positive probability. The conditional means \(r_-=\mathbb E_Q[r\mid B]\) and \(r_+=\mathbb E_Q[r\mid B^c]\) satisfy \(r_-<1<r_+\). If \(D_f(P\|Q)\) is finite, Jensen's inequality on each set places both means in the effective domain. Writing \(w=Q(B)\) gives
\[
    D_f(P\|Q)\ge w f(r_-)+(1-w)f(r_+)
    > f\bigl(wr_-+(1-w)r_+\bigr)=0.
\]
If the divergence is infinite it cannot be zero either. Thus zero divergence forces \(r=1\) \(Q\)-almost surely.

For (iii), each branch gives \(\widetilde g(u,v)=\widetilde f(u,v)+c(u-v)\), using \(g_\infty=f_\infty+c\) when \(v=0<u\). The added term integrates to \(c(P(Y)-Q(Y))=0\), even for nondominated pairs.

For (iv), \eqref{eq:f-divergence-perspective-affine} is a supremum of linear functions and therefore convex. For two pairs \((P_i,Q_i)\), take a single dominating measure \(P_1+Q_1+P_2+Q_2\); the densities of the mixtures are the corresponding mixtures of densities. Integrate the pointwise convexity inequality for mixture weights \(0<\theta<1\). The endpoints are identities.
\end{proof}

\begin{remark}[Strictness and singular mass]
The dominated strictness proof does not apply unchanged when \(P_\perp(Y)>0\): the mean of \(r\) under \(Q\) is then \(1-P_\perp(Y)\), not \(1\). Nor must the two contributions in the singular-part formula be separately nonnegative. For instance, \(f(t)=1-t\) has \(f_\infty=-1\); its contributions cancel and \(D_f\) vanishes for every pair.
\end{remark}

\begin{example}[Finite alphabet with zero cells]
Let \(Y=\{1,\ldots,n\}\), \(P=(p_1,\ldots,p_n)\), and \(Q=(q_1,\ldots,q_n)\). Then
\[
    D_f(P\|Q)
    =
    \sum_{j:q_j>0}q_jf(p_j/q_j)
    +
    \sum_{j:q_j=0,\,p_j>0}p_jf_\infty.
\]
The second sum is zero if empty. For \(P=(1,0,0)\) and \(Q=(1/2,1/2,0)\) we have \(P\ll Q\) and \(\KL(P\|Q)=\log 2\). Yet the reverse-KL generator \(f(t)=-\log t\) gives \(D_f(P\|Q)=+\infty\) because the second cell has \(q_j>0\) and \(f(0)=+\infty\), even though \(f_\infty=0\). Swapping \(P,Q\) makes the forward KL infinite instead, because \(t\log t\) has \(f_\infty=+\infty\). The third cell contributes zero in both directions.
\end{example}

\begin{example}[Affine generators define the same divergence]
The generators
\[
    f(t)=t\log t,
    \qquad
    g(t)=t\log t+7(t-1)
\]
look different but define the same divergence, because
\[
    \int 7(p-q)\,d\lambda=0.
\]
This holds without \(P\ll Q\). It is why tables of \(f\)-divergence generators often use different normalizations for the same divergence.
\end{example}

\begin{example}[Mutually singular laws]
Let \(P=\delta_0\) and \(Q=\delta_1\) on \(\mathbb R\). Then \(P_\perp(Y)=1\), so
\[
    D_f(P\|Q)=f(0)+f_\infty
\]
under the common-dominating-measure convention with \(\lambda=P+Q\). For KL, \(f(t)=t\log t\), so \(f_\infty=+\infty\) and \(\KL(P\|Q)=+\infty\). For total variation with \(f(t)=\frac12|t-1|\), one obtains \(D_f(P\|Q)=1\), matching the convention \(\TV(P,Q)=\sup_A|P(A)-Q(A)|\). For squared Hellinger the endpoint constants are both \(1\), giving \(H^2(P,Q)=2\). For equal-weight Jensen--Shannon they are both \(\tfrac12\log 2\), giving \(\JS(P,Q)=\log 2\).
\end{example}

\begin{warning}[Total variation normalization]
Some information-theory references write \(|P-Q|=\int|dP-dQ|\), which equals \(2\TV(P,Q)\) under the convention used in these notes. Always check this factor when translating \(f(t)=|t-1|\) versus \(f(t)=\frac12|t-1|\).
\end{warning}

\section{Canonical Examples}

\begin{center}
\begin{tabular}{llll}
\toprule
Name & Generator $f(t)$ & Symmetric? & Metric? \\
\midrule
KL & $t\log t$ & No & No \\
Reverse KL & $-\log t$ & No & No \\
Chi-square & $(t-1)^2$ & No & No \\
Total variation & $\frac12|t-1|$ & Yes & Yes \\
Squared Hellinger & $(\sqrt t-1)^2$ & Yes & No; $H$ is a metric \\
Jensen--Shannon & $f_{\mathrm{JS}}(t)$ in \eqref{eq:js-generator} & Yes & No; $\sqrt{\JS}$ is a metric \\
\bottomrule
\end{tabular}
\end{center}

\subsection{Kullback-Leibler Divergence}

If $P\ll Q$, the Kullback-Leibler divergence is
\[
    \KL(P\|Q)=\int \log\!\left(\frac{dP}{dQ}\right)dP
    =
    \int \frac{dP}{dQ}\log\!\left(\frac{dP}{dQ}\right)dQ.
\]
It is directional. The divergence $\KL(P\|Q)$ penalizes mass that $P$ puts where $Q$ assigns little or no mass. The reverse divergence $\KL(Q\|P)$ has a different support behavior and often leads to different approximations in variational inference or optimization.

\subsection{Hellinger Distance}

For probability laws \(P,Q\) on a common measurable space, take a sigma-finite measure \(\lambda\) dominating both, for example \(P+Q\), with densities \(p,q\). We use
\[
    H^2(P,Q)=\int(\sqrt p-\sqrt q)^2\,d\lambda,
    \qquad H(P,Q)=\sqrt{H^2(P,Q)}.
\]
The generator \(f_H(t)=(\sqrt t-1)^2\) has \(f_H(0)=(f_H)_\infty=1\). Its perspective is \((\sqrt p-\sqrt q)^2\), including at the zero cells, so the value is independent of \(\lambda\). A convention with a factor of \(1/2\) on \(H^2\) divides the rooted distance by \(\sqrt 2\); see \cite[Section~II-B, Eq.~(53) and following text]{sason_verdu_2016}.

\begin{proposition}[Rooted Hellinger metric]
\label{prop:hellinger-metric}
The distance \(H\) is a metric on the probability laws of the given measurable space, with \(0\le H^2\le 2\). The upper bound is attained exactly for mutually singular pairs.
\end{proposition}

\begin{proof}
The expression \(H^2=2-2\int\sqrt{pq}\,d\lambda\) gives the upper bound, and equality requires \(pq=0\) almost everywhere, equivalent to mutual singularity. Symmetry follows from the integrand, and \(H=0\) requires \(p=q\) almost everywhere. For a triangle involving \(P,Q,R\), choose a \emph{single} reference \(\lambda=P+Q+R\) with densities \(p,q,r\). All three square roots belong to \(L^2(\lambda)\) with norm one. Then
\[
    H(P,R)=\|\sqrt p-\sqrt r\|_{L^2(\lambda)}
    \leq \|\sqrt p-\sqrt q\|_{L^2(\lambda)}+
          \|\sqrt q-\sqrt r\|_{L^2(\lambda)}.
\]
Thus the root is the distance between points on the unit sphere, with no need for a fixed reference to dominate every law in the space.
\end{proof}

\subsection{Jensen-Shannon Divergence}

The ordinary equal-weight Jensen--Shannon divergence is
\[
    \JS(P,Q)
    =
    \frac12\KL(P\|M)+\frac12\KL(Q\|M),
    \qquad
    M=\frac12(P+Q).
\]
Use natural logarithms. Given a common dominating sigma-finite measure \(\lambda\), \(\JS(P,Q)=\int j(p,q)\,d\lambda\), where
\[
    j(a,b)=\frac{F(a)+F(b)}{2}-F\!\left(\frac{a+b}{2}\right),
    \qquad F(s)=s\log s,\quad F(0)=0 .
\]
Indeed the mixture density is \((p+q)/2\); cancellation gives the displayed integrand. The strict convexity of \(F\) gives \(j\ge0\), with equality exactly when \(a=b\). This is the perspective of
\begin{equation}
    f_{\mathrm{JS}}(t)=j(t,1)
    =\frac12\left[t\log\!\left(\frac{2t}{1+t}\right)
                  +\log\!\left(\frac{2}{1+t}\right)\right],
    \qquad t>0 .
    \label{eq:js-generator}
\end{equation}
The generator is convex since \(f_{\mathrm{JS}}''(t)=1/(2t(1+t))\), and \(f_{\mathrm{JS}}(0)=(f_{\mathrm{JS}})_\infty=\tfrac12\log 2\). Homogeneity of \(j\) gives the perspective for \(q>0\); its value at \(j(p,0)\) is the recession contribution.

\begin{proposition}[Jensen--Shannon range and metric root]
\label{prop:js-metric}
On the probability laws of a common measurable space, \(0\leq\JS\leq\log 2\), with zero exactly when \(P=Q\) and the upper endpoint exactly at mutual singularity. The square root \(\sqrt{\JS}\) is a metric. Endres and Schindelin give a scalar triangle proof and state the measurable-space form with the normalization \(\sqrt{2\JS}\) \cite[Section~III, Lemma~2 and Eq.~(4)]{endres_schindelin_2003_js_metric}.
\end{proposition}

\begin{proof}
The density formulation proves symmetry, nonnegativity and separation. For \(a+b>0\), \(j(a,b)=\tfrac12[a\log(2a/(a+b))+b\log(2b/(a+b))]\), with zero-mass terms omitted. Each logarithm is at most \(\log 2\) on its positive-mass term, strictly less if both masses are positive. Thus \(j(a,b)\le (a+b)\log 2/2\), with equality exactly when \(ab=0\); integration proves the range and upper equality.

Here is an integral proof of the scalar triangle step. For \(a\ge0\) set \(G_a(t)=(1-e^{-at})/(2t)\) for \(t>0\). If \(0<a<b\), using \(G_b(t)-G_a(t)=\tfrac12\int_a^b e^{-ut}\,du\) and Tonelli's theorem gives
\[
    4\int_0^\infty |G_b(t)-G_a(t)|^2\,dt
    =\int_a^b\int_a^b\frac{du\,dv}{u+v}
    = F(2a)+F(2b)-2F(a+b)
    =4j(a,b).
\]
The middle identity integrates \(F''(u+v)=1/(u+v)\) twice. The identity extends to \(a=0<b\) by monotone convergence as \(a\downarrow0\) and continuity of \(F\) at zero; the case \(a=b\) has both sides zero. In particular \(G_a\in L^2(0,\infty)\) by taking the other argument zero, so \(\sqrt j\) satisfies the scalar triangle inequality as an \(L^2\) distance.

For three laws use \(\lambda=P+Q+R\) with densities \(p,q,r\). The scalar triangle gives \(\sqrt{j(p,r)}\leq\sqrt{j(p,q)}+\sqrt{j(q,r)}\) pointwise. Taking \(L^2(\lambda)\) norms and then applying Minkowski gives \(\sqrt{\JS(P,R)}\leq\sqrt{\JS(P,Q)}+\sqrt{\JS(Q,R)}\).
\end{proof}

\paragraph{What boundedness does and does not say.}
Jensen--Shannon stays finite even for mutually singular laws. Base-two logarithms rescale the divergence by \(1/\log 2\) and make the upper endpoint \(1\). Boundedness limits the scale of the population discrepancy; it does not give numerical stability or a statistical guarantee for an estimator.

\paragraph{Why the roots matter.}
On a two-point space take \(P=\delta_0\), \(R=\delta_1\), and \(M=(P+R)/2\). Then \(H^2(P,R)=2\), while \(H^2(P,M)+H^2(M,R)=4-2\sqrt2<2\). Also \(\JS(P,R)=\log 2\), whereas each intermediate JS value is \(\tfrac34\log(4/3)\), and \(\tfrac32\log(4/3)<\log 2\) since \((4/3)^3<4\). Thus neither unrooted quantity satisfies the triangle inequality.

\section{Data Processing}

\begin{definition}[Post-processing by a Markov kernel]
Let \((\mathcal X,\mathcal A)\) and \((\mathcal Z,\mathcal B)\) be measurable spaces. A Markov kernel \(K:\mathcal X\rightsquigarrow\mathcal Z\) assigns to each \(x\in\mathcal X\) a probability measure \(K(x,\cdot)\) on \(\mathcal Z\), with \(x\mapsto K(x,B)\) measurable for each \(B\in\mathcal B\). If \(P\) is a probability law on \(\mathcal X\), its post-processed law is
\[
    PK(B)=\int_{\mathcal X}K(x,B)\,P(dx),
    \qquad B\in\mathcal B.
\]
The joint law obtained by drawing \(X\sim P\) and then \(Z\sim K(X,\cdot)\) is denoted \(P\otimes K\).
\end{definition}

\begin{theorem}[Data processing under a Markov kernel]
\label{thm:f-divergence-data-processing}
Let \(f\) be a proper lower-semicontinuous convex generator on \([0,\infty)\) with \(f(1)=0\), and use the closed perspective of Definition~\ref{def:f-divergence-perspective}. Let \(P,Q\) be probability laws on \((\mathcal X,\mathcal A)\) and \(K:\mathcal X\rightsquigarrow\mathcal Z\) a Markov kernel to \((\mathcal Z,\mathcal B)\). Then
\[
    D_f(PK\|QK)\leq D_f(P\|Q).
\]
The inequality is in \([0,+\infty]\); no absolute continuity between \(P\) and \(Q\) is required.
\end{theorem}

\begin{proof}
Put \(\lambda=(P+Q)/2\), let \(p=dP/d\lambda,\ q=dQ/d\lambda\), and write \(J=\lambda\otimes K\) for the joint probability law of the coordinates \(X,Z\). The output reference law is \(\lambda K=(PK+QK)/2\). Set \(\bar p=d(PK)/d(\lambda K)\) and \(\bar q=d(QK)/d(\lambda K)\). For \(B\in\mathcal B\),
\[
    \int_B \bar p(z)\,(\lambda K)(dz)
    = PK(B)
    = \int p(x)K(x,B)\,\lambda(dx)
    = \E_J[p(X)\mathbf 1_{\{Z\in B\}}].
\]
Consequently \(\bar p(Z)=\E_J[p(X)\mid\sigma(Z)]\), \(J\)-almost surely; the same argument gives \(\bar q(Z)=\E_J[q(X)\mid\sigma(Z)]\). This identifies the conditional expectations via the marginal densities and does not require a regular conditional law of \(X\) given \(Z\).

Now set \(V=\widetilde f(p(X),q(X))\). Its negative part is integrable by the affine lower bound in \eqref{eq:f-divergence-perspective-affine}, so its extended conditional expectation is defined. For each affine minorant \((a,b)\in A_f\), monotonicity gives
\[
    \E_J[V\mid\sigma(Z)]\geq a\bar p(Z)+b\bar q(Z)
    \qquad J\text{-almost surely}.
\]
Take a countable dense subset of \(A_f\subseteq\mathbb R^2\). The inequalities for those minorants hold off a single \(J\)-null set, and their supremum is \(\widetilde f(\bar p(Z),\bar q(Z))\) by continuity in \((a,b)\) and \eqref{eq:f-divergence-perspective-affine}. This is conditional Jensen for the closed perspective, including at the boundary. Integrating and using the two marginal laws of \(J\) gives
\[
    D_f(PK\|QK)
    = \E_J[\widetilde f(\bar p(Z),\bar q(Z))]
    \leq \E_J[V]
    = D_f(P\|Q).
\]
\end{proof}

\begin{remark}[Likelihood ratios in the dominated case]
If \(P\ll Q\), one can use \(\lambda=Q\) instead: \(QK(B)=0\) forces \(K(x,B)=0\) \(Q\)-almost surely and hence \(P\)-almost surely, so \(PK\ll QK\). The same test on output events gives
\[
    \frac{d(PK)}{d(QK)}(Z)
    = \E_{Q\otimes K}\!\left[\frac{dP}{dQ}(X)\,\middle|\,\sigma(Z)\right]
    \qquad (Q\otimes K)\text{-almost surely}.
\]
Thus ordinary conditional Jensen for the likelihood ratio suffices in this case. For the classical data-processing context, see \cite[Section II-B]{sason_verdu_2016} and \cite[Section 1]{sason_2018}.
\end{remark}

\begin{proposition}[Finite-channel form]
\label{prop:finite-channel-f-dpi}
Let \(\mathcal X=\{1,\ldots,n\}\), \(\mathcal Z=\{1,\ldots,m\}\), and let \(A=(a_{ij})\) be a stochastic matrix, so \(a_{ij}\geq0\) and \(\sum_j a_{ij}=1\). For probability vectors \(p,q\) on \(\mathcal X\), define
\[
    p'_j=\sum_{i=1}^n p_i a_{ij},
    \qquad
    q'_j=\sum_{i=1}^n q_i a_{ij}.
\]
For any \(p,q\) and the generator of Theorem~\ref{thm:f-divergence-data-processing},
\[
    \sum_{j=1}^m\widetilde f(p'_j,q'_j)
    \leq \sum_{i=1}^n\widetilde f(p_i,q_i).
\]
When each \(q_i>0\), this is \(\sum_{j:q'_j>0}q'_j f(p'_j/q'_j)\leq\sum_i q_i f(p_i/q_i)\).
\end{proposition}

\begin{proof}
By \eqref{eq:f-divergence-perspective-affine}, each affine minorant evaluated at \((p'_j,q'_j)\) is at most the sum of the corresponding weighted perspective values. Taking the supremum gives
\[
    \widetilde f(p'_j,q'_j)
    \leq \sum_{i:a_{ij}>0} a_{ij}\widetilde f(p_i,q_i).
\]
Zero coefficients are omitted, even when some perspective values are infinite. Sum over \(j\) and use \(\sum_{j:a_{ij}>0} a_{ij}=1\). If every \(q_i>0\), then \(q'_j=0\) implies that the whole column is zero and contributes \(\widetilde f(0,0)=0\). If some \(q_i=0\), an output with \(q'_j=0<p'_j\) must instead be evaluated by the recession branch.
\end{proof}

\begin{corollary}[Deterministic statistics and coarsening]
For the generator and input laws of Theorem~\ref{thm:f-divergence-data-processing}, let \(T:\mathcal X\to\mathcal Z\) be measurable. Then
\[
    D_f(P\circ T^{-1}\|Q\circ T^{-1})
    \leq
    D_f(P\|Q).
\]
Thus replacing the full observation by a statistic cannot increase an \(f\)-divergence.
\end{corollary}

\begin{proof}
Apply Theorem~\ref{thm:f-divergence-data-processing} to the deterministic kernel \(K(x,\cdot)=\delta_{T(x)}\).
\end{proof}

\begin{example}[Binary symmetric channel]
Let \(P=\mathrm{Bernoulli}(p)\), \(Q=\mathrm{Bernoulli}(q)\), and let \(K\) flip a bit with probability \(\varepsilon\in[0,1]\). Then
\[
    PK=\mathrm{Bernoulli}(\varepsilon+(1-2\varepsilon)p),
    \qquad
    QK=\mathrm{Bernoulli}(\varepsilon+(1-2\varepsilon)q).
\]
No \(f\)-divergence increases under this channel. At \(\varepsilon=1/2\) both output laws are \(\mathrm{Bernoulli}(1/2)\), so the processed divergence is zero. At \(\varepsilon=0\) the channel is the identity; at \(\varepsilon=1\) it is an invertible relabeling. Both preserve the divergence. For singular inputs \(P=\delta_0,\ Q=\delta_1\), the forward KL is \(+\infty\) before processing but finite for \(0<\varepsilon<1\), because both outputs give positive mass to each bit.
\end{example}

\begin{example}[No information loss under an invertible statistic]
If \(T:\mathcal X\to\mathcal Z\) is a measurable bijection with measurable inverse, then applying \(T\) and then \(T^{-1}\) gives both inequalities
\[
    D_f(P\circ T^{-1}\|Q\circ T^{-1})
    \leq D_f(P\|Q)
    \leq D_f(P\circ T^{-1}\|Q\circ T^{-1}).
\]
Hence equality holds. Irreversible coarsening can lose information, but need not do so for every pair. For example, a statistic that drops an independent coordinate with the same law under both hypotheses preserves all \(f\)-divergences: the discarded coordinate can be resampled from its common law, and data processing then gives the reverse inequality.
\end{example}

This theorem is the reason \(f\)-divergences are natural for information loss under channels, privacy mechanisms, sufficient statistics, and randomized algorithms. The result does not come from a triangle inequality. It comes from convexity and averaging of densities under a common reference law.

\begin{remark}[What data processing means]
The same kernel must be applied to both laws. Even equal input laws can yield distinct outputs if they are passed through different kernels.
\end{remark}

\begin{remark}[Strong data processing]
The ordinary data-processing inequality only gives a contraction factor at most one. A strong data-processing inequality asks for a constant \(\eta_f(K)<1\) such that
\[
    D_f(PK\|QK)\leq \eta_f(K)D_f(P\|Q)
\]
over a prescribed class of input pairs with \(0<D_f(P\|Q)<\infty\). Diagonal or other zero-divergence pairs already satisfy \(D_f(PK\|QK)=0\) by ordinary data processing. Such constants depend on the channel, the divergence, and the allowed input laws; strict decrease for individual pairs does not by itself give a uniform factor below one.
\end{remark}

\section{Variational Representations}

\begin{definition}[Convex conjugate]
Let \(f\) be a proper closed convex generator with \(f(1)=0\). Its convex conjugate, using the extension \(f=+\infty\) on negative arguments, is
\[
    f^*(u)=\sup_{t\geq0}\{ut-f(t)\},
    \qquad u\in\mathbb R .
\]
The effective domain \(\operatorname{dom}f^*\) is the set of \(u\) for which this supremum is finite. At \(r\) with \(f(r)<\infty\), the subdifferential \(\partial f(r)\) consists of slopes \(u\in\mathbb R\) such that \(f(t)\geq f(r)+u(t-r)\) for every \(t\geq0\). It is empty when \(f(r)=+\infty\) and can be empty even at a finite boundary value.
\end{definition}

Fenchel--Young gives \(ut-f^*(u)\leq f(t)\), with equality for finite values exactly when \(u\in\partial f(t)\). Since \(f\) is proper, closed and convex, Fenchel--Moreau gives
\[
    f(t)=\sup_{u\in\operatorname{dom} f^*}\{ut-f^*(u)\},\qquad t\geq0.
\]
This identity does not require a supporting slope at the chosen \(t\).

\begin{theorem}[Finite-space variational formula]
\label{thm:finite-f-variational}
Let \(Y=\{1,\ldots,n\}\), let \(P=(p_1,\ldots,p_n)\), and let \(Q=(q_1,\ldots,q_n)\) with \(q_j>0\) for every \(j\). Let \(f\) be proper, convex, lower semicontinuous on \([0,\infty)\), and normalized by \(f(1)=0\). Then
\[
    D_f(P\|Q)
    =
    \sup_{\phi\in(\operatorname{dom} f^*)^n}
    \left\{
        \sum_{j=1}^n p_j\phi_j
        -
        \sum_{j=1}^n q_j f^*(\phi_j)
    \right\}.
\]
If the divergence is finite, a vector attains the supremum exactly when \(\phi_j\in\partial f(p_j/q_j)\) for every \(j\). In particular, if every ratio lies in the interior of the effective domain of the extended generator and \(f\) is differentiable there, the unique maximizer is
\[
    \phi_j=f'(p_j/q_j).
\]
There is no maximizing vector in the displayed class if the divergence is infinite.
\end{theorem}

\begin{proof}
Write \(r_j=p_j/q_j\). For each admissible vector, Fenchel--Young gives
\[
    \phi_j r_j-f^*(\phi_j)\leq f(r_j).
\]
Multiplying by \(q_j\) and summing gives
\[
    \sum_j p_j\phi_j-\sum_jq_jf^*(\phi_j)
    \leq
    \sum_jq_jf(r_j)
    =
    D_f(P\|Q).
\]
For the reverse inequality, first suppose all \(f(r_j)\) are finite. For any \(\varepsilon>0\), choose \(\phi_j\) by Fenchel--Moreau so that \(\phi_j r_j-f^*(\phi_j)>f(r_j)-\varepsilon\). Summing with weights \(q_j\) gives an objective greater than \(D_f(P\|Q)-\varepsilon\). If some \(f(r_k)=+\infty\), hold all other coordinates fixed in \(\operatorname{dom}f^*\) and make the \(k\)-th contribution arbitrarily large. Since \(q_k>0\), the supremum is infinite.

For finite divergence, the gap is a sum of nonnegative Fenchel gaps with positive weights. The sum is zero exactly when each slope lies in the corresponding subdifferential. At an interior differentiability point that subdifferential contains only the derivative.
\end{proof}

\begin{proposition}[Variational formula for dominated pairs]
\label{prop:f-variational-measurable}
Let \(P\ll Q\) on a measurable space \((Y,\mathcal A)\), let \(r=dP/dQ\), and let \(f\) be as in Theorem~\ref{thm:finite-f-variational}. Call a real measurable critic \(\phi\) admissible if \(\phi\in L^1(P)\) and \(f^*(\phi)\in L^1(Q)\). Then
\[
    D_f(P\|Q)=\sup_{\phi\ \mathrm{admissible}}\{P\phi-Qf^*(\phi)\}.
\]
The value is unchanged if the supremum is restricted to simple measurable critics with values in \(\operatorname{dom}f^*\). For finite divergence, an admissible critic attains it exactly when \(\phi(y)\in\partial f(r(y))\) for \(Q\)-almost every \(y\).
\end{proposition}

\begin{proof}
For any admissible critic, \(P\phi=\int r\phi\,dQ\), and integrating
\[
    r\phi-f^*(\phi)\leq f(r)
\]
shows that each objective value is a lower bound on \(D_f(P\|Q)\). Both objective integrals are finite by admissibility. If the divergence is finite, the nonnegative pointwise gap integrates to zero exactly when the subgradient condition holds \(Q\)-almost everywhere.

For the reverse inequality, take a countable dense family \((a_i,b_i)\) of affine minorants from \eqref{eq:f-divergence-perspective-affine}. The integrable functions \(h_n=\max_{1\leq i\leq n}(a_i r+b_i)\) increase pointwise to \(f(r)\), using a finite version of \(r\) on a \(Q\)-null set if needed. Choose the least index \(i_n(y)\) realizing the maximum. This index is measurable because its level sets are defined by finitely many comparisons of measurable functions. Set \(\phi_n(y)=a_{i_n(y)}\). Since \(f^*(a_i)\leq-b_i\) and \(f^*(a_i)\geq a_i\) (test \(t=1\)), \(\phi_n\) is an admissible simple critic. Pointwise,
\[
    r\phi_n-f^*(\phi_n)\geq h_n.
\]
Monotone convergence applied to \(h_n-h_1\) gives \(\int h_n\,dQ\uparrow D_f(P\|Q)\), even when the limit is infinite. No exact measurable subgradient is needed to approximate the supremum.
\end{proof}

For a chosen subclass \(\mathcal G\) of admissible critics, the population objective satisfies
\[
    \sup_{\phi\in\mathcal G}\{P\phi-Qf^*(\phi)\}
    \leq
    D_f(P\|Q).
\]
Equality of the population values requires objective values arbitrarily close to the unrestricted supremum (arbitrarily large when it is infinite), not necessarily convergence to a maximizing critic. For finite values, the class-restriction gap is distinct from sampling error and numerical optimization error. The latter two arise only after replacing population expectations by estimates and attempting to optimize. For applications of this lower-bound principle to divergence estimation and adversarial models, see \cite[Section~II-A, Lemma~1]{nguyen_wainwright_jordan_2010} and \cite[Section~2.2, Eq.~(4)]{nowozin_cseke_tomioka_2016}. The former places the likelihood ratio in the opposite orientation.

\begin{example}[KL conjugate]
For $f(t)=t\log t$ with $f(0)=0$, the convex conjugate on $t\geq0$ is
\[
    f^*(u)=e^{u-1}.
\]
Thus for $P\ll Q$,
\[
    \KL(P\|Q)=\sup_\phi\{P\phi-Qe^{\phi-1}\},
\]
where the supremum uses the admissibility conditions in Proposition~\ref{prop:f-variational-measurable}. If \(\KL(P\|Q)<\infty\) and \(r>0\) \(Q\)-almost surely, the critic \(\phi=1+\log r\) attains it. Its conjugate term is \(r\in L^1(Q)\); the critic is \(P\)-integrable since \(r\log r\) has bounded negative part and finite integral.

For \(P=(1,0)\) and \(Q=(1/2,1/2)\), KL equals \(\log 2\) but no real critic attains it. At \(r=0\), \(\partial f(0)=\varnothing\): a finite slope \(u\) would require \(\log t\geq u\) for every \(t>0\). The critics \(\phi=(1+\log 2,-m)\) have objective \(\log 2-\tfrac12e^{-m-1}\) and approach the supremum as \(m\to\infty\).
\end{example}

\begin{example}[Reverse KL domain restriction]
For reverse KL in the convention \(D_f(P\|Q)=\int f(dP/dQ)\,dQ\), the generator is \(f(t)=-\log t\). Its conjugate is
\[
    f^*(u)=-1-\log(-u),
    \qquad u<0,
\]
and \(f^*(u)=+\infty\) for \(u\geq0\). An admissible critic must therefore be negative \(Q\)-almost surely and satisfy the stated integrability conditions.
\end{example}

\section{Comparison with IPMs}

The presence of a supremum over functions does not by itself make a discrepancy an IPM. An IPM has the form
\[
    \sup_{\phi\in\Fcal}|P\phi-Q\phi|.
\]
Replacing \(\Fcal\) by \(\Fcal\cup(-\Fcal)\) lets us remove the absolute value inside the supremum. In that signed form a fixed witness pairs the same function with both laws, and its objective is linear in \(P-Q\). The absolute value at a fixed witness is not linear.

In contrast, at a fixed admissible \(f\)-divergence critic the objective is \(P\phi-Qf^*(\phi)\), also linear in the two laws wherever the integrals are finite. Its defining feature is that the function paired with \(Q\) is generally different from the one paired with \(P\); they are coupled by \(f^*\).

The two mechanisms can coincide. Total variation is an IPM for indicator witnesses and an \(f\)-divergence generated by \(f(t)=(t-1)_+\), which differs from \(\tfrac12|t-1|\) by \(\tfrac12(t-1)\). In this case,
\[
    f^*(u)=
    \begin{cases}
        \max(0,u), & u\leq1,\\
        +\infty, & u>1 .
    \end{cases}
\]
This follows by separately maximizing over \(0\leq t\leq1\) and \(t\geq1\). In the dominated variational formula, clipping negative critics to zero keeps \(Qf^*(\phi)\) fixed and can only increase \(P\phi\). Thus the supremum can be taken over \(0\leq\phi\leq1\), where \(f^*(\phi)=\phi\), giving the usual signed TV witness formula.

\begin{center}
\begin{tabular}{lll}
\toprule
Feature & IPM & $f$-divergence \\
\midrule
Fixed-witness term & $(P-Q)\phi$ (signed form) & $P\phi-Qf^*(\phi)$ \\
Primitive object & signed measure $P-Q$ & density-ratio perspective \\
Failure mode & class fails to separate & endpoint or critic restrictions \\
Estimation tools & empirical processes, U-statistics & density ratios, variational critics \\
\bottomrule
\end{tabular}
\end{center}

\section{Renyi and Alpha-Type Divergences}

Renyi divergence is built from the same power integrals that generate several Hellinger-type $f$-divergences, but the logarithm changes the geometry. This section develops only the Renyi family and its directly associated power divergences. Other conventions called ``alpha-divergences'' occur in information geometry; they use related formulas but different normalizations and should not be silently identified with the objects below.

Let \(P\) and \(Q\) be probability laws on a measurable space \((Y,\mathcal A)\), and let \(\lambda\) be a sigma-finite measure dominating both laws. Write
\[
    p=\frac{dP}{d\lambda},
    \qquad
    q=\frac{dQ}{d\lambda}.
\]
For \(\alpha\in(0,\infty)\setminus\{1\}\), define the power integral
\[
    Z_\alpha(P,Q)
    =
    \int p^\alpha q^{1-\alpha}\,d\lambda.
\]
The integrand is zero where \(p=0\), including when \(p=q=0\). Where \(q=0<p\), it is zero for \(\alpha<1\) and \(+\infty\) for \(\alpha>1\). These are conditions on densities, not on topological supports. Equivalently,
\[
    Z_\alpha(P,Q)=\int (q/p)^{1-\alpha}\,dP,
\]
using the ratio on \(\{p>0\}\) and the same zero or infinite value when \(q/p=0\). Here \(q/p\) is the \(P\)-density of the absolutely continuous part of \(Q\) relative to \(P\); this expression proves reference independence. When \(P\ll Q\), one may also write
\[
    Z_\alpha(P,Q)
    =
    \int \left(\frac{dP}{dQ}\right)^\alpha dQ.
\]

\begin{definition}[Renyi divergence]
\label{def:renyi-divergence}
For \(\alpha\in(0,\infty)\setminus\{1\}\), the order-\(\alpha\) Renyi divergence is
\[
    D_\alpha(P\|Q)
    =
    \frac{1}{\alpha-1}
    \log
    Z_\alpha(P,Q).
\]
The logarithm is natural, with \(\log 0=-\infty\) and \(\log(+\infty)=+\infty\). Set
\[
    D_0(P\|Q)=-\log Q(p>0),
    \qquad
    D_1(P\|Q)=\KL(P\|Q),
\]
and
\[
    D_\infty(P\|Q)=
    \begin{cases}
        \log\operatorname*{ess\,sup}_{Q}(dP/dQ), & P\ll Q,\\
        +\infty, & P\not\ll Q.
    \end{cases}
\]
The order-one formula is always the limit from below. It is not in general a two-sided limit. The precise limit statements are proved below.
\end{definition}

\begin{warning}[Do not erase the logarithm]
The power integral inside Renyi divergence is closely related to $f$-divergence and Hellinger-type quantities. After applying the logarithm, however, the object has different convexity and averaging behavior. Treat it as a related information divergence, not automatically as an ordinary $f$-divergence.
\end{warning}

\begin{definition}[Power or Hellinger divergence]
For \(\alpha\in(0,\infty)\setminus\{1\}\), define
\[
    H_\alpha(P\|Q)
    =
    \frac{Z_\alpha(P,Q)-1}{\alpha-1}.
\]
Equivalently, \(H_\alpha\) is the \(f\)-divergence generated by
\[
    f_\alpha(t)=\frac{t^\alpha-1}{\alpha-1},
    \qquad t\geq0.
\]
The generator is convex and satisfies \(f_\alpha(1)=0\). The relation with Renyi divergence is
\[
    D_\alpha(P\|Q)
    =
    \frac{1}{\alpha-1}
    \log\!\left(1+(\alpha-1)H_\alpha(P\|Q)\right).
\]
\end{definition}

The divergence \(H_\alpha\) inherits data processing for all input pairs from Theorem~\ref{thm:f-divergence-data-processing}, including singular pairs. The corollary below transfers that inequality to Renyi divergence. Convexity statements do not transfer in the same way through the logarithm.

\begin{proposition}[Special orders]
With the squared Hellinger convention
\[
    H^2(P,Q)=\int(\sqrt p-\sqrt q)^2\,d\lambda,
\]
one has
\[
    D_{1/2}(P\|Q)
    =
    -2\log\left(1-\frac12H^2(P,Q)\right).
\]
If \(P\ll Q\), then
\[
    D_2(P\|Q)=\log\left(1+\chi^2(P\|Q)\right),
\]
where
\[
    \chi^2(P\|Q)=\int\left(\frac{dP}{dQ}-1\right)^2dQ.
\]
\end{proposition}

\begin{proof}
For \(\alpha=1/2\),
\[
    Z_{1/2}(P,Q)=\int\sqrt{pq}\,d\lambda.
\]
The displayed convention for squared Hellinger distance gives
\[
    H^2(P,Q)
    =
    \int p\,d\lambda+\int q\,d\lambda-2\int\sqrt{pq}\,d\lambda
    =
    2(1-Z_{1/2}(P,Q)).
\]
Substituting \(Z_{1/2}=1-H^2/2\) into the definition of \(D_{1/2}\) gives the formula.

For \(\alpha=2\), assuming \(P\ll Q\) and writing \(r=dP/dQ\),
\[
    Z_2(P,Q)=\int r^2\,dQ.
\]
Since \(\int r\,dQ=1\),
\[
    \chi^2(P\|Q)
    =
    \int(r-1)^2\,dQ
    =
    \int r^2\,dQ-1
    =
    Z_2(P,Q)-1.
\]
Thus \(D_2(P\|Q)=\log Z_2(P,Q)=\log(1+\chi^2(P\|Q))\).
\end{proof}

\begin{theorem}[Nonnegativity and identity]
\label{thm:renyi-nonnegativity}
For every \(\alpha\in[0,\infty]\), \(D_\alpha(P\|Q)\geq0\). For \(\alpha\in(0,\infty]\), equality holds if and only if \(P=Q\). At \(\alpha=0\), equality holds if and only if \(Q\ll P\) \cite[Theorem~8]{van_erven_harremoes_2014}.
\end{theorem}

\begin{proof}
Consider first \(0<\alpha<1\). Holder's inequality gives
\[
    Z_\alpha(P,Q)
    =
    \int p^\alpha q^{1-\alpha}\,d\lambda
    \leq
    \left(\int p\,d\lambda\right)^\alpha
    \left(\int q\,d\lambda\right)^{1-\alpha}
    =
    1.
\]
Since \(\alpha-1<0\), \(\log Z_\alpha\leq0\) implies \(D_\alpha(P\|Q)\geq0\), including \(+\infty\) if \(Z_\alpha=0\). Equality in Holder's inequality forces proportionality of \(p\) and \(q\) \(\lambda\)-almost everywhere on the whole space, not only where both are positive. The normalizations make the proportionality constant one.

For \(\alpha>1\), if \(P\not\ll Q\), then \(D_\alpha(P\|Q)=\infty\). If \(P\ll Q\), write \(r=dP/dQ\). Jensen's inequality for the convex function \(t\mapsto t^\alpha\) gives
\[
    Z_\alpha(P,Q)
    =
    \int r^\alpha\,dQ
    \geq
    \left(\int r\,dQ\right)^\alpha
    =
    1.
\]
Now \(\alpha-1>0\), so \(D_\alpha(P\|Q)\geq0\). Equality in Jensen's inequality forces \(r\) to be constant \(Q\)-almost surely, hence \(r=1\) and \(P=Q\). At order \(1\), apply Proposition~\ref{prop:f-divergence-basic-properties} to \(t\log t\) in the dominated case; otherwise KL is infinite. At order \(+\infty\), if \(P\ll Q\) then \(\operatorname*{ess\,sup}_Q r\geq\int r\,dQ=1\). If the essential supremum equals one then \(r\leq1\) almost surely and has mean one, so \(r=1\) almost surely. When domination fails, \(D_\infty=+\infty\).

At order zero, \(D_0=0\) exactly when \(Q(p=0)=0\). If \(Q\ll P\), this follows because \(\{p=0\}\) is \(P\)-null. Conversely, if \(Q(p=0)=0\), every \(P\)-null set is contained in \(\{p=0\}\) up to a \(\lambda\)-null set and is therefore \(Q\)-null.
\end{proof}

\begin{theorem}[Monotonicity and order limits]
\label{thm:renyi-order-limits}
For arbitrary probability laws \(P,Q\) on a common measurable space, \(D_\alpha(P\|Q)\) is nondecreasing in \(\alpha\in[0,\infty]\). In the extended-real sense,
\[
    \lim_{\alpha\downarrow0}D_\alpha=D_0,\qquad
    \lim_{\alpha\uparrow1}D_\alpha=D_1,\qquad
    \lim_{\alpha\to+\infty}D_\alpha=D_\infty.
\]
The right limit at order \(1\) equals \(D_1\) if and only if either \(D_1=+\infty\) or \(D_\beta<+\infty\) for some \(\beta>1\). If neither condition holds, every order above \(1\) is infinite while \(D_1\) is finite. Compare \cite[Theorems~3--6]{van_erven_harremoes_2014}.
\end{theorem}

\begin{proof}
\emph{Monotonicity away from the extended orders.}
If \(P\ll Q\), set \(r=dP/dQ\) and \(\Lambda(\alpha)=\log\int r^\alpha\,dQ\) for \(\alpha>0\). The integral is positive since \(r\) has mean one. Holder's inequality gives convexity of \(\Lambda\) as an extended-real function, and \(\Lambda(1)=0\). Thus the secant slopes through \((1,0)\) are nondecreasing wherever \(\Lambda\) is finite. If an order \(\alpha>1\) has infinite moment, every \(\beta>\alpha\) has infinite moment too: \(r^\alpha\leq1+r^\beta\). Thus monotonicity also holds when an upper-order value is infinite.

If \(P\not\ll Q\), all orders above \(1\) are infinite. For \(0<\alpha<1\), put \(S=q/p\) on \(\{p>0\}\). Then \(D_\alpha=-\log\|S\|_{L^{1-\alpha}(P)}\), where \(\|S\|_{L^a(P)}=(\int S^a\,dP)^{1/a}\) for \(a>0\), without claiming a norm for \(a<1\). These means are finite because \(\int S\,dP=Q(p>0)\leq1\). By Jensen, they are nondecreasing in \(a\): for \(0<a<b<1\), apply concavity of \(x^{a/b}\) to \(S^b\). Since \(a=1-\alpha\) decreases as \(\alpha\) increases, \(D_\alpha\) is nondecreasing. If \(S=0\) \(P\)-almost surely then the values are all \(+\infty\).

\emph{Order zero and the singular branch at order one.}
For \(0<\alpha<1\) the integrand \(p^\alpha q^{1-\alpha}\) is bounded by \(p+q\) by the weighted arithmetic--geometric mean inequality. Dominated convergence yields
\[
    \lim_{\alpha\downarrow0} Z_\alpha=Q(p>0),
    \qquad
    \lim_{\alpha\uparrow1} Z_\alpha=P(q>0).
\]
The first identity gives \(D_0\), even if the limit of \(Z_\alpha\) is zero. If \(P\not\ll Q\), the second limit is strictly below one. In that case \(-\log Z_\alpha\) is bounded away from zero near order \(1\), so \(D_\alpha=(-\log Z_\alpha)/(1-\alpha)\) tends to \(+\infty=\KL(P\|Q)\) as \(\alpha\uparrow1\).

\emph{Order one for dominated pairs.}
Let \(P\ll Q\), \(r=dP/dQ\), and \(T=\log r\), which is finite \(P\)-almost surely. The negative part is \(P\)-integrable since \(-r\log r\leq 1/e\) for \(0<r\leq1\). For \(s=\alpha-1\neq0\), one has \(Z_{1+s}=\E_P e^{sT}\). By convexity of the exponential as a function of \(s\), its secant slope \(g_s(T)=(e^{sT}-1)/s\) is nondecreasing in \(s\) and tends to \(T\) as \(s\to0\). For \(-1/2\leq s<0\), it is bounded below by \(g_{-1/2}(T)\), which is integrable since \(Z_{1/2}\leq1\). Monotone convergence after subtracting this lower bound gives
\[
    \lim_{s\uparrow0}\frac{Z_{1+s}-1}{s}
    =\E_P T=\KL(P\|Q).
\]
Here \(Z_{1+s}\to1\) as \(s\uparrow0\). Thus replacing \(Z_{1+s}-1\) by \(\log Z_{1+s}\) gives the same limit: the ratio \(\log z/(z-1)\) extends continuously to \(1\) with value one. This argument includes infinite KL.

If \(D_\beta<\infty\) for some \(\beta>1\), then \(P\ll Q\). For \(s_0=\beta-1\) and \(0<s\leq s_0\), \(T\leq g_s(T)\leq g_{s_0}(T)\), with \(g_{s_0}(T)\) integrable. Thus \(g_s(T)\) is dominated in absolute value by \(T^-+g_{s_0}(T)^+\), and dominated convergence gives the same secant limit from the right, now finite. In particular \(Z_{1+s}=1+s\,\E_P g_s(T)\to1\); the log ratio argument applies. If there is no finite \(D_\beta\) with \(\beta>1\), the right limit is \(+\infty\) and equals \(D_1\) exactly when \(D_1=+\infty\).

\emph{Order infinity.}
If \(P\not\ll Q\), all orders above \(1\) are infinite, as is \(D_\infty\). Otherwise for \(\alpha>1\),
\[
    D_\alpha=\frac{\alpha}{\alpha-1}\log\|r\|_{L^\alpha(Q)}.
\]
Writing \(M=\operatorname*{ess\,sup}_Q r\), the norm is bounded above by \(M\) and below by \(b\,Q(r>b)^{1/\alpha}\) for any \(0<b<M\). Letting \(\alpha\to\infty\) and then \(b\uparrow M\) gives the required limit, also for \(M=+\infty\).

The limits at \(0\) and \(+\infty\) give the lower and upper endpoints of the monotone function. For any \(\beta>1\), \(D_\alpha\leq D_\beta\) for \(0<\alpha<1\), so taking the left limit gives \(D_1\leq D_\beta\).
\end{proof}

\begin{corollary}[Data processing for Renyi divergence]
\label{cor:renyi-data-processing}
Let \(P,Q\) be probability laws on a measurable space \(Y\), and let \(K\) be a Markov kernel from \(Y\) to another measurable space \(Z\). Then, for every order \(\alpha\in[0,\infty]\),
\[
    D_\alpha(PK\|QK)\leq D_\alpha(P\|Q).
\]
\end{corollary}

\begin{proof}
For \(\alpha\in(0,\infty)\setminus\{1\}\), the generator \(f_\alpha\) has recession coefficient \(0\) when \(\alpha<1\) and \(+\infty\) when \(\alpha>1\). This accounts for the part of \(P\) singular with respect to \(Q\), where the power integral has its \(0\) or \(+\infty\) endpoint at \(q=0<p\). Thus the perspective form of \(H_\alpha\) applies without domination, and Theorem~\ref{thm:f-divergence-data-processing} gives
\[
    H_\alpha(PK\|QK)\leq H_\alpha(P\|Q).
\]
If \(\alpha>1\), this gives \(Z_\alpha(PK,QK)\leq Z_\alpha(P,Q)\), and the logarithm preserves the order. If \(0<\alpha<1\), it gives \(Z_\alpha(PK,QK)\geq Z_\alpha(P,Q)\), and dividing the log inequality by \(\alpha-1<0\) reverses it. These steps allow \(\log 0=-\infty\) and \(\log(+\infty)=+\infty\) in the respective regimes. Order \(1\) follows from the general \(f\)-divergence theorem applied to KL. At orders \(0\) and \(+\infty\), use the corresponding limits in Theorem~\ref{thm:renyi-order-limits}. For a direct data-processing proof, see \cite[Theorem~9 and Example~2]{van_erven_harremoes_2014}.
\end{proof}

\begin{example}[Finite alphabets and support sensitivity]
If \(Y=\{1,\ldots,n\}\), \(P=(p_1,\ldots,p_n)\), and \(Q=(q_1,\ldots,q_n)\), then for \(\alpha>0\), \(\alpha\neq1\),
\[
    D_\alpha(P\|Q)
    =
    \frac{1}{\alpha-1}
    \log
    \sum_{i=1}^n p_i^\alpha q_i^{1-\alpha},
\]
with the zero-cell conventions above. For two Bernoulli laws \(P=(p,1-p)\) and \(Q=(q,1-q)\),
\[
    D_\alpha(P\|Q)
    =
    \frac{1}{\alpha-1}
    \log\left[
        p^\alpha q^{1-\alpha}
        +(1-p)^\alpha(1-q)^{1-\alpha}
    \right],
\]
with the same extended-real convention.

The order controls support sensitivity. Let \(P=(1/2,1/2)\) and \(Q=(1,0)\). For \(0<\alpha<1\),
\[
    Z_\alpha(P,Q)=(1/2)^\alpha,
    \qquad
    D_\alpha(P\|Q)=\frac{\alpha}{1-\alpha}\log 2<\infty.
\]
For \(\alpha>1\), the second cell has \(p_i>0\) and \(q_i=0\), so \(D_\alpha(P\|Q)=\infty\). At \(\alpha=1\), KL is also infinite. Thus higher orders penalize missing support more severely.
\end{example}

\paragraph{Right discontinuity at order one without singular mass.}
On the positive integers let \(P(n)=c n^{-3}\), with \(c^{-1}=\sum_{n\geq1}n^{-3}\), and \(Q(n)=2^{-n}\). Both assign positive mass to every integer. The log ratio is
\[
    \log\!\frac{P(n)}{Q(n)}=\log c-3\log n+n\log 2.
\]
Its absolute value is summable against \(P\), since it is bounded by a constant times \(1+\log n+n\). Thus \(D_1=\KL(P\|Q)<\infty\). In contrast, for every \(\alpha>1\) the terms \(c^\alpha n^{-3\alpha}2^{(\alpha-1)n}\) of \(Z_\alpha\) do not even tend to zero. Therefore \(D_\alpha=+\infty\) for every \(\alpha>1\). The left limit still equals KL. This is a failure of a higher likelihood-ratio moment, not a failure of absolute continuity.

\begin{remark}[Metric status]
Renyi divergence is generally asymmetric and does not satisfy the triangle inequality. The order \(1/2\) formula is symmetric in \(P\) and \(Q\), but it is still a logarithmic transform of the Hellinger affinity rather than the Hellinger metric itself. When a metric is needed, use the Hellinger distance, a symmetrized and metrized construction, or another probability metric with an explicit triangle inequality.
\end{remark}

\section{Worked Example: Two-Point Laws}

Let $Y=\{0,1\}$, $P=(p,1-p)$, and $Q=(q,1-q)$ with $0<q<1$. If $0<p<1$, then
\[
    \KL(P\|Q)
    =
    p\log\frac{p}{q}
    +
    (1-p)\log\frac{1-p}{1-q}.
\]
The total variation distance is
\[
    \TV(P,Q)=|p-q|
\]
under the supremum-over-sets convention. The squared Hellinger distance, with the convention used above, is
\[
    H^2(P,Q)
    =
    (\sqrt p-\sqrt q)^2
    +
    (\sqrt{1-p}-\sqrt{1-q})^2.
\]

If $p=1$ and $q<1$, then $\KL(P\|Q)=\log(1/q)$ is finite. If $q=0$ and $p>0$, then $\KL(P\|Q)=\infty$. The same finite two-point space already shows the directional support sensitivity of KL.

\paragraph{Joint laws with a common input marginal.}
Suppose two joint laws \(P,Q\) have input marginal \(\mu\)
and conditional rows \(K_x,L_x\), with jointly measurable densities
\(p(x,y),q(x,y)\) against a common \(\sigma\)-finite output measure
\(\eta\). The joint densities against \(\mu\otimes\eta\) are then the
same functions. By the perspective definition and Fubini's theorem,
\[
    D_f(P\|Q)=\int_X D_f(K_x\|L_x)\,\mu(dx).
\]
The negative part of the perspective is integrable by the affine
minorant bound following Definition~\ref{def:f-divergence-perspective};
Tonelli handles the positive part, which may have infinite integral.
This identity does not require \(K_x\ll L_x\): the perspective
accounts for any singular mass. Nor does it compare conditional
rows at inputs outside the common marginal.

\section{Exercises}

\begin{exercise}[Jensen nonnegativity]
\label{ex:fdiv:jensen-nonnegativity}
Prove nonnegativity of $D_f(P\|Q)$ in the dominated case, including when the ratio can vanish or the generator can take the value $+\infty$. State a sufficient strictness condition under which equality forces $P=Q$.
\end{exercise}

\begin{exercise}[Support mismatch]
\label{ex:fdiv:support-mismatch}
Let \(P=\delta_0\) and \(Q=\delta_1\). Compute or classify as infinite \(\KL(P\|Q)\), \(\KL(Q\|P)\), \(\TV(P,Q)\), \(H^2(P,Q)\), and \(\JS(P,Q)\). The two-point triangle counterexamples above use singular laws. Show that the failures for \(H^2\) and \(\JS\) persist on strictly positive probability vectors by perturbing the two endpoints toward the common midpoint.
\end{exercise}

\begin{exercise}[Finite singular-cell formula]
\label{ex:fdiv:finite-singular-cell-formula}
Let \(Y=\{1,\ldots,n\}\), \(P=(p_1,\ldots,p_n)\), and \(Q=(q_1,\ldots,q_n)\). Starting from the perspective definition, prove that
\[
    D_f(P\|Q)
    =
    \sum_{j:q_j>0}q_jf(p_j/q_j)
    +
    \sum_{j:q_j=0,\,p_j>0}p_j f_\infty.
\]
Apply the formula to mutually singular point masses for KL, total variation with \(f(t)=\frac12|t-1|\), and \(\chi^2\) with \(f(t)=(t-1)^2\). For \(P=(1,0,0)\) and \(Q=(1/2,1/2,0)\), compute both directions of \(\chi^2\) and identify which endpoint is responsible for any infinity.
\end{exercise}

\begin{exercise}[Affine generator invariance]
\label{ex:fdiv:affine-generator-invariance}
Let \(g(t)=f(t)+c(t-1)\). Prove directly in the dominated case and then in the general case that
\[
    D_g(P\|Q)=D_f(P\|Q).
\]
Explain why this means that different tables may list different generators for the same divergence.
\end{exercise}

\begin{exercise}[Finite-channel data processing; proof; medium]
\label{ex:fdiv:finite-channel-data-processing}
Let \(A=(a_{ij})\) be a stochastic matrix from \(\{1,\ldots,n\}\) to \(\{1,\ldots,m\}\). For probability vectors \(p,q\) with \(q_i>0\), define \(p'_j=\sum_i p_i a_{ij}\) and \(q'_j=\sum_i q_i a_{ij}\). Prove
\[
    \sum_{j:q'_j>0}q'_j f(p'_j/q'_j)
    \leq
    \sum_i q_i f(p_i/q_i).
\]
In the Jensen step, sum only over \(i\) with \(a_{ij}>0\). Then drop the positivity assumption on \(q\) and use the perspective to compute the input and output Pearson \(\chi^2\) divergences for \(p=(1,0)\), \(q=(0,1)\), and \(A\) with rows \((1/2,1/2,0)\) and \((1/4,3/4,0)\).
\end{exercise}

\begin{exercise}[Deterministic coarsening; proof and example; medium]
\label{ex:fdiv:deterministic-coarsening}
Let \(T:\mathcal X\to\mathcal Z\) be measurable. Prove
\[
    D_f(P\circ T^{-1}\|Q\circ T^{-1})\leq D_f(P\|Q)
\]
for arbitrary \(P,Q\) by choosing a deterministic kernel. Give a finite example of strict inequality with both input laws of full support and with finite input divergence.
\end{exercise}

\begin{exercise}[Binary symmetric channel; computation; medium]
\label{ex:fdiv:binary-symmetric-channel}
Let \(P=\mathrm{Bernoulli}(p)\), \(Q=\mathrm{Bernoulli}(q)\), and let \(K\) flip a bit with probability \(\varepsilon\in[0,1]\). Compute \(PK\) and \(QK\). What happens to every \(f\)-divergence when \(\varepsilon=1/2\)? Give simple cases of equality in data processing.
\end{exercise}

\begin{exercise}[Finite Renyi formula; computation; medium]
\label{ex:fdiv:finite-renyi-formula}
Let \(P=(p_1,\ldots,p_n)\) and \(Q=(q_1,\ldots,q_n)\) be probability vectors. Derive the finite-alphabet formula at simple orders, including the zero-cell rule. For \(P=(1/2,1/2)\) and \(Q=(1,0)\), compute \(D_\alpha(P\|Q)\) at all orders, including \(0,1,+\infty\). Repeat with the two laws interchanged and explain the difference.
\end{exercise}

\begin{exercise}[Special Renyi orders; algebra; medium]
\label{ex:fdiv:special-renyi-orders}
Using the conventions in this chapter, prove
\[
    D_{1/2}(P\|Q)
    =
    -2\log\left(1-\frac12H^2(P,Q)\right)
\]
and, when \(P\ll Q\),
\[
    D_2(P\|Q)=\log(1+\chi^2(P\|Q)).
\]
\end{exercise}

\begin{exercise}[Renyi nonnegativity; proof; hard]
\label{ex:fdiv:renyi-nonnegativity}
Prove nonnegativity and characterize equality for \(0<\alpha<1\) using Holder's inequality, and for \(1<\alpha<\infty\) using Jensen's inequality when \(P\ll Q\). Explain the singular case for \(1<\alpha<\infty\), and prove the equality criteria at \(0\) and \(+\infty\) directly from their formulas.
\end{exercise}

\begin{exercise}[Two-point KL]
\label{ex:fdiv:two-point-kl}
For $P=(p,1-p)$ and $Q=(q,1-q)$, derive the formula for $\KL(P\|Q)$. Identify the values of $p,q$ for which it is infinite.
\end{exercise}

\begin{exercise}[Variational formula versus IPM]
\label{ex:fdiv:variational-formula-versus-ipm}
Compare the signed form of an IPM with
\[
    \sup_\phi\{P\phi-Qf^*(\phi)\}
\]
by identifying which function is evaluated under each law. Give a discrepancy with both representations. If the admissible critics are restricted to a neural-network class, distinguish population class restriction from sampling and optimization error.
\end{exercise}

\begin{exercise}[Finite variational representation]
\label{ex:fdiv:finite-variational-representation}
Let \(Y=\{1,\ldots,n\}\), \(q_j>0\), \(r_j=p_j/q_j\), and \(D_f(P\|Q)=\sum_j q_jf(r_j)\), for a proper closed convex generator with \(f(1)=0\). Prove
\[
    D_f(P\|Q)
    =
    \sup_{\phi\in(\operatorname{dom} f^*)^n}
    \left\{
        \sum_jp_j\phi_j-\sum_jq_jf^*(\phi_j)
    \right\}.
\]
Use Fenchel--Moreau for the reverse bound, including the case of infinite divergence. For finite divergence, characterize when a vector attains the supremum and give the optimizer when all ratios are interior differentiability points.
\end{exercise}

\begin{exercise}[KL convex conjugate]
\label{ex:fdiv:kl-convex-conjugate}
For $f(t)=t\log t$ with $f(0)=0$, compute
\[
    f^*(u)=\sup_{t\geq0}\{ut-t\log t\}.
\]
Use this to write the variational representation for \(P\ll Q\) and explain when a real admissible critic attains it. Give a finite example of equality of the supremum value without attainment.
\end{exercise}

\begin{exercise}[Restricted critic lower bound]
\label{ex:fdiv:restricted-critic-lower-bound}
Assume \(P\ll Q\) and let \(\mathcal G\) be a nonempty class of measurable critics with \(\phi\in L^1(P)\) and \(f^*(\phi)\in L^1(Q)\) for every \(\phi\in\mathcal G\). Prove that
\[
    \sup_{\phi\in\mathcal G}\{P\phi-Qf^*(\phi)\}\leq D_f(P\|Q).
\]
In the finite case with all ratios interior differentiability points, give a sufficient condition on \(\mathcal G\) for equality. For KL with \(P=Q\), evaluate the lower bound when \(\mathcal G\) contains only the critic \(\phi=0\). Does the restricted value necessarily define a divergence?
\end{exercise}

\begin{exercise}[Integrated divergence assumptions]
\label{ex:fdiv:integrated-divergence-assumptions}
Derive the common-input identity above from the perspective
definition, including rows with \(q(x,y)=0<p(x,y)\). Explain
why joint measurability and the negative-part bound suffice for
an extended-valued identity, and why they do not alone guarantee
a finite value.
\end{exercise}

\section{Further Reading}

\emph{General $f$-divergence theory and inequalities.} Sason and Verdu \cite{sason_verdu_2016} provide a broad survey of inequalities among $f$-divergences and related information measures. Sason \cite{sason_2018} gives additional integral representations and local behavior.

\emph{Variational estimation and machine learning.} Nguyen, Wainwright, and Jordan \cite{nguyen_wainwright_jordan_2010} is the main reference for estimating divergence functionals and likelihood ratios by convex risk minimization. Nowozin, Cseke, and Tomioka \cite{nowozin_cseke_tomioka_2016} explain how variational $f$-divergence objectives enter generative modeling. Sugiyama, Suzuki, and Kanamori \cite{sugiyama_suzuki_kanamori_2012} is a useful reference for density-ratio estimation.

\emph{R\'enyi and Jensen--Shannon divergences.} Van Erven and Harremo\"es \cite{van_erven_harremoes_2014} discuss R\'enyi divergence and its relation to KL. For the ordinary equal-weight Jensen--Shannon metric root, see Endres and Schindelin \cite{endres_schindelin_2003_js_metric}. For generalizations and centroids see \cite[Sections~2--3]{nielsen_2019_js}; for the information-radius formulation see \cite[Section~2]{nielsen_2021_js}.

\section{Research Directions}

\begin{enumerate}[label=(\roman*)]
    \item \textbf{Federated density-ratio estimation.} Identify which variational divergence objectives can be estimated when clients share only aggregated critic statistics, gradients, or privatized summaries.
    \item \textbf{Support-mismatch diagnostics.} Use the different singularity behavior of KL, reverse KL, JS, Hellinger, and TV to design practical warnings for distribution shift.
    \item \textbf{Divergence choice in robust learning.} Compare which divergence balls are computationally tractable, statistically estimable, and meaningful under heterogeneous client distributions.
\end{enumerate}

\section{Chapter Summary}

$f$-divergences compare laws through convex functions of density ratios. Convexity gives nonnegativity, data processing, variational formulas, and inequalities. It does not usually give symmetry or triangle inequalities. The main assumptions to watch are domination, support overlap, integrability, and function-class richness for variational estimation.

%% file: chapters/chapter_06_ipm_rkhs_mmd_energy.tex
\chapter[Witness Classes and RKHS Distances]{Witness Classes, RKHS Embeddings, MMD, and Energy Distance}
\label{chap:ipm-rkhs-mmd-energy}

\section{Purpose of the Chapter}

This chapter treats IPMs, RKHS distances, MMD, and energy distance as one mathematical branch of the taxonomy. We give the details needed to understand why these objects work.

The guiding idea is simple:
\[
    \text{compare laws}
    \quad\Longrightarrow\quad
    \text{compare their expectations against witnesses}.
\]
The subtle part is choosing the witness class. If the class is too small, distinct laws may look identical. If it is too large, the discrepancy may be hard to estimate or compute. RKHS methods are important because they give a useful middle ground: rich witness classes with Hilbert-space geometry and computable empirical estimators.

\begin{remark}[See also]
Chapter~\ref{chap:six-mechanisms} introduced test-function suprema and embedding-then-norm constructions as two of the six mechanisms. This chapter studies their main overlap: MMD is both an IPM and a Hilbert-norm distance between mean embeddings. Chapter~\ref{chap:optimal-transport} gives the coupling mechanism and another overlap: \(W_1\) admits both a coupling minimum and a witness supremum.
\end{remark}

\section{Integral Probability Metrics}

\subsection{Definition}

\begin{definition}[Integral probability metric]
Let \(\Fcal\) be a nonempty class of measurable real-valued functions on a measurable space \(Y\). Fix a law class \(\mathcal C\) such that \(\int |f|\,dP<\infty\) for each \(f\in\Fcal\) and \(P\in\mathcal C\). Write \(Pf=\int f\,dP\). The integral probability metric induced by \(\Fcal\) is
\[
    \gamma_{\Fcal}(P,Q)=\sup_{f\in\Fcal}|Pf-Qf|.
\]
Each difference is finite, but the supremum can be \(+\infty\).
\end{definition}

The phrase ``integral probability metric'' can be misleading at first. The formula is not always a metric. It is always nonnegative and symmetric, and it satisfies the triangle inequality when finite, but it separates probability measures only when the witness class $\Fcal$ is sufficiently rich.

Because the definition uses an absolute value, one can also view the IPM as the support function of the symmetrized witness class. This technical point is useful when comparing IPM duality with one-sided variational formulas for convex divergences.

\begin{lemma}[IPM pseudometric property]
If $\gamma_{\Fcal}(P,Q)<\infty$ for the laws under consideration, then $\gamma_{\Fcal}$ is a pseudometric. It is a metric on a class $\mathcal C$ of probability laws if and only if $\Fcal$ separates $\mathcal C$, meaning that $Pf=Qf$ for all $f\in\Fcal$ implies $P=Q$ for $P,Q\in\mathcal C$.
\end{lemma}

\begin{proof}
Nonnegativity and symmetry follow from the absolute value. For the triangle inequality, fix $f\in\Fcal$ and write
\[
    |Pf-Rf|
    \leq
    |Pf-Qf|+|Qf-Rf|
    \leq
    \gamma_{\Fcal}(P,Q)+\gamma_{\Fcal}(Q,R).
\]
Taking the supremum over $f$ gives the triangle inequality. Finally, $\gamma_{\Fcal}(P,Q)=0$ exactly says that $Pf=Qf$ for all $f\in\Fcal$, so identity of indiscernibles is exactly the separation condition.
\end{proof}

\begin{example}[Witness classes]
Different choices of $\Fcal$ recover familiar discrepancies.
\begin{enumerate}[label=(\roman*)]
    \item Indicators \(\{\mathbf 1_A:A\text{ measurable}\}\) give \(\TV(P,Q)=\sup_A|P(A)-Q(A)|\). The measurable ball \(\|f\|_\infty\leq1\) gives \(2\TV(P,Q)\) by Theorem~\ref{thm:tv-equivalent-formulas}. All bounded measurable functions \emph{without} a common bound give infinity for \(P\ne Q\), by scaling a separating indicator.
    \item The normalized bounded-Lipschitz class in Definition~\ref{def:bounded-lipschitz} gives a weak-convergence metric on Polish spaces.
    \item All \(1\)-Lipschitz functions on a Polish metric space give the Kantorovich--Rubinstein representation of \(W_1\) on laws with finite first moments.
    \item The RKHS unit ball gives maximum mean discrepancy on the law domain specified below.
\end{enumerate}
\end{example}

\begin{warning}[Large witness classes are not always better]
If \(\Fcal\subseteq\mathcal G\) on a common law domain, then \(\gamma_{\Fcal}\leq\gamma_{\mathcal G}\). This is a comparison of the specified, normalized classes, not a ranking of their statistical power. For example, \(\sup_y k(y,y)\leq \kappa^2\) puts the RKHS unit ball inside \(\|f\|_\infty\leq\kappa\); hence \(\MMD_k\leq2\kappa\TV\). Direct empirical TV can still be uninformative when two independent samples come from a common atomless law.
\end{warning}

\begin{warning}[An empirical supremum need not be measurable]
Measurability of each \(f\) does not imply measurability of an uncountable supremum. For example, let \(A\subset[0,1]\) be non-Borel, take \(\Fcal=\{\mathbf 1_{\{a\}}:a\in A\}\), and let \(Q\) be uniform on the Borel unit interval. Every individual witness is bounded and Borel, but \(\gamma_{\Fcal}(\delta_x,Q)=\mathbf 1_A(x)\). A sufficient repair in applications is to justify an equal supremum over a fixed countable subclass, so the empirical supremum is countably many measurable functions. A finite population IPM alone does not provide such a subclass.
\end{warning}

\section{RKHS Background}

\subsection{Positive-Definite Kernels}

\begin{definition}[Positive-definite kernel]
A function $k:Y\times Y\to\mathbb R$ is positive definite if it is symmetric and, for every finite set $y_1,\ldots,y_n\in Y$ and coefficients $a_1,\ldots,a_n\in\mathbb R$,
\[
    \sum_{i,j=1}^n a_i a_j k(y_i,y_j)\geq 0.
\]
\end{definition}

A positive-definite kernel defines a reproducing-kernel Hilbert space $\Hcal_k$ of functions on $Y$. The defining property is
\[
    f(y)=\langle f,k(\cdot,y)\rangle_{\Hcal_k}.
\]
This is called the reproducing property. To see where the space comes from, give the formal sections \(k(\cdot,y)\) the Gram inner product \(\langle k(\cdot,y),k(\cdot,z)\rangle=k(y,z)\). Quotient their finite linear combinations by the zero seminorm vectors, then complete. Evaluation at \(y\) is bounded by \(\sqrt{k(y,y)}\) times the seminorm, so it descends through the quotient and extends to the completion. An element with all evaluations zero is orthogonal to every section, hence vanishes because their span is dense. See \cite[Section~2.2.1]{hofmann_scholkopf_smola_2008} for the construction.

\begin{historicalnote}
Kernel methods became a central part of machine learning because they allow nonlinear function classes to be handled with Hilbert-space linear algebra. For a broad overview of RKHS methods in machine learning, see Hofmann, Scholkopf, and Smola \cite{hofmann_scholkopf_smola_2008}.
\end{historicalnote}

\subsection{Mean Embeddings}

\begin{definition}[Law domain for a kernel mean]
Let \(Y\) be a measurable space and \(k\) a jointly measurable positive-definite kernel. Write \(s_k(y)=\sqrt{k(y,y)}\). We work with probability laws \(P\) such that \(P s_k<\infty\). Their kernel mean \(m_P\) is the Riesz representer of \(f\mapsto Pf\) in \(\Hcal_k\) from Proposition~\ref{prop:prelim-mean-embedding-expectation}:
\[
    Pf=\langle f,m_P\rangle_{\Hcal_k},\qquad f\in\Hcal_k .
\]
\end{definition}

Bounded diagonal gives the moment condition, but not strong measurability of \(\Phi_k\). With strong \(P\)-measurability, \(m_P\) also equals the Bochner integral of \(\Phi_k\). The bounded-functional construction and its use in expectation formulas are developed in \cite[Section~3.1]{sejdinovic_sriperumbudur_gretton_fukumizu_2013} and \cite[Lemma~3.1]{muandet_fukumizu_sriperumbudur_scholkopf_2017}.

\paragraph{Example: bounded features without a Bochner mean.}
On Borel \(Y=[0,1]\) take \(k(y,z)=\mathbf 1_{\{y=z\}}\). The diagonal belongs to the product sigma-field. The kernel is positive definite because it is the inner product of the orthonormal coordinate vectors \(e_y\) of \(\ell^2([0,1])\). Their dense span identifies this Hilbert space with \(\Hcal_k\). A separable subspace contains at most countably many of the \(e_y\), since distinct vectors have distance \(\sqrt2\). A strongly measurable map must be essentially separably valued, because the union of the ranges of an approximating sequence of simple maps is countable. Thus \(\Phi_k(y)=e_y\) is not strongly \(P\)-measurable for any nonatomic \(P\), despite \(s_k=1\). However every \(f\in\ell^2([0,1])\) vanishes outside a countable set, so \(Pf=0\) and \(m_P=0\). For instance, the uniform laws on \([0,1/2]\) and \([1/2,1]\) are distinct but their MMD for this kernel is zero.

\begin{lemma}[Scalar product formula for kernel means]
\label{lem:kernel-mean-product-formula}
For \(P,Q\) in the law domain, \(k\) is absolutely integrable under \(P\otimes Q\) and
\[
    \langle m_P,m_Q\rangle_{\Hcal_k}=\int k(y,z)\,P(dy)Q(dz).
\]
\end{lemma}

\begin{proof}
Cauchy--Schwarz in the RKHS gives \(|k(y,z)|\leq s_k(y)s_k(z)\), whose product integral is \((P s_k)(Q s_k)<\infty\). Evaluating the Riesz identity for \(Q\) on the section \(k(\cdot,y)\) gives \(m_Q(y)=\int k(y,z)\,Q(dz)\). Evaluating the identity for \(P\) on \(m_Q\) gives \(\langle m_Q,m_P\rangle=P m_Q\). Substituting the scalar formula for \(m_Q(y)\) and using Fubini proves the lemma without a vector integral.
\end{proof}

\section{Maximum Mean Discrepancy}

\begin{definition}[Maximum mean discrepancy]
For \(P,Q\) in the law domain of a jointly measurable positive-definite kernel \(k\), the maximum mean discrepancy is
\[
    \MMD_k(P,Q)=\|m_P-m_Q\|_{\Hcal_k}.
\]
\end{definition}

\begin{theorem}[MMD as an IPM]
On this domain,
\[
    \MMD_k(P,Q)
    =
    \sup_{\|f\|_{\Hcal_k}\leq 1}|Pf-Qf|.
\]
\end{theorem}

\begin{proof}
By the mean-embedding representation,
\[
    Pf-Qf
    =
    \langle f,m_P-m_Q\rangle_{\Hcal_k}.
\]
Taking the supremum over $\|f\|_{\Hcal_k}\leq1$ and using Cauchy-Schwarz gives
\[
    |Pf-Qf|
    \leq
    \|m_P-m_Q\|_{\Hcal_k}.
\]
Equality is achieved when $m_P\neq m_Q$ by taking
\[
    f=\frac{m_P-m_Q}{\|m_P-m_Q\|_{\Hcal_k}}.
\]
If $m_P=m_Q$, both sides are zero.
\end{proof}

\begin{remark}
The Riesz construction represents each expectation, and the Hilbert dual norm then computes the supremum. The infinite-dimensional optimization over witnesses collapses to a norm of one vector.
\end{remark}

\subsection{Expectation Formula}

For \(P,Q\) in the stated law domain, Lemma~\ref{lem:kernel-mean-product-formula} gives
\[
\begin{aligned}
    \MMD_k^2(P,Q)
    &=
    \|m_P-m_Q\|_{\Hcal_k}^2 \\
    &=
    \E k(Y,Y')+\E k(Z,Z')-2\E k(Y,Z),
\end{aligned}
\]
where \(Y,Y'\) have law \(P\), \(Z,Z'\) have law \(Q\), and all four variables are independent.

\begin{proof}
Expand the squared norm:
\[
    \|m_P-m_Q\|^2
    =
    \langle m_P,m_P\rangle
    +
    \langle m_Q,m_Q\rangle
    -
    2\langle m_P,m_Q\rangle.
\]
Apply Lemma~\ref{lem:kernel-mean-product-formula} to each scalar product:
\[
    \langle m_P,m_P\rangle=\E k(Y,Y'),\qquad
    \langle m_Q,m_Q\rangle=\E k(Z,Z'),\qquad
    \langle m_P,m_Q\rangle=\E k(Y,Z).
\]
\end{proof}

\section{Characteristic Kernels and Failure Modes}

\begin{definition}[Integral strict positive definiteness]
For a bounded jointly measurable positive-definite kernel \(k\), define
\[
    E_k(\nu)=\iint k(y,z)\,\nu(dy)\nu(dz)
\]
for a finite signed measure \(\nu\). Boundedness makes the integral absolutely convergent with respect to \(|\nu|\otimes|\nu|\). The kernel is \emph{integrally strictly positive definite} on a class of signed measures if \(E_k(\nu)>0\) for each nonzero \(\nu\) in that class.
\end{definition}

\begin{definition}[Characteristic kernel]
A kernel \(k\) is characteristic on a class \(\mathcal C\) in its mean-embedding domain if the mean map is injective there, that is, if
\[
    m_P=m_Q \quad\Longrightarrow\quad P=Q
\]
for all \(P,Q\in\mathcal C\).
\end{definition}

\begin{proposition}[Metric status of MMD]
\label{prop:mmd-characteristic-metric}
Assume \(m_P\) exists for every \(P\in\mathcal C\). Then \(\MMD_k\) is a pseudometric on \(\mathcal C\). It is a metric on \(\mathcal C\) if and only if \(k\) is characteristic on \(\mathcal C\).
\end{proposition}

\begin{proof}
The map \(P\mapsto m_P\) sends laws in \(\mathcal C\) into the Hilbert space \(\Hcal_k\), and
\[
    \MMD_k(P,Q)=\|m_P-m_Q\|_{\Hcal_k}.
\]
Nonnegativity, symmetry, and the triangle inequality therefore follow from the Hilbert norm. The only possible failure of metricity is identity of indiscernibles:
\[
    \MMD_k(P,Q)=0
    \quad\Longleftrightarrow\quad
    m_P=m_Q.
\]
Thus zero MMD implies \(P=Q\) exactly when the mean embedding is injective on \(\mathcal C\).
\end{proof}

Characteristicness tests equality of two probability laws. It does not assert positivity for signed measures of nonzero total mass, or say that distances tending to zero control a specified topology.

\begin{example}[Linear kernel collapse]
Let $Y=\mathbb R$ and let $k(y,z)=yz$. Then $\Hcal_k$ corresponds to linear functions and
\[
    \MMD_k(P,Q)=|\E_P Y-\E_Q Z|
\]
when the first moments exist. Thus any two distinct distributions with the same mean have zero MMD. This kernel is not characteristic on all probability laws with finite first moment.
\end{example}

\begin{proposition}[What finite features identify]
\label{prop:finite-feature-law-separation}
Let \(\Phi:Y\to\mathbb R^d\) be measurable with \(P\|\Phi\|,Q\|\Phi\|<\infty\), and let \(k(y,z)=\langle\Phi(y),\Phi(z)\rangle\). Then
\[
    \MMD_k(P,Q)=\|P\Phi-Q\Phi\|_2.
\]
On a finite set of distinct points with measurable singletons, the mean map separates all laws supported there exactly when their feature vectors are affinely independent. In particular, on a space with at least \(d+2\) such points, it cannot separate all finitely supported laws.
\end{proposition}

\begin{proof}
By the expectation formula and scalar Fubini in each coordinate, the squared discrepancy is \(\|P\Phi-Q\Phi\|_2^2\). On points \(y_i\), two distinct probability vectors on the set have the same feature mean only if their difference gives a nonzero vector \((a_i)_i\) satisfying
\[
    \sum_i a_i=0,\qquad \sum_i a_i\Phi(y_i)=0 .
\]
Conversely, if such a vector exists, its positive and negative parts have the same strictly positive total mass. Dividing both by that mass gives two laws with disjoint supports and equal feature means. Distinctness uses measurability of the singletons. The vectors \((1,\Phi(y_i))\) lie in \(\mathbb R^{d+1}\), so \(d+2\) of them are always linearly dependent.
\end{proof}

\begin{example}[The law class matters]
The scalar feature \(\Phi(y)=y\) separates the entire family of Dirac laws on \(\mathbb R\), and all Bernoulli laws on \(\{0,1\}\). It does not separate \(\delta_0\) from \((\delta_{-1}+\delta_1)/2\). Finite-dimensional features can be sufficient for a restricted model without identifying arbitrary mixtures.
\end{example}

\begin{definition}[Universal kernel on a compact space]
Let \(Y\) be compact Hausdorff, and let \(k\) be continuous with RKHS \(\Hcal_k\subset C(Y)\). The kernel is universal in the compact \(C(Y)\)-sense if \(\Hcal_k\) is dense in \(C(Y)\) under the supremum norm:
\[
    \overline{\Hcal_k}^{\|\cdot\|_\infty}=C(Y).
\]
\end{definition}

\begin{theorem}[Useful characteristic and topology criteria]
\label{thm:characteristic-kernel-criteria}
\leavevmode
\begin{enumerate}[label=(\roman*)]
    \item If a bounded jointly measurable \(k\) is integrally strictly positive definite on the finite signed measures of \(Y\), then it is characteristic on its probability laws.
    \item Let \(Y=\mathbb R^d\), and let \(k(y,z)=\psi(y-z)\), where \(\psi\) is bounded, continuous, real-valued, and positive definite. Let \(\Lambda\) be the finite nonnegative Borel measure whose Fourier transform is \(\psi\), as in Bochner's theorem. Then \(k\) is characteristic on Borel probability laws on \(\mathbb R^d\) if and only if
    \[
        \operatorname{supp}\Lambda=\mathbb R^d.
    \]
    Gaussian and Laplacian kernels satisfy this full-support condition; bandlimited kernels whose spectral support is a proper subset do not.
    \item On a Polish space, a bounded jointly continuous \(k\) satisfies
    \(P_n\Rightarrow P\Longrightarrow \MMD_k(P_n,P)\to0\).
    On a compact metric space, a continuous \(k\) metrizes weak convergence on \(\mathcal P(Y)\) if and only if it is characteristic there. Compact \(C(Y)\)-universality is sufficient but not necessary.
\end{enumerate}
\end{theorem}

\begin{proof}
For (i), the expectation formula gives \(\MMD_k^2(P,Q)=E_k(P-Q)\). Thus if the MMD is zero, integral strict positive definiteness forces \(P=Q\).

For (ii), set \(\nu=P-Q\). Bochner's Fourier representation and Fubini give
\[
    \MMD_k^2(P,Q)=\int |\widehat\nu(t)|^2\,\Lambda(dt),
    \qquad \widehat\nu(t)=\int e^{it\cdot y}\,\nu(dy).
\]
The exchange is justified by finiteness of \(\Lambda\) and of \(|\nu|\). With full spectral support, continuity of \(\widehat\nu\) turns \(\Lambda\)-almost-everywhere vanishing into vanishing everywhere. Uniqueness of characteristic functions gives \(P=Q\).

If the support is proper, choose a ball in its open complement that avoids \(0\) and is disjoint from its reflection. The reflection is also in the complement because a real even \(\psi\) has symmetric spectral measure. Take a nonzero real even smooth bump supported in the two balls. Its inverse Fourier transform \(h\) is real and rapidly decreasing. Its integral is zero since the bump vanishes at \(0\). Normalize \(h_+\) and \(h_-\) by their common positive mass to obtain two distinct probability densities. The transform of their difference vanishes on the spectral support, so their MMD is zero. This gives the spectral criterion of \cite[Theorems~7 and~9]{sriperumbudur_gretton_fukumizu_scholkopf_lanckriet_2010}, which also establishes the signed-positivity implication in its Borel setting.

For (iii), start with \(P_n\Rightarrow P\). By the Prokhorov results in Chapter~\ref{chap:classical-probability-metrics}, couple \(P_n,P\) with probability at most \(\varepsilon_n\) of a displacement larger than \(\varepsilon_n\), where \(\varepsilon_n\to0\). Two independent copies of this coupling give a coupling of \(P_n\otimes P_n\) and \(P\otimes P\) in the maximum product metric, with failure probability at most \(2\varepsilon_n\) at distance \(\varepsilon_n\). For \(P_n\otimes P\) use the same coupling in the first coordinate and couple the second coordinate identically and independently. The Prokhorov coupling criterion thus gives
\[
    P_n\otimes P_n\Rightarrow P\otimes P,
    \qquad P_n\otimes P\Rightarrow P\otimes P .
\]
Joint bounded continuity of \(k\) now gives convergence of the scalar integrals in the squared-MMD formula. Pointwise convergence of RKHS expectations alone would not justify the supremum over the whole unit ball.

If \(Y\) is compact metric, its probability laws form a weakly compact space by Prokhorov's theorem; the weak topology is metrizable. The forward result makes \(P\mapsto m_P\) continuous from this space to the RKHS with its norm. If \(k\) is characteristic, this is a continuous injection from a compact space into a Hausdorff space, hence a homeomorphism onto its image. Conversely, metrization requires separation. If the RKHS is uniformly dense in \(C(Y)\), equal embeddings give equal integrals on \(C(Y)\) and hence equal laws. For the universal-kernel criterion see \cite[Theorem~23]{sriperumbudur_gretton_fukumizu_scholkopf_lanckriet_2010}; \cite[Theorem~7]{simon_gabriel_barp_scholkopf_mackey_2023_metrizing_mmd} gives the compact Hausdorff characterization on Radon probabilities.
\end{proof}

\paragraph{Compact metrization without universality.}
On the discrete two-point space \(\{0,1\}\), the kernel \(k(y,z)=\mathbf 1_{\{y=z=1\}}\) is characteristic: its MMD is the absolute difference of the masses at \(1\). The RKHS is the span of \(\mathbf 1_{\{1\}}\), so it is not dense in the two-dimensional \(C(Y)\). MMD still metrizes the weak topology.

\begin{warning}[The noncompact criterion has a domain]
On a noncompact locally compact Hausdorff space \(Y\), consider Radon (regular Borel) probability laws and a bounded jointly measurable kernel with \(\Hcal_k\subset C_0(Y)\), where \(C_0(Y)\) consists of continuous functions vanishing at infinity. Under these hypotheses, \cite[Theorem~9]{simon_gabriel_barp_scholkopf_mackey_2023_metrizing_mmd} gives an exact criterion: MMD metrizes weak convergence if and only if \(k\) is continuous and integrally strictly positive definite on \emph{all finite signed Radon measures}. This is the corrected criterion within the stated \(C_0\) setting, not a characterization for arbitrary noncompact kernels.
\end{warning}

For the role of \(C_0(Y)\), under \(\Hcal_k\subset C_0(Y)\) uniform density there is equivalent to separating finite signed Radon measures by integration against the RKHS. Indeed, Hahn--Banach and the Riesz--Markov representation identify failure of density with a nonzero signed Radon measure annihilating the RKHS. Its representing mean has squared norm \(E_k(\nu)\), by applying the scalar product formula to its normalized positive and negative parts and restoring their masses. Thus density is equivalent to integral strict positive definiteness in this setting. This is \(C_0\)-universality, a condition on a specified approximation space \cite[Eq.~(13) and Proposition~2]{sriperumbudur_fukumizu_lanckriet_2010_hilbert}. It is stronger than separating probabilities in the noncompact example below.

To see how density gives the reverse convergence implication, suppose \(\MMD_k(P_n,P)\to0\) with \(P\) a Radon probability. Uniform approximation gives \(P_ng\to Pg\) for every \(g\in C_0(Y)\). For bounded continuous \(f\) and \(\varepsilon>0\), choose a continuous compactly supported cutoff \(0\leq\chi\leq1\) with \(P(1-\chi)<\varepsilon\), using inner regularity and a cutoff equal to one on a large compact set. Then \(f\chi,\chi\in C_0(Y)\), and \(P_n(1-\chi)\to P(1-\chi)\) since both laws have mass one. Thus \(\limsup_n|P_nf-Pf|\leq2\|f\|_\infty\varepsilon\). The fact that the proposed limit is a probability is essential to this step.

\paragraph{Characteristic but not weak-metrizing.}
Let \(Y=\{0,1,2,\ldots\}\) have the discrete topology, with features \(\Phi(0)=0\) and \(\Phi(n)=e_n/n\) for \(n\ge1\) in \(\ell^2\). Their inner products define a bounded continuous kernel. Its mean has coordinates \(P\{n\}/n\) for \(n\ge1\); total mass one then determines \(P\{0\}\). Thus \(k\) is characteristic. Its RKHS lies in \(C_0(Y)\) because \(|f(n)|\leq\|f\|_{\Hcal_k}/n\), but it does not separate signed measures: \(m_{\delta_0}=0\). In fact \(\MMD_k(\delta_n,\delta_0)=1/n\), whereas testing against \(\mathbf 1_{\{0\}}\) rules out weak convergence to \(\delta_0\).

Adding the constant kernel \(1\) makes \(k+1\) integrally strictly positive definite: the signed energy becomes \(\nu(Y)^2+\sum_{n\ge1}\nu\{n\}^2/n^2\). It does not change the MMD between probability laws, since \((P-Q)(Y)=0\). Now the RKHS is not contained in \(C_0(Y)\), as the section at \(0\) is the constant function \(1\). This shows why the criterion cannot simply omit its \(C_0\) hypothesis. The broader claim in \cite[Theorem~12]{simon_gabriel_scholkopf_2018} was corrected in \cite[Section~5.1]{simon_gabriel_barp_scholkopf_mackey_2023_metrizing_mmd}: a vague limit of probability laws need not retain mass one. Here \(\delta_n\) converges vaguely to the zero measure, although its MMD to \(\delta_0\) tends to zero.

\begin{warning}[Characteristicness is not a lower bound on signal]
The Gaussian kernel \(k_\sigma(y,z)=\exp(-\|y-z\|^2/(2\sigma^2))\) is characteristic for every \(\sigma>0\). Yet, for fixed \(P,Q\), as \(\sigma\to\infty\) the kernel tends to \(1\), so the three terms in the squared MMD cancel in the limit. As \(\sigma\downarrow0\) it tends to the equality indicator; if both laws are atomless, all three independent-pair expectations tend to zero. Both limits use dominated convergence. The small-bandwidth conclusion need not hold for atomic laws: for \(P=\delta_y\) and \(Q=\delta_z\) with \(y\ne z\), the squared MMD tends to \(2\). These are statements about population signal, not power bounds for a calibrated test.
\end{warning}

\section{Empirical MMD}

\subsection{Biased and Unbiased Estimators}

Let \(Y_1,\ldots,Y_m\) be i.i.d.\ from \(P\) and \(Z_1,\ldots,Z_n\) be i.i.d.\ from \(Q\), with the two samples independent. Use a real, jointly measurable positive-definite kernel \(k\). Write \(Y,Y'\sim P\) and \(Z,Z'\sim Q\) for mutually independent draws. For population identities and unbiasedness assume \(\E s_k(Y),\E s_k(Z)<\infty\), where \(s_k(y)=\sqrt{k(y,y)}\). The empirical mean embeddings are
\[
    \widehat m_P=\frac1m\sum_{i=1}^m k(\cdot,Y_i),
    \qquad
    \widehat m_Q=\frac1n\sum_{j=1}^n k(\cdot,Z_j).
\]
The \emph{squared plug-in} or V-statistic is
\[
\begin{aligned}
    \widehat S_{\mathrm V}
    &=
    \|\widehat m_P-\widehat m_Q\|_{\Hcal_k}^2\\
    &=
    \frac1{m^2}\sum_{i,i'=1}^m k(Y_i,Y_{i'})
    +
    \frac1{n^2}\sum_{j,j'=1}^n k(Z_j,Z_{j'})
    -
    \frac2{mn}\sum_{i=1}^m\sum_{j=1}^n k(Y_i,Z_j).
\end{aligned}
\]
The \emph{full-cross unbiased estimator}, for \(m,n\geq2\), is
\begin{equation}
\label{eq:mmd-full-cross}
\begin{aligned}
    \widehat S_{\mathrm{fc}}
    &=
    \frac{\sum_{i\ne i'} k(Y_i,Y_{i'})}{m(m-1)}
    +\frac{\sum_{j\ne j'} k(Z_j,Z_{j'})}{n(n-1)}
    -\frac{2}{mn}\sum_{i=1}^m\sum_{j=1}^n k(Y_i,Z_j).
\end{aligned}
\end{equation}
The within-sample sums are over ordered distinct indices. The cross term retains \emph{every} cross pair: even \(Y_i\) and \(Z_i\) are independent when both indices exist.

For the theory of two-sample testing it is useful to specialize to equal sample sizes \(m=n=N\) and pair observations as
\[
    W_i=(Y_i,Z_i),\qquad i=1,\ldots,N.
\]
Define the symmetric core
\[
    h(W_i,W_j)
    =
    k(Y_i,Y_j)+k(Z_i,Z_j)-k(Y_i,Z_j)-k(Y_j,Z_i).
\]
The \emph{paired U-statistic}, for \(N\geq2\), is a one-sample order-two U-statistic on the i.i.d.\ pairs \(W_i\sim P\otimes Q\):
\begin{equation}
\label{eq:mmd-paired-u}
    \widehat S_{\mathrm{pair}}
    =
    \frac{1}{N(N-1)}
    \sum_{i\neq j}h(W_i,W_j).
\end{equation}
This statistic leaves out the matched-index cross terms \(k(Y_i,Z_i)\), not just the within-group self-pairs. If \(C_{\mathrm{diag}}=N^{-1}\sum_i k(Y_i,Z_i)\) and \(C_{\mathrm{off}}=[N(N-1)]^{-1}\sum_{i\ne j} k(Y_i,Z_j)\), the full cross average is \(C_{\mathrm{diag}}/N+(1-1/N)C_{\mathrm{off}}\). Thus
\[
    \widehat S_{\mathrm{pair}}-\widehat S_{\mathrm{fc}}
    =\frac{2}{N}(C_{\mathrm{diag}}-C_{\mathrm{off}}).
\]
The paired statistic is invariant under simultaneous permutations of the pairs, but it can change if only one sample's order changes. For the original formulas see \cite[Lemma~6, Eqs.~(3)--(5)]{gretton_borgwardt_rasch_scholkopf_smola_2012}; Eq.~(5) there displays the \emph{root} of our \(\widehat S_{\mathrm V}\).

\paragraph{Matrix form.}
Let \(K_{YY},K_{ZZ},K_{YZ}\) be the kernel matrices in the two within-sample blocks and the cross block, and let \(\mathbf 1_r\) denote an \(r\)-vector of ones. Then
\[
    \widehat S_{\mathrm V}
    =\frac{\mathbf 1_m^\top K_{YY}\mathbf 1_m}{m^2}
    +\frac{\mathbf 1_n^\top K_{ZZ}\mathbf 1_n}{n^2}
    -\frac{2\mathbf 1_m^\top K_{YZ}\mathbf 1_n}{mn}.
\]
The full-cross formula subtracts the traces in the two within-sample blocks and renormalizes; the paired one additionally subtracts the trace in the cross block and renormalizes it.

\begin{proposition}[Unbiasedness and diagonal bias]
\label{prop:mmd-unbiasedness}
Under the sampling and square-root diagonal moment assumptions above, both \(\widehat S_{\mathrm{fc}}\) and \(\widehat S_{\mathrm{pair}}\) are unbiased for \(\MMD_k^2(P,Q)\) at their respective sample sizes. For the plug-in expectation, assume additionally that \(\E k(Y,Y)\) and \(\E k(Z,Z)\) are finite. Then
\[
    \E\widehat S_{\mathrm V}-\MMD_k^2(P,Q)
    =
    \frac{\E k(Y,Y)-\E k(Y,Y')}{m}
    +\frac{\E k(Z,Z)-\E k(Z,Z')}{n}.
\]
The bias is nonnegative and, for bounded kernels, of order at most \(m^{-1}+n^{-1}\).
\end{proposition}

\begin{proof}
The bound \(|k(y,z)|\leq s_k(y)s_k(z)\) makes the independent-copy terms integrable. Each normalized off-diagonal within-sample sum has expectation \(\E k(Y,Y')\) or \(\E k(Z,Z')\). The cross averages over all pairs and over off-diagonal pairs have the same expectation \(\E k(Y,Z)\). The population MMD formula then gives both unbiasedness assertions.

In the plug-in, the \(m\) diagonal terms have total weight \(1/m\) and replace that fraction of the independent-copy terms in the \(P\) block. The \(Q\) block changes in the same way with weight \(1/n\); the cross term is unchanged. For the sign, write \(\Phi(y)=k(\cdot,y)\). By the reproducing property and the population mean definition,
\[
    \E\|\Phi(Y)-m_P\|^2=\E k(Y,Y)-\|m_P\|^2
    =\E k(Y,Y)-\E k(Y,Y').
\]
The equality uses scalar expectations of \(k(Y,Y)\) and \(m_P(Y)\) and does not require a Bochner integral of \(\Phi\). The same calculation applies to \(Q\).
\end{proof}

\begin{example}[Same two empirical laws, different pairings]
On \(\{0,1\}\) use \(k(y,z)=\mathbf 1_{\{y=z\}}\). For \(Y=(0,1)\), \(Z=(0,1)\), both within-sample off-diagonal averages vanish, \(C_{\mathrm{diag}}=1\), and \(C_{\mathrm{off}}=0\). Hence \(\widehat S_{\mathrm V}=0\), \(\widehat S_{\mathrm{fc}}=-1\), and \(\widehat S_{\mathrm{pair}}=0\). Reversing \(Z\) leaves the empirical laws and full cross average unchanged but interchanges \(C_{\mathrm{diag}}\) and \(C_{\mathrm{off}}\), so \(\widehat S_{\mathrm{pair}}=-2\). Only \(\widehat S_{\mathrm V}\) is necessarily nonnegative. The unbiased estimators target a squared quantity; they are not squares and cannot in general be square-rooted.
\end{example}

\begin{example}[A finite population discrepancy with infinite plug-in expectation]
For \(k(y,z)=yz\) on \([0,\infty)\), take \(P\) with Pareto tail \(P\{Y>t\}=t^{-a}\) for \(t\geq1\) and \(1<a<2\), and \(Q=\delta_0\). The population squared MMD is \((\E Y)^2<\infty\); the two unbiased estimators have finite expectation. But \(\widehat S_{\mathrm V}=(m^{-1}\sum_iY_i)^2\geq Y_1^2/m^2\), so its expectation is infinite. The extra diagonal moment in Proposition~\ref{prop:mmd-unbiasedness} is not automatic.
\end{example}

\begin{theorem}[Bounded-kernel concentration]
\label{thm:mmd-u-concentration}
Assume \(0\leq k(y,z)\leq K\) with \(K>0\). Then the paired U-statistic satisfies, for \(t>0\),
\[
    \Pr\!\left\{
        \widehat S_{\mathrm{pair}}-\MMD_k^2(P,Q)>t
    \right\}
    \leq
    \exp\!\left(-\frac{t^2\lfloor N/2\rfloor}{8K^2}\right),
\]
The same bound holds for the lower tail. If only \(|k|\leq K\) is assumed, replace \(8K^2\) by \(32K^2\). Either bound gives convergence in probability to \(\MMD_k^2(P,Q)\).
\end{theorem}

\begin{proof}
Let \(b=\lfloor N/2\rfloor\). For a fixed ordering of the pairs \(W_i\), average the \(b\) core values on disjoint consecutive blocks of size two. Averaging this block statistic over all orderings gives \(\widehat S_{\mathrm{pair}}\), since each unordered pair of indices occurs with the same frequency. The exponential moment of the centered \(\widehat S_{\mathrm{pair}}\) is therefore at most the average of the exponential moments of the centered block statistics, by convexity of the exponential. For a fixed ordering, the \(b\) core values are independent and lie in \([-2K,2K]\). Hoeffding's lemma bounds the exponential moment at argument \(s\) by \(\exp(2s^2K^2/b)\). Markov's inequality with \(s=bt/(4K^2)\) gives the upper tail, as in \cite[Theorem~10]{gretton_borgwardt_rasch_scholkopf_smola_2012}. For the lower tail apply the same argument to \(-h\). If \(|k|\le K\), the range instead lies in \([-4K,4K]\); doubling its width multiplies the tail denominator by four. The zero kernel yields a constant statistic.
\end{proof}

\begin{theorem}[Asymptotic regimes of the paired MMD statistic]
\label{thm:mmd-null-alternative-asymptotics}
In the sampling and moment setting above, let \(N\to\infty\) and assume \(\E h(W_1,W_2)^2<\infty\). Set \(\theta=\MMD_k^2(P,Q)\) and \(h_1(w)=\E h(w,W_2)-\theta\).
\begin{enumerate}[label=(\roman*)]
    \item If \(\operatorname{Var}(h_1(W_1))>0\), then
    \[
        \sqrt N(\widehat S_{\mathrm{pair}}-\theta)
        \Rightarrow \mathcal N(0,4\operatorname{Var}(h_1(W_1))).
    \]
    \item Under \(P=Q\), \(h_1=0\) almost surely and \(\sqrt N\widehat S_{\mathrm{pair}}\to0\) in probability. Center \(k\) at \(P\) by
    \[
        k_c(y,y')=k(y,y')-m_P(y)-m_P(y')+\|m_P\|_{\Hcal_k}^2 .
    \]
    The operator \(T_c f(y)=\int k_c(y,y')f(y')\,P(dy')\) on \(L^2(P)\) is self-adjoint and Hilbert--Schmidt. If \(\lambda_\ell\) are its nonzero eigenvalues, counted with multiplicity, then on the \emph{per-group} scale,
    \[
        N\widehat S_{\mathrm{pair}}
        \Rightarrow 2\sum_\ell\lambda_\ell(\xi_\ell^2-1),
    \]
    with \(\xi_\ell\) independent standard normals and the series convergent in \(L^2\). If there are no nonzero eigenvalues, the limit is zero.
\end{enumerate}
\end{theorem}

\begin{proof}
\emph{First and second order.} The kernel
\(r(w,w')=h(w,w')-\theta-h_1(w)-h_1(w')\) has conditional mean zero given either argument. Writing \(U_N(r)\) for its ordered off-diagonal average gives
\[
    \widehat S_{\mathrm{pair}}-\theta=\frac2N\sum_i h_1(W_i)+U_N(r),
    \qquad
    \E U_N(r)^2=\frac{2\,\E r(W_1,W_2)^2}{N(N-1)} .
\]
For the variance formula, disjoint unordered pairs are independent; terms sharing just one index have zero covariance by conditioning on that index. Only identical unordered pairs contribute. Thus the ordinary i.i.d.\ CLT applies to the linear term in (i), and the remainder goes to zero at the \(\sqrt N\) scale.

\emph{Null spectrum.} Under \(P=Q\) the four terms of \(h\) cancel in the conditional expectation given \(W_1\), so \(\theta=0\), \(h_1=0\), and \(r=h\). Moreover, the conditional expectation of \(h(W_1,W_2)\) given \(Y_1,Y_2\) is \(k_c(Y_1,Y_2)\), which proves square integrability of \(k_c\). Centering makes \(T_c\) annihilate constants. By the spectral theorem for symmetric square-integrable kernels,
\(k_c=\sum_\ell\lambda_\ell e_\ell\otimes e_\ell\) in \(L^2(P\otimes P)\), with centered orthonormal \(e_\ell\) and \(\sum_\ell\lambda_\ell^2<\infty\).
Replace \(k\) by \(k_c\) in \(h\), which leaves its four-term difference unchanged. Each \(e_\ell\otimes e_\ell\) contributes the product of the two differences \(e_\ell(y)-e_\ell(z)\) and \(e_\ell(y')-e_\ell(z')\).
The functions \(\psi_\ell(y,z)=(e_\ell(y)-e_\ell(z))/\sqrt2\) are centered and orthonormal in \(L^2(P\otimes P)\) by independence. Hence \(h=\sum_\ell 2\lambda_\ell\psi_\ell\otimes\psi_\ell\) as a kernel on the space of pairs. The substitution is valid in \(L^2\) because each of the four evaluations uses two independent draws from \(P\).

\emph{Passing to the limit.} A single product kernel contributes
\[
 N U_N(\psi_\ell\otimes\psi_\ell)
 =\frac{N}{N-1}\left[
     \left(\frac1{\sqrt N}\sum_i\psi_\ell(W_i)\right)^2
     -\frac1N\sum_i\psi_\ell(W_i)^2
 \right].
\]
For finitely many \(\ell\), the multivariate CLT and the law of large numbers give independent normal coordinates and a subtraction of \(1\) in each term. If \(h_M\) truncates the expansion at \(M\), the variance formula for the canonical tail gives \(\E|N U_N(h-h_M)|^2\le4\|h-h_M\|_{L^2}^2\) for \(N\ge2\). This tends uniformly to zero, and the limiting series tail has variance \(8\sum_{\ell>M}\lambda_\ell^2\to0\). Finite truncations therefore give the claimed weak limit.
\end{proof}

\begin{remark}[Sample-size and centering conventions]
Gretton et al.\ \cite[Theorem~12 and Appendix~B.1]{gretton_borgwardt_rasch_scholkopf_smola_2012} use the full-cross statistic in their proof and scale it by \(m+n\). At equal group sizes their term is \(\lambda_\ell[(\sqrt2 a_\ell-\sqrt2 b_\ell)^2-4]\) for independent standard normals. With \(\xi_\ell=(a_\ell-b_\ell)/\sqrt2\), dividing by two to change from \(2N\) to \(N\) gives \(2\lambda_\ell(\xi_\ell^2-1)\). For bounded \(k\) the two unbiased statistics share this balanced limit: \(C_{\mathrm{diag}}\) and \(C_{\mathrm{off}}\) in their difference both converge in probability to \(\E k(Y,Z)\). For \(C_{\mathrm{off}}\), the variance is \(O(N^{-1})\) since at most \(O(N^3)\) of the \(O(N^4)\) pairs of summands share an observation. This does not identify the finite-sample laws, and the squared plug-in retains a diagonal contribution; see Chapter~\ref{chap:estimation-computation}.
\end{remark}

\begin{example}[Degeneracy is not an identity test]
If \(P=Q\) is a point mass, the paired statistic and its null limit are identically zero. Conversely, let \(P=\delta_y\), \(Q=\delta_z\) for \(y\ne z\) and take any bounded characteristic kernel. The squared MMD is positive, but each \(W_i=(y,z)\) is deterministic, so \(h\equiv\theta\) on the sampling support and \(h_1(W_i)=0\). Separation does not imply a nonzero first-order variance under every alternative.
\end{example}

\begin{proposition}[Permutation calibration under the i.i.d. null]
\label{prop:mmd-permutation-calibration}
Under the i.i.d.\ null \(P=Q\), put the observations in \(2N\) ordered slots and use the same measurable rule for the statistic \(T\) on every reordered vector. Let \(G\) be the full group of slot permutations, \(x\) the observed vector, and let \(A(x), B(x)\) count group elements with \(T(gx)>T(x)\), \(T(gx)=T(x)\), respectively. Then
\[
    p_{\ge}(x)=\frac{A(x)+B(x)}{|G|},
    \qquad p_{\mathrm{rand}}(x)=\frac{A(x)+V B(x)}{|G|}
\]
are respectively super-uniform and uniform under the null, where \(V\) is an independent uniform \([0,1]\) variable. The exhaustive distribution counts each group element, including the identity; equal values are counted with multiplicity.
\end{proposition}

\begin{proof}
Let \(G_0\) be independent and uniform on \(G\). Exchangeability gives \(G_0X\stackrel{d}=X\). For fixed \(X=x\), the multiset of permutation scores is unchanged when \(x\) is replaced by \(G_0x\), because right multiplication by \(G_0\) permutes \(G\). A tie block with \(b\) elements and \(a\) strictly larger elements is selected with probability \(b/|G|\). Conditional on selecting it, the randomized value is uniform on \([a/|G|,(a+b)/|G|]\). These intervals partition \([0,1]\) up to endpoints, and selection probabilities equal their lengths. This proves uniformity; \(p_{\ge}\ge p_{\mathrm{rand}}\) gives the conservative version. This group argument uses no density or no-ties assumption; see \cite[Theorem~1 and Section~3.4]{hemerik_goeman_2018_exact_permutations}.
\end{proof}

\begin{warning}[Why null calibration is not automatic]
For the paired MMD, place permuted observations into the same ordered slots and pair by slot each time. The full-cross and plug-in statistics are unchanged by reordering inside each group, so their full permutation distributions can be computed over unordered balanced subsets instead. For the paired statistic this reduction generally changes the distribution. Calibration after data-dependent kernel selection, Monte Carlo calibration, and the distinction from dependent-data tests are discussed in Chapter~\ref{chap:estimation-computation}.
\end{warning}

\subsection{Why MMD Is Statistically Attractive}

For bounded kernels, empirical MMD has concentration behavior that is typically much easier than high-dimensional empirical Wasserstein distance. The reason is structural: empirical MMD is essentially a Hilbert-space average, while empirical optimal transport solves a geometric matching problem. This does not mean MMD is always more powerful. It means MMD has a favorable estimation/computation profile once the kernel is chosen.

\begin{warning}[Kernel choice and power]
A characteristic kernel gives population separation, not a power theorem. A consistent estimator and a valid test with vanishing threshold give fixed-alternative consistency, as shown for the bounded-kernel permutation test in Chapter~\ref{chap:estimation-computation}. Optimizing the kernel for model criticism is one approach \cite{sutherland_tung_strathmann_de_etal_2017}. Test-location methods instead choose finite spatial or frequency features to optimize a power criterion for their own statistic \cite[Section~3]{jitkrittum_sutherland_gretton_2016}.
\end{warning}

\begin{table}[tbp]
\centering
\small
\begin{tabular}{@{}p{0.24\linewidth}p{0.29\linewidth}p{0.37\linewidth}@{}}
\toprule
Quantity & Sign or role & Under \(P=Q\) \\
\midrule
\(\MMD_k(P,Q)\) & Nonnegative norm and IPM & Exactly zero \\
\(\MMD_k^2(P,Q)\) & Nonnegative square; not generally a metric & Exactly zero \\
\(\widehat S_{\mathrm V}\) & Nonnegative plug-in for the square & At scale \(N\), retains a diagonal shift in its limit \\
\(\widehat S_{\mathrm{fc}}\) & Unbiased for the square; may be negative & At scale \(N\), same centered limit as paired, but different scores \\
\(\widehat S_{\mathrm{pair}}\) & Unbiased for the square; may be negative & At scale \(N\), centered chi-square series, possibly zero \\
\bottomrule
\end{tabular}
\caption{Population quantities and sample scores. The sample null column uses two independent i.i.d.\ groups of equal size \(N\) and a bounded kernel. The full-cross score also admits unequal sizes, which are not covered by this column.}
\label{tab:mmd-quantity-estimator}
\end{table}

\subsection{Computation and Random Features}

Computing a sample score in Table~\ref{tab:mmd-quantity-estimator} directly takes \(O((m+n)^2)\) kernel evaluations. Storing the whole Gram matrix costs quadratic storage, but computing a single score only requires accumulating sums; this uses constant auxiliary storage when observations can be revisited. Retaining the Gram matrix can save work across many relabelings.

For a continuous real translation-invariant positive-definite kernel on \(\mathbb R^r\) with \(k(y,y)=1\), the spectral measure in Theorem~\ref{thm:characteristic-kernel-criteria} is a probability. Draw \(J\geq 1\) independent frequencies \(\omega_j\) from it and set \(D=2J\). The paired sine and cosine features and their kernel are
\[
\begin{aligned}
    \phi_D(y)
    &=J^{-1/2}(\cos(\omega_j^\top y),\sin(\omega_j^\top y))_{j=1}^J,\\
    k_D(y,z)
    &=\langle\phi_D(y),\phi_D(z)\rangle
      =J^{-1}\sum_{j=1}^J\cos(\omega_j^\top(y-z)).
\end{aligned}
\]
Thus \(\E_\omega k_D(y,z)=k(y,z)\) at each fixed pair. This identity is not a uniform bound over pairs; see \cite[Eq.~(1) and Section~2.3]{sutherland_schneider_2015} for the construction and uniform-error analysis with additional hypotheses.

If \(\sup_{y,z\in S}|k_D(y,z)-k(y,z)|\leq\varepsilon\) for a measurable set \(S\) carrying both laws, then
\[
    |\MMD_{k_D}^2(P,Q)-\MMD_k^2(P,Q)|\leq4\varepsilon .
\]
Apply the expectation formula to the three terms with absolute coefficients \(1,1,2\). The same bound applies to squared plug-in scores if \(S\) contains all observations. It controls a change in the target, not a sampling error. For fixed features the plug-in is the squared norm of two empirical feature means. Accumulating those means takes \(O((m+n)D)\) arithmetic after feature evaluation and stores \(O(D)\) running totals; forming the dense frequency projections also costs \(O((m+n)Dr)\). The observed score can be computed from the two means, but calibrating it by relabeling generally requires per-observation features or recomputation.

If the features are drawn independently of the observations, condition on them and calibrate the \emph{actual} approximate score by Proposition~\ref{prop:mmd-permutation-calibration}. This retains the null level; finite feature dimension can still change the population discrepancy and which alternatives are distinguishable. The nonseparation claim of Proposition~\ref{prop:finite-feature-law-separation} is for each fixed draw, not a claim that a given pair of laws fails to separate for almost every draw.

\section{Energy Distance}

\subsection{Definition and Moment Assumptions}

Let \(Y\) be a measurable space and let \(\rho:Y\times Y\to[0,\infty)\) be a symmetric, jointly measurable function with \(\rho(y,y)=0\). In this section we call \(\rho\) a semimetric when \(\rho(y,z)=0\) implies \(y=z\); the triangle inequality is not assumed. Finite first \(\rho\)-moment means, for some reference point \(y_0\),
\[
    \int \rho(y,y_0)\,P(dy)<\infty.
\]
If \(\rho\) is a metric, the choice of \(y_0\) does not matter by the triangle inequality. For a negative-type semimetric, the result below instead uses the triangle inequality for \(\sqrt\rho\).

For probability laws \(P,Q\) for which the expectations are finite, define the unrooted energy functional
\[
    \mathcal E_\rho(P,Q)
    =
    2\E\rho(Y,Z)-\E\rho(Y,Y')-\E\rho(Z,Z'),
\]
where \(Y,Y'\) have law \(P\), \(Z,Z'\) have law \(Q\), and all four variables are independent. Then \(\rho\) is integrable under \(|\nu|\otimes|\nu|\) for \(\nu=P-Q\), since \(|\nu|\leq P+Q\). Expanding the signed integral gives
\[
    \mathcal E_\rho(P,Q)
    =
    -\int_{Y\times Y}\rho(y,z)\,\nu(dy)\,\nu(dz).
\]
This expression fixes the signs. Nonnegativity for negative-type semimetrics on the admitted law domain is proved below.

\begin{warning}
For an arbitrary semimetric $\rho$, this quantity need not be nonnegative and need not separate probability laws. The geometry of $\rho$ matters.
\end{warning}

\begin{remark}[Rooted versus unrooted conventions]
Some authors call $\sqrt{\mathcal E_\rho(P,Q)}$ the energy distance and call $\mathcal E_\rho(P,Q)$ the squared energy distance. We keep the unrooted form in formulas because it aligns exactly with squared MMD. Metric triangle inequalities belong to the rooted version under the appropriate assumptions.
\end{remark}

\begin{example}[Two-point calculation]
\label{ex:energy-two-point}
Let \(Y=\{0,1\}\) and \(\rho(0,1)=\rho(1,0)=c>0\). If \(P=\mathrm{Bernoulli}(p)\) and \(Q=\mathrm{Bernoulli}(q)\), then
\[
    \E\rho(Y,Z)=c\{p(1-q)+(1-p)q\},
    \qquad
    \E\rho(Y,Y')=2cp(1-p),
\]
and similarly for \(Q\). Hence
\[
    \mathcal E_\rho(P,Q)=2c(p-q)^2.
\]
The rooted quantity is \(\sqrt{2c}|p-q|\). The unrooted quantity fails the triangle inequality: \(p=0\) and \(q=1\) give \(2c\), but the two legs through parameter \(1/2\) sum to \(c\).
\end{example}

\begin{counterexample}[A semimetric can give negative energy]
Let \(Y=\{a,b,c\}\), set \(\rho(a,b)=\rho(a,c)=1\), \(\rho(b,c)=10\), and extend symmetrically with zero diagonal. Take \(P=\delta_a\) and \(Q=(\delta_b+\delta_c)/2\). Then
\[
    2\E\rho(Y,Z)=2,
    \qquad
    \E\rho(Y,Y')=0,
    \qquad
    \E\rho(Z,Z')=5,
\]
so \(\mathcal E_\rho(P,Q)=-3\). The failure is not statistical; it is geometric. This \(\rho\) is not of negative type.
\end{counterexample}

\subsection{Negative Type and Strong Negative Type}

\begin{definition}[Negative type]
A semimetric $\rho$ has negative type if for every finite collection $y_1,\ldots,y_N\in Y$ and real coefficients $a_1,\ldots,a_N$ with $\sum_i a_i=0$,
\[
    \sum_{i,j=1}^N a_i a_j \rho(y_i,y_j)\leq0.
\]
\end{definition}

\begin{theorem}[Hilbert embedding criterion for negative type]
\label{thm:negative-type-hilbert-embedding}
Let \((Y,\rho)\) be a semimetric space. Then \(\rho\) has negative type if and only if there are a real Hilbert space \(H\) and an injective map \(\Phi:Y\to H\) such that
\[
    \rho(y,z)=\|\Phi(y)-\Phi(z)\|_H^2,
    \qquad y,z\in Y.
\]
Consequently \(\rho^{1/2}\) is a metric whenever \(\rho\) has negative type.
\end{theorem}

\begin{proof}
First suppose a Hilbert representation exists. Expanding its squared distances gives
\[
    \sum_{i,j}a_i a_j\|\Phi(y_i)-\Phi(y_j)\|_H^2
    =
    -2\Big\|\sum_i a_i\Phi(y_i)\Big\|_H^2
    \leq0,
\]
because \(\sum_i a_i=0\). For the converse, fix a base point \(y_0\) and define
\[
    k_{y_0}(y,z)
    =
    \frac12\{\rho(y,y_0)+\rho(z,y_0)-\rho(y,z)\}.
\]
Given coefficients \(a_i\) on \(y_i\), add \(y_0\) with coefficient \(-\sum_i a_i\). The resulting zero-sum quadratic form for \(\rho\) is \(-2\sum_{i,j}a_i a_j k_{y_0}(y_i,y_j)\), so \(k_{y_0}\) is positive definite. In its RKHS, the squared norm of the difference of the two sections at \(y,z\) is \(k_{y_0}(y,y)+k_{y_0}(z,z)-2k_{y_0}(y,z)=\rho(y,z)\). The feature map is injective because \(\rho\) separates points, and the Hilbert triangle inequality proves the assertion about \(\sqrt\rho\). This is the anchored Schoenberg construction; see \cite[Proposition~3]{sejdinovic_sriperumbudur_gretton_fukumizu_2013} and \cite[Section~3]{lyons_2013}.
\end{proof}

\paragraph{Moment consequences.}
For negative type, the triangle inequality for \(\sqrt\rho\) gives
\[
    \rho(y,z)\leq 2\rho(y,y_0)+2\rho(z,y_0).
\]
Taking \(z\) to be another anchor proves independence of the first-moment condition from the anchor. Integrating under the three product laws shows that a finite first \(\rho\)-moment for each law suffices for the defining energy expectations. Conversely, if \(\int\rho(y,z)\,P(dy)P(dz)<\infty\), Tonelli gives a finite anchor for \(P\). These statements use first moments of \(\rho\), not just the half moments sufficient for a kernel mean.

For example, on \(\mathbb R\) take \(\rho(y,z)=(y-z)^2\), generated by the linear kernel. If \(P\{n\}=c n^{-3}\) for positive integers \(n\), with \(c\) the normalizing constant, then \(\E_P|Y|<\infty\) but \(\E_P Y^2=+\infty\). The linear-kernel mean exists, whereas the energy expectations for \(P\) and \(\delta_0\) do not satisfy the finiteness requirements: their cross term alone is \(\E_P Y^2\).

\begin{definition}[Strong negative type]
A negative-type semimetric has strong negative type on a class $\mathcal C$ of probability laws with finite first $\rho$-moment if
\[
    \mathcal E_\rho(P,Q)=0
    \quad\Longrightarrow\quad
    P=Q
\]
for all $P,Q\in\mathcal C$.
\end{definition}

\begin{theorem}[Energy nonnegativity and separation]
\label{thm:energy-negative-type}
Let \(\rho\) be a jointly measurable negative-type semimetric and let \(P,Q\) have finite first \(\rho\)-moments. Then
\[
    \mathcal E_\rho(P,Q)\geq0.
\]
If \(\rho\) has strong negative type on the relevant law class, then
\[
    \mathcal E_\rho(P,Q)=0
    \quad\Longleftrightarrow\quad
    P=Q.
\]
The root \(\sqrt{\mathcal E_\rho}\) is a pseudometric on the finite first-\(\rho\)-moment class and a metric on any class on which \(\rho\) has strong negative type.
\end{theorem}

\begin{proof}
Use the measurable anchored kernel \(k_{y_0}\) of Theorem~\ref{thm:negative-type-hilbert-embedding}. Its diagonal is \(\rho(y,y_0)\), so the first \(\rho\)-moment guarantees the diagonal and square-root diagonal moments. For \(\nu=P-Q\), write \(\rho(y,z)=k_{y_0}(y,y)+k_{y_0}(z,z)-2k_{y_0}(y,z)\). The diagonal terms integrate to zero against \(\nu\otimes\nu\) by \(\nu(Y)=0\) and their absolute integrability. Apply Lemma~\ref{lem:kernel-mean-product-formula} to the remaining kernel terms to obtain
\[
    \mathcal E_\rho(P,Q)
    =
    2\|m_P-m_Q\|_{\mathcal H_{k_{y_0}}}^2\geq0.
\]
The triangle inequality for the root is the Hilbert norm inequality; strong negative type says exactly that equality of the two Riesz means implies equality of the laws on the class. See Lyons \cite[Section~3, Proposition~3.1]{lyons_2013} for the barycenter formulation in separable metric spaces.
\end{proof}

\begin{counterexample}[Negative type need not be strong]
Take \(\rho(y,z)=(y-z)^2\) on \(\{-1,0,1\}\). It has negative type because it is a squared Hilbert distance. The energy of \(\delta_0\) and \((\delta_{-1}+\delta_1)/2\) is zero: the cross expectation is \(1\), the second law's within-law expectation is \(2\), and the first law's is zero. Thus even on a finite space the rooted quantity can identify two distinct laws.
\end{counterexample}

\begin{remark}[Negative type is not the same as strong negative type]
Negative type explains why the energy functional is nonnegative. Strong negative type is the measure-level injectivity condition. For testing it guarantees a positive population signal under each distinct alternative on the law class, not estimator convergence or valid calibration by itself.
\end{remark}

\section{Energy-MMD Equivalence}

\begin{definition}[Distance-induced kernel]
Suppose \(\rho\) has negative type and fix an anchor \(y_0\in Y\). With the anchor understood, denote the kernel \(k_{y_0}\) above by
\[
    k_\rho(y,z)
    =
    \frac12\{\rho(y,y_0)+\rho(z,y_0)-\rho(y,z)\}.
\]
\end{definition}

By Theorem~\ref{thm:negative-type-hilbert-embedding}, \(k_\rho\) is positive definite. Kernels obtained from different reference points are equivalent in the sense that they differ by additive one-body terms \(f(y)+f(z)\). Such terms disappear from \(\MMD^2\) because \(P-Q\) has total mass zero.

\begin{theorem}[The energy functional is twice squared MMD]
\label{thm:energy-mmd-equivalence}
Let \(\rho\) be a jointly measurable negative-type semimetric. Let \(k\) be a jointly measurable positive-definite kernel that generates \(\rho\), meaning
\[
    \rho(y,z)=k(y,y)+k(z,z)-2k(y,z).
\]
If \(P,Q\) have finite first \(\rho\)-moment, then
\[
    \mathcal E_\rho(P,Q)=2\MMD_k^2(P,Q).
\]
Consequently \(\mathcal E_\rho(P,Q)\geq0\), and on any class of such laws strong negative type is equivalent to characteristicness of each measurable generating kernel. The root of \(\mathcal E_\rho\) is \(\sqrt2\,\MMD_k\).
\end{theorem}

\begin{proof}
The canonical feature map satisfies \(\|\Phi_k(y)-\Phi_k(y_0)\|^2=\rho(y,y_0)\). Hence
\[
    k(y,y)\leq 2\rho(y,y_0)+2k(y_0,y_0).
\]
The first \(\rho\)-moments give integrability of the diagonal under \(P+Q\), and thus of its square root. By the product bound in Lemma~\ref{lem:kernel-mean-product-formula}, all terms below are absolutely integrable under \(|\nu|\otimes|\nu|\), where \(\nu=P-Q\). Since \(\nu(Y)=0\),
\[
\begin{aligned}
    \mathcal E_\rho(P,Q)
    &=
    -\int\!\!\int \rho(y,z)\,\nu(dy)\nu(dz)\\
    &=
    -\int\!\!\int \{k(y,y)+k(z,z)-2k(y,z)\}\,\nu(dy)\nu(dz)\\
    &=
    2\int\!\!\int k(y,z)\,\nu(dy)\nu(dz).
\end{aligned}
\]
By Lemma~\ref{lem:kernel-mean-product-formula} the last double integral without the factor \(2\) is \(\|m_P-m_Q\|_{\Hcal_k}^2\). This proves the formula and identifies the separation properties on the same law class. See \cite[Proposition~20, Theorem~22 and Proposition~29]{sejdinovic_sriperumbudur_gretton_fukumizu_2013} for the moment, identity, and separation results.
\end{proof}

\begin{remark}[What the reference point does]
Changing \(y_0\) changes the kernel, but not \(\MMD_{k_\rho}\) on the first-\(\rho\)-moment class: its square is half the energy functional for every anchor.
\end{remark}

\begin{example}[Point masses]
For point masses,
\[
    \mathcal E_\rho(\delta_y,\delta_z)=2\rho(y,z),
    \qquad
    \MMD_{k_\rho}(\delta_y,\delta_z)=\rho(y,z)^{1/2}.
\]
Thus the rooted energy distance extends the ground geometry \(\rho^{1/2}\) from points to probability laws, up to the factor \(\sqrt2\).
\end{example}

\begin{example}[Energy-MMD cancellation]
Insert the reference-point kernel into the expectation formula
\[
    \MMD_{k_\rho}^2(P,Q)
    =
    \E k_\rho(Y,Y')+\E k_\rho(Z,Z')-2\E k_\rho(Y,Z).
\]
Terms involving \(\rho(\cdot,y_0)\) cancel because each law has mass one. The remaining terms, with their coefficients, are
\[
    \E\rho(Y,Z)-\tfrac12\E\rho(Y,Y')-\tfrac12\E\rho(Z,Z')
    =\tfrac12\mathcal E_\rho(P,Q).
\]
\end{example}

\subsection{Empirical Energy Statistics}

Use the same independent, within-group i.i.d.\ sampling as for empirical MMD. The plug-in energy statistic is
\[
    \widehat{\mathcal E}_{\rho,V}
    =
    \frac{2}{mn}\sum_{i=1}^m\sum_{j=1}^n \rho(Y_i,Z_j)
    -
    \frac{1}{m^2}\sum_{i=1}^m\sum_{i'=1}^m \rho(Y_i,Y_{i'})
    -
    \frac{1}{n^2}\sum_{j=1}^n\sum_{j'=1}^n \rho(Z_j,Z_{j'}).
\]
The full-cross version, for \(m,n\geq2\), replaces only the within-group averages by off-diagonal averages:
\[
    \widehat{\mathcal E}_{\rho,\mathrm{fc}}
    =
    \frac{2}{mn}\sum_{i=1}^m\sum_{j=1}^n \rho(Y_i,Z_j)
    -
    \frac{1}{m(m-1)}\sum_{i\neq i'} \rho(Y_i,Y_{i'})
    -
    \frac{1}{n(n-1)}\sum_{j\neq j'} \rho(Z_j,Z_{j'}).
\]
For equal sizes \(m=n=N\geq2\), a paired energy statistic uses \(W_i=(Y_i,Z_i)\) and the core
\[
\begin{aligned}
    g_\rho(W_i,W_j)
    &=\rho(Y_i,Z_j)+\rho(Y_j,Z_i)-\rho(Y_i,Y_j)-\rho(Z_i,Z_j),\\
    \widehat{\mathcal E}_{\rho,\mathrm{pair}}
    &=\frac{1}{N(N-1)}\sum_{i\ne j}g_\rho(W_i,W_j).
\end{aligned}
\]

\begin{proposition}[Empirical energy: unbiasedness and matched MMD identities]
\label{prop:empirical-energy-unbiased}
If the population pairwise distance expectations are finite, \(\widehat{\mathcal E}_{\rho,\mathrm{fc}}\) and \(\widehat{\mathcal E}_{\rho,\mathrm{pair}}\) are unbiased for \(\mathcal E_\rho(P,Q)\). If \(k\) generates \(\rho\), then at the respective sample sizes the following identities hold for every data set, without population moment assumptions:
\[
\begin{aligned}
    \widehat{\mathcal E}_{\rho,V}&=2\widehat S_{\mathrm V},\\
    \widehat{\mathcal E}_{\rho,\mathrm{fc}}&=2\widehat S_{\mathrm{fc}},\\
    \widehat{\mathcal E}_{\rho,\mathrm{pair}}&=2\widehat S_{\mathrm{pair}}.
\end{aligned}
\]
In particular, the full-cross energy formula does not in general give twice the paired MMD statistic.
\end{proposition}

\begin{proof}
For unbiasedness, each cross term has expectation \(\E\rho(Y,Z)\), while the two off-diagonal within-group averages have expectations \(\E\rho(Y,Y')\) and \(\E\rho(Z,Z')\). The coefficients \(2,-1,-1\) give the energy formula in either case.

For the identities, substitute \(\rho(y,z)=k(y,y)+k(z,z)-2k(y,z)\). In each plug-in or full-cross within-group average, the one-point terms contribute twice the average diagonal of that group, since every index appears equally often in each position. The same contributions occur with opposite signs in twice the cross average. With these terms canceled, the coefficients of the remaining kernel entries are precisely twice those of the matched MMD estimator. In the paired core, each of the four diagonal values cancels for each individual pair of indices, so \(g_\rho(W_i,W_j)=2h(W_i,W_j)\).
\end{proof}

\noindent The plug-in identity also follows by evaluating the population identity at the empirical laws; see \cite[Theorem~22 and Eq.~(7.1)]{sejdinovic_sriperumbudur_gretton_fukumizu_2013}. One cannot evaluate at empirical laws to obtain the full-cross identity, because that formula changes the within-sample weights.

\begin{remark}[Computation and calibration]
Direct energy computation uses \(O((m+n)^2)\) pairwise evaluations without needing to store the distance matrices. The exact factor two implies that matched energy and MMD scores have the same permutation ranks, provided both are evaluated on the same permuted samples or slots using their respective matched formulas. Asymptotic claims still require the corresponding moments and the appropriate U- or V-statistic centering.
\end{remark}

\begin{historicalnote}
There are two distinct statistical problems here. The energy statistic compares two laws. Distance covariance, as formulated in \cite[Section~2]{szekely_rizzo_bakirov_2007}, measures dependence between coordinates of a joint law. Sejdinovic et al.\ \cite[Section~1 and Theorems~22 and~24]{sejdinovic_sriperumbudur_gretton_fukumizu_2013} trace these developments separately and show two kernel correspondences: energy with squared MMD, and distance covariance with a product-kernel dependence statistic. Neither correspondence identifies two-sample energy with distance covariance.
\end{historicalnote}

\section{Learned Witnesses and Operator-Modified Witnesses}

The witness class \(\Fcal\) or kernel \(k\) can be selected or learned. Selection using test labels needs the calibration safeguards in Chapter~\ref{chap:estimation-computation}; selection invariant to relabeling does not have the same problem. In a separate application, learned critics for MMD-based generative training change the optimization target \cite[Sections~2--3]{binkowski_sutherland_arbel_gretton_2018}; this use does not imply a two-sample power guarantee.

An operator can transform a base witness class before expectations are compared, as in Stein-type constructions. When the operator is fixed, one can analyze its image class as a common class if the required integrals exist. When the operator changes with the target law, the witness class also changes. The IPM triangle proof above, which holds the class fixed for all three laws, then does not automatically apply.

\paragraph{Averaging squared MMD over inputs.}
For an input probability \(\mu\), suppose the row means
\(x\mapsto m_{K_x},m_{L_x}\) are strongly measurable and have
square-integrable norms. Then
\[
    I_{\MMD_k^2}(K,L;\mu)
    =
    \|m_{K_\cdot}-m_{L_\cdot}\|_{L^2(\mu;\Hcal_k)}^2.
\]
The \(L^2\) triangle inequality makes the root a pseudometric on
these kernels. If \(k\) separates the admitted row laws, its zero
classes are precisely the \(\mu\)-a.e.\ equality classes. The
row-map hypotheses do not follow from existence of individual
row means. Even for the linear kernel on \(\mathbb R\), the rows
\(\delta_{1/x}\) and \(\delta_0\) on \((0,1)\) have finite MMD at
each \(x\) but an infinite integrated square under Lebesgue measure.
Chapter~\ref{chap:estimation-computation} treats a finite-client
sampling example.

\section{Exercises}

The exercises emphasize proof mechanisms, finite-sample computation, kernel failure modes, and the bridge to conditional and kernel-level discrepancies.

\begin{exercise}[IPM separation; proof and counterexample; medium]
\label{ex:kernel-methods:ipm-separation}
Let $\Fcal=\{x\mapsto ax+b: |a|\leq 1,\ b\in\mathbb R\}$ on $\mathbb R$. Characterize what $\gamma_{\Fcal}(P,Q)=0$ means for laws with finite first moments. Is this a metric on that class?
\end{exercise}

\begin{exercise}[MMD formula; proof; medium]
\label{ex:kernel-methods:mmd-formula}
Under the law-domain conditions above, derive the expectation formula for \(\MMD_k^2(P,Q)\) using scalar expectations. For the diagonal kernel on \([0,1]\), let \(P=(1-a)U+a\delta_0\) and \(Q=(1-b)U+b\delta_0\), where \(U\) is the uniform law and \(a,b\in[0,1]\). Compute \(\MMD_k^2(P,Q)\) and determine for which \(a\) the canonical feature map has a Bochner integral under \(P\).
\end{exercise}

\begin{exercise}[Linear kernel; counterexample; easy]
\label{ex:kernel-methods:linear-kernel}
For \(k(y,z)=yz\) on \(\mathbb R\), show that MMD on laws with finite first moment compares only means. Give two distinct such laws with zero MMD.
\end{exercise}

\begin{exercise}[Finite feature maps and separation; proof and counterexample; medium]
\label{ex:kernel-methods:finite-feature-maps-and-separation}
Let \(\Phi:Y\to\mathbb R^d\) be measurable, with integrable norm under \(P,Q\), and let \(k(y,z)=\langle\Phi(y),\Phi(z)\rangle_{\mathbb R^d}\). Prove that
\[
    \MMD_k(P,Q)=\|\E_P\Phi(Y)-\E_Q\Phi(Z)\|_2.
\]
Then take \(Y=\mathbb R\), \(\Phi(y)=(y,y^2)\), and give two distinct probability laws with the same first two moments. On the four points \(-2,-1,1,2\), use a nonzero affine relation to construct two laws with disjoint supports and the same first two moments.
\end{exercise}

\begin{exercise}[Universality implies weak convergence control; proof sketch; hard]
\label{ex:kernel-methods:universality-implies-weak-convergence-control}
Let \(Y\) be compact metric and \(k\) continuous, with \(\Hcal_k\) uniformly dense in \(C(Y)\). Show directly that \(\MMD_k(P_n,P)\to0\) implies \(P_n\Rightarrow P\). For the forward weak-to-MMD implication on compact \(Y\), give a proof using finite sums of product functions and Stone--Weierstrass. Finally, on \(Y=\{0\}\cup\{1/n:n\geq1\}\) with the inherited Euclidean topology, use the diagonal kernel \(\mathbf 1_{\{y=z\}}\) to show why continuity cannot be dropped just because the kernel is characteristic.
\end{exercise}

\begin{exercise}[Empirical estimator; computation; medium]
\label{ex:kernel-methods:empirical-estimator}
For \(k(y,z)=yz\) on \(\mathbb R\) and observations \(Y=(0,1)\), \(Z=(1,2)\), compute \(\widehat S_{\mathrm V}\), \(\widehat S_{\mathrm{fc}}\), and \(\widehat S_{\mathrm{pair}}\). Recompute after reversing \(Z\) and explain which averages change. Which unbiased formula would still apply if a third value were added only to \(Z\)?
\end{exercise}

\begin{exercise}[MMD U-statistic unbiasedness and degeneracy; proof; hard]
\label{ex:kernel-methods:mmd-u-statistic-unbiasedness-and-degeneracy}
For equal sample sizes, define
\[
    h((y,z),(y',z'))
    =
    k(y,y')+k(z,z')-k(y,z')-k(y',z).
\]
Prove that the corresponding U-statistic is unbiased for \(\MMD_k^2(P,Q)\). Then prove that, under \(P=Q\),
\[
    \E\{h((Y,Z),(Y',Z'))\mid Y,Z\}=0.
\]
For \(k(y,y')=yy'\) and \(P=Q=\operatorname{Bernoulli}(p)\), with \(0<p<1\), compute the nonzero eigenvalue of \(T_c\) and the limit of \(N\widehat S_{\mathrm{pair}}\). What happens when \(p=0\) or \(p=1\)?
\end{exercise}

\begin{exercise}[Permutation calibration; proof; medium]
\label{ex:kernel-methods:permutation-calibration}
Assume \(Y_1,\ldots,Y_N,Z_1,\ldots,Z_N\) are i.i.d.\ under \(H_0:P=Q\). For a fixed slot rule, explain how the counts of strictly larger and tied scores determine the randomized rank under a uniform slot permutation. If all scores are equal, what are the two \(p\)-values in Proposition~\ref{prop:mmd-permutation-calibration}? What can fail if a kernel chosen using the test labels is held fixed across permutations?
\end{exercise}

\begin{exercise}[Gaussian versus linear kernels; conceptual comparison; medium]
\label{ex:kernel-methods:gaussian-versus-linear-kernels}
Let \(P,Q\) have the same mean and different finite variances on \(\mathbb R\). Explain why the linear kernel cannot distinguish them by MMD and why a Gaussian kernel with any fixed positive bandwidth has strictly positive population MMD.
\end{exercise}

\begin{exercise}[Energy-MMD algebra; medium]
\label{ex:kernel-methods:energy-mmd-algebra}
For jointly measurable negative-type \(\rho\) and laws of finite first \(\rho\)-moment, use independent draws to verify cancellation of the reference-point terms. Identify the normalization for both squared MMD and its root.
\end{exercise}

\begin{exercise}[Two-point energy distance; computation; easy]
\label{ex:kernel-methods:two-point-energy-distance}
Let \(Y=\{0,1\}\), \(\rho(0,1)=c>0\), \(P=\mathrm{Bernoulli}(p)\), and \(Q=\mathrm{Bernoulli}(q)\). Compute \(\mathcal E_\rho(P,Q)\). When is it zero? Compare the rooted and unrooted triangle inequalities along parameters \(1/4,1/2,3/4\).
\end{exercise}

\begin{exercise}[Negative type from Hilbert embeddings; proof; medium]
\label{ex:kernel-methods:negative-type-from-hilbert-embeddings}
Suppose \(\rho(y,z)=\|\Phi(y)-\Phi(z)\|_H^2\) for a map \(\Phi:Y\to H\) into a Hilbert space. Prove the negative-type inequality, and say when \(\rho\) separates points.
\end{exercise}

\begin{exercise}[Unbiased empirical energy; proof; medium]
\label{ex:kernel-methods:unbiased-empirical-energy}
For independent i.i.d.\ samples of sizes \(m,n\geq2\), derive unbiasedness of \(\widehat{\mathcal E}_{\rho,\mathrm{fc}}\) under the finite pairwise moment assumptions. In the preceding empirical estimator exercise, compute the full-cross energy directly with \(\rho(y,z)=(y-z)^2\); check whether it equals twice the paired statistic for either order of \(Z\).
\end{exercise}

\begin{exercise}[Random feature approximation; computation and interpretation; hard]
\label{ex:kernel-methods:random-feature-approximation}
For a bounded \(k\), take an independently drawn measurable feature map \(\phi:Y\to\mathbb R^D\), with \(k_D(y,z)=\langle\phi(y),\phi(z)\rangle\). Suppose \(\sup_{y,z\in S}|k_D(y,z)-k(y,z)|\le\varepsilon\) on a measurable set carrying both laws and containing the observations. Derive the mean formula and bounds for the changes in squared and rooted plug-in MMD. Does this error bound have to be added to the permutation cutoff when the actual approximate score is calibrated?
\end{exercise}

\begin{exercise}[Integrated MMD; synthesis; hard]
\label{ex:kernel-methods:integrated-mmd}
Let $X$ be finite with probability weights $\mu(x)$ and let $K,L$ be finite-state stochastic kernels. Write the integrated squared MMD as a finite weighted sum of kernel-matrix expressions.
\end{exercise}

\section{Further Reading}

\begin{furtherreading}
Read this chapter's literature in layers.

\emph{IPMs and probability metrics.} Sriperumbudur et al.\ \cite{sriperumbudur_fukumizu_lanckriet_2009_ipm} is the natural bridge between IPMs, divergences, and classification. It is best read after Chapter~\ref{chap:six-mechanisms}, because its value is clearest once witness classes and density-ratio divergences are distinguished.

\emph{RKHS and mean embeddings.} Hofmann, Scholkopf, and Smola \cite{hofmann_scholkopf_smola_2008} gives general RKHS background for machine learning. Sriperumbudur et al.\ \cite{sriperumbudur_gretton_fukumizu_scholkopf_lanckriet_2010} develops Hilbert-space embeddings as probability metrics. Muandet et al.\ \cite{muandet_fukumizu_sriperumbudur_scholkopf_2017} is the broad survey for kernel mean embeddings, including conditional embeddings and applications beyond two-sample testing.

\emph{Characteristic kernels and topology.} Sriperumbudur, Fukumizu, and Lanckriet \cite[Section~3]{sriperumbudur_fukumizu_lanckriet_2010_hilbert} compare universality and separation by signed measures. For weak metrization see \cite[Theorems~7 and~9]{simon_gabriel_barp_scholkopf_mackey_2023_metrizing_mmd}; Section~5.1 of that paper corrects Theorem~12 of \cite{simon_gabriel_scholkopf_2018}.

\emph{Testing and computation.} Gretton et al.\ \cite{gretton_borgwardt_rasch_scholkopf_smola_2012} distinguish the direct quadratic-time scores from an estimator using only disjoint pairs (Lemma~14). That estimator is a different statistic, not merely an implementation of the complete paired U-statistic. For methods that change the score, read the random-feature section above alongside \cite{sutherland_schneider_2015}, on kernel approximation error, and \cite{jitkrittum_sutherland_gretton_2016}, on test-location features.

\emph{Energy distance and negative type.} Sejdinovic et al.\ \cite{sejdinovic_sriperumbudur_gretton_fukumizu_2013} is the key source for the RKHS-energy equivalence. Lyons \cite{lyons_2013} gives the measure-theoretic negative-type perspective. Szekely et al.\ \cite{szekely_rizzo_bakirov_2007} is the entry point for distance covariance. Janson's preprint \cite{janson_2019} discusses dependence in metric and Hilbert spaces; B{\"o}ttcher et al.\ \cite{boettcher_keller_ressel_schilling_2019} develop multivariate extensions.

\end{furtherreading}

\section{Research Directions}

\begin{itemize}
    \item \textbf{Mature directions.} The basic theory of IPMs, RKHS mean embeddings, MMD testing, characteristic kernels, and energy distance is mature. Strong research contributions usually refine assumptions, topology, calibration, or computation rather than redefining the objects.
    \item \textbf{Rapidly developing directions.} Learned kernels, optimized witnesses, random feature approximations, scalable two-sample testing, and model criticism remain active because they expose a central tension: the most expressive witness class may not be the easiest one to calibrate or compute.
    \item \textbf{Decentralized and federated directions.} With a common feature map and prescribed client weights, weighted feature means can recover the mean of the pooled law. Weighted local squared discrepancies generally target a different quantity. Summaries can reduce communication without guaranteeing privacy or retaining the information needed for calibration.
    \item \textbf{Speculative directions.} Kernel discrepancies may be useful for evaluating generative models, synthetic data, language-model outputs, or multimodal systems across tasks and populations. These applications require careful choice of feature space; a characteristic kernel on raw objects is not automatically meaningful for semantic or decision-relevant differences.
\end{itemize}

\section{What to Remember}

IPMs compare probability laws by testing them against functions. MMD is the RKHS unit-ball IPM on the stated mean domain and is a metric exactly when the embedding is injective there. The unrooted energy functional equals twice squared MMD for a measurable generating kernel under the first-\(\rho\)-moment condition. Its root is a metric on a class with strong negative type. With strongly measurable, square-integrable row means, the integrated squared MMD is the square of a Hilbert-valued \(L^2\) discrepancy.

%% file: chapters/chapter_07_optimal_transport.tex
\chapter[Optimal Transport]{Couplings, Transport Geometry, and Regularization}
\label{chap:optimal-transport}

\section{Purpose of the Chapter}

This chapter presents optimal transport as the coupling branch of the taxonomy. We explain why couplings are powerful, why moment assumptions matter, why exact transport can be statistically and computationally difficult, and why regularized and sliced variants are common in modern statistics and machine learning.

The guiding idea is:
\[
    \text{compare laws}
    \quad\Longrightarrow\quad
    \text{compare all joint ways of matching their mass}.
\]
This differs from IPMs and MMD. IPMs choose witnesses and compare expectations. OT chooses a joint distribution with fixed marginals and minimizes transport cost.

\begin{remark}[See also]
Chapter~\ref{chap:six-mechanisms} introduced couplings as one of the six mechanisms. Chapter~\ref{chap:ipm-rkhs-mmd-energy} developed the witness/Hilbert branch. The viewpoints overlap at \(W_1\): a coupling describes how to move mass, whereas a Lipschitz witness certifies a lower bound on the cost.
\end{remark}

\section{Couplings}

\begin{definition}[Coupling]
Let \(\alpha\) and \(\beta\) be probability laws on possibly different measurable spaces \((X,\mathcal A)\) and \((Y,\mathcal B)\). A coupling is a probability law \(\pi\) on \((X\times Y,\mathcal A\otimes\mathcal B)\) such that
\[
    \pi(A\times Y)=\alpha(A),
    \qquad
    \pi(X\times B)=\beta(B)
\]
for \(A\in\mathcal A\) and \(B\in\mathcal B\). Denote the set of couplings by \(\Pi(\alpha,\beta)\). On Polish spaces we use the Borel sigma-fields; the product Borel sigma-field agrees with the product of the Borel sigma-fields.
\end{definition}

A coupling is a probabilistic matching. The product law \(\alpha\otimes\beta\) is always a coupling, but it imposes independence. Other plans can pair mass differently, and a plan may split mass: a point mass cannot be sent to a nontrivial mixture by a deterministic map.

\begin{example}[Finite coupling table]
Suppose $Y=\{1,2\}$, $P=(p,1-p)$, and $Q=(q,1-q)$. A coupling is a nonnegative $2\times2$ matrix
\[
    \pi=
    \begin{pmatrix}
    \pi_{11} & \pi_{12}\\
    \pi_{21} & \pi_{22}
    \end{pmatrix}
\]
whose row sums are $P$ and whose column sums are $Q$. The transport problem is a linear program over this transportation polytope.
\end{example}

\section{Wasserstein Distances}

\begin{definition}[Wasserstein distance]
Let \((Y,d)\) be a Polish metric space, \(1\le p<\infty\), and let \(P\) be a Borel probability law. It has finite \(p\)-th moment if
\[
    \int d(y,y_0)^p\,P(dy)<\infty
\]
for some and hence every $y_0\in Y$. Let $\Pcal_p(Y)$ be the class of such laws. For $P,Q\in\Pcal_p(Y)$,
\[
    W_p(P,Q)
    =
    \left(
        \inf_{\pi\in\Pi(P,Q)}
        \int d(y,z)^p\,\pi(dy,dz)
    \right)^{1/p}.
\]
\end{definition}

The finite-moment condition makes the cost finite for \emph{every} coupling: use \(d(y,z)\le d(y,y_0)+d(z,y_0)\) and the two marginal moments. Outside this domain the same formula can be infinite; for example, a coupling with \(\delta_{y_0}\) in one coordinate has no freedom to reduce the radial moment of the other law. The displayed definition does not include \(p=\infty\).

\begin{counterexample}[Weak convergence does not control tails]
Let $P_n=(1-1/n)\delta_0+(1/n)\delta_n$ on $\mathbb R$. Then $P_n$ converges weakly to $\delta_0$, but
\[
    W_1(P_n,\delta_0)=1
\]
for every $n$. Weak convergence sees the escaping mass vanish; Wasserstein distance also sees how far it travels.
\end{counterexample}

\section{Why the Triangle Inequality Uses Gluing}

The triangle inequality for \(W_p\) needs two couplings to live on a common triple. Independent draws from the two plans would generally give two different middle coordinates.

\begin{lemma}[Gluing through a common marginal]
\label{lem:transport-gluing}
Let \(Y_1,Y_2,Y_3\) be Polish spaces with Borel probability laws \(P_1,P_2,P_3\). Given \(\pi_{12}\in\Pi(P_1,P_2)\) and \(\pi_{23}\in\Pi(P_2,P_3)\), there is a probability law \(\gamma\) on \(Y_1\times Y_2\times Y_3\) with those two pair marginals.
\end{lemma}

\begin{proof}
The regular conditional probability theorem from
Section~\ref{sec:conditional-law-conventions} lets us write
\[
    \pi_{12}(dx,dy)=A(y,dx)P_2(dy),\qquad
    \pi_{23}(dy,dz)=P_2(dy)B(y,dz).
\]
Use the conditional product \(\gamma(dx,dy,dz)=A(y,dx)P_2(dy)B(y,dz)\). This is the measure obtained by drawing \(y\) and then drawing the two outer coordinates independently conditional on \(y\). Integrating out \(z\) or \(x\) gives the desired marginals because the kernels are probability kernels. This is the gluing construction in \cite[Chapter~1]{villani_2009_optimal_transport}; it uses disintegration, not a common dominating density.
\end{proof}

\begin{theorem}[Optimal plans and the Wasserstein metric]
\label{thm:transport-wp-metric}
Let \((Y,d)\) be Polish and \(1\le p<\infty\). For \(P,Q\in\Pcal_p(Y)\) an optimal plan exists, and \(W_p\) is a metric on \(\Pcal_p(Y)\).
\end{theorem}

\begin{proof}
For any \(\varepsilon>0\), choose compact sets \(C,D\subseteq Y\) whose complements have \(P\)- and \(Q\)-mass at most \(\varepsilon/2\), respectively. Every coupling gives mass at least \(1-\varepsilon\) to \(C\times D\). Thus \(\Pi(P,Q)\) is tight. Projections preserve weak convergence, so the fixed-marginal constraints are weakly closed. Prokhorov's theorem gives a weakly convergent subsequence of a minimizing sequence, and Portmanteau for the nonnegative continuous cost \(d^p\) makes its limit optimal. This is the direct-method argument for this cost; see \cite[Theorem~4.1]{villani_2009_optimal_transport} for the more general existence theorem.

Nonnegativity and symmetry follow from the cost and the swap of coordinates. A diagonal coupling has cost zero when \(P=Q\). Conversely, an optimal plan of cost zero satisfies \(d(y,z)=0\) almost surely, so its marginals coincide.

For \(P,Q,R\in\Pcal_p(Y)\), glue optimal plans for \((P,Q)\) and \((Q,R)\) by Lemma~\ref{lem:transport-gluing}. Under the resulting triple law, let \(U,V,W\) be its coordinates. Its outer pair couples \(P,R\), so the triangle inequality of \(d\) and Minkowski give
\[
    W_p(P,R)\le\|d(U,W)\|_{L^p}
    \le\|d(U,V)\|_{L^p}+\|d(V,W)\|_{L^p}
    =W_p(P,Q)+W_p(Q,R).
\]
\end{proof}

\begin{remark}
This proof explains why coupling structure is not incidental. Any attempt to generalize Wasserstein-style kernel comparison must identify whether the argument needs gluing or only needs an abstract triangle inequality.
\end{remark}

\section[Duality and the Special Role of W1]{Duality and the Special Role of \(W_1\)}

Optimal transport is defined by a minimization over couplings, but it also has a dual description in terms of potentials. This is one of the main reasons OT connects geometry, convex analysis, algorithms, and statistics.

\begin{theorem}[Finite Kantorovich duality]
\label{thm:finite-kantorovich-duality}
Let $a\in\Delta_n$, $b\in\Delta_m$, and let $C\in\mathbb R^{n\times m}$ be a cost matrix. Define
\[
    U(a,b)
    =
    \{\Pi\in\mathbb R_+^{n\times m}:\Pi \mathbf 1_m=a,\ \Pi^\top\mathbf 1_n=b\}.
\]
Then
\[
    \min_{\Pi\in U(a,b)}
    \sum_{i=1}^n\sum_{j=1}^m C_{ij}\Pi_{ij}
    =
    \max_{\substack{u\in\mathbb R^n,\ v\in\mathbb R^m\\ u_i+v_j\leq C_{ij}}}
    \left\{
        \sum_{i=1}^n a_i u_i+\sum_{j=1}^m b_j v_j
    \right\}.
\]
\end{theorem}

\begin{proof}
Weak duality is the calculation
\[
    \sum_{i,j} C_{ij}\Pi_{ij}
    \geq
    \sum_{i,j}(u_i+v_j)\Pi_{ij}
    =
    \sum_i a_i u_i+\sum_j b_j v_j
\]
for every feasible primal coupling $\Pi$ and every feasible dual pair $(u,v)$. Equality of the optimum values is finite-dimensional linear-programming duality. Equivalently, introduce Lagrange multipliers $u$ and $v$ for the row and column constraints; minimizing the Lagrangian over $\Pi\geq0$ forces the inequalities $u_i+v_j\leq C_{ij}$. This is the discrete duality statement in Peyre and Cuturi \cite[Prop.~2.4]{peyre_cuturi_2019}.
\end{proof}

The same idea has an infinite-dimensional version. A clean version is available when the spaces are compact and the cost is continuous.

\paragraph{Lifting a finite plan.}
For finite measurable partitions \((A_i)_i\) of \(X\) and \((B_j)_j\) of \(Y\), a coupling projects to the matrix of masses on \(A_i\times B_j\). Conversely, let \(M\) be any feasible matrix with row masses \(\alpha(A_i)\) and column masses \(\beta(B_j)\). For each \(M_{ij}>0\) let \(\alpha_i=\alpha(\cdot\cap A_i)/\alpha(A_i)\) and \(\beta_j=\beta(\cdot\cap B_j)/\beta(B_j)\). Then
\begin{equation}
\label{eq:ot-finite-cell-lift}
    \pi=\sum_{i,j:\,M_{ij}>0} M_{ij}(\alpha_i\otimes\beta_j)
\end{equation}
is a coupling of \(\alpha,\beta\). Summing over columns gives the first marginal \(\alpha\), and summing over rows gives \(\beta\). Zero-mass cells have zero entries and are never normalized.

\begin{theorem}[Compact Kantorovich duality for continuous costs]
\label{thm:compact-kantorovich-duality}
Let $X$ and $Y$ be compact metric spaces, let $\alpha\in\mathcal P(X)$ and $\beta\in\mathcal P(Y)$, and let $c:X\times Y\to\mathbb R$ be continuous. Then
\[
    \min_{\pi\in\Pi(\alpha,\beta)}\int_{X\times Y}c(x,y)\,\pi(dx,dy)
    =
    \max_{\substack{\varphi\in C(X),\ \psi\in C(Y)\\
    \varphi(x)+\psi(y)\leq c(x,y)}}
    \left\{
        \int_X \varphi\,d\alpha+\int_Y \psi\,d\beta
    \right\}.
\]
The functions $\varphi$ and $\psi$ are called Kantorovich potentials.
\end{theorem}

\begin{proof}
\emph{Weak duality and primal attainment.} Integrating feasibility against any coupling gives \(\alpha\varphi+\beta\psi\leq\int c\,d\pi\), so the primal value \(V\) is at least the dual supremum. Compactness of \(X\times Y\) and closedness of the marginal constraints give a weakly compact coupling set. The continuous objective attains its minimum. This does not yet give equality with the dual.

\emph{Finite approximation.} Choose finite Borel partitions with representatives \(x_i,y_j\) within distance \(\delta\) of every point in their respective cells. Such partitions exist by compactness, using finite nets and assigning ties by index. On \(A_i\times B_j\), \(|c(x,y)-c(x_i,y_j)|\leq\omega_\delta\), where \(\omega_\delta\to0\) by uniform continuity. Let \(V_\delta\) be the finite transport value with matrix \(c(x_i,y_j)\) and masses \(\alpha(A_i),\beta(B_j)\). Projecting any coupling changes its objective by at most \(\omega_\delta\), and lifting a finite optimal plan by \eqref{eq:ot-finite-cell-lift} changes its objective by at most the same amount. Therefore \(|V_\delta-V|\leq\omega_\delta\).

\emph{Continuous potentials and attainment.} Finite optimal potentials \(u_i,v_j\) exist by Theorem~\ref{thm:finite-kantorovich-duality}. Put \(\varphi_0=u_i\) on \(A_i\) and \(\psi_0=v_j-\omega_\delta\) on \(B_j\). The pair is feasible and has value \(V_\delta-\omega_\delta\). Replace the first and then the second potential by
\[
    \varphi_1(x)=\inf_{y\in Y}\{c(x,y)-\psi_0(y)\},\qquad
    \psi_1(y)=\inf_{x\in X}\{c(x,y)-\varphi_1(x)\}.
\]
Each replacement increases the potential and preserves feasibility. Each new potential is continuous: its change in its own coordinate is bounded by the uniform modulus of \(c\) in that coordinate, regardless of the other potential. The dual supremum is therefore at least \(V_\delta-\omega_\delta\geq V-2\omega_\delta\); taking \(\delta\downarrow0\) proves equality.

The transformed potentials along a sequence \(\delta\downarrow0\) are equicontinuous. Shift constants between them to make \(\varphi_1(x_0)=0\) at one fixed point. The first family is then uniformly bounded by the oscillation of \(c\) in \(x\). The second is uniformly bounded since it remains the infimum transform of the normalized first potential and \(c\) is bounded. Arzel\`a--Ascoli gives a subsequence converging uniformly in both coordinates. The limit is feasible and attains \(V\). See \cite[Proposition~2.5]{peyre_cuturi_2019} for the continuous dual formula; the proof here uses finite linear-programming duality and the two transformations above.
\end{proof}

In this compact setting a feasible plan and feasible potentials are optimal together exactly when \(c=\varphi+\psi\) almost surely under the plan: the primal--dual gap is the integral of their nonnegative slack.

\begin{example}[A dual certificate for a translated interval]
Take the uniform laws on \(X=[0,1]\) and \(Y=[1,2]\), and cost \(c(x,y)=(y-x)^2\). The plan \(y=x+1\) has cost \(1\). The potentials \(\varphi(x)=-2x\), \(\psi(y)=2y-1\) satisfy \(\varphi(x)+\psi(y)\le c(x,y)\), because the slack is \((y-x-1)^2\). It vanishes on the proposed plan, proving optimality without searching over plans.
\end{example}

For $c=d$ on a metric space, the dual collapses to a single class of Lipschitz witnesses.

\begin{theorem}[Kantorovich-Rubinstein theorem]
\label{thm:kantorovich-rubinstein}
Let \((Y,d)\) be a separable metric space, not necessarily compact or complete, and let \(P,Q\) be Borel probability laws with finite first moments. Use the same coupling infimum for \(W_1\). Then
\[
    W_1(P,Q)
    =
    \sup_{\operatorname{Lip}(f)\leq1}
    \left|
        \int_Y f\,dP-\int_Y f\,dQ
    \right|,
\]
where the supremum may be taken over real-valued $1$-Lipschitz functions satisfying $f(y_0)=0$ for any fixed base point $y_0$.
\end{theorem}

\begin{proof}
Subtracting \(f(y_0)\) preserves the integral difference and gives \(|f(y)|\le d(y,y_0)\), so the integrals are finite. For any coupling and such a witness,
\[
    \int f\,dP-\int f\,dQ
    =
    \int_{Y\times Y}(f(y)-f(z))\,\pi(dy,dz)
    \leq
    \int d(y,z)\,\pi(dy,dz).
\]
Taking the infimum over $\pi$ gives one inequality, and applying the same argument to $-f$ gives the absolute-value form.

For the reverse inequality, first work on a finite metric space \(S\). From finite Kantorovich duality, take optimal potentials \(u,v\) with \(u(s)+v(t)\le d(s,t)\) and set
\[
    h(s)=\min_{t\in S}\{d(s,t)-v(t)\}.
\]
The triangle inequality shows \(h\) is \(1\)-Lipschitz. Feasibility gives \(h\ge u\), and choosing \(t=s\) gives \(-h\ge v\). Thus the witness value \(Ph-Qh\) is at least the finite dual value. Weak duality gives equality.

For general \(Y\), take increasing finite sets \(S_j\) from a countable dense set starting at \(y_0\), with union dense in \(Y\). Let \(q_j(y)\) be a nearest point in \(S_j\), with ties resolved by index so that \(q_j\) is Borel. Write \(P_j=(q_j)_\#P\), \(Q_j=(q_j)_\#Q\), and
\[
    e_j=\int d(y,q_j(y))\,(P+Q)(dy).
\]
The integrand tends to zero and is bounded by \(d(y,y_0)\), so \(e_j\to0\). Pushing an original coupling forward or lifting a finite coupling by \eqref{eq:ot-finite-cell-lift} changes its cost by at most \(e_j\): pointwise, the change in distance is at most the sum of the two displacements to representatives, whose integrals are fixed by the marginals. Taking infima shows \(|W_1(P,Q)-W_1(P_j,Q_j)|\le e_j\).

Extend the finite optimal witness \(h_j\) to \(Y\) by
\[
    f_j(y)=\min_{s\in S_j}\{h_j(s)+d(y,s)\}.
\]
This is \(1\)-Lipschitz by the triangle inequality and equals \(h_j\) on \(S_j\) by the Lipschitz bound there. Subtract a constant to normalize if needed; this does not change a difference of expectations. Replacing the two quantized laws with their original laws costs at most \(e_j\) in witness value, hence \(P f_j-Q f_j\ge W_1(P,Q)-2e_j\). Let \(j\to\infty\). This proof uses neither compactness of the whole space nor existence of an optimum there. For the classical formula on Polish spaces see \cite[Particular Case~5.16]{villani_2009_optimal_transport} and \cite[Section~2.3]{panaretos_zemel_2019}.
\end{proof}

\begin{example}[Two-point space]
Let \(Y=\{0,1\}\) with \(d(0,1)=1\), and let \(P=(a,1-a)\) and \(Q=(b,1-b)\). Every \(1\)-Lipschitz function satisfies \(|f(0)-f(1)|\leq1\), so
\[
    \int f\,dP-\int f\,dQ
    =
    (a-b)\{f(0)-f(1)\}.
\]
The supremum is therefore \(|a-b|\). Thus on this two-point metric space,
\[
    W_1(P,Q)=|a-b|=\TV(P,Q).
\]
More generally, on any countable space with the normalized discrete metric \(d(y,z)=\mathbf 1_{\{y\ne z\}}\), the powered cost is the mismatch probability for every exponent. The maximal-coupling formula in Theorem~\ref{thm:tv-maximal-coupling} thus gives \(W_p^p(P,Q)=\TV(P,Q)\). In particular, the two-point formula is \(W_p(P,Q)=|a-b|^{1/p}\). Extending this rooted formula to \(0<p<1\) would violate the triangle inequality: the \(0\)-to-\(1\) endpoint cost in the probability parameter is one, while the two legs through \(1/2\) sum to \(2(1/2)^{1/p}<1\). This does not rule out using \(d^p\) as a different ground metric when \(0<p<1\).
\end{example}

The theorem represents \(W_1\) as an IPM over the \(1\)-Lipschitz witnesses. For the sum norm \(\|f\|_{\mathrm{BL}}=\|f\|_\infty+\operatorname{Lip}(f)\) of Definition~\ref{def:bounded-lipschitz}, \(d_{\mathrm{BL}}\le W_1\) by inclusion. If \(d\) has finite diameter \(D\), center each \(1\)-Lipschitz witness at the midpoint of its range so that its sup norm is at most \(D/2\); dividing then gives \(W_1\le (1+D/2)d_{\mathrm{BL}}\). On bounded Polish metric spaces the two metrics therefore give the same weak topology. The escaping-mass example shows why the upper comparison cannot hold globally on an unbounded space.

\begin{warning}[Do not overgeneralize the dual formula]
Kantorovich duality for cost \(d^p\) concerns \(W_p^p\), before taking a root; for the general Polish-space dual see \cite[Theorem~5.10]{villani_2009_optimal_transport}. For \(p>1\), \(W_p\) cannot be a fixed-witness IPM on all laws even on two points. For \(P_t=(1-t)\delta_0+t\delta_1\), an IPM satisfies \(\gamma_{\Fcal}(P_t,\delta_0)=t\gamma_{\Fcal}(\delta_1,\delta_0)\), since the signed difference scales by \(t\). But \(W_p(P_t,\delta_0)=t^{1/p}\) on the unit two-point space. The primal problem remains essential when the object of interest is the plan rather than only its value.
\end{warning}

\section{Topology and Empirical Behavior}

By Theorem~\ref{thm:wasserstein-topology}, on a Polish metric space and for \(1\le p<\infty\), \(W_p(P_n,P)\to0\) on \(\Pcal_p(Y)\) holds exactly when \(P_n\Rightarrow P\) and \(P_n[d(\cdot,y_0)^p]\to P[d(\cdot,y_0)^p]\) at a fixed base point \(y_0\). Under weak convergence the choice of base point does not affect this condition. On bounded Polish metric spaces weak convergence alone suffices, since the radial test function is then bounded and continuous.

For the empirical law \(\widehat P_n\) of i.i.d.\ draws from \(P\), keep \(\E W_p^p(\widehat P_n,P)\) distinct from \(\E W_p(\widehat P_n,P)\). For example, the Euclidean moment bounds of \cite[Theorem~1]{fournier_guillin_2015} (for \(p\ge1\) here) apply to the powered cost. An upper bound for \(\E W_p\) follows by taking the \(p\)-th root, by Jensen's inequality; the two rates are not interchangeable. Compact-space rates can depend on the geometry of the law as quantified in \cite{weed_bach_2019}; see also \cite[Section~3]{panaretos_zemel_2019}. Chapter~\ref{chap:estimation-computation} treats rates and testing separately. Changing the score to MMD changes the estimand; a faster MMD estimation rate is not a faster estimator for Wasserstein distance.

\begin{warning}[Geometry versus estimation]
Wasserstein distance gives meaningful geometry, but empirical estimation of that geometry can be expensive. A good discrepancy for modeling is not automatically a good statistic at small sample size.
\end{warning}

\section{Barycenters}
\label{sec:wasserstein-barycenters}

\begin{definition}[Fr\'echet and Wasserstein barycenters]
Let \((\mathcal M,\rho)\) be a metric space, let \(z_1,\ldots,z_m\in\mathcal M\), let \(1\le p<\infty\), and let \(\lambda_i\geq0\) with \(\sum_i\lambda_i=1\). A Fr\'echet \(p\)-barycenter of the points \(z_1,\ldots,z_m\) is a minimizer, if there is one, of
\[
    z\mapsto \sum_{i=1}^m \lambda_i \rho(z,z_i)^p .
\]
For a Polish ground space \(Y\), take \(\mathcal M=\Pcal_p(Y)\) and \(\rho=W_p\). A Wasserstein \(p\)-barycenter of \(P_1,\ldots,P_m\in\Pcal_p(Y)\) is a law \(R\in\Pcal_p(Y)\) minimizing
\[
    \mathcal F(R)
    =
    \sum_{i=1}^m \lambda_i W_p^p(R,P_i).
\]
\end{definition}

The support of the finite mixture \(\sum_i\lambda_i P_i\) is the union of the supports of the positive-weight components. When the laws have densities, the mixture density need not retain all their modes. A barycenter can instead put mass at new locations, because its objective measures the cost of reaching each component by transport. This distinction motivates the distribution-aggregation examples of \cite{agueh_carlier_2011,cuturi_doucet_2014}.

\begin{theorem}[Existence on compact ground spaces]
\label{thm:barycenter-compact-existence}
Let \((Y,d)\) be a compact metric space, \(1\le p<\infty\), and \(P_1,\ldots,P_m\in\Pcal(Y)\). Fix weights \(\lambda_i\ge0\) with \(\sum_i\lambda_i=1\). Then the Wasserstein barycenter problem
\[
    \inf_{R\in\mathcal P(Y)}
    \sum_{i=1}^m \lambda_i W_p^p(R,P_i)
\]
has at least one minimizer.
\end{theorem}

\begin{proof}
Since \(Y\) is compact metric, Prokhorov's theorem makes \(\Pcal(Y)\) compact for weak convergence. Corollary~\ref{cor:bounded-metric-wasserstein} says that \(W_p\) metrizes this topology here. The reverse triangle inequality makes \(R\mapsto W_p(R,P_i)\) continuous; taking the \(p\)-th power and a finite weighted sum preserves continuity. Thus \(\mathcal F\) attains its minimum.
\end{proof}

\begin{remark}[Beyond compact spaces]
The compact theorem proves existence, not uniqueness. On \(\mathbb R^d\), Theorem~\ref{thm:barycenter-multimarginal} below handles quadratic existence under finite second moments. Agueh and Carlier \cite[Sections~3--5]{agueh_carlier_2011} give uniqueness and regularity under further hypotheses. For quantitative stability under perturbing the input laws, see \cite[Theorem~1.5 in arXiv:2209.10217v3]{carlier_delalande_merigot_2022}; those estimates have additional assumptions and are not a consequence of compactness alone.
\end{remark}

\begin{example}[Barycenter versus mixture]
On the real line with squared Euclidean cost, the Wasserstein barycenter of two point masses $\delta_0$ and $\delta_2$ with equal weights is $\delta_1$. The ordinary mixture is
\[
    \frac12\delta_0+\frac12\delta_2.
\]
Thus the barycenter moves mass to an average location, while the mixture keeps both original locations. This is the simplest example of displacement averaging.
\end{example}

\begin{example}[Dirac inputs]
Let \(y_1,\ldots,y_m\in\mathbb R^d\), let \(P_i=\delta_{y_i}\), and take \(p=2\). For any \(R\in\mathcal P_2(\mathbb R^d)\),
\[
    \sum_{i=1}^m \lambda_i W_2^2(R,\delta_{y_i})
    =
    \int_{\mathbb R^d}\sum_{i=1}^m \lambda_i |z-y_i|^2\,R(dz).
\]
The integrand is minimized at
\[
    \bar y=\sum_{i=1}^m \lambda_i y_i,
\]
so the unique barycenter is \(\delta_{\bar y}\). This is the literal sense in which \(W_2\)-barycenters extend Euclidean weighted averages.
\end{example}

\begin{counterexample}[Nonuniqueness for \(W_1\)]
Let \(P_1=\delta_0\) and \(P_2=\delta_2\) on \(\mathbb R\), with equal weights and \(p=1\). If \(R\) is any probability law supported on \([0,2]\), then
\[
    \frac12 W_1(R,\delta_0)+\frac12 W_1(R,\delta_2)
    =
    \frac12\int |x|\,R(dx)+\frac12\int |x-2|\,R(dx)
    =
    1.
\]
No smaller value is possible because \(|x|+|x-2|\geq2\), with equality exactly on \([0,2]\). Thus the minimizers are precisely the laws carried by \([0,2]\). Strict quadratic cost does not ensure uniqueness for general input laws either, as the multi-marginal example below shows.
\end{counterexample}

\subsection{Fixed Sites, Candidate Selection, and Moving Sites}

\begin{proposition}[Finite fixed-site formulation]
\label{prop:fixed-support-barycenter}
On a Polish metric space \((Y,d)\), fix distinct sites \(X=\{x_1,\ldots,x_n\}\subset Y\), with \(1\le p<\infty\) and the weights \(\lambda_i\) as above. For each \(i\), let
\[
    P_i=\sum_{j=1}^{m_i} b_{ij}\delta_{y_{ij}},
    \qquad
    b_i\in\Delta_{m_i},
\]
and define \(C^i_{\ell j}=d(x_\ell,y_{ij})^p\). A barycenter constrained to be supported on \(X\) has weights \(a\in\Delta_n\) solving
\[
    \min_{a\in\Delta_n}
    \sum_{i=1}^m \lambda_i
    \min_{T^i\in U(a,b_i)}
    \langle C^i,T^i\rangle .
\]
The objective is convex in \(a\), and a minimum is attained. The sites are allowed locations, not a requirement that every \(a_\ell\) be positive.
\end{proposition}

\begin{proof}
For fixed \(i\), the finite Kantorovich duality theorem gives
\[
    \min_{T^i\in U(a,b_i)}\langle C^i,T^i\rangle
    =
    \max_{\substack{u\in\mathbb R^n,\ v\in\mathbb R^{m_i}\\
    u_\ell+v_j\leq C^i_{\ell j}}}
    \left\{
        u^\top a+v^\top b_i
    \right\}.
\]
The feasible dual set is independent of \(a\), so the value is a supremum of affine functions of \(a\), hence convex. Nonnegative \(\lambda_i\) preserve convexity. For attainment, minimize the joint linear objective in \(a,T^1,\ldots,T^m\). Its feasible set is nonempty (use product couplings), closed by the row and column constraints, and bounded since the arrays are nonnegative with mass one. The attained joint optimum is an optimum of the original problem. This argument also covers boundary weights \(a_\ell=0\); compare \cite[Section~4.1, Proposition~1]{cuturi_doucet_2014}.
\end{proof}

\paragraph{Selection from a finite dictionary.}
The sites can be known while the selected subset is not. To allow arbitrary weights on at most \(k\) of the prescribed sites, add binary variables \(\eta_\ell\) with \(a_\ell\leq\eta_\ell\) and \(\sum_\ell\eta_\ell\leq k\). To require exactly \(k\) equally weighted sites, instead impose \(a_\ell=\eta_\ell/k\) and \(\sum_\ell\eta_\ell=k\), with \(1\le k\le n\). Each is a mixed-integer linear formulation, not the fixed-site LP with free weights. Relaxing the binary constraints changes the feasible set.

\paragraph{Continuous site locations.}
For discrete input laws on \(\mathbb R^d\), a different restriction is to optimize at most \(k\) atoms over all locations. Using \(k\) labelled slots (possibly repeated or given zero weight), the problem is
\[
    \min_{\substack{a\in\Delta_k,\ x_1,\ldots,x_k\in\mathbb R^d\\
    T^i\in U(a,b_i)}}
    \sum_{i=1}^m \lambda_i
    \sum_{\ell=1}^k\sum_{j=1}^{m_i}
    |x_\ell-y_{ij}|^p T^i_{\ell j}.
\]
One may restrict the sites to the compact convex hull of the input sites: Euclidean projection onto the hull fixes every input site and does not increase any distance to it. The continuous objective on this hull and the compact set of feasible weights and plans therefore attains a minimum.

Even the transport value after optimizing the plans can be nonconvex in the labelled location vector. For \(p=2\), take identical inputs \((\delta_{-1}+\delta_1)/2\) and fix two weights \(1/2,1/2\). The two site vectors \((-1,1)\) and \((1,-1)\) have zero cost. Their coordinate midpoint \((0,0)\) produces \(\delta_0\) and has cost one. This is nonconvexity in the site coordinates, not a failure of convexity under mixtures of the output laws. Cuturi and Doucet \cite[Section~4.4 and Algorithm~2]{cuturi_doucet_2014} treat moving locations by iterative updates; a computed iterate does not by itself certify a global minimum.

\begin{example}[What the federated algorithms select]
Lin and Ruszczy\'nski call their formulation ``free support'' because the chosen sites are unknown, but they select exactly \(k\) sites from a prescribed finite dictionary and give each selected site mass \(1/k\). The journal model appears in \cite[Equations~(7)--(12)]{lin_ruszczynski_2025_federated_barycenter}; the workshop model uses the same support restriction \cite[Sections~2--3]{lin_ruszczynski_2025_mlxor_barycenter}. Neither formulation optimizes continuous site coordinates.

In the journal paper the Lagrangian dual gives the value of the linear relaxation \cite[Section~3, after Eq.~(21)]{lin_ruszczynski_2025_federated_barycenter}. This can be strictly smaller than the binary optimum at the prescribed \(k\). Indeed, relaxing \(\eta_\ell\in\{0,1\}\) amounts to imposing \(0\leq a_\ell\leq1/k\) and \(\sum_\ell a_\ell=1\), not a cardinality bound. For one input uniform on three sites of the unit discrete metric and \(k=2\), the relaxed optimum is zero at the input law itself, but every binary selection has powered cost \(1/3\) by the mismatch formula. A dual value alone need not certify an exact binary solution.

In the workshop's Algorithm~1, each client sends one score per candidate site and receives the selection vector. Local samples, per-sample costs, and local dual variables are not sent in that step. The communication volume depends on the number of candidates, precision, and rounds; a smaller transcript is not automatic. Keeping raw data local is a property of the messages, not a differential privacy guarantee or a bound on what can be inferred from the transcript.
\end{example}

\subsection{Quadratic Multi-Marginal Transport}

\begin{theorem}[Quadratic multi-marginal characterization]
\label{thm:barycenter-multimarginal}
Let \(P_1,\ldots,P_m\in\Pcal_2(\mathbb R^d)\) and let \(\lambda_i>0\), with \(\sum_i\lambda_i=1\). Define
\[
    B(y_1,\ldots,y_m)=\sum_{i=1}^m \lambda_i y_i.
\]
Then
\[
    \min_{R\in\Pcal_2(\mathbb R^d)}
    \sum_{i=1}^m \lambda_i W_2^2(R,P_i)
    =
    \min_{\gamma\in\Pi(P_1,\ldots,P_m)}
    \int
    \sum_{i=1}^m \lambda_i |B(y_1,\ldots,y_m)-y_i|^2
    \,\gamma(dy_1\cdots dy_m).
\]
Here \(\Pi(P_1,\ldots,P_m)\) consists of joint laws with the indicated one-coordinate marginals. Both minima are attained. The barycenters are exactly the laws \(B_\#\gamma^\star\) obtained from optimal multi-marginal plans. No uniqueness is asserted.
\end{theorem}

\begin{proof}
The key identity is the weighted variance decomposition
\[
    \sum_{i=1}^m\lambda_i |z-y_i|^2
    =
    |z-B(y_1,\ldots,y_m)|^2
    +
    \sum_{i=1}^m\lambda_i |B(y_1,\ldots,y_m)-y_i|^2 .
\]
Denote the last sum by \(c(y_1,\ldots,y_m)\). Taking \(z=0\) in the identity gives \(0\le c(y_1,\ldots,y_m)\le\sum_i\lambda_i |y_i|^2\), so every feasible plan has finite cost. The joint-law set is tight: choose compact sets with total omitted marginal mass at most \(\varepsilon\); their product then has mass at least \(1-\varepsilon\) under every joint law. The constraints are weakly closed. Since \(c\) is continuous and nonnegative, Prokhorov's theorem and Portmanteau yield an optimal \(\gamma^\star\). Write \(V\) for its cost.

For any \(R\in\Pcal_2(\mathbb R^d)\), choose optimal plans from \(R\) to each \(P_i\) by Theorem~\ref{thm:transport-wp-metric}. Disintegrate them over \(R\) and take the product of the conditional laws of the \(Y_i\) given \(Z\sim R\), as in Lemma~\ref{lem:transport-gluing}. If \(\gamma\) is the marginal law of \((Y_1,\ldots,Y_m)\), then
\[
    \mathcal F(R)
    =\E|Z-B(Y_1,\ldots,Y_m)|^2+\int c\,d\gamma
    \ge V .
\]
In the other direction, \(B_\#\gamma^\star\) has a finite second moment by Jensen's inequality. Pair \(B(Y_1,\ldots,Y_m)\) with each \(Y_i\) under \(\gamma^\star\) to see that \(\mathcal F(B_\#\gamma^\star)\le V\). This proves equality and barycenter attainment. If \(R\) is any barycenter, equality in the above decomposition forces \(Z=B(Y_1,\ldots,Y_m)\) almost surely and \(\int c\,d\gamma=V\). Thus \(R=B_\#\gamma\) for an optimal \(\gamma\).

Agueh and Carlier \cite[Section~4 and Proposition~4.2]{agueh_carlier_2011} relate quadratic barycenters to multi-marginal optimal transport in their regularity setting. The argument here gives the finite-second-moment statement without using their transport-map or uniqueness hypotheses.
\end{proof}

\begin{counterexample}[Quadratic barycenters need not be unique]
In \(\mathbb R^2\), let \(P_1\) be uniform on \(\{(-1,0),(1,0)\}\), \(P_2\) uniform on \(\{(0,-1),(0,1)\}\), and take equal weights. Every pair of input points has squared distance two. The multi-marginal cost at their midpoint is \(\tfrac14|y_1-y_2|^2=\tfrac12\) for every tuple, so every coupling is optimal. Matching like signs gives a barycenter supported on \(\{(-1/2,-1/2),(1/2,1/2)\}\); matching opposite signs gives a barycenter supported on \(\{(-1/2,1/2),(1/2,-1/2)\}\).
\end{counterexample}

\section{Entropic Regularization}

In discrete OT, exact transport is a linear program over the transportation polytope. Entropic regularization replaces this linear objective by a strictly convex objective. This changes the optimization problem, but the change exposes a scaling structure that is the basis of Sinkhorn algorithms.

\begin{definition}[Finite entropic optimal transport]
\label{def:finite-entropic-ot}
Let $a\in\Delta_n$ and $b\in\Delta_m$ have strictly positive entries, let $C\in\mathbb R^{n\times m}$ be a finite cost matrix, and let $\varepsilon>0$. The entropic OT value is
\[
    \operatorname{OT}_\varepsilon(a,b;C)
    =
    \min_{\Pi\in U(a,b)}
    \left\{
        \langle C,\Pi\rangle
        +\varepsilon\KL(\Pi\,\|\,a\otimes b)
    \right\}.
\]
Here \((a\otimes b)_{ij}=a_i b_j\) and the KL term is \(\sum_{i,j}\Pi_{ij}\log(\Pi_{ij}/(a_i b_j))\), with \(0\log 0=0\).
\end{definition}

Write \(\operatorname{OT}^{\rm cnt}_\varepsilon\) for the value using \(\sum_{i,j}\Pi_{ij}(\log\Pi_{ij}-1)\) instead of product-relative KL. In the notation \(H(a)=-\sum_i a_i\log a_i\), the marginal constraints give
\[
    \operatorname{OT}^{\rm cnt}_\varepsilon(a,b;C)
       =\operatorname{OT}_\varepsilon(a,b;C)
          -\varepsilon\bigl[H(a)+H(b)+1\bigr].
\]
The minimizers coincide at fixed \(a,b\), but the raw values do not. In particular, the difference cannot be discarded if the marginal weights themselves are optimization variables. The product convention extends to laws without a reference counting measure. If a marginal entry is zero in the finite problem, its entire row or column is zero and can be deleted.

\begin{theorem}[Scaling form of the entropic optimizer]
\label{thm:finite-entropic-scaling}
Under Definition~\ref{def:finite-entropic-ot}, there is a unique optimizer and every entry is strictly positive. If
\[
    K_{ij}=\exp(-C_{ij}/\varepsilon),
\]
then there exist positive vectors $u\in\mathbb R^n_+$ and $v\in\mathbb R^m_+$ such that
\[
    \Pi^\varepsilon
    =
    \operatorname{diag}(u)\,K\,\operatorname{diag}(v),
\]
and the marginal constraints become
\[
    u\odot(Kv)=a,
    \qquad
    v\odot(K^\top u)=b.
\]
Here \(\odot\) denotes componentwise multiplication. The scaling vectors are unique up to the transformation $(u,v)\mapsto(\lambda u,v/\lambda)$, while the coupling $\Pi^\varepsilon$ is unique.
\end{theorem}

\begin{proof}
Work with the counting objective, which differs by a constant. The objective is continuous and strictly convex on the compact convex polytope, so a unique minimizer \(\Pi_*\) exists. If \(\Pi_*\) has a zero entry, move to \((1-t)\Pi_*+t(a\otimes b)\) for \(0<t<1\). Every zero entry contributes \(\varepsilon t a_i b_j\log t+O(t)\) to the objective change. The contribution from each positive entry and from the linear cost is \(O(t)\). The coefficient of \(t\log t\) is strictly positive, so the objective decreases for small \(t\), a contradiction.

At this positive plan the gradient is orthogonal to the space of perturbations with zero row and column sums. That space is the kernel of the marginal map, so its orthogonal complement is the image of the adjoint: arrays \(f_i+g_j\). Thus
\[
    C_{ij}+\varepsilon\log(\Pi_*)_{ij}=f_i+g_j.
\]
Exponentiation gives \(u_i=e^{f_i/\varepsilon}\) and \(v_j=e^{g_j/\varepsilon}\); substitution gives the marginal equations. If another positive pair gives the same plan, cancellation of \(K_{ij}>0\) gives \(u_i v_j=\widetilde u_i\widetilde v_j\) for every \(i,j\), so the two pairs differ by one reciprocal scalar. See \cite[Proposition~4.3]{peyre_cuturi_2019} and \cite[Section~4]{cuturi_2013}.
\end{proof}

\begin{definition}[Sinkhorn iteration]
Given $K_{ij}=\exp(-C_{ij}/\varepsilon)$ and positive marginals $a,b$, the classical Sinkhorn updates are
\[
    u^{(\ell+1)}=\frac{a}{Kv^{(\ell)}},
    \qquad
    v^{(\ell+1)}=\frac{b}{K^\top u^{(\ell+1)}},
\]
where division is componentwise.
\end{definition}

From any strictly positive \(v^{(0)}\), the positive-matrix Sinkhorn convergence theorem gives convergence of
\[
    \Pi^{(\ell)}
    =
    \operatorname{diag}(u^{(\ell)})K\operatorname{diag}(v^{(\ell)})
\]
to \(\Pi^\varepsilon\) \cite[Theorem~4.2]{peyre_cuturi_2019}; the two scalings can also be compared up to their reciprocal normalization. A pair of dense updates costs \(O(nm)\) arithmetic operations. The marginal residual
\[
    \|\Pi^{(\ell)}\mathbf 1_m-a\|_1
    +
    \|(\Pi^{(\ell)})^\top\mathbf 1_n-b\|_1
\]
is a stopping diagnostic, not an unregularized cost-error certificate. For an additive exact-OT cost tolerance \(0<\delta<L\) and \(0\le C_{ij}\le L\), Altschuler, Niles-Weed, and Rigollet \cite[Algorithms~1--2 and Theorem~1]{altschuler_weed_rigollet_2017} tune the regularization and residual tolerance, then round to a feasible plan whose cost is within \(\delta\) of optimal. Their square bound, in arithmetic operations, is \(O(N^2+N^2\log N\,(L/\delta)^3)\) for \(N\ge2\). One can use \(N=\max(n,m)\) by splitting positive masses on the shorter side into copies with identical costs; projecting a split plan back by summing the copies preserves cost and feasibility. This bound is nearly linear in the square matrix size at fixed \(L/\delta\), not uniformly in accuracy.

\begin{proposition}[Limits as the regularization changes]
\label{prop:finite-entropic-limits}
For fixed finite probability marginals and finite costs, \(\Pi^\varepsilon\) converges as \(\varepsilon\downarrow0\) to the unique maximum-entropy exact optimal plan. The raw KL-regularized value converges to the exact optimal cost. As \(\varepsilon\uparrow\infty\), the plan converges to the independent coupling and the raw KL-regularized value converges to its expected cost.
\end{proposition}

\begin{proof}
Delete zero-mass rows and columns. Write \(D(\Pi)=\KL(\Pi\,\|\,a\otimes b)\), \(V=\min_{U(a,b)}\langle C,\Pi\rangle\), and let \(\Pi^0\) minimize \(D\) on the exact optimal face. It exists by compactness and is unique by strict convexity; on this face minimizing \(D\) is equivalent to maximizing \(H(\Pi)\). Optimality gives
\[
    0\le \langle C,\Pi^\varepsilon\rangle-V
       \le \varepsilon\bigl[D(\Pi^0)-D(\Pi^\varepsilon)\bigr].
\]
The right side is at most \(\varepsilon D(\Pi^0)\), and \(D(\Pi^\varepsilon)\le D(\Pi^0)\). Every small-\(\varepsilon\) cluster point is therefore exact optimal and minimizes \(D\) there by continuity. The regularized value lies between \(V\) and \(V+\varepsilon D(\Pi^0)\).

For large \(\varepsilon\), comparison with the product gives \(0\le D(\Pi^\varepsilon)\le(\max C-\min C)/\varepsilon\). By compactness and uniqueness of the zero of \(D\), \(\Pi^\varepsilon\to a\otimes b\). The value is between \(\langle C,\Pi^\varepsilon\rangle\) and \(\langle C,a\otimes b\rangle\), so it has the asserted limit. The coupling limits are also in \cite[Proposition~4.1]{peyre_cuturi_2019}.
\end{proof}

The coupling limits apply to the counting convention too, but the large-\(\varepsilon\) claim about the raw value does not. For finite laws with a common symmetric cost \(c\) and \(c(x,x)=0\), Proposition~\ref{prop:finite-entropic-limits} gives two limits of the debiased value defined below: the exact cost at zero regularization and \(-\frac12\iint c\,d(P-Q)\,d(P-Q)\) at infinite regularization. The latter is a squared kernel discrepancy when \(-c\) is positive semidefinite on zero-mass signed measures; it need not separate laws. For example, with \(c(x,y)=|x-y|^2\) it is the squared difference of the means.

\begin{warning}[Regularization changes the target]
Entropic OT is not merely a faster way to compute exact OT. It defines a different objective unless one studies the limit $\varepsilon\downarrow0$ with corresponding error control.
\end{warning}

\begin{warning}[Small \(\varepsilon\) and numerical stability]
The entries of \(K=\exp(-C/\varepsilon)\) can underflow when \(\varepsilon\) is small or the cost range is large. Practical implementations therefore often work with dual potentials and log-sum-exp stabilization rather than directly scaling \(K\).
\end{warning}

\section{Sinkhorn Divergences}
\label{sec:sinkhorn-divergences}

Raw KL-regularized OT generally has a nonzero self-cost. Exact transport with a metric ground cost can pair each point with itself for free, but relative entropy penalizes departures from the independent coupling. The example below separates this effect from the choice of additive constant.

\begin{definition}[Sinkhorn divergence]
On a compact metric space \(X\), fix a continuous symmetric cost \(c:X\times X\to[0,\infty)\) and \(\varepsilon>0\). For Borel probability laws \(P,Q\), define
\[
    \operatorname{OT}_\varepsilon(P,Q)
      =\inf_{\pi\in\Pi(P,Q)}
       \left\{\int c\,d\pi+\varepsilon\KL(\pi\,\|\,P\otimes Q)\right\}.
\]
The KL term is infinite for \(\pi\not\ll P\otimes Q\). The product coupling is a finite competitor. The debiased Sinkhorn divergence is
\[
    S_\varepsilon(P,Q)
    =
    \operatorname{OT}_\varepsilon(P,Q)
    -
    \frac12\operatorname{OT}_\varepsilon(P,P)
    -
    \frac12\operatorname{OT}_\varepsilon(Q,Q).
\]
\end{definition}

The three finite values give \(S_\varepsilon(P,P)=0\) by cancellation. For finite laws, the same cancellation removes exactly the marginal entropies and constant that distinguish \(\operatorname{OT}^{\rm cnt}_\varepsilon\) from \(\operatorname{OT}_\varepsilon\). Here debiasing means removing self-costs, not making an empirical estimator unbiased.

\begin{example}[A nonzero raw self-cost]
Let \(P=(\delta_0+\delta_1)/2\) and \(c(x,y)=|x-y|\) on \(\{0,1\}\). A zero-cost coupling must be diagonal, whereas zero KL requires the product, which has off-diagonal mass \(1/2\). A minimum is attained by Theorem~\ref{thm:finite-entropic-scaling}, so the two nonnegative terms cannot sum to zero. In contrast, for any Dirac law the only coupling is both diagonal and independent.
\end{example}

Zero diagonal alone does not give nonnegativity. On the enlarged set \(\{0,1,2\}\), keep the unit mismatch cost on \(\{0,1\}\) but set \(c(x,2)=c(2,x)=0\) for every \(x\). For the same \(P\) and \(Q=\delta_2\), the cross-value and the \(Q\) self-value are zero, so \(S_\varepsilon(P,Q)=-\operatorname{OT}_\varepsilon(P,P)/2<0\).

\begin{lemma}[Product-KL dual on compact spaces]
\label{lem:compact-entropic-dual}
Let \(X\) be compact metric and let \(c:X^2\to\mathbb R\) be continuous. For \(\varepsilon>0\) and Borel probability laws \(P,Q\) on \(X\), the product-KL infimum (with the same definition for a signed cost) is
\[
    \operatorname{OT}_\varepsilon(P,Q)
      =\max_{f,g\in C(X)}
          (P\otimes Q)\phi_{f,g},\qquad
    \phi_{f,g}(x,y)=f(x)+g(y)
      -\varepsilon\bigl(e^{(f(x)+g(y)-c(x,y))/\varepsilon}-1\bigr).
\]
The value is jointly weakly continuous. Maximizers can be chosen to satisfy the two soft-min equations on \(X\), one of which is
\[
    f(x)=-\varepsilon\log\!\int e^{(g(y)-c(x,y))/\varepsilon}\,Q(dy).
\]
The other exchanges \(f,x,P\) with \(g,y,Q\) (retaining \(c(x,y)\)).
\end{lemma}

\begin{proof}
Weak duality follows from \(r\log r-r+1\ge rt-e^t+1\) for \(r\ge0\), using \(r=d\pi/d(P\otimes Q)\) and \(t=(f+g-c)/\varepsilon\); the two marginal constraints integrate the linear terms. To see attainment of the dual supremum, start from any continuous pair and maximize first in \(f\), then in \(g\). Pointwise differentiation in the respective coordinate gives the two soft minima, each of which preserves continuity and raises or preserves the objective.

Each updated function has the modulus of continuity of \(c\) in its own coordinate, uniformly in the other variable: changing that coordinate changes the logarithm of the integral by at most the supremum change in \(c\) divided by \(\varepsilon\). Normalize \(f(x_0)=0\) at a fixed \(x_0\) by shifting \(f\) and \(g\) oppositely, which preserves both the objective and the equation for \(g\). This bounds \(f\) by the oscillation of \(c\) and \(g\) by \(\|c\|_\infty+\|f\|_\infty\) via its soft minimum. Arzela--Ascoli gives a compact class of bounded, equicontinuous pairs, independent of \(P,Q\), containing all these normalized pairs. A maximizing pair exists, since the dual objective is continuous in the uniform norms on that class.

At a maximizing pair put \(r=e^{(f+g-c)/\varepsilon}\). The derivative in a continuous direction \(h\) of \(f\) is \(Ph-\int h(x)r(x,y)\,(P\otimes Q)(dx,dy)=0\). The analogous derivative in \(g\) vanishes as well. Continuous tests determine the marginal laws, so \(r(P\otimes Q)\) is a feasible plan. Its density attains equality in the scalar inequality, proving strong duality. Maximization in each coordinate is strict pointwise, so the soft-min equations hold at least \(P\)- and \(Q\)-almost surely, respectively. Replacing \(f\) everywhere by its soft minimum leaves it unchanged \(P\)-almost surely; updating \(g\) next does the same \(Q\)-almost surely and does not disturb the equation for \(f\). Normalize the new pair as before.

Finally, weak convergence of both marginals implies weak convergence of their product: test finite sums of products of continuous functions, then use the Stone--Weierstrass theorem on \(X^2\). On the compact dual class one can pass to a uniformly convergent subsequence of maximizers for the upper limit and test a fixed limiting maximizer for the lower limit. This proves joint weak continuity. Compare \cite[Section~2.1 and Eqs.~(8)--(10)]{feydy_sejourne_vialard_amari_trouvan_carlier_peyre_2019}.
\end{proof}

\begin{theorem}[Sinkhorn separation and weak convergence]
\label{thm:sinkhorn-weak-convergence}
Let \(X\) be compact metric and \(c:X\times X\to[0,\infty)\) be symmetric, Lipschitz, and zero on the diagonal. Fix \(\varepsilon>0\). Assume that the Gibbs kernel
\[
    k_\varepsilon(x,y)=\exp(-c(x,y)/\varepsilon)
\]
is positive semidefinite and its RKHS is dense in \(C(X)\) in the uniform norm. Then \(S_\varepsilon\) is symmetric, nonnegative, and separates probability laws:
\[
    S_\varepsilon(P,Q)\geq0,
    \qquad
    S_\varepsilon(P,Q)=0
    \quad\Longleftrightarrow\quad
    P=Q.
\]
Moreover, \(S_\varepsilon(P_n,P)\to0\) if and only if \(P_n\Rightarrow P\) weakly.
\end{theorem}

\begin{proof}
We give a direct dual lower bound for the claims used here; see \cite[Theorem~1 and Sections~2.1--2.3]{feydy_sejourne_vialard_amari_trouvan_carlier_peyre_2019} for the proof via Sinkhorn negentropy and additional convexity and differentiability results. Symmetry follows by transposition. By symmetry and concavity of the dual, each self-problem admits a maximizing pair \((f_P,f_P)\): average any maximizing pair and its transpose. Put \(\nu_P=e^{f_P/\varepsilon}P\) and define \(\nu_Q\) likewise. These are finite positive measures, not necessarily probability measures. The density in the proof of Lemma~\ref{lem:compact-entropic-dual} integrates to one, so
\[
    \iint k_\varepsilon\,d\nu_P\,d\nu_P=1,\qquad
    \operatorname{OT}_\varepsilon(P,P)=2P f_P ,
\]
and similarly for \(Q\). Test the cross dual at \((f_P,f_Q)\); subtracting the two self-values gives
\[
    S_\varepsilon(P,Q)\ \ge\
     \varepsilon\!\left(1-\iint k_\varepsilon\,d\nu_P\,d\nu_Q\right)
     =\frac{\varepsilon}{2}
        \iint k_\varepsilon\,d(\nu_P-\nu_Q)\,d(\nu_P-\nu_Q).
\]
The last expression is a squared Hilbert norm times \(\varepsilon/2\), by the kernel mean identity for finite signed measures. A zero norm means that every RKHS function integrates to zero against \(\nu_P-\nu_Q\). Density in \(C(X)\) and uniqueness of measures tested by \(C(X)\) give \(\nu_P=\nu_Q\). The self-plan marginals recover the original law:
\[
     P(dx)=\left(\int k_\varepsilon(x,y)\,\nu_P(dy)\right)\nu_P(dx).
\]
Thus \(\nu_P=\nu_Q\) implies \(P=Q\). Entrywise positivity of \(k_\varepsilon\) by itself would not give the signed-measure separation used here.

Joint weak continuity from the lemma gives one direction of the convergence claim. If \(S_\varepsilon(P_n,P)\to0\), every weakly convergent subsequence has limit \(P\) by continuity and separation. The space of probability laws on \(X\) is weakly compact and metrizable, so \(P_n\Rightarrow P\).
\end{proof}

\begin{counterexample}[Separation and weak convergence do not give a triangle inequality]
For Diracs and a zero-diagonal cost, \(S_\varepsilon(\delta_x,\delta_y)=c(x,y)\). On \(X=\{0,1,2\}\) with squared Euclidean cost, the Gaussian Gibbs kernel is universal, as in the Euclidean example of \cite[Theorem~1]{feydy_sejourne_vialard_amari_trouvan_carlier_peyre_2019}. Yet the direct value is \(S_\varepsilon(\delta_0,\delta_2)=4>1+1\). This disproves the triangle inequality for the unrooted \(S_\varepsilon\); it says nothing about a particular transformation of that divergence.
\end{counterexample}

At fixed \(\varepsilon\) the regularized dual can be smoother than the exact transport dual, giving different statistical error bounds \cite{genevay_chizat_bach_cuturi_peyre_2019}. Proposition~\ref{prop:finite-entropic-limits} handles the finite-support approximation limit, whereas the next result concerns sampling error at a fixed regularization.

\begin{proposition}[Fixed-\(\varepsilon\) statistical behavior]
\label{prop:sinkhorn-fixed-epsilon}
Let \(P,Q\) be supported in a compact set in the interior of a bounded closed cube \(B\subset\mathbb R^d\). Suppose the symmetric nonnegative cost \(c\) is smooth on a neighborhood of \(B^2\), and fix \(\varepsilon>0\). Let \(P_n,Q_n\) be empirical laws of two independent i.i.d.\ samples of size \(n\) from \(P,Q\), respectively. For a constant \(A_\varepsilon<\infty\) depending on \(B,c,\varepsilon\) and the compact support set,
\begin{align*}
    \mathbb E|\operatorname{OT}_\varepsilon(P_n,Q_n)
                 -\operatorname{OT}_\varepsilon(P,Q)| &\le A_\varepsilon/\sqrt n,\\
    \mathbb E|S_\varepsilon(P_n,Q_n)-S_\varepsilon(P,Q)|
        &\le 2A_\varepsilon/\sqrt n .
\end{align*}
No Gibbs-kernel universality is needed for these estimation bounds.
\end{proposition}

\begin{proof}
Use the Sobolev idea of \cite[Theorems~2--3]{genevay_chizat_bach_cuturi_peyre_2019}, but compare empirical product laws by changing one marginal at a time. Work in the compact dual on \(B\). For an integer \(s>d/2\), the normalized soft-min equations give uniform bounds on derivatives of \(f\) and \(g\) through order \(s\), independent of the marginals. Indeed, the integral defining each soft minimum is bounded above and away from zero, by the uniform bounds on \(c,f,g\). Differentiation under the integral bounds its derivatives by the corresponding bounds on \(c\) and the exponential, and the chain rule bounds the derivatives of its logarithm. This also bounds derivatives of the slices \(\phi_{f,g}(\cdot,y)\) and \(\phi_{f,g}(x,\cdot)\) uniformly. Multiply each slice by a smooth cutoff supported in the cube's interior and equal to one on the compact support set. The resulting functions lie in one ball of radius \(R_\varepsilon\) in \(H^s(\mathbb R^d)\), the Sobolev space with norm given by the square root of the sum of squared \(L^2\) norms of weak derivatives through order \(s\), including order zero.

Write \(D_s(M',M)\) for the IPM of the unit ball in this Sobolev space. For any four laws on the support set, compare the dual values by testing the optimizer for each pair against the other pair. The identity \(M'\otimes N'-M\otimes N=(M'-M)\otimes N'+M\otimes(N'-N)\) and the slice bounds give
\[
   |\operatorname{OT}_\varepsilon(M',N')-\operatorname{OT}_\varepsilon(M,N)|
        \le R_\varepsilon\,[D_s(M',M)+D_s(N',N)].
\]
This is deterministic. Since \(s>d/2\), Sobolev embedding bounds the evaluation norm uniformly, so \(H^s(\mathbb R^d)\) is an RKHS with a bounded diagonal, say at most \(K_s\). The variance identity for the empirical mean embedding (Chapter~\ref{chap:ipm-rkhs-mmd-energy}) gives \(\mathbb E D_s(M_n,M)\le\sqrt{K_s/n}\) for i.i.d.\ data. Take \(A_\varepsilon=2R_\varepsilon\sqrt{K_s}\). The same deterministic inequality applies to \((P_n,P_n)\) versus \((P,P)\), using the same IPM term twice; likewise for \(Q_n\). The sum of the three error bounds with weights \(1,1/2,1/2\) proves the second assertion.
\end{proof}

The bounds concern expected absolute statistical error at fixed \(\varepsilon\), not solver accuracy or a uniform guarantee as \(\varepsilon\downarrow0\).

\section{Sliced and Max-Sliced Wasserstein}
\label{sec:sliced-wasserstein}

Sliced Wasserstein replaces a high-dimensional transport problem by an average of one-dimensional transport problems. Let \(P,Q\in\mathcal P_p(\mathbb R^d)\), let \(S^{d-1}\) be the unit sphere, let \(\sigma\) be normalized surface measure, and define
\[
    \pi_\theta(x)=\langle \theta,x\rangle,
    \qquad
    \theta\in S^{d-1}.
\]

\begin{definition}[Sliced and max-sliced Wasserstein]
For \(d\geq1\), \(1\leq p<\infty\), and \(P,Q\in\mathcal P_p(\mathbb R^d)\), the sliced Wasserstein distance is
\[
    \operatorname{SW}_p(P,Q)
    =
    \left(
    \int_{S^{d-1}}
    W_p^p((\pi_\theta)_\#P,(\pi_\theta)_\#Q)
    \,\sigma(d\theta)
    \right)^{1/p}.
\]
The max-sliced Wasserstein distance is
\[
    \operatorname{MSW}_p(P,Q)
    =
    \sup_{\theta\in S^{d-1}}
    W_p((\pi_\theta)_\#P,(\pi_\theta)_\#Q).
\]
\end{definition}

The one-dimensional costs can be computed by sorting. Slicing uses the average of their \(p\)-th powers and then takes a root; max-slicing looks for the largest projected distance. Except in dimension one, the exact average uses a continuum of directions. Sampled projections give a finite approximation \cite[Eqs.~(7)--(8)]{kolouri_nadjahi_simsekli_badeau_rohde_2019}; a generative-model example is \cite[Section~3 and Algorithm~1]{deshpande_zhang_schwing_2018}.

\begin{theorem}[One-dimensional quantile formula]
\label{thm:one-dimensional-quantile-ot}
Let \(1\leq p<\infty\), let \(P,Q\in\mathcal P_p(\mathbb R)\), and let
\[
    F_P^{-1}(u)=\inf\{x\in\mathbb R:F_P(x)\geq u\},
    \qquad 0<u<1,
\]
be the generalized inverse distribution function. Then
\[
    W_p^p(P,Q)
    =
    \int_0^1 |F_P^{-1}(u)-F_Q^{-1}(u)|^p\,du.
\]
\end{theorem}

\begin{proof}
For a common \(U\sim\operatorname{Unif}(0,1)\), the event \(F_P^{-1}(U)\leq x\) is \(U\leq F_P(x)\), by monotonicity and right continuity of \(F_P\). Thus the shared-uniform construction is a coupling, and both quantiles belong to \(L^p(0,1)\).

\emph{Finite laws, with arbitrary positive masses.}
Write the two lists in nondecreasing order, retaining separate labels if values tie. For \(x\leq x'\) and \(y\leq y'\), the nondecreasing increments of the convex function \(h(t)=|t|^p\) give
\[
     |x-y|^p+|x'-y'|^p\leq |x-y'|^p+|x'-y|^p.
\]
In fact, for \(t=x-y'\), \(r=x'-x\), and \(s=y'-y\) the inequality is \(h(t+s)-h(t)\le h(t+r+s)-h(t+r)\). Among the optimal finite plans \(T\), choose one maximizing \(\sum_{i,j}ijT_{ij}\), which is possible by compactness. If \(i<k,\ j<\ell\) and both cells \((i,\ell),(k,j)\) carry positive mass, move the smaller of those two masses from each crossing cell to each of \((i,j),(k,\ell)\). The objective does not increase, and the auxiliary sum increases by that mass times \((k-i)(\ell-j)>0\), a contradiction. The secondary choice is needed because uncrossing can preserve the transport cost.

In a crossing-free plan the first cell receives the smaller of the two first residual masses: otherwise the first row must send to a later column and the first column must receive from a later row, forming a crossing. Delete each exhausted row or column and repeat. This is exactly the plan that matches successive intervals of mass on the \(u\)-axis, hence the common-quantile coupling. The proof permits repeated locations and does not claim that every optimizer is crossing-free.

\emph{Passage to general laws.}
On each dyadic interval in \((0,1)\) of length \(2^{-k}\), replace each quantile by its mean there, giving nondecreasing step functions \(q_{P,k},q_{Q,k}\). They converge to the original quantiles in \(L^p\): dyadic averaging is a contraction by Jensen, and the convergence holds uniformly for continuous functions on \([0,1]\), a dense class in \(L^p(0,1)\). The step functions are quantiles almost everywhere of \(P_k=\operatorname{Law}(q_{P,k}(U))\) and \(Q_k=\operatorname{Law}(q_{Q,k}(U))\). The shared-\(U\) coupling gives \(W_p(P_k,P)\le\|q_{P,k}-F_P^{-1}\|_{L^p}\), and likewise for \(Q_k,Q\). The triangle inequality therefore gives convergence of \(W_p(P_k,Q_k)\) to \(W_p(P,Q)\), while the finite formula converges to the norm of the original quantile difference. This proves the formula; compare \cite[Remark~2.30 and Eq.~(2.36)]{peyre_cuturi_2019} for the monotone rearrangement identity.
\end{proof}

\begin{proposition}[Metric and contraction properties]
\label{prop:sliced-metric-contraction}
For \(d\geq1\) and \(1\leq p<\infty\), the directional distance is continuous in \(\theta\) and its maximum is attained on \(S^{d-1}\). Both \(\operatorname{SW}_p\) and \(\operatorname{MSW}_p\) are metrics on \(\mathcal P_p(\mathbb R^d)\), with
\[
    \operatorname{SW}_p(P,Q)\leq \operatorname{MSW}_p(P,Q)\leq W_p(P,Q).
\]
\end{proposition}

\begin{proof}
Write \(M_p(P)=(\int |x|^p P(dx))^{1/p}\). Coupling the two projections of the same draw gives
\[
    W_p((\pi_\theta)_\#P,(\pi_\eta)_\#P)
       \leq |\theta-\eta|\,M_p(P).
\]
By the reverse triangle inequality, the directional distance is Lipschitz in \(\theta\) with constant \(M_p(P)+M_p(Q)\). This supplies measurability for the integral and attainment on the compact sphere.

Nonnegativity and symmetry follow from the corresponding properties of \(W_p\) on each projected line. For the triangle inequality of \(\operatorname{SW}_p\), apply the pointwise triangle inequality in direction \(\theta\), then Minkowski's inequality in \(L^p(S^{d-1},\sigma)\). For \(\operatorname{MSW}_p\), take suprema after the pointwise triangle inequality.

The normalized surface measure has full support (in \(d=1\), it gives mass \(1/2\) to each sign). A nonnegative continuous directional cost with zero integral must vanish everywhere, so the Cram\'er--Wold theorem gives \(P=Q\). Zero maximum gives the same conclusion.

Finally, \(\pi_\theta\) is \(1\)-Lipschitz. If \(\gamma\in\Pi(P,Q)\), then \((\pi_\theta,\pi_\theta)_\#\gamma\) is a coupling of the projected laws and
\[
    \int |\pi_\theta(x)-\pi_\theta(y)|^p\,\gamma(dx,dy)
    \leq
    \int |x-y|^p\,\gamma(dx,dy).
\]
Taking the infimum over \(\gamma\) gives the upper bound for the maximum. The \(L^p\) norm under a probability measure is bounded by the maximum. See also \cite[Proposition~2.2]{bayraktar_guo_2021_wasserstein_equivalence}.
\end{proof}

\begin{corollary}[Sliced and max-sliced convergence]
\label{cor:sliced-wasserstein-topology}
For fixed finite \(d\geq1\) and \(1\leq p<\infty\), the two sliced metrics and \(W_p\) induce the same topology on \(\mathcal P_p(\mathbb R^d)\).
\end{corollary}

\begin{proof}
Only \(\operatorname{SW}_p(P_n,P)\to0\) implying \(W_p(P_n,P)\to0\) needs proof. By rotational invariance and Tonelli,
\[
    \operatorname{SW}_p(P,\delta_0)=\kappa_{d,p}M_p(P),
    \qquad
    \kappa_{d,p}=\left(\int |\langle\theta,e_1\rangle|^p\,\sigma(d\theta)\right)^{1/p}>0 .
\]
Thus \(M_p(P_n)\to M_p(P)\) by the reverse triangle inequality. The directional distances for \(P_n,P\) have a common Lipschitz bound by Proposition~\ref{prop:sliced-metric-contraction}. If a subsequence of their maxima stayed above some \(\eta>0\), its maximizing directions would have a convergent subsequence. On a fixed neighborhood of the limiting direction, the distances would then be at least \(\eta/2\) for all large indices in that subsequence. This contradicts convergence to zero of their \(p\)-th power integrals, since the neighborhood has positive surface measure. Consequently every projected law converges in \(W_p\), hence weakly; Cram\'er--Wold gives \(P_n\Rightarrow P\). The weak-plus-moment criterion of Theorem~\ref{thm:wasserstein-topology} finishes the proof.
\end{proof}

The topological statement is Theorem~2.3(i) of \cite{bayraktar_guo_2021_wasserstein_equivalence}, retained in its erratum \cite{bayraktar_guo_2025_wasserstein_erratum}. This statement does not imply a uniform linear reverse comparison.

\begin{warning}[Finite directions define a different object]
For fixed directions \(\theta_1,\ldots,\theta_L\), \(L\geq1\), put
\[
    \operatorname{SW}_{p,L}(P,Q)
    =
    \left(\frac1L\sum_{\ell=1}^L
    W_p^p((\pi_{\theta_\ell})_\#P,(\pi_{\theta_\ell})_\#Q)\right)^{1/p}.
\]
The rooted quantity is a pseudometric by the finite form of Minkowski's inequality. Its \(p\)-th power need not even be a pseudometric: for Diracs at \(0,e_1,2e_1\) and the single direction \(e_1\), the powered costs violate the triangle inequality when \(p>1\) since \(2^p>1+1\).

Even spanning directions need not separate laws. In \(\mathbb R^2\), the equally weighted diagonal and antidiagonal pairs of vertices of the unit square have the same marginals along \(e_1,e_2\). In fact, no finite set of directions separates all finitely supported laws when \(d\geq2\). For each \(\ell\), choose \(v_\ell\perp\theta_\ell\) with \(|v_\ell|=3^\ell\), so all subset sums \(\sum_{\ell\in A}v_\ell\) are distinct (the largest differing vector dominates the shorter ones). Put uniform mass separately on the even and the odd subsets' sums. The two supports are disjoint. In direction \(\theta_j\), toggling membership of \(j\) pairs the even and odd subsets without changing their projections, proving equality of those projected laws.
\end{warning}

\begin{example}[One-dimensional empirical transport]
Let
\[
    P_n=\frac1n\sum_{i=1}^n\delta_{y_i},
    \qquad
    Q_n=\frac1n\sum_{i=1}^n\delta_{z_i}
\]
on $\mathbb R$, and let $y_{(1)}\leq\cdots\leq y_{(n)}$ and $z_{(1)}\leq\cdots\leq z_{(n)}$ be the order statistics. The quantile plan pairs $y_{(i)}$ with $z_{(i)}$ for the cost $|y-z|^p$. Hence
\[
    W_p^p(P_n,Q_n)=\frac1n\sum_{i=1}^n |y_{(i)}-z_{(i)}|^p.
\]
With unequal masses or sample sizes, sweep over the two sorted lists, spending the smaller of the current residual masses and advancing each exhausted list. This takes \(O(n+m)\) operations after sorting lists of lengths \(n,m\). For instance, \(P=\frac13\delta_0+\frac23\delta_3\) and \(Q=\frac12\delta_1+\frac12\delta_2\) couple \(0\) to \(1\) with mass \(1/3\), \(3\) to \(1\) with mass \(1/6\), and \(3\) to \(2\) with mass \(1/2\); the powered cost is \(5/6+2^p/6\). Including projection, the dense arithmetic cost per direction for inputs in \(\mathbb R^d\) is \(O((n+m)d+n\log n+m\log m)\).
\end{example}

\begin{example}[Projection shrinkage for a mean shift]
Let \(P=\delta_0\) and \(Q=\delta_a\) on \(\mathbb R^d\), with \(a\neq0\). Then
\[
    W_p(P,Q)=|a|,
    \qquad
    \operatorname{MSW}_p(P,Q)=|a|,
\]
because the best direction is \(\theta=a/|a|\). By contrast,
\[
    \operatorname{SW}_p^p(P,Q)
    =
    |a|^p\int_{S^{d-1}}|\langle\theta,a/|a|\rangle|^p\,\sigma(d\theta).
\]
For \(p=2\), rotational symmetry gives
\[
    \operatorname{SW}_2(P,Q)=\frac{|a|}{\sqrt d}.
\]
This example isolates how averaging dilutes a single preferred direction. Max-slicing replaces integration by an optimization problem over the sphere \cite[Section~3.3]{deshpande_hu_sun_schwing_2019}. Any finite search gives a lower bound for the true maximum. If the search set is an \(h\)-net of the sphere (every direction is within Euclidean distance \(h\) of a searched direction), Proposition~\ref{prop:sliced-metric-contraction} bounds the gap by \(h[M_p(P)+M_p(Q)]\). Existence of a maximizer does not supply such a certificate for a heuristic search.
\end{example}

\begin{proposition}[Monte Carlo projection error]
\label{prop:sliced-monte-carlo}
Fix \(P,Q\) with a common support set of diameter at most \(D>0\). Let \(\Theta_1,\ldots,\Theta_L\) be i.i.d.\ with law \(\sigma\), and define
\[
    \widehat{\operatorname{SW}}_{p,L}^p(P,Q)
    =
    \frac1L\sum_{\ell=1}^L
    W_p^p((\pi_{\Theta_\ell})_\#P,(\pi_{\Theta_\ell})_\#Q).
\]
Then \(\widehat{\operatorname{SW}}_{p,L}^p(P,Q)\) is an unbiased estimator of \(\operatorname{SW}_p^p(P,Q)\), and for every \(t>0\),
\[
    \mathbb P\left(
    \left|
    \widehat{\operatorname{SW}}_{p,L}^p(P,Q)
    -
    \operatorname{SW}_p^p(P,Q)
    \right|\geq t
    \right)
    \leq
    2\exp\left(-\frac{2Lt^2}{D^{2p}}\right).
\]
\end{proposition}

\begin{proof}
Unbiasedness is the definition of the integral over directions. Because \(\pi_\theta\) is \(1\)-Lipschitz and both projected laws are supported on an interval of length at most \(D\), each random variable
\[
    W_p^p((\pi_{\Theta_\ell})_\#P,(\pi_{\Theta_\ell})_\#Q)
\]
lies in \([0,D^p]\). Hoeffding's inequality gives the displayed bound. If the support set has diameter zero, the error is identically zero.
\end{proof}

\begin{remark}[Sampling, integration, and search errors]
For empirical inputs from the same bounded support set, this is a conditional bound given the data if the directions are drawn independently of the data. It estimates the powered value of the empirical laws, not the powered population value. The root is generally downward biased when \(p>1\), by Jensen's inequality; its error is at most the \(1/p\)-th power of the powered error. On the rooted scale, an additional error bounded by \(\operatorname{SW}_p(P_n,P)+\operatorname{SW}_p(Q_m,Q)\) accounts for replacing the laws by empirical laws, by the triangle inequality. Increasing \(L\) controls only the integration error in this scheme. It does not control the gap for an optimized direction or calibrate a test based on a data-dependent search.
\end{remark}

\section{Unbalanced Optimal Transport}
\label{sec:unbalanced-transport}

Classical OT assumes both objects have the same total mass. Unbalanced OT relaxes exact mass preservation. It compares positive measures by allowing mass to be created or removed with a penalty. This is useful for intensity data, partial observations, missingness, and subprobability measures.

The main change is that the competitor no longer has to have the prescribed measures as exact marginals. Instead, the marginals of the plan are allowed to deviate from the input measures, and these deviations are penalized by entropy or divergence terms.

\begin{definition}[Entropy-transport relaxation]
\label{def:entropy-transport}
Let \(X_1,X_2\) be measurable spaces, let \(\mu_i\in\mathcal M_+(X_i)\) be finite nonnegative measures, and let \(c:X_1\times X_2\to[0,\infty]\) be product-measurable. Take proper lower semicontinuous convex functions \(F_i:[0,\infty)\to[0,\infty]\) with \(F_i(1)=0\). For a finite nonnegative measure \(\gamma\in\mathcal M_+(X_1\times X_2)\), write
\[
    \gamma_i=(\pi_i)_\#\gamma,
    \qquad i=1,2.
\]
The entropy-transport value is
\[
    \operatorname{ET}_{F_1,F_2,c}(\mu_1,\mu_2)
    =
    \inf_{\gamma\in\mathcal M_+(X_1\times X_2)}
    \left\{
        D_{F_1}(\gamma_1\|\mu_1)
        +
        D_{F_2}(\gamma_2\|\mu_2)
        +
        \int c(x_1,x_2)\,\gamma(dx_1,dx_2)
    \right\}.
\]
Write \(J(\gamma)\) for the objective in braces. In the finite-measure convention of Chapter~\ref{chap:f-divergences}, if \(\eta=r\mu+\eta^\perp\) is the Lebesgue decomposition then
\[
    D_F(\eta\|\mu)=\int F(r)\,d\mu+F'_\infty\,\eta^\perp(X),
    \qquad F'_\infty=\lim_{s\to\infty}F(s)/s .
\]
The singular term is zero if \(\eta^\perp=0\), even for infinite slope. A feasible instance here means that some plan has finite objective, not merely that the set of nonnegative plans is nonempty.
\end{definition}

The plan \(\gamma\) is the mass actually transported. Its first marginal \(\gamma_1\) need not equal \(\mu_1\), and its second marginal \(\gamma_2\) need not equal \(\mu_2\). The terms \(D_{F_i}(\gamma_i\|\mu_i)\) charge the amount by which the transported mass differs from the available mass. Thus unbalanced OT combines two mechanisms from this text: coupling geometry and convex density-ratio penalties.

\begin{proposition}[Balanced OT as a hard-constraint case]
\label{prop:entropy-transport-balanced}
Let
\[
    I_1(s)=
    \begin{cases}
    0, & s=1,\\
    \infty, & s\neq 1.
    \end{cases}
\]
If \(F_1=F_2=I_1\), the value is the Kantorovich infimum over plans with the two exact marginals (with the empty infimum understood as \(+\infty\)). Such plans exist exactly when the input masses agree. Even then, whether any plan has finite objective depends on \(c\).
\end{proposition}

\begin{proof}
Because \(I'_{1,\infty}=+\infty\), the divergence is finite only if \(\gamma_i\ll\mu_i\); the density must be one \(\mu_i\)-almost everywhere. Hence both penalties vanish on the exact-marginal plans and exclude all others. Total masses must agree, and for a common mass \(m>0\) the plan \(m^{-1}\mu_1\otimes\mu_2\) has the desired marginals; for \(m=0\) use the zero plan. These are existence arguments for couplings, not finite-cost certificates. For example, with positive masses concentrated at two sites joined only by a cost \(+\infty\), the unique exact-marginal plan has infinite cost.
\end{proof}

\begin{definition}[Entropy transport on finite ground sets]
Take \(X_1=\{x_1,\ldots,x_n\}\) and \(X_2=\{y_1,\ldots,y_m\}\) as the ground sets with distinct listed sites. Let
\[
    \mu_1=\sum_{i=1}^n a_i\delta_{x_i},
    \qquad
    \mu_2=\sum_{j=1}^m b_j\delta_{y_j},
\]
where \(a_i,b_j>0\), and let \(C_{ij}=c(x_i,y_j)\). A finite unbalanced transport plan is a nonnegative matrix \(\Gamma\in\mathbb R_+^{n\times m}\). Its relaxed row and column marginals are
\[
    r_i(\Gamma)=\sum_{j=1}^m\Gamma_{ij},
    \qquad
    s_j(\Gamma)=\sum_{i=1}^n\Gamma_{ij}.
\]
The finite entropy-transport value is
\[
    \inf_{\Gamma\geq0}
    \left\{
        \sum_{i=1}^n a_i F_1\!\left(\frac{r_i(\Gamma)}{a_i}\right)
        +
        \sum_{j=1}^m b_j F_2\!\left(\frac{s_j(\Gamma)}{b_j}\right)
        +
        \sum_{i=1}^n\sum_{j=1}^m C_{ij}\Gamma_{ij}
    \right\}.
\]
\end{definition}

This is a convex problem on nonnegative matrices, not on \(U(a,b)\). Entries with \(C_{ij}=+\infty\) must vanish for finite objective, using \(0\cdot\infty=0\). On larger ground sets, the matrix formula applies to the problem restricted to the listed sites. For superlinear \(F_i\), every finite-value plan is forced onto the input supports by domination. With finite recession slopes, mass outside those supports can be permitted at a finite singular penalty, so a restriction to the listed sites is a modeling decision.

\begin{theorem}[Existence under coercive entropy-transport assumptions]
\label{thm:entropy-transport-existence}
In Definition~\ref{def:entropy-transport}, take Polish ground spaces with their Borel structures, lower semicontinuous \(c\), and a finite-value competitor. Assume either
\begin{enumerate}
    \item \(F'_{1,\infty}=F'_{2,\infty}=+\infty\); or
    \item each finite cost sublevel \(\{c\leq L\}\) is compact and \(F'_{1,\infty}+F'_{2,\infty}+\inf c>0\).
\end{enumerate}
Then \(J\) attains its infimum, and the minimizing set is compact for weak convergence of finite measures and is convex. This is the Polish-space case of \cite[Theorem~3.3]{liero_mielke_savare_2018}.
\end{theorem}

\begin{proof}
For case (1), each finite-objective marginal has a density \(r_i\) relative to \(\mu_i\). Given \(A>0\), superlinearity gives a constant \(B_i(A)\ge0\) such that \(F_i(s)\ge As-B_i(A)\) for all \(s\). On the sublevel \(J\le R\), for any Borel set \(E\subset X_i\),
\[
    A\gamma_i(E)\le R+B_i(A)\mu_i(E).
\]
Taking \(E=X_i\) gives a total-mass bound. For tightness, first make \(R/A\) small and then take \(E\) to be the complement of a compact set with small \(\mu_i\)-mass. The two compact marginal sets yield tightness on their product.

For case (2), choose finite slopes \(A_i\ge0\) below \(F'_{i,\infty}\) when that slope is positive (take \(A_i=0\) for zero slope), and a finite \(q\le\inf c\), \(q\ge0\), with \(A_1+A_2+q>0\). The affine bounds \(F_i(s)\ge A_i s-B_i\) extend to the divergences because the singular penalty is at least \(A_i\) per unit mass. Thus, with \(m=\gamma(X_1\times X_2)\),
\[
    J(\gamma)\ge (A_1+A_2+q)m-\sum_i B_i\mu_i(X_i).
\]
For \(L>0\), the mass outside \(\{c\le L\}\) is at most \(R/L\) on \(J\le R\). This yields tightness in the second case.

In either case, boundedness and tightness give relative weak compactness by Prokhorov's theorem for finite measures. The marginal maps are weakly continuous, the entropy terms are weakly lower semicontinuous by \cite[Theorem~2.7]{liero_mielke_savare_2018}, and Portmanteau applies to the nonnegative cost. A minimizing sequence in a finite sublevel has an optimal limit; the same bounds and closedness make the minimizers weakly compact. Convexity follows from the two convex penalties and the linear transport integral on the finite-value domain.
\end{proof}

Lower semicontinuity matters even on one site. If it is dropped and both entropies are instead \(F(0)=1\), \(F(s)=0\) for \(s>0\), the functions remain convex with \(F(1)=0\). With unit input masses and cost one, plan mass \(g>0\) has objective \(g\), whereas \(g=0\) has objective two. The infimum zero is not attained.

\begin{warning}[Entropy relaxation is not entropic regularization]
Marginal entropy relaxes the constraints. Plan entropy regularizes the coupling and need not relax any constraint. The two modifications can be combined. When marginals are relaxed, changing the plan-entropy reference from counting measure to the product of the input measures is not in general an additive constant: the row and column sums in that correction now vary with the plan.
\end{warning}

\begin{proposition}[Duality for logarithmic entropy transport]
\label{prop:log-entropy-transport-dual}
Take \(F_1=F_2=F_{\rm KL}\), where \(F_{\rm KL}(s)=s\log s-s+1\) with \(F_{\rm KL}(0)=1\). If \(\varphi,\psi\) are bounded measurable real potentials satisfying
\[
    \varphi(x_1)+\psi(x_2)\leq c(x_1,x_2)
    \qquad\text{for all }(x_1,x_2),
\]
then every nonnegative finite plan satisfies
\[
\begin{aligned}
    J(\gamma)
    &\qquad\geq
    \int_{X_1}(1-e^{-\varphi})\,d\mu_1
    +
    \int_{X_2}(1-e^{-\psi})\,d\mu_2.
\end{aligned}
\]
On Polish ground spaces with lower semicontinuous \(c\), the supremum of this lower bound over such pairs equals the primal value. It suffices to take simple lower semicontinuous potentials (finite range). The statement concerns the supremum and does not promise a bounded maximizing pair.
\end{proposition}

\begin{proof}
The right-hand side is finite. If \(J(\gamma)=+\infty\) the claim holds immediately. Otherwise both marginals are dominated, since \(F'_{{\rm KL},\infty}=+\infty\). For \(r_i=d\gamma_i/d\mu_i\), the conjugate \(F_{\rm KL}^*(u)=e^u-1\) gives
\[
    F_{\rm KL}(r_1)+r_1\varphi\geq 1-e^{-\varphi},
    \qquad
    F_{\rm KL}(r_2)+r_2\psi\geq 1-e^{-\psi},
\]
using \(u=-\varphi\) and \(u=-\psi\) respectively. Integrate these inequalities against the corresponding input measures. The two linear terms sum to \(\int(\varphi(x_1)+\psi(x_2))\,d\gamma\leq\int c\,d\gamma\). They are integrable by boundedness, proving the lower bound.

For strong duality, apply \cite[Theorem~4.11 and Eqs.~(4.9)--(4.12)]{liero_mielke_savare_2018}. Both entropies are superlinear, the zero plan has finite value, and \(-F_{\rm KL}^*(-\,\cdot\,)\) is finite on the whole real line. Thus the source's simple lower semicontinuous class has only the pointwise cost constraint in this case. Its supremum equals the primal value by the cited theorem; weak duality then gives the same supremum over all bounded measurable admissible pairs.
\end{proof}

\begin{example}[Logarithmic entropy transport between weighted Diracs]
\label{ex:entropy-transport-weighted-diracs}
Let \(\mu_1=a\delta_x\), \(\mu_2=b\delta_y\), and \(a,b>0\). Finiteness forces the plan to be supported on \((x,y)\). Write \(c_0=c(x,y)\); for \(c_0<\infty\) the objective at mass \(g\ge0\) is
\[
    aF_{\rm KL}(g/a)+bF_{\rm KL}(g/b)+c_0g .
\]
Its derivative for \(g>0\) is \(\log(g/a)+\log(g/b)+c_0\), strictly increasing from \(-\infty\) to \(+\infty\). Thus
\[
    g_*=\sqrt{ab}\,e^{-c_0/2},
    \qquad
    J(g_*\delta_{(x,y)})=a+b-2g_* .
\]
If \(c_0=+\infty\) or one of the masses is zero, only the zero plan has finite objective, giving value \(a+b\). At the same site with zero cost, the formula reduces to \((\sqrt a-\sqrt b)^2\), including the zero-mass cases.
\end{example}

\begin{proposition}[Scaling for a regularized finite KL model]
\label{prop:finite-unbalanced-scaling}
In the finite model, let \(a_i,b_j>0\), all \(C_{ij}<\infty\), and let \(\rho_1,\rho_2,\varepsilon>0\). Use marginal penalties \(\rho_iD_{F_{\rm KL}}\) and add the plan entropy \(\varepsilon\sum_{i,j}\Gamma_{ij}(\log\Gamma_{ij}-1)\) to the cost. This differs from finite-measure KL relative to the all-ones array by a fixed constant. Put \(K_{ij}=e^{-C_{ij}/\varepsilon}\). The unique optimum has the form \(\Gamma=\operatorname{diag}(u)K\operatorname{diag}(v)\), found by alternating
\[
    u=\left(\frac{a}{Kv}\right)^{\rho_1/(\rho_1+\varepsilon)},
    \qquad
    v=\left(\frac{b}{K^\top u}\right)^{\rho_2/(\rho_2+\varepsilon)},
\]
with componentwise operations and strictly positive initialization of \(v\). These updates solve the regularized objective, not the unregularized entropy-transport value.
\end{proposition}

\begin{proof}
At a positive plan, the derivative in cell \(ij\) is
\[
    C_{ij}+\varepsilon\log\Gamma_{ij}
       +\rho_1\log(r_i/a_i)+\rho_2\log(s_j/b_j).
\]
Setting it to zero gives the scaled form with \(u_i=(a_i/r_i)^{\rho_1/\varepsilon}\) and \(v_j=(b_j/s_j)^{\rho_2/\varepsilon}\). Inserting \(r_i=u_i(Kv)_i\) and \(s_j=v_j(K^\top u)_j\) yields the displayed updates. The map \(z\mapsto\log(K e^z)\) is \(1\)-Lipschitz in the sup norm: changing every \(z_j\) by at most \(h\) changes each positive sum by a factor between \(e^{-h}\) and \(e^h\). The same holds for \(K^\top\). Hence the map from \(\log v\) to the next \(\log v\) contracts by at most the product of the two exponents, strictly below one. The contraction theorem gives a unique fixed point and convergence from positive initialization. Its positive plan has zero gradient and minimizes the convex objective, including against boundary plans by continuity. Strict convexity of the plan entropy gives uniqueness. See \cite[Algorithm~1 and Table~1]{chizat_peyre_schmitzer_vialard_2018} for the corresponding scaling scheme and broader marginal penalties.
\end{proof}

\begin{theorem}[Hellinger--Kantorovich in unit logarithmic normalization]
\label{thm:hellinger-kantorovich-metric}
Let \((X,d)\) be a complete separable metric space. Use two unit \(F_{\rm KL}\) penalties and the cost
\[
 c_{\rm HK}(x,y)=
 \begin{cases}
 -2\log\cos d(x,y),& d(x,y)<\pi/2,\\
 +\infty,& d(x,y)\ge\pi/2.
 \end{cases}
\]
Then \(\mathrm{HK}=\bigl(\operatorname{ET}_{F_{\rm KL},F_{\rm KL},c_{\rm HK}}\bigr)^{1/2}\) is a metric on finite nonnegative Borel measures, including the zero measure. Its square is the optimal squared transport cost among probability plans on the metric cone \(\mathfrak C(X)\) whose two homogeneous marginals are the given measures.
\end{theorem}

\begin{proof}[Proof of metricity, using the cone representation]
The cone consists of points \([x,r]\) with \(x\in X,r\ge0\), identifying all points with \(r=0\) at the apex. Its squared distance is
\[
 d_{\mathfrak C}([x,r],[y,s])^2
    =r^2+s^2-2rs\cos\bigl(d(x,y)\wedge\pi\bigr).
\]
For a probability lift \(\alpha\) with finite second radial moment, its homogeneous marginal \(\mathfrak h_2\alpha\) integrates a bounded Borel test \(f\) as \(\int r^2 f(x)\,\alpha(d[x,r])\), with zero contribution from the apex. A probability plan on two cone copies is admissible when applying this map to its two marginals gives the prescribed base measures. The minimum of \(\int d_{\mathfrak C}^2\) is attained and equals the entropy-transport value by \cite[Theorems~7.6 and~7.20]{liero_mielke_savare_2018}. The cone's angular cutoff at \(\pi\) is not the cutoff at \(\pi/2\) in \(c_{\rm HK}\).

Symmetry follows by transposition; an attained zero-cost plan is diagonal on the cone, so its two homogeneous marginals agree. Conversely, a diagonal lift plan costs zero. For the triangle inequality use the compatible-lift result \cite[Corollary~7.13]{liero_mielke_savare_2018}: for three base measures one can choose three lifts \(\alpha_1,\alpha_2,\alpha_3\) so that \(W_2^{\mathfrak C}(\alpha_i,\alpha_{i+1})=\mathrm{HK}(\mu_i,\mu_{i+1})\) for \(i=1,2\). Two arbitrarily chosen optimal pairwise lift plans need not share a lift of the middle measure. With the compatible lifts,
\[
\begin{aligned}
    \mathrm{HK}(\mu_1,\mu_3)
    &\le W_2^{\mathfrak C}(\alpha_1,\alpha_3)\\
    &\le W_2^{\mathfrak C}(\alpha_1,\alpha_2)
          +W_2^{\mathfrak C}(\alpha_2,\alpha_3)
     =\mathrm{HK}(\mu_1,\mu_2)+\mathrm{HK}(\mu_2,\mu_3).
\end{aligned}
\]
The first inequality uses admissibility of cone couplings of the specified lifts, and the second is the usual Wasserstein inequality on the cone.
\end{proof}

Example~\ref{ex:entropy-transport-weighted-diracs} gives the explicit check
\[
    \mathrm{HK}^2(a\delta_x,b\delta_y)
       =a+b-2\sqrt{ab}\cos\bigl(d(x,y)\wedge\pi/2\bigr).
\]
Below the cutoff some mass may be transported for the optimal plan; at and beyond it, the logarithmic transport plan has zero mass. Even for three masses at one site, \(\mathrm{HK}^2\) can fail the triangle inequality: masses \(1,4,9\) give squared costs \(1,1,4\).

\paragraph{Dynamic normalization.}
On Euclidean \(\mathbb R^d\), this same unit-normalized squared distance is the minimum action
\[
    \mathrm{HK}^2(\mu_0,\mu_1)
      =\min \int_0^1\!\int_{\mathbb R^d}
                   \bigl(|v_t(x)|^2+\tfrac14 |w_t(x)|^2\bigr)\,\mu_t(dx)\,dt .
\]
The admissible triples consist of a weakly continuous curve of finite nonnegative measures with endpoints \(\mu_0,\mu_1\), and Borel fields of finite action satisfying \(\partial_t\mu_t+\nabla\cdot(v_t\mu_t)=w_t\mu_t\) in distributions \cite[Theorem~8.18]{liero_mielke_savare_2018}. The source term describes mass change. Chizat et al.\ use the action \(\tfrac12\int (|v|^2+\delta^2|w|^2)\,d\mu\,dt\) for squared Wasserstein--Fisher--Rao on a compact convex Euclidean domain with nonempty interior and no flux through the boundary \cite[Definitions~2.1 and~5.5]{chizat_peyre_schmitzer_vialard_2018_dynamic}. Their static entropy-transport problem has cost \(-2\log\cos(|x-y|/(2\delta))\) below the angular cutoff \(\pi/2\) and value \(\mathrm{WFR}_{\delta}^2/(2\delta^2)\) \cite[Corollary~5.9]{chizat_peyre_schmitzer_vialard_2018_dynamic}. At \(\delta=1/2\) this cost is \(c_{\rm HK}\), so our squared \(\mathrm{HK}\) equals \(2\mathrm{WFR}_{1/2}^2\) in their convention. The static problems on the domain and on \(\mathbb R^d\) agree for those inputs because finite-objective plans cannot leave the endpoint supports.

\begin{warning}[Not every unbalanced OT objective is a metric]
Some unbalanced formulations produce genuine metric structures, such as Hellinger-Kantorovich/Wasserstein-Fisher-Rao distances under appropriate assumptions. Others are useful convex optimization objectives or statistically motivated discrepancies without a triangle inequality. Metric status depends on the mass-variation penalty, the ground cost, the exponent, and sometimes a cone or dynamic formulation. It should be proved or cited, not inferred from the words ``optimal transport.''
\end{warning}

\section{Gromov-Wasserstein}
\label{sec:gromov-wasserstein}

The Wasserstein distance compares probability laws on a common ground space. Gromov--Wasserstein comparison is different: the two objects may live on unrelated spaces, and the discrepancy compares their internal metric structures. This makes it suitable for graphs, shapes, object spaces, and heterogeneous data sets where there is no canonical point-to-point ground cost across the two supports \cite{chowdhury_needham_2020,weitkamp_proksch_tameling_2020}.

\begin{definition}[Compact metric-measure space]
A compact metric-measure space is a triple
\[
    \mathbb X=(X,d_X,\mu_X),
\]
where \((X,d_X)\) is a compact metric space and \(\mu_X\in\mathcal P(X)\) is a Borel probability measure. In many metric statements one either assumes \(\mu_X\) has full support or works with the support \(\operatorname{supp}\mu_X\).
\end{definition}

Two compact metric-measure spaces \(\mathbb X=(X,d_X,\mu_X)\) and \(\mathbb Y=(Y,d_Y,\mu_Y)\) are \emph{mm-isomorphic} if there is a surjective isometry
\[
    T:\operatorname{supp}\mu_X\to \operatorname{supp}\mu_Y
\]
such that \(T_\#\mu_X=\mu_Y\). A coupling places no mass outside the product of the two supports, so points outside the supports play no role. On the supports the comparison still records masses and the full distance relationships, not just the list of pairwise distances.

\begin{definition}[Distortion of a coupling]
For \(1\leq p<\infty\) and \(\pi\in\Pi(\mu_X,\mu_Y)\), the \(p\)-distortion of \(\pi\) is
\[
    \operatorname{dis}_p(\pi)
    =
    \left(
    \int_{(X\times Y)^2}
    \left|
        d_X(x,x')-d_Y(y,y')
    \right|^p
    \,\pi(dx,dy)\,\pi(dx',dy')
    \right)^{1/p}.
\]
The integrand compares pairwise distances inside \(X\) with pairwise distances inside \(Y\), after matching \(X\)-points to \(Y\)-points through \(\pi\).
\end{definition}

\begin{definition}[Gromov--Wasserstein distance]
\label{def:compact-gw}
For compact metric-measure spaces \(\mathbb X,\mathbb Y\) and \(1\le p<\infty\), define
\[
    \operatorname{GW}_p(\mathbb X,\mathbb Y)
    =
    \inf_{\pi\in\Pi(\mu_X,\mu_Y)}
    \operatorname{dis}_p(\pi).
\]
In M\'emoli's convention \cite[Eq.~(5.9)]{memoli_2011_gw_object_matching}, \(D_p=\tfrac12\operatorname{GW}_p\) for full-support compact spaces, so \(D_p^p=2^{-p}\operatorname{GW}_p^p\). The notes use the unhalved convention throughout.
\end{definition}

The powered objective is quadratic in the coupling because the law \(\pi\otimes\pi\) appears. This differs from the linear objective of ordinary Kantorovich transport. The benefit is intrinsic comparison: \(X\) and \(Y\) need not be embedded in a common ambient space.

\begin{theorem}[Existence of an optimal GW coupling]
\label{thm:compact-gw-existence}
Under Definition~\ref{def:compact-gw}, there exists \(\pi^\star\in\Pi(\mu_X,\mu_Y)\) such that
\[
    \operatorname{GW}_p(\mathbb X,\mathbb Y)
    =
    \operatorname{dis}_p(\pi^\star).
\]
\end{theorem}

\begin{proof}
The coupling set contains the product of the marginals. It is weakly compact because \(X\times Y\) is compact and the marginal constraints are closed under weak convergence. The function
\[
    ((x,y),(x',y'))
    \mapsto
    |d_X(x,x')-d_Y(y,y')|^p
\]
is bounded and continuous on \((X\times Y)^2\). If \(\pi_n\Rightarrow\pi\), then \(\pi_n\otimes\pi_n\Rightarrow\pi\otimes\pi\): convergence holds on products of continuous functions of the two pairs, and their finite linear span is uniformly dense by Stone--Weierstrass. Thus the powered objective is continuous and attains its minimum.
\end{proof}

\begin{theorem}[Metric status on quotient metric-measure spaces]
\label{thm:compact-gw-quotient}
For \(1\leq p<\infty\), \(\operatorname{GW}_p\) is a pseudometric on compact metric-measure spaces before taking the quotient, with zero distance exactly for mm-isomorphic spaces. It is invariant under mm-isomorphisms and induces a metric on the equivalence classes of measured supports. Compare \cite[Theorem~5.1(a) and Section~10.1]{memoli_2011_gw_object_matching}.
\end{theorem}

\begin{proof}
Nonnegativity follows from the integrand and symmetry from transposing a plan. Measured isometries push feasible plans to feasible plans with the same cost, in both directions. An mm-isomorphism \(T\) gives a zero-cost plan \((\operatorname{id},T)_\#\mu_X\).

For the triangle inequality choose optimal couplings \(\pi_{XY}\) and \(\pi_{YZ}\). By Lemma~\ref{lem:transport-gluing}, there is a law \(\lambda\) on \(X\times Y\times Z\) with these two pair marginals. Let \(\pi_{XZ}\) be its first and third marginal. For two independent triples \((x,y,z),(x',y',z')\) with law \(\lambda\),
\[
\begin{aligned}
    |d_X(x,x')-d_Z(z,z')|
    &\leq
    |d_X(x,x')-d_Y(y,y')|  \\
    &\quad+
    |d_Y(y,y')-d_Z(z,z')|.
\end{aligned}
\]
Minkowski's inequality under \(\lambda\otimes\lambda\) gives
\[
    \operatorname{dis}_p(\pi_{XZ})
    \leq
    \operatorname{dis}_p(\pi_{XY})
    +
    \operatorname{dis}_p(\pi_{YZ}).
\]
The left side bounds \(\operatorname{GW}_p(\mathbb X,\mathbb Z)\) from above; the two right-hand terms are the other two GW distances.

For the converse, let \(\pi\) attain zero distortion and let \(S=\operatorname{supp}\pi\). The continuous nonnegative integrand vanishes on all of \(S\times S\): positivity at a pair of support points would persist on a product of neighborhoods of positive \(\pi\)-mass. The projection of \(S\) onto \(X\) is compact and has full \(\mu_X\)-mass, so contains \(\operatorname{supp}\mu_X\). Conversely a point of \(S\) cannot project outside \(\operatorname{supp}\mu_X\), since it would have a neighborhood of zero \(\pi\)-mass. The same argument applies to \(Y\). If \((x,y),(x,\tilde y)\in S\), vanishing distortion gives \(d_Y(y,\tilde y)=d_X(x,x)=0\), so \(y=\tilde y\). Interchanging the roles gives uniqueness in the other coordinate. Hence \(S\) is the graph of a bijection \(T\) of the two supports. The distortion equality for every two graph points says that \(T\) is an isometry. The two marginal identities then give \(T_\#\mu_X=\mu_Y\). No arbitrary removal of additional null sets is needed.
\end{proof}

\subsection{Finite Objectives and What Solvers Certify}

\begin{definition}[Finite GW problem]
\label{def:finite-gw}
Let \(X=\{x_1,\ldots,x_n\}\), \(Y=\{y_1,\ldots,y_m\}\), let \(a\in\Delta_n\), \(b\in\Delta_m\), and let
\[
    D^X_{ik}=d_X(x_i,x_k),
    \qquad
    D^Y_{j\ell}=d_Y(y_j,y_\ell).
\]
The finite coupling polytope is
\[
    U(a,b)=
    \left\{
    \Pi\in\mathbb R_+^{n\times m}:
    \Pi\mathbf 1_m=a,\;
    \Pi^\top\mathbf 1_n=b
    \right\}.
\]
For \(1\le p<\infty\),
\[
    \operatorname{GW}_p^p(\mathbb X,\mathbb Y)
    =
    \min_{\Pi\in U(a,b)}
    \sum_{i,k=1}^n
    \sum_{j,\ell=1}^m
    |D^X_{ik}-D^Y_{j\ell}|^p
    \Pi_{ij}\Pi_{k\ell}.
\]
\end{definition}

\paragraph{Derivation.}
A coupling \(\pi\) between the two finite measures has the form
\[
    \pi=\sum_{i=1}^n\sum_{j=1}^m \Pi_{ij}\delta_{(x_i,y_j)}
\]
with \(\Pi\in U(a,b)\). Substituting this atomic measure into the distortion integral replaces the double integral over \((X\times Y)^2\) by the displayed four-index sum. Conversely every matrix in \(U(a,b)\) defines such a coupling. Write \(G_p(\Pi)\) for the powered cost of a plan (before minimizing).

For \(p=2\), expanding the square and summing the terms that depend on only one space gives, on \(U(a,b)\),
\[
\begin{aligned}
   G_2(\Pi)
   &=\sum_{i,k}(D^X_{ik})^2 a_i a_k
      +\sum_{j,\ell}(D^Y_{j\ell})^2 b_j b_\ell\\
   &\quad -2\langle D^X\Pi D^Y,\Pi\rangle_{\mathrm F}.
\end{aligned}
\]
Here \(\langle\cdot,\cdot\rangle_{\mathrm F}\) is the entrywise inner product and the distance matrices are symmetric. The first two terms are fixed, and the remaining matrix products take \(O(n^2m+nm^2)\) dense arithmetic per evaluation, not counting optimization. For a linearization on the polytope one can differentiate the last term, giving \(-4D^X\Pi D^Y\). This uses the formula on feasible directions, not off the polytope.

A conditional-gradient step computes \(T\in\arg\min_{U(a,b)}\langle\nabla G_2(\Pi),T\rangle_{\rm F}\) by a linear transport solve and searches along \((1-t)\Pi+tT\), \(0\le t\le1\). The linear oracle is the same as for ordinary transport, but the objective used for line search is quadratic \cite[Algorithm~1 with structural weight one]{vayer_etal_2019_fgw_graphs}. Any feasible iterate gives an upper bound on the exact minimum when evaluated with the unregularized cost. A zero linearization gap, \(\langle\nabla G_2(\Pi),\Pi-T\rangle_{\rm F}=0\), only certifies first-order stationarity.

\begin{counterexample}[A stationary point above the exact minimum]
\label{ex:gw-stationary-not-optimal}
Take identical uniform two-point metric spaces with interpoint distance one. Their two permutation plans have zero cost. Every feasible matrix has diagonal entries \(u\) and off-diagonal entries \(1/2-u\), for \(0\le u\le1/2\). The integrand is one exactly when the two within-space comparisons disagree about equality of their points. Summing these two events gives \(G_2(\Pi)=8u(1/2-u)\). At the independent plan \(u=1/4\), the first derivative along the feasible interval is zero, so the linearization gap is zero. Yet \(G_2(\Pi)=1/2\), strictly above the global minimum zero. This also proves nonconvexity.
\end{counterexample}

\begin{example}[One point versus two points]
Let \(\mathbb X\) be a one-point space with mass one. Let \(\mathbb Y\) have two points, each of mass \(1/2\), with distance \(d>0\) between them. There is only one coupling between \(\mu_X\) and \(\mu_Y\). The \(X\)-distance is always \(0\). Under two independent draws from the coupling, the two \(Y\)-points differ with probability \(1/2\). Hence
\[
    \operatorname{GW}_p^p(\mathbb X,\mathbb Y)
    =
    \frac12 d^p,
    \qquad
    \operatorname{GW}_p(\mathbb X,\mathbb Y)
    =
    2^{-1/p}d.
\]
This calculation shows that GW detects nontrivial internal geometry even when one side has no spatial variation.
\end{example}

\begin{example}[Two uniform two-point spaces]
Let their positive interpoint distances be \(r\) and \(s\). Under two independent draws from any coupling, the events \(A\) and \(B\) that the points differ in the first and second space each have probability \(1/2\). Writing \(z=\mathbb P(A\cap B)\), the powered cost is
\[
    z|r-s|^p+(\tfrac12-z)(r^p+s^p).
\]
Since \(|r-s|^p<r^p+s^p\), the minimum occurs at the largest possible \(z\), namely \(1/2\), realized by either permutation coupling. The distance is \(2^{-1/p}|r-s|\).
\end{example}

\begin{example}[Relabeling invariance]
Let \(X=\{x_1,\ldots,x_n\}\) and \(Y=\{y_1,\ldots,y_n\}\), with equal weights after a permutation \(\sigma\). If
\[
    d_Y(y_{\sigma(i)},y_{\sigma(k)})=d_X(x_i,x_k)
    \qquad
    \text{for all }i,k,
\]
then the permutation coupling \(\Pi_{i,\sigma(i)}=a_i\) has zero distortion. Therefore \(\operatorname{GW}_p(\mathbb X,\mathbb Y)=0\). The two labeled spaces may look different as data files, but they represent the same metric-measure object.
\end{example}

\begin{example}[Why this is not ordinary Wasserstein]
On the real line, let \(P\) be uniform on \(\{0,1\}\) and \(Q\) its translate by \(t\neq0\). Translation preserves the internal distances and the weights, so the two measured supports have GW distance zero. In the common ambient line, \(W_p(P,Q)=|t|\): the translation plan realizes this cost and Jensen's inequality bounds any plan below by the absolute difference of the means. On unrelated ambient spaces ordinary \(W_p\) would first require a cross-space ground cost, whereas GW uses only the intrinsic distances and masses.
\end{example}

\subsection{Lower Bounds and Empirical Values}

Let \(\nu_X=(d_X)_\#(\mu_X\otimes\mu_X)\) and define \(\nu_Y\) likewise. Under \(\pi\otimes\pi\) the joint law of the two internal distances couples \(\nu_X,\nu_Y\). Its powered cost is \(\operatorname{dis}_p(\pi)^p\), so
\[
       W_p(\nu_X,\nu_Y)\le \operatorname{GW}_p(\mathbb X,\mathbb Y).
\]
This one-dimensional relaxation allows couplings of the scalar distances that need not come from two draws of a common point coupling. Conversely, disintegrating each product measure given its scalar distance lifts any scalar coupling to a coupling of the two product measures with the same cost. Thus \(W_p(\nu_X,\nu_Y)\) is the unhalved version of the second lower bound in \cite[Section~6.2]{memoli_2011_gw_object_matching}.

\begin{counterexample}[Distance distributions do not identify objects]
Give the six-cycle and the disjoint union of two triangles the uniform vertex measures. Use distance one for edges, two for distinct nonedges, and zero on the diagonal; these are metrics by the triangle inequality since all nonzero distances lie in \([1,2]\). Each graph has six unordered edges and hence distance probabilities \(1/6,1/3,1/2\) at \(0,1,2\). The scalar lower bound is zero. An isometry would preserve the edges (precisely the pairs at distance one), which is impossible since one graph is connected and the other is not. The exact GW distance is therefore positive.
\end{counterexample}

\begin{proposition}[Stability for measures on fixed ground spaces]
\label{prop:gw-fixed-ground-stability}
Fix compact metric spaces \(X,Y\), \(1\le p<\infty\), and write \(\mathbb X_P=(X,d_X,P)\), \(\mathbb Y_Q=(Y,d_Y,Q)\). For two probability laws on each space,
\[
\begin{aligned}
 &|\operatorname{GW}_p(\mathbb X_P,\mathbb Y_Q)
       -\operatorname{GW}_p(\mathbb X_{P'},\mathbb Y_{Q'})|\\
 &\qquad\le 2 W_p(P,P')+2 W_p(Q,Q'),
\end{aligned}
\]
where each Wasserstein distance on the right uses its own ground metric.
\end{proposition}

\begin{proof}
For two coupled draws \((x,\tilde x),(x',\tilde x')\) of laws on \(X\), the difference between \(d_X(x,x')\) and \(d_X(\tilde x,\tilde x')\) is bounded in absolute value by \(d_X(x,\tilde x)+d_X(x',\tilde x')\). Taking \(L^p\) norms and minimizing over the law of the coupled draw gives \(\operatorname{GW}_p(\mathbb X_P,\mathbb X_{P'})\le 2W_p(P,P')\); compare \cite[Theorem~5.1(c)]{memoli_2011_gw_object_matching} in the halved normalization. Use the quotient triangle inequality and repeat on \(Y\).
\end{proof}

For i.i.d.\ samples of each fixed input law, the empirical laws converge weakly almost surely and hence in \(W_p\) on the corresponding compact ground spaces. Thus the exact empirical optimum is a consistent estimator of the population GW value. This does not control the numerical solver's error or identify a limiting distribution for the optimal value or its plan. Weitkamp et al.\ \cite{weitkamp_proksch_tameling_2020} develop inference for a possibly trimmed statistic built from pairwise distance distributions, not a limit theorem for the optimizer of full GW.

\subsection{Three Changes to the Objective}

\paragraph{Feature and structure together.}
For finite objects with feature vectors \(f_i,g_j\) in a common feature metric \(d_F\), one fused objective is
\[
    \min_{\Pi\in U(a,b)}
        \left\{(1-\alpha)\sum_{ij}d_F(f_i,g_j)^p\Pi_{ij}
               +\alpha G_p(\Pi)\right\},
         \qquad 0\le\alpha\le 1.
\]
This is the finite choice with outer exponent one and inner exponent \(p\) in \cite[Definition~8]{vayer2018FGWFoundations}. At \(\alpha=0\) only the feature laws matter; at \(\alpha=1\) it is the powered GW cost. Intermediate weights use one plan to explain both features and structure, useful when a relabeling preserves geometry but changes attached features.

\paragraph{Plan regularization.}
For positive finite marginals, adding entropy gives the target
\[
    \min_{\Pi\in U(a,b)} \{G_2(\Pi)+\varepsilon\KL(\Pi\|a\otimes b)\}.
\]
At these fixed marginals the product-KL and negative-entropy conventions differ by a constant. Entropy enables scaling steps in certain algorithms \cite[Section~2.3]{peyre_cuturi_solomon_2016_gw}, but the regularized objective is not generally convex. In Counterexample~\ref{ex:gw-stationary-not-optimal}, each permutation plan has KL \(\log 2\), while the independent midpoint has KL zero and distortion cost \(1/2\). Thus for \(\varepsilon\log 2<1/2\) the regularized objective also fails convexity. A solver's regularized objective value is not a certificate for the exact unregularized minimum.

\paragraph{Marginal relaxation.}
With finite nonnegative measures instead of probability laws, one unbalanced variant uses the same powered distortion integral \(G_p(\pi)\) but drops the exact marginal constraints:
\[
\begin{aligned}
    \inf_{\pi\in\mathcal M_+(X\times Y)}
    \bigl\{G_p(\pi)
       &+\rho D_{F_{\rm KL}}(\pi_1^{\otimes 2}\|\mu_X^{\otimes 2})\\
       &+\rho D_{F_{\rm KL}}(\pi_2^{\otimes 2}\|\mu_Y^{\otimes 2})\bigr\},
       \qquad \rho>0.
\end{aligned}
\]
Here \(F_{\rm KL}\) is the finite-measure entropy of Section~\ref{sec:unbalanced-transport}. This specializes Definition 1 of \cite{sejourne2020UnbalancedGW}. The tensorization makes the marginal penalties scale quadratically when plan and inputs are all scaled by the same factor, matching the distortion integral. The penalized discrepancy is distinct from that paper's separately constructed conic metric; its value is not identified with that metric.

\section{Comparing the Transport Objectives}

Table~\ref{tab:transport-targets} compares the actual objective values,
not the names of the algorithms. These are different ways to change
the problem: put a penalty on the plan, subtract self-costs, project
the laws, relax the marginals, or compare internal distances.

\begin{table}[!htbp]
\centering
\small
\setlength{\tabcolsep}{3pt}
\renewcommand{\arraystretch}{1.18}
\caption{What the transport objectives compare and what a computation returns. A root means a \(p\)-th root unless otherwise indicated.}
\label{tab:transport-targets}
\begin{tabular}{@{}
    >{\raggedright\arraybackslash}p{.146\linewidth}
    >{\raggedright\arraybackslash}p{.219\linewidth}
    >{\raggedright\arraybackslash}p{.174\linewidth}
    >{\raggedright\arraybackslash}p{.175\linewidth}
    >{\raggedright\arraybackslash}p{.201\linewidth}@{}}
\toprule
\textbf{Target} & \textbf{Plans and objective} & \textbf{Root; self-cost} & \textbf{Metric status} & \textbf{What to compute}\\
\midrule
Exact \(W_p\)
& Fixed marginals on one metric ground space; minimize \(d^p\)-cost.
& Take the root; zero diagonal.
& Metric on \(\Pcal_p\); the power can fail the triangle inequality.
& A finite LP or one-dimensional quantile matching gives \(W_p^p\).\\
\addlinespace
Raw entropic OT
& Prescribe marginals; penalize plan KL relative to the product plan.
& No root; self-cost can be positive when \(c=d^p\).
& Not a metric in general.
& Scaling targets the penalized optimum, not the exact OT value.\\
\addlinespace
Sinkhorn divergence
& Subtract half of each raw self-cost from the raw cross-cost.
& No root; zero self-cost by cancellation.
& Separates under Theorem~\ref{thm:sinkhorn-weak-convergence}; triangle can fail.
& Combine three entropic values with common cost and regularization.\\
\addlinespace
Sliced and max-sliced
& Couple projected laws. Average powered costs or maximize rooted costs over directions.
& Root the average, not the rooted maximum. Zero self-cost.
& Metrics on \(\Pcal_p(\mathbb R^d)\); finitely many directions can lose separation.
& Sort projections. Sample the powered average or lower-bound the maximum by a finite search.\\
\addlinespace
Entropy transport
& Minimize cost plus marginal entropies, without fixed marginals.
& No canonical root; zero self-cost on a common ground if \(c(x,x)=0\).
& Not a metric in general.
& Finite convex problem. Fractional scaling uses an extra plan penalty and positivity assumptions.\\
\addlinespace
Hellinger--Kantorovich
& Special logarithmic entropy transport; equivalently a cone transport problem.
& Take the square root; zero diagonal.
& Metric on finite nonnegative measures in Theorem~\ref{thm:hellinger-kantorovich-metric}.
& Use the specific entropy-transport or cone formulation.\\
\addlinespace
Gromov--Wasserstein
& Couple possibly different spaces. Minimize distortion under two draws from the plan.
& Take the root; zero diagonal.
& Metric on compact measured-support isometry classes.
& A feasible plan gives an upper bound; a zero first-order gap does not certify optimality.\\
\bottomrule
\end{tabular}
\end{table}

Marginal penalties are also distinct from \emph{partial transport with
prescribed mass}. In a fixed-mass formulation the plan must satisfy
\(\gamma_i\leq\mu_i\) and \(\gamma(X_1\times X_2)=m\) for a specified
\(0\le m\le\min_i\mu_i(X_i)\); see Figalli
\cite[Section~1]{figalli_2010_partial_transport} for the Euclidean
problem. Entropy transport does not impose those constraints in
general. This chapter does not develop partial transport beyond
this distinction.

\section{Conditional-Transport Viewpoint}
\label{sec:conditional-transport-handoff}

\paragraph{Compare laws at the same input.}
Let \((X,\mathcal X,\mu)\) be an input probability space, let \((Y,d)\)
be Polish, and let \(K,L\) be probability kernels from \(X\) to \(Y\).
Write \(K_x=K(x,\cdot)\) and \(L_x=L(x,\cdot)\).
For \(1\leq p<\infty\), use the class of kernels satisfying
\[
    \int_X\int_Y d(y,y_0)^p\,K_x(dy)\,\mu(dx)<\infty
\]
for a fixed \(y_0\in Y\). This condition is independent of the base
point and makes \(K_x\in\Pcal_p(Y)\) for \(\mu\)-almost every \(x\).
On this class, define
\[
    I_{W_p^p}(K,L;\mu)=\int_X W_p^p(K_x,L_x)\,\mu(dx),
    \qquad
    d_{W_p,p,\mu}(K,L)=I_{W_p^p}(K,L;\mu)^{1/p}.
\]
Each kernel is measurable as a map into the weak Borel space of
probability laws (see Chapter~\ref{chap:preliminaries}).
The optimal \(d^p\)-cost, allowed to be infinite on general laws, is
weakly lower semicontinuous in the marginal pair: along any sequence
with finite cost liminf, take nearly optimal plans along a subsequence
approaching that liminf. Tightness of the convergent marginals makes
the plans tight, and a weak limit has the limiting marginals.
Portmanteau applied to \(d^p\) bounds its cost by the liminf.
Thus the row cost is measurable. Coupling each row to \(\delta_{y_0}\)
and applying the Wasserstein triangle inequality bounds the rooted
row cost by the sum of the two radial \(p\)-moment roots. Minkowski
gives integrability of its \(p\)-th power and also proves the
integrated triangle inequality.
The rooted quantity is a pseudometric before taking the quotient and
a metric modulo \(\mu\)-almost-everywhere equality of kernels: zero
cost forces \(W_p(K_x,L_x)=0\) almost everywhere, and hence equality
of those rows. The powered quantity is generally not a metric for
\(p>1\), as constant
kernels at \(\delta_0,\delta_1,\delta_2\) on the line illustrate.

Pointwise moments alone do not suffice. With uniform \(\mu\) on
\((0,1)\), take \(K_x=\delta_{1/x}\) and \(L_x=\delta_0\)
on \(\mathbb R\). Every row has finite \(p\)-moment, but the powered
row cost \(x^{-p}\) has infinite integral. Lin and Ruszczy\'nski
\cite[author version, Section~3]{lin_ruszczynski_2023_itd} use the same rooted
aggregation, with a polynomial moment-growth class on a metric
input space and an input law of finite \(p\)-moment. The lift above
only assumes integrated output moments for the fixed \(\mu\).

\paragraph{Move inputs, or discard them?}
For finite \(X\), define the joint law \(\mu\circledast K\) by
\((\mu\circledast K)(\{x\}\times A)=\mu(x)K_x(A)\) and the pooled
output law \((\mu\circ K)(A)=\sum_x\mu(x)K_x(A)\).
Minimizing output cost among joint couplings constrained to keep
the inputs equal gives exactly \(I_{W_p^p}\): restrict a plan to each
common-input block and normalize by \(\mu(x)\) at positive-weight
inputs; conversely, combine any row couplings with those weights.
If \(d_X\) is a metric on \(X\) and one instead uses
\[
    \rho_\lambda\big((x,y),(x',z)\big)
       =\big(\lambda^p d_X(x,x')^p+d(y,z)^p\big)^{1/p},
       \qquad \lambda>0,
\]
unrestricted joint transport can trade output movement against
input movement. Its rooted value lies between the Wasserstein
distance of the pooled laws (by projection) and \(d_{W_p,p,\mu}\)
(by testing the matched-input plans).

For an explicit case, let \(X=\{0,1\}\) have the unit metric and
equal weights, and take \(K_x=\delta_x,\ L_x=\delta_{1-x}\) on
\(\mathbb R\). Keeping the inputs costs \(1\) per pair in the powered
objective, while crossing the inputs costs \(\lambda^p\).
The pooled laws coincide. Every joint plan is a mixture of the
two matchings, so its minimum powered cost is
\(\min\{1,\lambda^p\}\). Thus \(0<\lambda<1\) makes both
inequalities strict:
\[
    W_p(\mu\circ K,\mu\circ L)=0
    < W_{p,\rho_\lambda}(\mu\circledast K,\mu\circledast L)=\lambda
    < d_{W_p,p,\mu}(K,L)=1 .
\]
This is the two-input comparison in
\cite[author version, Section~3]{lin_ruszczynski_2023_itd},
written with the input geometry scaled explicitly. Beyond finite \(X\),
assembling nearly optimal row plans requires a measurability argument
for the \emph{plans}, not just for their scalar costs.

\paragraph{From comparison to propagation.}
An average under a fixed \(\mu\) does not by itself bound errors
under a different visitation law. Chapter~\ref{chap:experiment-channel-operator}
explains the role of the actual input laws when composing updates.

\section{Exercises}

The exercises emphasize coupling constraints, moment sensitivity, one-dimensional computation, regularization, projection summaries, and conditional-kernel consequences.

\begin{exercise}[Finite coupling polytope; computation; easy]
\label{ex:ot:coupling-polytope}
For \(P=(1/3,2/3)\) and \(Q=(1/2,1/2)\) on \(\{1,2\}\), parameterize the coupling polytope. Minimize the cost with \(C_{11}=C_{22}=0\), \(C_{12}=2\), \(C_{21}=1\). Find feasible dual potentials that certify your solution.
\end{exercise}

\begin{exercise}[Weak convergence and Wasserstein; proof; medium]
\label{ex:ot:weak-convergence}
Verify that \(P_n=(1-1/n)\delta_0+(1/n)\delta_n\) converges weakly to \(\delta_0\). Compute \(W_p(P_n,\delta_0)\) for every \(1\le p<\infty\).
\end{exercise}

\begin{exercise}[Gluing intuition; construction; medium]
\label{ex:ot:gluing}
On \(\{1,2,3\}\), take \(\pi_{PQ}\) with nonzero entries \(\pi_{PQ}(1,1)=\pi_{PQ}(2,1)=1/4\), \(\pi_{PQ}(3,2)=1/2\). Take \(\pi_{QR}\) with nonzero entries \(\pi_{QR}(1,1)=\pi_{QR}(1,3)=1/4\), \(\pi_{QR}(2,2)=1/2\). Identify the shared marginal and construct the conditional-product triple law. Verify both prescribed pair marginals.
\end{exercise}

\begin{exercise}[Weak Kantorovich duality; proof; medium]
\label{ex:ot:weak-duality}
Let $c:X\times Y\to\mathbb R$ be a measurable cost, let $\alpha\in\mathcal P(X)$ and $\beta\in\mathcal P(Y)$, and suppose $\varphi,\psi$ are integrable functions satisfying $\varphi(x)+\psi(y)\leq c(x,y)$ for all $x,y$. Prove that
\[
    \int\varphi\,d\alpha+\int\psi\,d\beta
    \leq
    \int c\,d\pi
\]
for every $\pi\in\Pi(\alpha,\beta)$.
Why is the cost integral well-defined even when it is not finite? Characterize equality for a fixed feasible plan and feasible potentials.
\end{exercise}

\begin{exercise}[Two-point Kantorovich-Rubinstein duality; computation; medium]
\label{ex:ot:kr-two-point}
Let \(Y=\{0,1\}\) with \(d(0,1)=1\) and let \(P=(a,1-a)\), \(Q=(b,1-b)\). Use Kantorovich--Rubinstein duality to compute \(W_1(P,Q)\); then compute \(W_p(P,Q)\) by examining the primal optimal mismatch. If \(p>1\), compare \(W_p(\delta_0,\delta_1)\) to \(W_p((\delta_0+\delta_1)/2,\delta_1)\) and explain why a fixed witness class cannot give both values.
\end{exercise}

\begin{exercise}[One-dimensional transport; computation; medium]
\label{ex:ot:one-dimensional}
For empirical measures with equal sample sizes on $\mathbb R$, show that the optimal $W_1$ matching pairs order statistics.
\end{exercise}

\begin{exercise}[Barycenter versus mixture; conceptual computation; easy]
\label{ex:ot:barycenter-mixture}
For $P=\delta_0$ and $Q=\delta_2$ on $\mathbb R$ with equal weights and squared Euclidean cost, compute the Wasserstein barycenter and compare it with the ordinary mixture.
\end{exercise}

\begin{exercise}[Nonuniqueness of \(W_1\)-barycenters; proof; medium]
\label{ex:ot:barycenter-nonunique}
Let \(P_1=\delta_0\) and \(P_2=\delta_2\) on \(\mathbb R\), with equal weights and \(p=1\). Prove that the barycenters are precisely the probability laws supported on \([0,2]\).
\end{exercise}

\begin{exercise}[Fixed-support barycenter formulation; derivation; medium]
\label{ex:ot:barycenter-fixed-support}
Derive the shared-weight linear program for finitely supported input laws and prescribed sites. Then take one input \(P=\tfrac34\delta_0+\tfrac14\delta_2\) and use squared Euclidean cost. Compare the minima for unrestricted weights on sites \(\{0,2\}\), selecting one site from \(\{0,2\}\), and moving one site anywhere on the real line. What happens if both sites in the dictionary must be selected with equal weights?
\end{exercise}

\begin{exercise}[Multi-marginal identity; proof; hard]
\label{ex:ot:barycenter-multimarginal}
Prove the weighted variance identity used in Theorem~\ref{thm:barycenter-multimarginal}:
\[
    \sum_{i=1}^m\lambda_i |z-y_i|^2
    =
    |z-B(y_1,\ldots,y_m)|^2
    +
    \sum_{i=1}^m\lambda_i |B(y_1,\ldots,y_m)-y_i|^2,
\]
where \(B(y_1,\ldots,y_m)=\sum_i\lambda_i y_i\). Then explain both directions of the barycenter/plan correspondence: why an optimal multi-marginal plan gives a barycenter, and why gluing pairwise optimal plans over any barycenter \(R\) forces the barycenter coordinate to equal \(B\) almost surely.
\end{exercise}

\begin{exercise}[Sinkhorn diagonal bias; algebra; medium]
\label{ex:ot:sinkhorn-diagonal}
For \(P=(\delta_0+\delta_1)/2\) with unit mismatch cost, parameterize the self-plan by its total off-diagonal mass and compute the KL-regularized self-cost. Then show that the marginal-dependent difference between the two entropy conventions cancels in the debiased divergence for any two finite laws.
\end{exercise}

\begin{exercise}[Sinkhorn scaling equations; derivation; medium]
\label{ex:ot:sinkhorn-scaling}
For strictly positive $a\in\Delta_n$, $b\in\Delta_m$, finite cost matrix $C$, and $\varepsilon>0$, first justify positivity of the optimizer by moving a boundary plan toward \(a\otimes b\). Then derive the first-order condition showing that the optimizer has the form
\[
    \Pi^\varepsilon=\operatorname{diag}(u)K\operatorname{diag}(v),
    \qquad
    K_{ij}=\exp(-C_{ij}/\varepsilon).
\]
Then derive the fixed-point equations
\[
    u=\frac{a}{Kv},
    \qquad
    v=\frac{b}{K^\top u}.
\]
Why are the factors determined only up to a scalar?
\end{exercise}

\begin{exercise}[A one-point diagonal calculation; computation; easy]
\label{ex:ot:sinkhorn-dirac}
Let $P=\delta_x$ and use the entropy convention
\[
    \operatorname{OT}_\varepsilon(P,P)
    =
    \min_{\pi\in\Pi(P,P)}
    \int C\,d\pi+\varepsilon\KL(\pi\,\|\,P\otimes P).
\]
Assume $C(x,x)=0$. Compute the raw diagonal value in both conventions and \(S_\varepsilon(P,P)\). Then compute \(S_\varepsilon(\delta_x,\delta_y)\) when both self-costs are zero. Why can this calculation by itself rule out the triangle inequality for some costs?
\end{exercise}

\begin{exercise}[Finite unbalanced transport objective; formulation; medium]
\label{ex:ot:unbalanced-finite}
On finite ground sets \(X_1=\{x_i\},X_2=\{y_j\}\), with masses \(a_i,b_j>0\) and costs \(C_{ij}=c(x_i,y_j)\), derive the finite entropy-transport objective for the plan matrix \(\Gamma\). To test whether restricting to the input supports is harmless, take both inputs \(\delta_0\) on \(\{0,1\}\), \(F_1(s)=F_2(s)=(1-s)_+\), \(c(0,0)=3\), and all other costs zero. Compare the infima on the input supports and on the full ground spaces.
\end{exercise}

\begin{exercise}[Balanced OT as an indicator-entropy case; proof; medium]
\label{ex:ot:unbalanced-hard-marginals}
Use \(I_1(s)=0\) at \(s=1\) and \(+\infty\) elsewhere, including its singular penalty, to recover the exact marginal constraints. Construct a coupling for arbitrary equal masses, including mass zero. Give an equal-mass instance with no finite-value plan.
\end{exercise}

\begin{exercise}[One-point logarithmic entropy transport; computation; medium]
\label{ex:ot:unbalanced-diracs}
Start with positive masses \(a,b\) on one site at zero cost. Minimize \(aF_{\rm KL}(g/a)+bF_{\rm KL}(g/b)\) and give constant dual potentials with the same value. What changes if the inputs' single sites have cross-cost \(c_0=+\infty\)? Can bounded potentials attain the dual supremum in this case? Finally, verify the unit-normalized dynamic action at one Euclidean site by taking \(m_t=((1-t)\sqrt a+t\sqrt b)^2\), \(v_t=0\), and \(w_t=\dot m_t/m_t\).
\end{exercise}

\begin{exercise}[Finite GW objective; derivation; medium]
\label{ex:ot:gw-finite-objective}
For finite measured spaces with weights \(a,b\) and symmetric distance matrices \(D^X,D^Y\), derive the four-index powered objective from \(\pi\otimes\pi\). When \(p=2\), identify the two terms fixed by the marginals and the matrix product needed to evaluate the remaining term. For two identical uniform unit-distance two-point spaces, calculate the objective and the linearization gap at the independent plan.
\end{exercise}

\begin{exercise}[Relabeling invariance for GW; proof; medium]
\label{ex:ot:gw-relabeling}
Construct a zero-distortion coupling for a permutation preserving masses and distances. Then add an extra zero-mass point at positive distance from every old point on one side, and explain why the GW value stays zero even though the named ground spaces are no longer isometric. Conversely, explain why a finite zero-distortion coupling cannot send the mass at one support point to two distinct support points.
\end{exercise}

\begin{exercise}[One-point versus two-point GW; computation; medium]
\label{ex:ot:gw-one-point}
Compare a one-point probability space to a two-point space with weights \(w,1-w\), \(0<w<1\), and interpoint distance \(d>0\). Compute the rooted value and its power, translate both to M\'emoli's convention, and decide whether the distance-distribution lower bound is exact for this pair.
\end{exercise}

\begin{exercise}[Sliced summaries; protocol design; medium]
\label{ex:ot:sliced-summaries}
Suppose clients hold data in \(\mathbb R^d\). Design a protocol for sharing \(r\) empirical quantiles in each of \(M\) fixed directions. Compare its message length to sending \(n_c\) vectors of dimension \(d\) at comparable precision. For one direction, distinguish the quantile of the pooled law from the weighted mean of client quantiles. Which one-dimensional transport problem does the latter solve when the full quantile functions are known?
\end{exercise}

\begin{exercise}[Sliced contraction; proof; medium]
\label{ex:ot:sliced-contraction}
For \(P,Q\in\mathcal P_p(\mathbb R^d)\) and \(1\le p<\infty\), show that \(\operatorname{SW}_p(P,Q)\leq \operatorname{MSW}_p(P,Q)\leq W_p(P,Q)\). Bound the difference between the rooted directional costs at two directions and use it to give a finite-net certificate for the best searched direction.
\end{exercise}

\begin{exercise}[Unequal empirical quantile matching; computation; medium]
\label{ex:ot:quantile-unequal}
Let \(P\) be the empirical law of \((0,2,2)\) and \(Q\) that of \((1,4)\). Give the mass assigned to each nonzero pair in the common-quantile coupling and calculate \(W_p^p(P,Q)\). For \(p=1\), also give two different optimal plans for the two equally weighted lists \((0,1)\) and \((2,3)\). Why does uncrossing not contradict their coexistence?
\end{exercise}

\begin{exercise}[Dirac sliced Wasserstein; computation; medium]
\label{ex:ot:sliced-diracs}
Let \(P=\delta_0\) and \(Q=\delta_a\) on \(\mathbb R^d\), where \(a\neq0\). Compute \(\operatorname{MSW}_p(P,Q)\). For \(p=2\), compute \(\operatorname{SW}_2(P,Q)\). For \(d\ge2\), is the rooted score from a single uniform random direction an unbiased estimate of \(\operatorname{SW}_2(P,Q)\)?
\end{exercise}

\begin{exercise}[Finite projections can miss differences; counterexample; medium]
\label{ex:ot:sliced-finite-projections}
Give two distinct probability laws on \(\mathbb R^2\) whose projected laws agree along both coordinate axes. Explain why the rooted finite-direction score is a pseudometric rather than a metric there. On these same two directions, use three Diracs to show that the powered score fails the triangle inequality for \(p>1\).
\end{exercise}

\begin{exercise}[Integrated Wasserstein; synthesis; hard]
\label{ex:ot:integrated-wasserstein}
Let \(X=\{0,1\}\) have the unit metric and let \(\mu(\{1\})=q\),
with \(0\le q\le1\). Use \(K_x=\delta_x\) and \(L_x=\delta_{1-x}\)
on \(\mathbb R\), and fix \(1\leq p<\infty\) and \(0<\lambda<1\).
Compute the powered matched-input, unrestricted joint (with
\(\rho_\lambda\)), and pooled costs. How much mass can an optimal
joint plan send across inputs? For which \(q\) are both comparisons
strict? Finally, for general kernels on a finite input set, explain
what zero integrated distance says about a row of weight zero.
\end{exercise}

\section{Further Reading}

\begin{furtherreading}
Read the OT literature by separating geometry, statistics, computation, and variants.

\emph{Core OT and computation.} Peyre and Cuturi \cite{peyre_cuturi_2019} is the recommended first reference for computational OT. It gives the language of couplings, duality, Sinkhorn algorithms, and barycenters in a form suitable for statistics and machine learning readers.

\emph{Statistical behavior.} Panaretos and Zemel \cite{panaretos_zemel_2019} is the broad statistical survey. Fournier and Guillin \cite{fournier_guillin_2015} and Weed and Bach \cite{weed_bach_2019} are important for empirical Wasserstein rates. Ramdas, Garc\'ia Trillos, and Cuturi \cite{ramdas_garcia_cuturi_2015} connect Wasserstein distances to two-sample testing.

\emph{Entropic OT and Sinkhorn.} Cuturi \cite{cuturi_2013} popularized entropy-regularized discrete OT in machine learning. Altschuler, Niles-Weed, and Rigollet \cite{altschuler_weed_rigollet_2017} analyze scaling and rounding for approximate exact OT. Feydy et al.\ \cite{feydy_sejourne_vialard_amari_trouvan_carlier_peyre_2019} analyze the debiased divergence; Genevay et al.\ \cite{genevay_chizat_bach_cuturi_peyre_2019} give fixed-regularization statistical bounds.

\emph{Barycenters and aggregation.} Cuturi and Doucet \cite{cuturi_doucet_2014} is a standard computational barycenter reference. Carlier, Delalande, and Merigot \cite{carlier_delalande_merigot_2022} is useful for stability and linearization ideas. The federated barycenter anchor paper should be read later as an application of this branch rather than as background for basic OT.

\emph{Sliced, unbalanced, and heterogeneous OT.} Kolouri et al.\ \cite{kolouri_nadjahi_simsekli_badeau_rohde_2019} study generalized slicing; Deshpande et al.\ \cite{deshpande_zhang_schwing_2018,deshpande_hu_sun_schwing_2019} connect slicing to generative modeling. For unbalanced OT, see the two complementary treatments \cite{chizat_peyre_schmitzer_vialard_2018,liero_mielke_savare_2018}. For GW, M\'emoli \cite{memoli_2011_gw_object_matching} develops compact comparison and lower bounds. Sturm \cite[Section~1]{sturm2012SpaceOfSpaces} develops the distortion geometry in a broader metric-measure setting, and Beier, Beinert, and Steidl \cite[Section~III]{beier_beinert_steidl_2021} study reference-based linearizations, a separate topic from exact pairwise optimization.

\emph{Applications.} Wasserstein DRO and robust optimization are represented by Mohajerin Esfahani and Kuhn \cite{esfahani_kuhn_2018}, Blanchet and Murthy \cite{blanchet_murthy_2019}, and Gao and Kleywegt \cite{gao_kleywegt_2016}. WGAN-style generative modeling is represented by Arjovsky et al.\ \cite{arjovsky_chintala_bottou_2017} and Gulrajani et al.\ \cite{gulrajani_ahmed_arjovsky_dumoulin_courville_2017}.
\end{furtherreading}

\section{Research Directions}

\begin{itemize}
    \item \textbf{Mature directions.} Exact Wasserstein geometry, duality, barycenters, empirical convergence, and entropic regularization all have substantial theory. New work usually advances the field by weakening assumptions, sharpening rates, improving algorithms, or identifying the right transport model for a specific data structure.
    \item \textbf{Rapidly developing directions.} Sinkhorn divergences, sliced and max-sliced Wasserstein methods, free-support barycenters, and scalable generative-model objectives remain active because they trade exact geometry for computation and sample efficiency. The key mathematical task is to state exactly which discrepancy is being estimated.
    \item \textbf{Federated and decentralized directions.} OT barycenters and sliced summaries are natural for federated distribution aggregation. Clients may communicate local supports, dual variables, Sinkhorn scalings, or projected quantiles rather than raw samples. The unresolved issues are communication complexity, privacy guarantees, heterogeneous client distributions, and valid uncertainty quantification.
    \item \textbf{Evaluation across representations.} OT-based fairness auditing and multimodal evaluation require specifying the ground space or relational geometry. The metric on representations need not separate the original objects or measure decision-relevant differences.
\end{itemize}

\section{What to Remember}

Optimal transport compares laws by optimizing over couplings. Wasserstein distances are geometrically rich and moment-sensitive, but empirical estimation can be expensive in high dimension. Entropic OT and Sinkhorn divergences improve computation and often sample behavior by changing the target discrepancy. Sliced methods trade full geometry for projection-based scalability. Unbalanced OT and Gromov-Wasserstein extend the coupling idea to unequal mass and heterogeneous spaces. For conditional and kernel-level transport distances, the key question is which arguments use true coupling structure and which use only abstract metric properties.

%% file: chapters/chapter_08_experiment_channel_operator.tex
\chapter[Experiments and Operators]{Experiments, Channels, and Markov Operators}
\label{chap:experiment-channel-operator}

\section{Purpose of the Chapter}

The previous chapters compared probability laws directly. Here the object changes. Sometimes the relevant mathematical object is a family of laws indexed by a parameter, a channel that transforms observations, or a Markov operator that propagates errors through time.

The guiding idea is:
\[
    \text{kernel}
    \quad\Longrightarrow\quad
    \text{randomization, channel, and operator}.
\]
A stochastic kernel can simulate one experiment from another, privatize data, transmit information, or evolve a Markov chain. These roles lead to comparison notions that are not ordinary distances between two probability laws.

\begin{remark}[Connection to the six mechanisms]
Chapter~\ref{chap:six-mechanisms} listed randomization comparisons and operator contraction as two mechanisms. This chapter explains them. The central warning is that decision equivalence and long-horizon stability cannot usually be read off from a scalar distance between two marginal laws.
\end{remark}

\section{Statistical Experiments}

\begin{definition}[Statistical experiment]
Let \(\Theta\) be a nonempty parameter set and \((Y,\mathcal Y)\) a nonempty
measurable sample space. A statistical experiment on this space is a family
\[
    \mathcal E=\{P_\theta:\theta\in\Theta\}
\]
of probability laws on \((Y,\mathcal Y)\). The law \(P_\theta\) describes the
observation under the unknown parameter \(\theta\). No sigma-field on
\(\Theta\) is needed for a comparison that takes the supremum over it.
\end{definition}

An experiment is not one probability measure. It is a parameter-indexed model. This distinction matters because two experiments can be close for every fixed parameter in one sense and still differ in decision-theoretic content if there is no uniform randomization or if the decision problem depends on the parameter family.

\begin{example}[Two binary experiments]
Let $\Theta=\{0,1\}$ and $Y=\{0,1\}$. One experiment might be
\[
    P_0=\operatorname{Bernoulli}(0.2),
    \qquad
    P_1=\operatorname{Bernoulli}(0.8).
\]
Another experiment on the same sample space uses probabilities \(0.4\)
and \(0.6\). Independently flipping the first experiment's bit with
probability \(1/3\) gives the second experiment: the success probability
\(p\) becomes \(1/3+p/3\) in both rows. This exhibits more than a
difference in testing difficulty. One observation can simulate the
other without knowing the parameter.
\end{example}

\section{Randomizations and Deficiency}

\begin{definition}[Randomization]
Let \(\mathcal E=\{P_\theta:\theta\in\Theta\}\) be an experiment on a measurable space \(Y\), and let \(\mathcal F=\{Q_\theta:\theta\in\Theta\}\) be an experiment on a measurable space \(Z\), with the same parameter set \(\Theta\). A randomization from \(\mathcal E\) to \(\mathcal F\) is a Markov kernel \(T:Y\to Z\). It transforms \(\mathcal E\) into the experiment
\[
    \mathcal E T
    =
    \{P_\theta T:\theta\in\Theta\}.
\]
The kernel \(T\) must not depend on \(\theta\).
\end{definition}

The last sentence is the core of the theory. For each fixed \(\theta\), one could often find a special coupling or map from \(P_\theta\) to \(Q_\theta\). Deficiency asks for a single observation-level randomization that works uniformly over the entire experiment.

\begin{definition}[One-sided deficiency]
\label{def:one-sided-deficiency}
The one-sided deficiency for simulating \(\mathcal F\) from \(\mathcal E\) is
\[
    \delta(\mathcal E,\mathcal F)
    =
    \inf_T \sup_{\theta\in\Theta}
    \TV(P_\theta T,Q_\theta),
\]
where the infimum is over Markov kernels $T:Y\to Z$. The symmetrized Le Cam distance is
\[
    \Delta(\mathcal E,\mathcal F)
    =
    \max\{\delta(\mathcal E,\mathcal F),\delta(\mathcal F,\mathcal E)\}.
\]
\end{definition}

The order of the arguments matters. If \(\delta(\mathcal E,\mathcal F)\) is small, then observations from \(\mathcal E\) can be randomized to approximately reproduce observations from \(\mathcal F\). This does not imply the reverse.

\begin{warning}[Normalization]
For laws on a common space \((S,\mathcal S)\), the convention here is
\[
    \TV(P,Q)=\sup_{A\in\mathcal S} |P(A)-Q(A)|
    =
    \frac12 |P-Q|(S).
\]
In the simulation error \(S=Z\). The full variation norm
\(|P-Q|(S)\) doubles the one-sided deficiency; compare the conventions
in \cite[Definition~2.4]{mariucci_2016} and
\cite[Eqs.~(2.4) and (7.2)]{van_der_vaart_2002_le_cam}.
\end{warning}

\begin{proposition}[Elementary properties of deficiency]
Let \(\mathcal E,\mathcal F,\mathcal G\) be experiments with the same parameter set. Then:
\begin{enumerate}[label=(\roman*)]
    \item \(0\leq \delta(\mathcal E,\mathcal F)\leq1\).
    \item If there exists a kernel \(T\) such that \(Q_\theta=P_\theta T\) for every \(\theta\), then \(\delta(\mathcal E,\mathcal F)=0\).
    \item If \(\mathcal E\) and \(\mathcal F\) have the same sample space, then
    \[
        \delta(\mathcal E,\mathcal F)
        \leq
        \sup_{\theta\in\Theta}\TV(P_\theta,Q_\theta).
    \]
    \item The one-sided triangle inequality holds:
    \[
        \delta(\mathcal E,\mathcal G)
        \leq
        \delta(\mathcal E,\mathcal F)+\delta(\mathcal F,\mathcal G).
    \]
\end{enumerate}
Consequently \(\Delta\) is a pseudometric on experiments with common
parameter set \(\Theta\) and a metric on the equivalence classes
defined by \(\Delta=0\) \cite[Definitions~2.5--2.6]{mariucci_2016}.
\end{proposition}

\begin{proof}
The first claim follows because total variation between probability laws lies in \([0,1]\). The second follows by using the exact randomization \(T\), for which every term in the supremum is zero. For the third claim, use the identity kernel on the common sample space.

For the triangle inequality, let \(T:Y\to Z\) and \(S:Z\to W\) be nearly optimal randomizations from \(\mathcal E\) to \(\mathcal F\) and from \(\mathcal F\) to \(\mathcal G\). Their composition \(TS:Y\to W\) satisfies
\[
    P_\theta TS=(P_\theta T)S.
\]
For every \(\theta\),
\[
\begin{aligned}
    \TV(P_\theta TS,R_\theta)
    &\leq
    \TV((P_\theta T)S,Q_\theta S)
    +
    \TV(Q_\theta S,R_\theta)       \\
    &\leq
    \TV(P_\theta T,Q_\theta)
    +
    \TV(Q_\theta S,R_\theta),
\end{aligned}
\]
For the second inequality, each target event \(B\) is pulled back to
the function \(z\mapsto S(z,B)\) with values in \([0,1]\).
The \([0,1]\) witness formula in
Theorem~\ref{thm:tv-equivalent-formulas} proves contraction after
taking the supremum over \(B\). Taking the supremum over \(\theta\)
then gives the sum of the two uniform simulation errors. Taking
both near-optimality errors to zero proves the one-sided inequality.
Applying it in both directions gives the triangle inequality for
\(\Delta\). That inequality also makes distances independent of the
representatives of the zero-distance classes.
\end{proof}

\begin{warning}[Not a pointwise law distance]
Deficiency is not
\[
    \sup_\theta D(P_\theta,Q_\theta)
\]
for a fixed law distance $D$. It optimizes over a single randomization that must work uniformly over all parameter values. This uniform kernel is the essential object.
\end{warning}

\begin{remark}[Decision meaning]
Small \(\delta(\mathcal E,\mathcal F)\) lets a decision maker observing
\(\mathcal E\) use rules designed for \(\mathcal F\). Sequences
\((\mathcal E_n)\) and \((\mathcal F_n)\), with a common parameter
set within each pair, are \emph{asymptotically equivalent} if
\(\Delta(\mathcal E_n,\mathcal F_n)\to0\)
\cite[Definition~2.6]{mariucci_2016}. The forward transfer bound
below then lets us copy decision rules in either direction with
uniformly vanishing risk error for losses in \([0,1]\), or in
intervals of uniformly bounded length. The difficulty is to
construct the randomizations or bound their errors for specific
models
\cite{mariucci_2015_density_gwn,ray_schmidt_hieber_2016}.
\end{remark}

\begin{definition}[Decision rule and risk]
Let \(\mathcal E=\{P_\theta:\theta\in\Theta\}\) be an experiment on \(Y\).
A decision problem consists of a nonempty measurable action space
\((A,\mathcal A)\) and a loss function
\[
    \ell:\Theta\times A\to[0,1],
\]
whose section \(a\mapsto\ell(\theta,a)\) is measurable for each \(\theta\).
A randomized decision rule is a Markov kernel \(\rho:Y\to A\).
Its risk at \(\theta\) is
\[
    R_\theta(\mathcal E,\rho,\ell)
    =
    \int_Y
    \int_A
    \ell(\theta,a)\,\rho(y,da)\,P_\theta(dy).
\]
\end{definition}

\begin{theorem}[Decision-rule transfer from deficiency]
\label{thm:deficiency-risk-transfer}
Suppose a randomization \(T:Y\to Z\) has uniform error
\(b=\sup_\theta\TV(P_\theta T,Q_\theta)\). For any decision rule
\(\rho_F:Z\to A\), the composed rule \(\rho_E=T\rho_F\) satisfies
\[
    \sup_{\theta\in\Theta}
    \big|R_\theta(\mathcal E,\rho_E,\ell)
        -R_\theta(\mathcal F,\rho_F,\ell)\big|
    \le b
\]
for every loss in \([0,1]\), with the same copied rule for all such
losses. In particular any \(\varepsilon>\delta(\mathcal E,\mathcal F)\)
admits a simulation and a uniform risk error strictly less than
\(\varepsilon\). If the deficiency infimum is attained, one may take
\(b=\delta(\mathcal E,\mathcal F)\).
\end{theorem}

\begin{proof}
Write the composed decision rule as
\[
    \rho_E(y,C)
    =
    \int_Z \rho_F(z,C)\,T(y,dz),
    \qquad C\in\mathcal A.
\]
For fixed \(\theta\), let
\[
    g_\theta(z)=\int_A \ell(\theta,a)\,\rho_F(z,da).
\]
Then \(0\leq g_\theta\leq1\), and
\[
    R_\theta(\mathcal E,\rho_E,\ell)
    =
    \int_Z g_\theta(z)\,(P_\theta T)(dz),
    \qquad
    R_\theta(\mathcal F,\rho_F,\ell)
    =
    \int_Z g_\theta(z)\,Q_\theta(dz).
\]
For the total-variation normalization used here,
\[
    \left|
    \int g_\theta\,d(P_\theta T)
    -
    \int g_\theta\,dQ_\theta
    \right|
    \leq
    \TV(P_\theta T,Q_\theta).
\]
Taking the parameter supremum proves the claim. The infimum over
\(T\) allows a choice with \(b<\varepsilon\) for every
\(\varepsilon>\delta(\mathcal E,\mathcal F)\), whether or not it is attained.
\end{proof}

\begin{remark}[Loss normalization and uniform error]
If all loss sections take values in an interval of length \(M\), the
same proof gives error at most \(Mb\) by shifting and rescaling
(constant sections have zero error). In particular \([-1,1]\)
allows error \(2b\), not \(b\). A strict inequality for each
\(\theta\) also need not give a strict bound on the supremum.
For a constant observation in \(\mathcal E\) and
\(Q_\theta=\operatorname{Bernoulli}(\theta)\), \(\theta\in(0,1)\),
a fair-coin simulation has error \(<1/2\) at every parameter.
Yet a simulated Bernoulli law with success probability \(q\) has
worst error \(\max(q,1-q)\), so the deficiency is \(1/2\).
Every copied rule has pointwise risk error strictly less than
\(1/2\), which does not imply \(\delta<1/2\).
\end{remark}

\subsection{Finite Deficiency: Linear Program and Risk Converse}

\begin{proposition}[Finite deficiency program]
\label{prop:finite-deficiency-lp}
Assume \(\Theta\), \(Y=\{1,\ldots,n\}\), and \(Z=\{1,\ldots,m\}\)
are nonempty and finite, with the power-set sigma-fields on the
observation spaces. Write \(p_\theta\in\Delta_n\) and
\(q_\theta\in\Delta_m\) for the probability rows of the experiments.
A randomization \(T:Y\to Z\) is a row-stochastic matrix satisfying
\(T\mathbf 1_m=\mathbf 1_n,\ T\ge0\). Then the infimum is attained and
\[
    \delta(\mathcal E,\mathcal F)
    =
    \min_{T\mathbf 1_m=\mathbf 1_n,\;T\geq0}
    \max_{\theta\in\Theta}
    \frac12
    \sum_{z=1}^m
    \left|
        \sum_{y=1}^n p_\theta(y)T_{yz}-q_\theta(z)
    \right|.
\]
Equivalently, one obtains a linear program by introducing variables \(u_{\theta z}\geq0\) and \(\eta\), imposing
\[
    -u_{\theta z}
    \leq
    \sum_y p_\theta(y)T_{yz}-q_\theta(z)
    \leq
    u_{\theta z},
    \qquad
    \frac12\sum_z u_{\theta z}\leq \eta,
\]
and minimizing \(\eta\).
\end{proposition}

\begin{proof}
The row-stochastic matrices form a compact polytope; the maximum over
the finite set of TV errors is continuous, so it attains its minimum.
The linear program replaces each absolute error by its smallest
nonnegative upper bound \(u_{\theta z}\), and then takes the smallest
\(\eta\) that bounds all the resulting row errors.
\end{proof}

\begin{theorem}[Finite randomization criterion]
\label{thm:finite-deficiency-risk-converse}
Under the hypotheses of Proposition~\ref{prop:finite-deficiency-lp},
let \(e\ge0\). Then \(\delta(\mathcal E,\mathcal F)\le e\) if and only
if for every nonempty finite action set \(A\), every loss \(\ell\)
with values in \([0,1]\), and every target rule \(\rho_F:Z\to A\),
there exists a source rule \(\rho_E:Y\to A\) with
\[
    \max_\theta\{R_\theta(\mathcal E,\rho_E,\ell)
                -R_\theta(\mathcal F,\rho_F,\ell)\}\le e .
\]
In the converse it suffices to test \(A=Z\) and the identity target
rule, for all losses with values in \([0,1]\).
\end{theorem}

\begin{proof}
The forward direction follows from finite attainment and
Theorem~\ref{thm:deficiency-risk-transfer}. For the converse, let
\(\mathcal C=\{r:r_{\theta z}=(p_\theta T)_z,\;T\text{ row-stochastic}\}\),
the compact convex set of simulated arrays. For each \(r\), the
worst row TV is the maximum of
\(\sum_{\theta,z}h_{\theta z}(q_\theta(z)-r_{\theta z})\) over
\[
    \lambda_\theta\ge0,\qquad
    \sum_\theta\lambda_\theta=1,\qquad
    0\le h_{\theta z}\le\lambda_\theta .
\]
Indeed, if \(\lambda_\theta>0\), then \(h_{\theta z}/\lambda_\theta\)
is a \([0,1]\)-valued TV witness; if \(\lambda_\theta=0\), the row
contributes zero. A maximizer can put all weight on a worst row and
choose its positive-difference indicator. By bilinear minimax on
these two compact convex sets \cite[Theorem~3.4]{sion_1958_minimax},
\[
    \delta(\mathcal E,\mathcal F)
      = \max_{\lambda,h}\min_{r\in\mathcal C}
        \sum_{\theta,z}h_{\theta z}(q_\theta(z)-r_{\theta z}).
\]
For a maximizing \((\lambda,h)\), set
\(\ell(\theta,z)=1-h_{\theta z}/\lambda_\theta\) in positive-weight
rows and zero in the others. Use the identity target rule on \(Z\).
For a source rule with simulated array \(r\), the displayed sum is
exactly the \(\lambda\)-weighted excess risk: the constant \(1\)
cancels in each row. The assumed transfer inequality for these losses
and this target rule gives an \(r\) for which the weighted excess
risk is at most \(e\). Hence the displayed minimum, and therefore the
deficiency, is at most \(e\).
\end{proof}

The proof reveals how a simulation error becomes a decision problem:
the dual weights select parameter rows and an action loss in each row.
The tolerance is non-strict in the criterion. A version for dominated
experiments on Polish observation and decision spaces is discussed in
\cite[Section~7, Theorem~7.2]{van_der_vaart_2002_le_cam};
that reference uses the full variation norm, so its loss tolerance
is half of its deficiency tolerance. The finite proof above does
not establish a general measurable-space converse.

\begin{example}[Noisy garbling]
If \(\mathcal F=\mathcal E T\) for a noise channel \(T\), then \(\delta(\mathcal E,\mathcal F)=0\). This does not say that \(P_\theta=Q_\theta\). It says that the observation from \(\mathcal F\) can be simulated exactly from the observation in \(\mathcal E\) without knowing \(\theta\).
\end{example}

\begin{example}[Asymmetry in a binary experiment]
Let \(\Theta=\{0,1\}\). Let the informative experiment \(\mathcal E\) observe \(Y=\theta\), so \(P_0=\delta_0\) and \(P_1=\delta_1\) on \(\{0,1\}\). Let the uninformative experiment \(\mathcal F\) observe a single point \(*\), so \(Q_0=Q_1=\delta_*\). The forgetful map \(Y\mapsto *\) gives \(\delta(\mathcal E,\mathcal F)=0\).

In the reverse direction, any randomization from \(\mathcal F\) to \(\{0,1\}\) produces the same law \(R=(r,1-r)\) for both parameter values. Hence
\[
    \sup_{\theta\in\{0,1\}}\TV(Q_\theta S,P_\theta)
    =
    \max\{1-r,r\}
    \geq \frac12.
\]
Choosing \(r=1/2\) attains this lower bound, so \(\delta(\mathcal F,\mathcal E)=1/2\). One-sided deficiency is therefore genuinely asymmetric.
\end{example}

\section{Blackwell Ordering}

\begin{definition}[Garbling and Blackwell comparison]
\label{def:blackwell-garbling}
Suppose \(\mathcal E=\{P_\theta:\theta\in\Theta\}\) and \(\mathcal F=\{Q_\theta:\theta\in\Theta\}\) have the same parameter set. We say that \(\mathcal F\) is a garbling of \(\mathcal E\), and write
\[
    \mathcal E\succeq_B \mathcal F,
\]
if there exists a Markov kernel \(T\) such that
\[
    Q_\theta=P_\theta T
    \qquad
    \text{for all }\theta\in\Theta.
\]
Then \(\mathcal E\) is at least as informative as \(\mathcal F\) in the Blackwell sense. The kernel \(T\) is also called a garbling, randomization, or post-processing.
\end{definition}

Blackwell comparison requires an exact simulator. It implies zero
one-sided deficiency on any of the measurable spaces above.
The converse requires attaining the infimum; the finite case
below supplies this step.

\begin{proposition}[Blackwell comparison is a preorder]
The relation \(\succeq_B\) is reflexive and transitive on experiments with a fixed parameter set.
\end{proposition}

\begin{proof}
Reflexivity follows from the identity kernel. If \(\mathcal E\succeq_B\mathcal F\) through \(T:Y\to Z\) and \(\mathcal F\succeq_B\mathcal G\) through \(S:Z\to W\), then the composed kernel \(TS:Y\to W\) satisfies
\[
    R_\theta
    =
    Q_\theta S
    =
    (P_\theta T)S
    =
    P_\theta(TS)
\]
for every \(\theta\). Hence \(\mathcal E\succeq_B\mathcal G\).
\end{proof}

\begin{warning}[Preorder, not metric]
Blackwell comparison does not assign a symmetric numerical distance. It says whether one experiment can simulate another exactly. Mutual Blackwell dominance is an equivalence relation, but not equality of labeled sample spaces. Two experiments on different spaces can be equivalent if each can be randomized into the other.
\end{warning}

\begin{definition}[Finite decision payoff]
Let \(\Theta\), \(Y=\{1,\ldots,n\}\), and \(A=\{1,\ldots,k\}\) be
nonempty and finite, with the power-set sigma-fields. A randomized
decision rule for \(\mathcal E=\{p_\theta:\theta\in\Theta\}\) is a
row-stochastic matrix
\[
    \Phi\in\mathbb R_+^{n\times k},
    \qquad
    \Phi\mathbf 1_k=\mathbf 1_n,
\]
where \(\Phi_{ya}\) is the probability of choosing action \(a\) after
observing \(y\). For \(u:\Theta\times A\to\mathbb R\), maximize the
unweighted sum of the expected payoffs over parameter values:
\[
    V(\mathcal E;A,u)
    =
    \max_{\Phi\mathbf 1_k=\mathbf 1_n,\;\Phi\geq0}
    \sum_{\theta\in\Theta}
    \sum_{y=1}^n
    \sum_{a=1}^k
    p_\theta(y)\Phi_{ya}u(\theta,a).
\]
Dividing by \(|\Theta|\) gives the optimal expected payoff under
the uniform prior. More generally, the comparison over all \(u\)
is unchanged if one inserts a fixed full-support prior \(\pi\) in
the parameter sum: each \(u(\theta,a)\) can be represented as
\(\pi(\theta)[u(\theta,a)/\pi(\theta)]\). This rescaling applies to
an exact comparison over arbitrary real payoffs, not to a fixed
error tolerance with payoffs restricted to \([0,1]\).
\end{definition}

\begin{theorem}[Finite Blackwell--Sherman--Stein theorem]
\label{thm:finite-blackwell-payoffs}
Under the finite-space hypotheses of
Proposition~\ref{prop:finite-deficiency-lp}, the following are equivalent:
\begin{enumerate}[label=(\roman*)]
    \item \(\mathcal E\succeq_B\mathcal F\); equivalently, there exists a row-stochastic matrix \(T:Y\to Z\) such that
    \[
        q_\theta(z)=\sum_{y\in Y}p_\theta(y)T_{yz}
        \qquad
        \text{for all }\theta,z.
    \]
    \item For every finite action set \(A\) and every payoff \(u:\Theta\times A\to\mathbb R\),
    \[
        V(\mathcal E;A,u)\geq V(\mathcal F;A,u).
    \]
\end{enumerate}
For the classical comparison in uniform-prior and column-vector
notation, see \cite[Section~2, Theorem~1]{buscemi_2012}.
\end{theorem}

\begin{proof}
Assume first that \(q_\theta=p_\theta T\). Given any randomized decision rule \(\Psi:Z\to A\) for \(\mathcal F\), define the composed decision rule \(\Phi=T\Psi:Y\to A\) for \(\mathcal E\). Then
\[
\begin{aligned}
    \sum_{y,a}p_\theta(y)\Phi_{ya}u(\theta,a)
    &=
    \sum_{y,a}p_\theta(y)
    \left(\sum_z T_{yz}\Psi_{za}\right)
    u(\theta,a)\\
    &=
    \sum_{z,a}
    \left(\sum_y p_\theta(y)T_{yz}\right)
    \Psi_{za}u(\theta,a)\\
    &=
    \sum_{z,a}q_\theta(z)\Psi_{za}u(\theta,a).
\end{aligned}
\]
Summing over \(\theta\) shows that every payoff achieved in \(\mathcal F\) can be achieved in \(\mathcal E\), so \(V(\mathcal E;A,u)\geq V(\mathcal F;A,u)\).

Conversely, suppose no row-stochastic \(T\) satisfies \(q_\theta=p_\theta T\) for all \(\theta\). Consider the compact convex set
\[
    \mathcal C
    =
    \left\{
    r:\; r_{\theta z}=\sum_y p_\theta(y)T_{yz}
    \text{ for some row-stochastic }T
    \right\}
    \subseteq \mathbb R^{|\Theta||Z|}.
\]
The vector \(q=(q_\theta(z))_{\theta,z}\) is outside \(\mathcal C\). By finite-dimensional separation, there are coefficients \(h_{\theta z}\) such that
\[
    \sup_{r\in\mathcal C}\sum_{\theta,z}h_{\theta z}r_{\theta z}
    <
    \sum_{\theta,z}h_{\theta z}q_\theta(z).
\]
Use the action set \(A=Z\) and payoff \(u(\theta,z)=h_{\theta z}\).
In \(\mathcal F\) the identity decision rule \(z\mapsto z\) achieves
the right-hand side, so \(V(\mathcal F;Z,u)\) is at least that
large. In \(\mathcal E\) every rule with action set \(Z\) is one of
the matrices defining \(\mathcal C\), so its optimal payoff is the
left-hand side. This contradicts payoff dominance.
\end{proof}

\begin{corollary}[Finite zero deficiency and Blackwell dominance]
\label{cor:finite-blackwell-zero-deficiency}
Under the finite-space hypotheses of
Proposition~\ref{prop:finite-deficiency-lp},
\[
    \mathcal E\succeq_B\mathcal F
    \qquad\Longleftrightarrow\qquad
    \delta(\mathcal E,\mathcal F)=0.
\]
\end{corollary}

\begin{proof}
Exact garbling gives zero deficiency. Conversely,
Proposition~\ref{prop:finite-deficiency-lp} gives a minimizing matrix
\(T\); if the minimum is zero, then
\[
    \max_\theta\TV(p_\theta T,q_\theta)=0
\]
forces \(p_\theta T=q_\theta\) for every \(\theta\).
\end{proof}

\begin{remark}[Exact payoff dominance and approximate risk]
Both proofs use the same set \(\mathcal C\) of simulable arrays.
For exact comparison a separating hyperplane gives an unrestricted
payoff. At positive tolerance the minimax proof normalizes the
rowwise witnesses into a prior and bounded losses in order to
preserve the constant in the risk bound. Blackwell's early
formulation compares attainable loss vectors and weighted risks
\cite[Sections~2--3]{blackwell_1951_comparison_experiments}.
\end{remark}

\begin{counterexample}[A prior that hides a parameter]
Put all prior mass on \(\theta=0\). In a binary experiment with
either a perfect or a constant observation, the optimal prior
payoff is \(\max_a u(0,a)\), since a constant rule can select that
action. Equality for every payoff under this prior does not give
garbling in both directions: a constant observation cannot be
randomized into two different parameter laws.
\end{counterexample}

\begin{example}[Independent noise as garbling]
Let $Y\in\{0,1\}$ be an observation from an experiment $\mathcal E$. Define $Z$ by flipping $Y$ with probability $\varepsilon$. The transition from $Y$ to $Z$ is a Markov kernel. The noisy experiment based on $Z$ is a garbling of the original experiment. It cannot contain more decision information than the original observation.
\end{example}

\begin{example}[Binary symmetric experiments]
Let \(\mathcal E_\varepsilon\) be the binary experiment
\[
    P_0^\varepsilon=(1-\varepsilon,\varepsilon),
    \qquad
    P_1^\varepsilon=(\varepsilon,1-\varepsilon),
\]
with \(0\leq\varepsilon\leq1/2\). If \(0\leq\varepsilon\leq\eta\leq1/2\), then \(\mathcal E_\varepsilon\succeq_B\mathcal E_\eta\). Indeed, add independent binary noise with flip probability
\[
    r=\frac{\eta-\varepsilon}{1-2\varepsilon}
    \in[0,1/2]
\]
when \(\varepsilon<1/2\). The resulting experiment has noise level
\(\eta\). At \(\varepsilon=1/2\) these two experiments coincide.
More generally an experiment with identical rows can garble to
exactly the experiments whose rows are all identical, by using
a constant output kernel for the desired law.

In the reverse direction, fix any binary randomization \(S\) and
let \(b=\max_{\theta}\TV(P_\theta^\eta S,P_\theta^\varepsilon)\).
The triangle inequality and common-kernel contraction give
\[
    1-2\varepsilon
       \le 2b+\TV(P_0^\eta S,P_1^\eta S)
       \le 2b+1-2\eta .
\]
Thus \(b\ge\eta-\varepsilon\). The identity randomization achieves
this error in both rows, so the reverse deficiency is exactly
\(\eta-\varepsilon\).
\end{example}

\begin{example}[Relabeling equivalence]
If \(\mathcal F\) is obtained from \(\mathcal E\) by a bijective relabeling of the sample space, then permutation matrices randomize \(\mathcal E\) into \(\mathcal F\) and \(\mathcal F\) back into \(\mathcal E\). The two experiments are Blackwell equivalent even though their sample labels differ.
\end{example}

\begin{remark}[Linear feasibility]
In finite problems, testing \(\mathcal E\succeq_B\mathcal F\) is a linear feasibility problem:
\[
    T_{yz}\geq0,
    \qquad
    \sum_z T_{yz}=1,
    \qquad
    \sum_y p_\theta(y)T_{yz}=q_\theta(z)
    \quad
    \text{for all }\theta,z.
\]
This is simpler than finite deficiency, which minimizes a worst-case total-variation error over the same stochastic matrix variables.
\end{remark}

\begin{counterexample}[Equal row separation is not Blackwell equivalence]
Consider binary observations with success probabilities \(0,1/2\)
in one experiment and \(1/4,3/4\) in the other, in the same parameter
order. Both pairs of rows have TV separation \(1/2\). A binary
randomization sends a success probability \(p\) to
\(a+(b-a)p\), where \(a,b\in[0,1]\) are the success probabilities
given input 0 and 1. Matching both rows in either direction
requires slope \(b-a=1\), hence \(a=0,b=1\).
That map cannot move the first row. Neither experiment garbles
to the other.
\end{counterexample}

\section{Channels and Privacy}
\label{sec:channels-privacy}

Stochastic kernels describe transitions, randomized decision rules,
and channels. A privacy mechanism is a randomized release channel
evaluated against a specified privacy condition. If \(K:Y\to Z\)
acts on an input law \(P\), its output law is
\[
    (PK)(B)=\int_Y K(y,B)\,P(dy).
\]

A common channel cannot increase an \(f\)-divergence
(Theorem~\ref{thm:f-divergence-data-processing}). For an IPM or a
Wasserstein distance, an operator bound instead needs control of
the witnesses or the transport geometry. Pure privacy uses the
same kernel notation but changes the comparison: it asks how
well one can distinguish the two output laws of adjacent inputs.

\begin{definition}[Privacy channel]
Let \((Y,\mathcal Y)\) and \((Z,\mathcal Z)\) be nonempty measurable
spaces. Equip \(Y\) with a symmetric adjacency relation \(\sim\)
that specifies which private inputs must be protected against
distinguishing one from the other. A release channel is a Markov
kernel \(K:Y\to Z\), with output law \(K_y=K(y,\cdot)\) at input \(y\).
\end{definition}

\begin{definition}[Pure differential privacy relative to adjacency]
\label{def:pure-dp-adjacency}
For \(0\leq\varepsilon<\infty\), the channel \(K\) is
\(\varepsilon\)-private relative to \(\sim\) if
\[
    K_y(B)\leq e^\varepsilon K_{y'}(B)
    \qquad\text{for every \(y\sim y'\) and every \(B\in\mathcal Z\).}
\]
Symmetry of adjacency imposes the same inequality with \(y,y'\)
interchanged. No distribution on the private inputs is part of
this definition.
\end{definition}

With database inputs and database-neighbor adjacency, this is
the pure guarantee in the central release model
\cite[Definition~2.4]{dwork_roth_2014}. In the usual
\emph{local} model, the input to the channel is one private record,
only the randomized output is released, and every pair of record
values is compared \cite[Section~2, Eq.~(6)]{kairouz_oh_viswanath_2016_extremal_ldp}.
An arbitrary adjacency relation alone does not specify the local model.

The event inequality is the measure domination
\(K_y\leq e^\varepsilon K_{y'}\). It is equivalent to
\[
    D_\infty(K_y\|K_{y'})\leq\varepsilon
    \qquad\text{for every \(y\sim y'\),}
\]
with the convention of Definition~\ref{def:renyi-divergence}.
In fact, if \(Q(B)=0\) and \(P\le e^\varepsilon Q\) then \(P(B)=0\),
so \(P\ll Q\). A set where \(dP/dQ>e^\varepsilon\) of positive
\(Q\)-mass would contradict domination on that set. Conversely,
integrating an almost-everywhere density bound gives event domination.
In particular, a null event for one row of an adjacent pair must be
null for the other; no likelihood ratio on a common null event is needed.

\begin{proposition}[Post-processing preserves privacy]
\label{prop:privacy-post-processing}
Let \(K:Y\to Z\) be \(\varepsilon\)-private relative to \(\sim\), and
let \(L:Z\to W\) be a Markov kernel on the released output, with no
additional access to the private input. Then \(KL:Y\to W\) is
\(\varepsilon\)-private for the same adjacency
\cite[Proposition~2.1]{dwork_roth_2014}.
\end{proposition}

\begin{proof}
For adjacent \(y\sim y'\) and measurable \(C\subseteq W\),
\[
    (KL)(y,C)
    =
    \int_Z L(z,C)\,K(y,dz).
\]
For the two adjacent input laws, event domination gives the same
integral inequality for nonnegative simple functions by taking
nonnegative linear combinations of event indicators. Approximate the
measurable \(z\mapsto L(z,C)\) from below by such functions and apply
monotone convergence. This gives
\[
    \int_Z L(z,C)\,K(y,dz)
    \leq
    e^\varepsilon
    \int_Z L(z,C)\,K(y',dz)
    =
    e^\varepsilon (KL)(y',C).
\]
Thus \(KL\) is \(\varepsilon\)-private.
\end{proof}

\begin{proposition}[Privacy and total-variation distinguishability]
\label{prop:privacy-tv-bound}
If \(K\) is \(\varepsilon\)-private, then for all adjacent \(y\sim y'\),
\[
    \TV(K(y,\cdot),K(y',\cdot))
    \leq
    \frac{e^\varepsilon-1}{e^\varepsilon+1}.
\]
\end{proposition}

\begin{proof}
Write \(P=K_y\), \(Q=K_{y'}\), and \(c=e^\varepsilon\ge1\).
Fix an event \(B\) with \(d=P(B)-Q(B)\ge0\); for a negative
difference use its complement instead. Domination on \(B\) in
one direction and on \(B^c\) in the other gives
\[
    d\leq(c-1)Q(B),
    \qquad
    cd\leq(c-1)Q(B^c).
\]
The second inequality follows by replacing \(P(B^c)\) by
\(Q(B^c)-d\) in \(Q(B^c)\le cP(B^c)\). Adding yields
\((1+c)d\le c-1\). This also holds at \(c=1\) and on null events.
Take the supremum of the absolute differences over all events.
\end{proof}

\begin{example}[Randomized response]
\label{ex:randomized-response-privacy}
Let \(Y=Z=\{0,1\}\), with adjacent inputs \(0\sim1\). For \(\varepsilon\geq0\), define
\[
    K(y,z)
    =
    \begin{cases}
    \dfrac{e^\varepsilon}{e^\varepsilon+1}, & z=y,\\[1.2ex]
    \dfrac{1}{e^\varepsilon+1}, & z\neq y.
    \end{cases}
\]
For every output \(z\), the likelihood ratio \(K(0,z)/K(1,z)\) is either \(e^\varepsilon\) or \(e^{-\varepsilon}\). Hence \(K\) is \(\varepsilon\)-private. Its two output laws have total variation distance
\[
    \frac{e^\varepsilon-1}{e^\varepsilon+1},
\]
so Proposition~\ref{prop:privacy-tv-bound} is sharp at every finite
\(\varepsilon\). This is the binary specialization of
\cite[Eq.~(15)]{kairouz_oh_viswanath_2016_extremal_ldp};
Dwork and Roth's two-coin example
\cite[Section~3.2]{dwork_roth_2014} corresponds to
\(\varepsilon=\log 3\). At \(\varepsilon=0\) both rows are the
fair coin. As \(\varepsilon\to\infty\), the channel approaches exact release.
\end{example}

\begin{remark}[One release and a binary testing task]
Give the two adjacent inputs equal prior probability. A test
that chooses \(y\) on \(B\) and \(y'\) off \(B\) succeeds with
probability \(\bigl(1+K_y(B)-K_{y'}(B)\bigr)/2\).
Taking the supremum gives \((1+\TV(K_y,K_{y'}))/2\).
Randomized tests cannot exceed this value by the \([0,1]\) TV
witness formula. The privacy bound therefore gives success
probability at most \(e^\varepsilon/(1+e^\varepsilon)\) in this
particular task. Guessing the received bit in binary randomized
response attains the bound. This is not an optimality claim for
other losses, priors, or sequences of releases.
\end{remark}

\begin{warning}[Adjacent control is not an arbitrary contraction claim]
If all distinct inputs are adjacent, Proposition~\ref{prop:privacy-tv-bound}
bounds the supremum of the TV distances between pairs of rows
of \(K\), the quantity used in the Dobrushin coefficient below.
For the corresponding
sharp finite-alphabet TV bound comparing two \emph{input} laws,
see \cite[Theorem~6 and Section~8.3]{kairouz_oh_viswanath_2016_extremal_ldp}.
With restricted adjacency there is no such uniform bound from
\(\varepsilon\) alone. For instance, if the only distinct adjacent
pair is \(0\sim1\), rows \(K_0=K_1=\delta_0\) and \(K_2=\delta_1\)
give \(0\)-privacy and a largest row TV of one.
\end{warning}

\begin{counterexample}[Strict TV contraction without pure privacy]
\label{ex:strict-tv-without-privacy}
On the binary input and output spaces set \(K_0=\delta_0\) and
\(K_1=(1-t)\delta_0+t\delta_1\) for \(0<t<1\). Input
\(\operatorname{Bernoulli}(p)\) produces output
\(\operatorname{Bernoulli}(tp)\), so the channel multiplies TV
between all pairs of input laws by \(t\). Nevertheless, if
\(0\sim1\), the event \(\{1\}\) has probability \(t\) under
one row and zero under the other. No finite \(\varepsilon\) can
satisfy event domination. Data processing, even with strict
contraction in TV, cannot replace the privacy test.
\end{counterexample}

\section{Markov Kernels as Operators}

Let \(K:Y\to Z\) be a Markov kernel between nonempty measurable
spaces. Its forward action on probabilities is
\[
    P\mapsto PK.
\]
The backward action on bounded measurable functions is
\[
    Kf(y)=\int f(z)\,K(y,dz).
\]
These actions satisfy
\[
    (PK)f=P(Kf).
\]
For bounded measurable \(f\) the two integrals are finite. For
an unbounded signed test the same identity holds if
\((PK)|f|<\infty\), with \(Kf\) interpreted \(P\)-almost surely
if necessary; apply kernel integration separately to the
positive and negative parts.

\begin{remark}[Why this matters]
The IPM contraction proof is usually a backward-operator argument. If every witness $f$ remains an admissible witness after applying $K$, then the IPM cannot increase. For Wasserstein distance, the same idea appears through Lipschitz constants or coupling arguments.
\end{remark}

\section{Dobrushin Coefficients}

\begin{definition}[Total-variation Dobrushin coefficient]
\label{def:dobrushin-tv-coefficient}
For a kernel \(K:Y\to Z\) on nonempty measurable spaces, define
\[
    \alpha_{\TV}(K)
    =
    \sup_{y,y'}\TV(K(y,\cdot),K(y',\cdot)).
\]
It compares the output laws at two individual inputs and
takes a supremum over all input pairs, not just adjacent ones.
\end{definition}

\begin{proposition}[Sharp TV operator bound]
\label{prop:dobrushin-tv-sharp}
For all probability laws \(P,Q\) on \(Y\),
\[
    \TV(PK,QK)
    \leq
    \alpha_{\TV}(K)\,\TV(P,Q).
\]
The coefficient is the least nonnegative constant valid for
all \(P,Q\), even if no pair of rows attains the supremum.
\end{proposition}

\begin{proof}
If \(P=Q\), the claim is immediate. Otherwise put
\(m=\TV(P,Q)>0\). The positive and negative parts of \(P-Q\)
both have mass \(m\), by Theorem~\ref{thm:tv-equivalent-formulas}.
Normalize them to probability measures \(U,V\) so that
\(P-Q=m(U-V)\). For each measurable \(B\subseteq Z\),
\[
  \big|(PK-QK)(B)\big|
    =m\left|\iint \big(K(y,B)-K(y',B)\big)\,U(dy)V(dy')\right|
    \leq m\,\alpha_{\TV}(K).
\]
Take the supremum in \(B\). Conversely, any nonnegative
constant that works for all input laws bounds the row distance
at \(y,y'\) by testing \(P=\delta_y,Q=\delta_{y'}\), since
\(\TV(\delta_y,\delta_{y'})\le1\). Take the row supremum.
On a one-point input the coefficient is zero, as it is whenever
there is only one input probability law.
\end{proof}

\begin{remark}[Norm and oscillation]
\label{rem:dobrushin-oscillation}
On finite signed measures of total mass zero, the forward
operator norm for half the variation norm is the same
coefficient: each nonzero such measure is \(m(U-V)\) with
\(\TV(U,V)=1\), by its Jordan decomposition. On bounded
measurable functions modulo constants, use
\(\operatorname{osc}(f)=\sup f-\inf f\). Shifting and rescaling
to a \([0,1]\) witness gives
\(\operatorname{osc}(Kf)\le\alpha_{\TV}(K)\operatorname{osc}(f)\);
constant functions map to constants. To see sharpness, test
\(f=\mathbf 1_B\) and take the supremum over \(B,y,y'\).
Gaubert and Qu \cite[Eqs.~(1)--(4) and Theorem~1.1]{gaubert_qu_2013}
give the finite matrix formulas and their extension to ordered cones.
\end{remark}

\begin{example}[Overlap of transition rows]
For a finite stochastic matrix,
\[
    \alpha_{\TV}(K)
    =
    \frac12\max_{i,j}\sum_z|K_{iz}-K_{jz}|
    =1-\min_{i,j}\sum_z\min\{K_{iz},K_{jz}\}.
\]
The overlap expression follows from the finite TV formula in
Theorem~\ref{thm:tv-equivalent-formulas}. Positive overlap
between each row pair suffices for strict contraction here
because there are only finitely many pairs. In contrast, take
the countable chain with \(K_0=\delta_0\) and
\(K_n=(\delta_0+n\delta_n)/(n+1)\) for \(n\ge1\). All rows overlap
at zero, but \(\TV(K_n,K_0)=n/(n+1)\), so the coefficient is one.
\end{example}

\section{Wasserstein and IPM Contraction}

Let \(K:Y\to Z\) be a Markov kernel. The forward action \(P\mapsto PK\) sends laws on \(Y\) to laws on \(Z\), while the backward action sends test functions on \(Z\) to test functions on \(Y\):
\[
    Kf(y)=\int_Z f(z)\,K(y,dz).
\]
Contraction results compare \(PK\) and \(QK\) in terms of \(P\) and \(Q\). The important point is that the contraction coefficient is not a property of the kernel alone; it is a property of the kernel together with the discrepancy being used.

\begin{definition}[IPM pullback constant]
\label{def:ipm-pullback-gauge}
Let \(\mathcal F_Z,\mathcal G_Y\) be nonempty classes of bounded
measurable real functions on \(Z,Y\), respectively. Set
\[
    C_{\mathcal F_Z\to\mathcal G_Y}(K)
    =
    \inf\{c\geq0: Kf\in c\,\mathcal G_Y+\mathbb R
    \text{ for every }f\in\mathcal F_Z\}.
\]
The infimum is \(+\infty\) if the feasible set is empty. The
notation \(c\,\mathcal G_Y+\mathbb R\) means functions \(cg+a\)
with \(g\in\mathcal G_Y\) and \(a\) constant. The constant can
depend on \(f\), since the difference of probability laws
annihilates it. In particular, \(c=0\) is feasible exactly
when all output witnesses pull back to constants.
\end{definition}

Feasibility is upward closed among positive scalings when
\(\mathcal G_Y\) is balanced (closed under multiplication
by scalars of absolute value at most one). Symmetry alone is
not enough: for the identity and
\(\mathcal F_Z=\mathcal G_Y=\{-g,g\}\) with \(g\) nonconstant,
only \(c=1\) is feasible. One can replace \(\mathcal G_Y\) by
its absolutely convex hull without changing its IPM: a linear
combination with the sum of absolute coefficients at most
one cannot increase the witness supremum.

\begin{proposition}[IPM contraction by pullback]
\label{prop:ipm-pullback-bound}
Let
\[
    \gamma_{\mathcal F_Z}(M,N)
    =
    \sup_{f\in\mathcal F_Z}
    \left|\int f\,dM-\int f\,dN\right|
\]
and define \(\gamma_{\mathcal G_Y}\) analogously.
If \(C_{\mathcal F_Z\to\mathcal G_Y}(K)<\infty\), then for laws
with \(\gamma_{\mathcal G_Y}(P,Q)<\infty\),
\[
    \gamma_{\mathcal F_Z}(PK,QK)
    \leq
    C_{\mathcal F_Z\to\mathcal G_Y}(K)
    \gamma_{\mathcal G_Y}(P,Q).
\]
In particular, if a pair has zero input IPM then it has zero
output IPM, even if the two input laws do not coincide.
\end{proposition}

\begin{proof}
For a \emph{feasible} \(c\), write \(Kf=cg_f+a_f\).
The constant \(a_f\) cancels, yielding
\[
\begin{aligned}
    \left|(PK)f-(QK)f\right|
    &=
    |P(Kf)-Q(Kf)|\\
    &=
    c\,|Pg_f-Qg_f|\\
    &\leq
    c\,\gamma_{\mathcal G_Y}(P,Q).
\end{aligned}
\]
Take the supremum over \(f\in\mathcal F_Z\) and then the
infimum over feasible \(c\). Finiteness of the input IPM
allows the last operation even if the infimum is zero
and not attained.
\end{proof}

\begin{warning}[A pointwise bounded class can give an infinite IPM]
For the identity and nonconstant bounded \(g\), take
\(\mathcal F_Z=\{g\}\) and \(\mathcal G_Y=\{ng:n\ge1\}\).
The scales \(1/n\) are feasible, so the pullback infimum is
zero. On laws with \(Pg\ne Qg\), the input IPM is infinite,
but the output IPM is strictly positive. The product
\(0\cdot\infty\) does not give a bound. A uniform sup-norm
bound on the input class is one way to ensure finite IPMs
on all probability pairs.
\end{warning}

\begin{example}[MMD as an operator-bound problem]
\label{ex:mmd-operator-bound}
Let \(k_Y,k_Z\) be jointly measurable positive-definite
kernels with bounded diagonals, so the Riesz means of
Chapter~\ref{chap:ipm-rkhs-mmd-energy} exist for all the
laws below. Suppose the backward action takes every
function of \(\Hcal_Z\) to \(\Hcal_Y\). The map
\(K:\Hcal_Z\to\Hcal_Y\) then has closed graph: convergence in
\(\Hcal_Z\) implies uniform
convergence by the bounded output diagonal, and applying \(K\)
preserves uniform convergence. If \(Kf_n\) also converges in
\(\Hcal_Y\), pointwise evaluation identifies its limit with
\(K(\lim_n f_n)\). The closed graph theorem gives boundedness
but no bound below one.

For the Hilbert adjoint \(K^*\),
\(\langle K^*m_P,f\rangle_{\Hcal_Z}=P(Kf)=(PK)f\); hence
\(K^*m_P=m_{PK}\) in \(\Hcal_Z\), where \(m_P\) is the
mean in \(\Hcal_Y\). Subtracting and taking norms gives
\[
    \MMD_{k_Z}(PK,QK)
    \leq
    \|K\|_{\Hcal_Z\to\Hcal_Y}\,\MMD_{k_Y}(P,Q).
\]
A finite bound is not necessarily a contraction. The estimate
gives nonexpansion if the operator norm is at most one and
a strict factor if it is less than one. For the identity on
a common space with \(k_Z=4k_Y\), the RKHSs contain the same
functions with \(\|f\|_{\Hcal_Z}=\|f\|_{\Hcal_Y}/2\): divide
the input inner product by four to make \(4k_Y(y,\cdot)\)
the reproducing vector at \(y\).
The norm of the identity in the displayed direction is two
for a nonzero RKHS, and the output MMD doubles on each pair
that the kernel separates.
\end{example}

\begin{definition}[Wasserstein transition Lipschitz coefficient]
\label{def:wasserstein-operator-coefficient}
Let \((Y,d_Y)\) and \((Z,d_Z)\) be nonempty Polish metric
spaces with their Borel sigma-fields, let \(1\le p<\infty\),
and suppose \(K_y=K(y,\cdot)\) belongs to \(\Pcal_p(Z)\)
for every \(y\in Y\). Define
\[
    \tau_p(K)
    =
    \sup_{y\neq y'}
    \frac{W_{p,d_Z}(K_y,K_{y'})}
         {d_Y(y,y')},
\]
with the empty-pair supremum set to zero.
\end{definition}

\begin{remark}[Discrete metrics and normalization]
On a countable space with the unit discrete metric and its power-set
sigma-field, the transport cost \(d^p\) is the mismatch indicator
for every \(p\). Thus \(W_p^p=\TV\) by
Theorem~\ref{thm:tv-maximal-coupling}. If both \(Y\) and \(Z\) have
this unit metric, then \(\tau_1(K)=\alpha_{\TV}(K)\) exactly.
Rudolf and Schweizer \cite[Section~2, Remark~2.1]{rudolf_schweizer_2018}
use a doubled discrete metric and the full variation norm;
that common scale cancels in the coefficient.
\end{remark}

\begin{theorem}[Sharp \(W_1\) operator bound]
\label{thm:wasserstein-one-operator-bound}
Assume the setting of Definition~\ref{def:wasserstein-operator-coefficient}
with \(p=1\) and \(\tau_1(K)<\infty\). Then the forward action
sends \(\Pcal_1(Y)\) into \(\Pcal_1(Z)\). For all
\(P,Q\in\Pcal_1(Y)\),
\[
    W_{1,d_Z}(PK,QK)
    \leq
    \tau_1(K)\,W_{1,d_Y}(P,Q).
\]
The constant \(\tau_1(K)\) is optimal for this class. For
the common-space formulation, see
\cite[Section~2, Proposition~2.1]{rudolf_schweizer_2018}.
\end{theorem}

\begin{proof}
Fix \(y_0\in Y,z_0\in Z\), and set \(\tau=\tau_1(K)\).
The single coupling with \(\delta_{z_0}\) and the \(W_1\)
triangle inequality give the growth estimate
\[
    \int_Z d_Z(z,z_0)\,K_y(dz)
      =W_{1,d_Z}(K_y,\delta_{z_0})
      \le W_{1,d_Z}(K_{y_0},\delta_{z_0})+\tau\,d_Y(y,y_0).
\]
Integrating against an input law of finite first moment proves
the output moment claim. Now take a \(1\)-Lipschitz
\(f:Z\to\mathbb R\), centered at \(z_0\) without changing
differences of expectations. It is bounded in absolute value
by \(d_Z(z,z_0)\), so all row expectations are finite, \(Kf\)
is measurable, and \((PK)f=P(Kf)\) by the growth bound and the
signed integration identity above. By Kantorovich--Rubinstein duality
(Theorem~\ref{thm:kantorovich-rubinstein}),
\[
    |Kf(y)-Kf(y')|
    =
    \left|
    \int f\,dK(y,\cdot)-\int f\,dK(y',\cdot)
    \right|
    \leq
    W_{1,d_Z}(K(y,\cdot),K(y',\cdot)).
\]
Thus \(Kf\) is \(\tau\)-Lipschitz on \(Y\). If \(\tau=0\),
it is constant, so every output dual difference vanishes.
If \(\tau>0\), apply input duality to \(Kf/\tau\). In both cases
the output supremum gives
\[
\begin{aligned}
    W_{1,d_Z}(PK,QK)
       &=\sup_{\operatorname{Lip}_{d_Z}(f)\le1}|P(Kf)-Q(Kf)|\\
       &\le \tau\, W_{1,d_Y}(P,Q).
\end{aligned}
\]
For optimality take \(P=\delta_y,Q=\delta_{y'}\), so the
ratio of the output to input distance is the row ratio
in the definition. On a singleton all output laws agree.
\end{proof}

\begin{example}[Deterministic Lipschitz maps]
If \(T:Y\to Z\) is \(L\)-Lipschitz on the spaces in the theorem,
the deterministic kernel \(K_y=\delta_{T(y)}\) satisfies
\[
    W_1(K(y,\cdot),K(y',\cdot))
    =
    d_Z(T(y),T(y'))
    \leq
    Ld_Y(y,y').
\]
Hence \(\tau_1(K)\) equals the least Lipschitz constant of \(T\), and
\[
    W_1(T_\#P,T_\#Q)\leq L W_1(P,Q).
\]
The deterministic pushforward theorem is therefore a special case of Markov-kernel contraction.
\end{example}

\begin{example}[Additive noise]
Let \(Y=Z=\mathbb R^d\) with \(d\ge1\), with Euclidean metric, and let
\[
    K(x,\cdot)=\mathcal L(x+\xi),
\]
where \(\xi\) has finite first moment and is independent of \(x\). Couple \(x+\xi\) and \(x'+\xi\) using the same noise. Then
\[
    W_1(K(x,\cdot),K(x',\cdot))\leq \|x-x'\|.
\]
For \(x\ne x'\), test the two laws against
\(z\mapsto\langle (x-x')/|x-x'|,z\rangle\). This is
\(1\)-Lipschitz and its expectations differ by \(|x-x'|\)
because the mean noise cancels. Thus \(\tau_1(K)=1\).
Even a smooth noise density does not give a strict global
\(W_1\) contraction for this translation channel.
\end{example}

\begin{proposition}[Wasserstein contraction on finitely supported inputs]
\label{prop:wasserstein-p-finite-operator-bound}
In the setting of Definition~\ref{def:wasserstein-operator-coefficient}
with \(\tau_p(K)<\infty\), let \(P,Q\) be finitely supported
input laws. Then their outputs are in \(\Pcal_p(Z)\), and
\[
     W_{p,d_Z}(PK,QK)\le \tau_p(K) W_{p,d_Y}(P,Q).
\]
The constant is optimal on finitely supported laws.
\end{proposition}

\begin{proof}
Output moments are finite because the outputs are finite mixtures of
the corresponding rows. Take an optimal input coupling \(\gamma\).
For each pair in its finite support choose an optimal coupling
\(\pi_{y,y'}\) of \(K_y,K_{y'}\) by
Theorem~\ref{thm:transport-wp-metric}. Then
\(\bar\pi=\sum_{y,y'}\gamma(\{(y,y')\})\pi_{y,y'}\) is a coupling of
\(PK,QK\), as can be checked by summing each plan's marginals. Its cost
is
\[
  \int d_Z^p\,d\bar\pi
   =\sum_{y,y'}\gamma(\{(y,y')\})W_{p,d_Z}^p(K_y,K_{y'})
   \le\tau_p(K)^p W_{p,d_Y}^p(P,Q).
\]
Take the \(p\)-th root. Dirac pairs give the lower bound on the global
constant as in the \(W_1\) proof.
\end{proof}

With general input laws the analogous coupling argument needs a
measurable choice of nearly optimal row couplings along the input
plan. The scalar row Lipschitz bound alone is not that selection
argument. The \(W_1\) dual proof bypasses it.
Section~\ref{sec:conditional-transport-handoff} illustrates the
difference between integrating values and assembling plans.

\begin{warning}[Contraction is not automatic]
A coefficient depends on the discrepancy. On \(\{0,1,10\}\)
with the real-line metric, let \(K_0=K_{10}=\delta_0\) and
\(K_1=(\delta_0+\delta_{10})/2\). Here \(\alpha_{\TV}(K)=1/2\),
but \(W_1(K_1,K_0)=5\) and the input distance from \(0\) to \(1\)
is one. The pair \(1,10\) has input distance nine and the other
row pair is identical, so \(\tau_1(K)=5\). Long-horizon bounds
need a one-step discrepancy and a compatible operator estimate.
\end{warning}

\section{Perturbation Through Time}
\label{sec:markov-perturbation-time}

Compare two Markov chains with the same initial law \(P\).
To compare their terminal laws, introduce intermediate laws
\(PL^tK^{n-t}\): use \(L\) for the first \(t\) steps and \(K\)
for the rest. Consecutive laws differ at one transition, with
the same incoming distribution and the same continuation.

\begin{proposition}[Visitation-weighted terminal TV bound]
\label{prop:visitation-terminal-tv}
Let \(K,L\) be transition kernels on a common nonempty
measurable space \(X\) and \(P\) a probability law on that
space. Assume that the row error
\(e(x)=\TV(K(x,\cdot),L(x,\cdot))\) is measurable. Write
\(\alpha=\alpha_{\TV}(K)\). For each integer \(n\ge1\),
\[
    \TV(PK^n,PL^n)
      \le \sum_{t=0}^{n-1}\alpha^{n-1-t}\int_X e(x)\,(PL^t)(dx).
\]
Here \(K^0,L^0\) are identity kernels and every zeroth-power
weight is one, also when \(\alpha=0\).
\end{proposition}

\begin{proof}
The consecutive differences telescope:
\[
  PK^n-PL^n
    =\sum_{t=0}^{n-1}\bigl((PL^t)K-(PL^t)L\bigr)K^{n-1-t}.
\]
For any input law \(R\) and any measurable event \(B\),
\[
    |(RK)(B)-(RL)(B)|
       \le \int_X |K(x,B)-L(x,B)|\,R(dx)
       \le \int_X e\,dR .
\]
Taking the event supremum gives the bound on the one-step
difference. Apply Proposition~\ref{prop:dobrushin-tv-sharp}
to the two probability laws \((PL^t)K,(PL^t)L\) for each
of the \(n-1-t\) remaining steps, then sum by the triangle
inequality. When there are no remaining steps the error
is unweighted.
\end{proof}

Measurability is automatic on a finite state space. It also
holds if its sigma-field is countably generated. For each
fixed row pair, any event can be approximated in symmetric
difference under the finite sum of the two row measures by
sets of the countable generating algebra. The approximable
sets contain the algebra and form a monotone class, by
continuity of a finite measure. Thus the TV event supremum
can be taken over that countable algebra.

\begin{remark}[What the weights mean]
The forward visit law is \(PL^t\) because \(L\) is used before
the switched transition. Swapping the kernels gives another
bound with \(PK^t\) before the switch and \(\alpha_{\TV}(L)\)
after it. To use a fixed reference law \(\mu\) in the displayed
bound, one sufficient condition is \(PL^t\le M_t\mu\) as measures:
then the one-step integral is at most \(M_t\int e\,d\mu\).
For example, starting at an invariant law of \(L\) makes the
visitation law constant.

If \(e\le\bar e\) everywhere and \(\alpha<1\), the sum is at most
\(\bar e(1-\alpha^n)/(1-\alpha)\); if \(\alpha=1\) it is at most
\(n\bar e\). If \(\alpha=0\), only the last term survives. TV never
amplifies an individual propagated term, but a succession of
errors can accumulate.
\end{remark}

\subsection{Terminal Laws Are Not Path Laws}
\label{subsec:terminal-and-path-laws}

On a finite state space, let \(\mathsf P_{K,n}\) and
\(\mathsf P_{L,n}\) denote the laws of the whole path
\((X_0,\ldots,X_n)\) with initial law \(P\). In this case a separate
estimate is
\[
    \TV(\mathsf P_{K,n},\mathsf P_{L,n})
       \le \sum_{t=0}^{n-1}\int_X e\,d(PL^t).
\]
Compare hybrid \emph{path} laws with the first \(t\) transitions
using \(L\) and the remainder using \(K\). Two successive hybrids
have the same law of the prefix up to \(X_t\), and differ in the
conditional law of \(X_{t+1}\). In the finite TV sum, take half
the absolute difference for each prefix and next state and
sum also over the common conditional suffix. The suffix
probabilities sum to one, so the distance between successive
hybrids is exactly the prefix average of \(e(X_t)\). The
triangle inequality gives the estimate. Unlike a terminal
marginal, the path retains the step at which the models differ.
Projection to \(X_n\) cannot increase TV, but a small terminal
distance alone gives no bound below one on path distance.

\begin{counterexample}[Terminal agreement with disjoint paths]
\label{ex:terminal-agreement-distinct-paths}
On \(X=\{a,b\}\), start from \(a\). Let \(K\) send both
states to \(a\), and let \(L\) alternate the two states.
After two transitions both terminal laws are \(\delta_a\),
but the paths are \((a,a,a)\) and \((a,b,a)\). Their TV
distance is one. Here \(\alpha=0\), and the last error
is evaluated at \(b\) under \(L\), where the two rows agree.
The zero terminal bound in Proposition~\ref{prop:visitation-terminal-tv}
therefore cannot serve as a path bound.
\end{counterexample}

For a Wasserstein marginal estimate using an ergodic coefficient
and Lyapunov control of visits, see
\cite[Section~3.1, Theorem~3.1]{rudolf_schweizer_2018}.
For a different target, the backward value of a nonlinear
transition risk mapping, Lin and Ruszczy\'nski
\cite[author version, Section~4, Theorem~4.1]{lin_ruszczynski_2023_itd}
use extra Lipschitz assumptions in the law and continuation
function. These are not consequences of the terminal TV bound.

\section{Comparing Statistical Systems}
\label{sec:system-comparison-quantifiers}

Table~\ref{tab:operator-comparison-quantifiers} separates four
questions that use the same kernel notation. The quantifiers
explain why one guarantee cannot be substituted for another.

\begin{table}[!htbp]
\centering
\small
\setlength{\tabcolsep}{4pt}
\renewcommand{\arraystretch}{1.14}
\caption{Four comparison questions and their quantifiers.}
\label{tab:operator-comparison-quantifiers}
\begin{tabular}{@{}
    >{\raggedright\arraybackslash}p{.23\linewidth}
    >{\raggedright\arraybackslash}p{.32\linewidth}
    >{\raggedright\arraybackslash}p{.35\linewidth}@{}}
\toprule
\textbf{Question} & \textbf{What is varied?} & \textbf{What is controlled?}\\
\midrule
Experiment simulation & Choose one randomization, then test all parameters.
& Uniform risk transfer in the direction of simulation (Theorem~\ref{thm:deficiency-risk-transfer}).\\
\addlinespace
Data processing & Apply a common fixed channel to each pair of input laws.
& Nonincrease of the specified divergence, e.g.\ an \(f\)-divergence.\\
\addlinespace
Pure privacy & For a fixed release, test every adjacent input pair and output event.
& Two-sided event domination, not just output TV (Definition~\ref{def:pure-dp-adjacency}).\\
\addlinespace
TV operator bound & Take the supremum over all pairs of rows of a fixed kernel.
& Best uniform TV factor on arbitrary laws (Proposition~\ref{prop:dobrushin-tv-sharp}).\\
\bottomrule
\end{tabular}
\end{table}

An integrated row discrepancy under a chosen reference law
is a different target again. It can miss states with low
reference mass even when a chain visits them often. It also
does not supply the shared randomization for an experiment
comparison or the per-pair event requirements for privacy.
Section~\ref{sec:conditional-law-conventions} records when a
reference-weighted comparison is independent of conditional versions.

\section{Exercises}

\begin{exercise}[Garbling of a binary experiment]
\label{ex:experiment:binary-garbling}
Let \(\Theta=\{0,1\}\) and \(P_\theta=\operatorname{Bernoulli}(p_\theta)\).
Let \(T\) flip the observation with probability \(\varepsilon\).
Compute the two success probabilities and the new TV separation.
What happens at \(\varepsilon=1/2\) and at \(\varepsilon=1\)?
\end{exercise}

\begin{exercise}[One-sided deficiency can be asymmetric]
\label{ex:experiment:asymmetry}
Let \(\mathcal E\) observe the parameter bit exactly, and let
\(\mathcal F\) observe it after an independent flip with probability
\(1/4\). Compute both directional deficiencies. To prove a lower
bound in the reverse direction, compare the TV separation of the
target rows with that of the two simulated rows.
\end{exercise}

\begin{exercise}[Triangle inequality for deficiency; proof; medium]
\label{ex:experiment:deficiency-triangle}
Prove that
\[
    \delta(\mathcal E,\mathcal G)
    \leq
    \delta(\mathcal E,\mathcal F)+\delta(\mathcal F,\mathcal G)
\]
by composing two nearly optimal randomizations and using total-variation contraction.
\end{exercise}

\begin{exercise}[Decision-transfer bound; proof; medium]
\label{ex:experiment:risk-transfer}
Assume there is a randomization \(T:Y\to Z\) such that
\[
    \sup_{\theta\in\Theta}\TV(P_\theta T,Q_\theta)\leq\varepsilon.
\]
Given a decision rule \(\rho_F:Z\to(A,\mathcal A)\) and a loss with
measurable action sections in an interval \([a,a+M]\), \(M\ge0\), construct
\(\rho_E:Y\to A\) independently of the loss and prove
\[
    \sup_\theta
       \big|R_\theta(\mathcal E,\rho_E,\ell)
             -R_\theta(\mathcal F,\rho_F,\ell)\big|
       \le M\varepsilon .
\]
\end{exercise}

\begin{exercise}[Uninformative versus informative deficiency; computation; medium]
\label{ex:experiment:constant-versus-perfect}
Let \(\Theta=\{0,1\}\). Let \(\mathcal E\) observe \(Y=\theta\)
and let \(\mathcal F\) observe a single point \(*\) at both
parameters. Compute \(\delta(\mathcal E,\mathcal F)\),
\(\delta(\mathcal F,\mathcal E)\), and \(\Delta(\mathcal E,\mathcal F)\).
Give a \([0,1]\)-valued loss for which no rule using the constant
observation can copy the perfect rule's risks to within a smaller
tolerance than the reverse deficiency.
\end{exercise}

\begin{exercise}[Finite garbling feasibility; computation; medium]
\label{ex:experiment:garbling-feasibility}
Let \(\mathcal E\) be the perfect binary experiment \(P_0=\delta_0\), \(P_1=\delta_1\), and let \(\mathcal F\) be the binary experiment
\[
    Q_0=(0.7,0.3),
    \qquad
    Q_1=(0.2,0.8).
\]
Find a row-stochastic matrix \(T\) such that \(Q_\theta=P_\theta T\). Conclude that \(\mathcal E\succeq_B\mathcal F\).
\end{exercise}

\begin{exercise}[Binary symmetric degradation; computation; medium]
\label{ex:experiment:binary-degradation}
For \(0\leq\varepsilon\leq\eta\leq1/2\), show that the binary symmetric experiment with noise \(\varepsilon\) Blackwell-dominates the binary symmetric experiment with noise \(\eta\). Compute the additional flip probability.
\end{exercise}

\begin{exercise}[Easy direction of Blackwell--Sherman--Stein; proof; medium]
\label{ex:experiment:blackwell-payoff}
Assume \(q_\theta=p_\theta T\) for a row-stochastic matrix \(T:Y\to Z\).
Prove that every randomized target rule can be copied with the same
payoff vector. Conversely, explain how one fixed full-support prior
and comparisons over all real payoffs recover the unweighted
comparison. Why can a prior supported on just one parameter fail?
\end{exercise}

\begin{exercise}[Randomized response privacy; computation; medium]
\label{ex:privacy:randomized-response}
For the binary randomized-response channel, verify event domination
in both directions, and find the smallest privacy parameter the
channel satisfies. Append an output symbol \(*\) that is never
released by either input. Does this change the parameter or the
TV distance? With equal prior weights on the inputs, compute the
success probability of guessing the received bit.
\end{exercise}

\begin{exercise}[Post-processing privacy; proof; medium]
\label{ex:privacy:post-processing}
For finite input, intermediate and output alphabets, prove
Proposition~\ref{prop:privacy-post-processing} using stochastic
matrices. Give a counterexample to preservation when the second
step can read the original private input as well as the released
value, even if the first release is \(0\)-private.
\end{exercise}

\begin{exercise}[Privacy and total variation; proof; medium]
\label{ex:privacy:tv-endpoints}
Assume two probability laws \(P,Q\) satisfy \(P(B)\leq cQ(B)\)
and \(Q(B)\leq cP(B)\) for every measurable \(B\), where
\(1\leq c<\infty\). Prove
\[
    \TV(P,Q)\leq \frac{c-1}{c+1}.
\]
Your proof should also work at \(c=1\) and for null events.
For any fixed \(c>1\), give laws satisfying the displayed TV
bound but not the two measure inequalities for that \(c\).
What happens to this converse at \(c=1\)?
\end{exercise}

\begin{exercise}[Finite Dobrushin coefficient]
\label{ex:operator:dobrushin-matrix}
Let
\[
    K=
    \begin{pmatrix}
    0.8 & 0.2\\
    0.3 & 0.7
    \end{pmatrix}.
\]
Compute \(\alpha_{\TV}(K)\) by row overlap. Give two input laws
attaining the TV operator bound, and compute \(\tau_p(K)\)
for \(1\le p<\infty\) when the two states are at distance one.
\end{exercise}

\begin{exercise}[IPM contraction by witness classes]
\label{ex:operator:ipm-pullback}
Prove that if \(Kf\in\mathcal F+\mathbb R\) for every
\(f\in\mathcal F\), then
\[
    \gamma_{\mathcal F}(PK,QK)\leq \gamma_{\mathcal F}(P,Q).
\]
On \(\{0,1,2\}\), let \(\mathcal F=\{-g,g\}\) with
\(g=\mathbf 1_{\{1\}}\). Find the feasible scales of the identity.
Now let \(K\) be the deterministic swap of 0 and 1, fixing 2.
Show that no finite factor works for the IPM with this \(K\),
even though the witness class is uniformly bounded.
\end{exercise}

\begin{exercise}[Deterministic Wasserstein contraction; proof; medium]
\label{ex:operator:deterministic-wasserstein}
Let \(T:(Y,d_Y)\to(Z,d_Z)\) be \(L\)-Lipschitz between the
nonempty Polish spaces in Definition~\ref{def:wasserstein-operator-coefficient}
and let \(1\le p<\infty\). Show that \(T_\#\) preserves the
finite \(p\)-moment domain and prove directly from couplings that
\[
    W_{p,d_Z}(T_\#P,T_\#Q)\leq L W_{p,d_Y}(P,Q).
\]
Find the optimal factor on all such pairs, and compare the
coupling proof with the dual proof when \(p=1\).
\end{exercise}

\begin{exercise}[Additive-noise coefficient; computation; medium]
\label{ex:operator:additive-noise}
Let \(K_x=\mathcal L(ax+\xi)\) on \(\mathbb R\), where
\(a\in\mathbb R\) and \(\xi\) has finite \(p\)-moment for
some \(1\le p<\infty\). Use a shared-noise coupling and the
means of the two transition laws to compute \(\tau_p(K)\).
For which \(a\) is the coefficient strictly less than one?
\end{exercise}

\begin{exercise}[Integrated discrepancy versus dynamics]
\label{ex:operator:visitation-versus-reference}
On \(\{a,b\}\), take \(P=\delta_a\) and a reference law
with \(\mu(\{b\})=\eta\in(0,1)\). Construct deterministic
kernels \(K,L\) differing only at \(b\), such that the two
chains agree at time one, have terminal TV one at time two,
and agree again at time three. Compute the row error averaged
under \(\mu\) and under the actual visitation laws \(P,PL\).
Evaluate the terminal bound at time two, and compare the
two path laws through time three.
\end{exercise}

\section{Further Reading}

For asymptotic equivalence through specific approximations, see
Mariucci and Ray--Schmidt-Hieber
\cite{mariucci_2016,mariucci_2015_density_gwn,ray_schmidt_hieber_2016}.
Buscemi \cite[Section~2]{buscemi_2012} reviews the classical
comparison as a starting point for quantum sufficiency.
Gaubert and Qu \cite[Theorem~1.1]{gaubert_qu_2013} place
the coefficient in an ordered-space framework.

\section{Research Directions}

\begin{openquestion}[Integrated experiment comparison]
For finitely many weighted groups with common observation spaces,
group-specific simulators can only improve the average of the
groupwise worst-parameter errors relative to a shared simulator.
Which restrictions on the experiments make the gap small, and
what decision risks does either weighted comparison control?
\end{openquestion}

\begin{openquestion}[Decision-aware federated summaries]
For finite client experiments and a fixed message alphabet,
how much decision risk must a summary sacrifice relative to
the raw observations? The answer may depend on whether the
decoder knows the client label and on the class of losses
to be protected.
\end{openquestion}

\begin{openquestion}[Integrated discrepancies with contraction]
When visitation laws are only estimated, how can their error
be propagated through a terminal discrepancy bound? The TV
proof above identifies the quantities to estimate; a different
row discrepancy also requires a compatible bound on mixtures
and a compatible operator estimate.
\end{openquestion}

%% file: chapters/chapter_09_estimation_concentration_computation.tex
\chapter{Estimation, Concentration, Testing, and Computation}
\label{chap:estimation-computation}

A distance between probability laws is a population object, while a statistical method is a procedure. This chapter explains that distinction in detail. We will use the same discrepancies as before, but we will now ask what happens when $P$ and $Q$ are observed only through data.

\section{Five Different Objects}

Suppose
\[
    X_1,\ldots,X_n\sim P,
    \qquad
    Y_1,\ldots,Y_m\sim Q,
\]
with independent groups, i.i.d.\ within each group, and \(n,m\ge1\). The empirical measures are
\[
    \widehat P_n=\frac1n\sum_{i=1}^n\delta_{X_i},
    \qquad
    \widehat Q_m=\frac1m\sum_{j=1}^m\delta_{Y_j}.
\]
Given a population discrepancy $D(P,Q)$, it is tempting to compute $D(\widehat P_n,\widehat Q_m)$ and call the problem solved. Sometimes this is reasonable; often it is incomplete.

\begin{definition}[Population, empirical, calibrated, and computational objects]
For a discrepancy $D$, distinguish the following objects.
\begin{enumerate}[label=(\roman*)]
\item The population discrepancy $D(P,Q)$.
\item An empirical estimator, such as $D(\widehat P_n,\widehat Q_m)$ or a U-statistic estimator.
\item A test statistic $T_{n,m}$, which may be a rescaled or centered form of the empirical estimator.
\item A calibration rule, such as an asymptotic critical value, permutation threshold, bootstrap threshold, or estimated $p$-value.
\item A computational surrogate, such as a random-feature MMD, a finite-projection sliced Wasserstein statistic, a Sinkhorn divergence with fixed regularization, or a neural critic objective.
\end{enumerate}
\end{definition}

\begin{warning}
These five objects are not interchangeable. For paired MMD the first-order fluctuation vanishes under the null, but the rescaled statistic can have a nonconstant second-order limit. A Sinkhorn statistic may be easy to compute, but for fixed regularization it estimates a regularized discrepancy, not exact Wasserstein distance.
\end{warning}

\section{Empirical Measures and Plug-In Estimators}

The empirical measure $\widehat P_n$ places mass $1/n$ at each observed point. It is the canonical nonparametric estimate of $P$. Many discrepancies admit the plug-in estimator
\[
    D(\widehat P_n,\widehat Q_m).
\]
This estimator is especially natural for discrepancies defined directly on probability measures. But its behavior depends on the mechanism behind $D$.

\begin{example}[Three plug-in estimators]
MMD at empirical laws is a norm of a difference of feature means; squared MMD is its square. The Wasserstein plug-in is an empirical optimal transport problem. For total variation, if both samples are drawn independently from a common atomless law on a standard Borel space, their empirical supports are disjoint almost surely. Thus their total variation distance is maximal even though \(P=Q\).
\end{example}

The example illustrates a recurring lesson: plug-in estimation is not a purely formal operation. It must be matched to the topology and data-generating structure of the discrepancy.

\section{MMD from Gram Matrices}
\label{sec:ch9-mmd-gram}

For the two independent i.i.d.\ groups above, let \(k\) be a real
jointly measurable positive-definite kernel with bounded diagonal
and RKHS \(\Hcal_k\). Boundedness of the diagonal also bounds
\(|k(x,y)|\) by Cauchy--Schwarz. For the population MMD use the
Riesz mean of Chapter~\ref{chap:ipm-rkhs-mmd-energy}, namely
\[
    \MMD_k(P,Q)=\|m_P-m_Q\|_{\Hcal_k},
    \qquad
    \langle f,m_P\rangle_{\Hcal_k}=Pf .
\]
The biased squared empirical MMD is
\[
    \widehat S_{\mathrm V}
    =
    \frac1{n^2}\sum_{i,i'=1}^n k(X_i,X_{i'})
    +\frac1{m^2}\sum_{j,j'=1}^m k(Y_j,Y_{j'})
    -\frac{2}{nm}\sum_{i=1}^n\sum_{j=1}^m k(X_i,Y_j).
\]
This is \(\MMD_k^2(\widehat P_n,\widehat Q_m)\), the squared
Hilbert norm of the difference between empirical mean embeddings.
It estimates the square, not the unsquared MMD.

\begin{example}[A small Gram-matrix computation]
\label{ex:ch9-mmd-gram-calculation}
Take $n=m=2$. Suppose
\[
K_{XX}=
\begin{pmatrix}
1 & 0.2\\
0.2 & 1
\end{pmatrix},
\qquad
K_{YY}=
\begin{pmatrix}
1 & 0.4\\
0.4 & 1
\end{pmatrix},
\qquad
K_{XY}=
\begin{pmatrix}
0.1 & 0.3\\
0.2 & 0.5
\end{pmatrix}.
\]
Then
\[
\widehat S_{\mathrm V}
=\frac{2.4}{4}+\frac{2.8}{4}-2\frac{1.1}{4}
=0.75.
\]
The joint symmetric Gram matrix, with lower-left block
\(K_{XY}^{\top}\), has leading principal minors
\(1,24/25,459/500,5709/10000\). All are positive, so the
blocks describe a valid positive-definite Gram matrix.
The two off-diagonal within-group averages are \(0.2\) and \(0.4\).
The full cross average is \(0.275\), giving a full-cross score
of \(0.05\). The paired score uses cross average
\((0.3+0.2)/2\), giving \(0.10\). Reversing the second group
changes that average to \((0.1+0.5)/2\) and its paired score
to \(0\), without changing either of the other scores.
\end{example}

\section{Biased and Unbiased MMD}

The squared plug-in includes diagonal terms $k(X_i,X_i)$ and $k(Y_j,Y_j)$. The full-cross estimator \eqref{eq:mmd-full-cross} omits them but retains all cross terms; here \(m,n\geq2\):
\[
    \widehat S_{\mathrm{fc}}
    =
    \frac{1}{n(n-1)}\sum_{i\neq i'} k(X_i,X_{i'})
    +\frac{1}{m(m-1)}\sum_{j\neq j'} k(Y_j,Y_{j'})
    -\frac{2}{nm}\sum_{i,j} k(X_i,Y_j).
\]
It is unbiased for \(\MMD_k^2(P,Q)\) under the sampling and
moment assumptions of Proposition~\ref{prop:mmd-unbiasedness}.
For balanced samples, the paired estimator~\eqref{eq:mmd-paired-u}
also omits the matched-index cross terms and renormalizes the
remaining cross average. Both estimators are unbiased under the stated
independence assumptions, and both can be negative. See
\cite[Lemma~6, Eqs.~(3)--(5)]{gretton_borgwardt_rasch_scholkopf_smola_2012}
for the formulas; their Eq.~(5) is the root of the squared plug-in.

\begin{remark}
The squared plug-in is always nonnegative because it is a squared norm. The full-cross estimator is invariant under separate reorderings of the two samples and is distinct from the paired statistic used below.
\end{remark}

\section{Why Null Degeneracy Matters}
\label{sec:ch9-mmd-calibration}

For two-sample testing, the null hypothesis is
\[
    H_0:P=Q,
    \qquad
    H_1:P\neq Q.
\]
The population number \(\MMD_k(P,Q)\) does not by itself define a test. A test also needs a sample statistic and a calibration rule. This is precisely where null degeneracy enters.

\begin{remark}[Why the first projection vanishes]
Write \(W_i=(Y_i,Z_i)\) for an i.i.d.\ pair as in
\eqref{eq:mmd-paired-u} and \(D_i=k(\cdot,Y_i)-k(\cdot,Z_i)\).
The paired core satisfies \(h(W_i,W_j)=\langle D_i,D_j\rangle\).
For fixed \(W_i\), taking the scalar expectation over an
independent \(W_j\) gives \(\langle D_i,m_P-m_Q\rangle\) by the
Riesz identity. Under \(P=Q\) this vanishes, as does the
population square. This is degeneracy of the first Hoeffding
projection, not a claim that the rescaled statistic is constant.
\end{remark}

\begin{definition}[Fixed-kernel MMD two-sample test]
\label{def:fixed-kernel-mmd-test}
Let \(N\ge2\), with independent samples \(Y_1,\ldots,Y_N\) i.i.d.\ from \(P\) and \(Z_1,\ldots,Z_N\) i.i.d.\ from \(Q\). Fix a bounded jointly measurable positive-definite kernel \(k\) and use the paired estimator \(\widehat S_{\mathrm{pair}}\) from \eqref{eq:mmd-paired-u}, not the full-cross estimator. Define the rescaled statistic
\[
    T_N=N\widehat S_{\mathrm{pair}}.
\]
A calibrated fixed-kernel MMD test rejects \(H_0\) when
\[
    T_N>c_{N,\alpha},
\]
where \(c_{N,\alpha}\) must be calibrated for this statistic and scale. We verify the exhaustive permutation choice below; spectral or bootstrap cutoffs would require separate justification.
\end{definition}

Under \(H_0\), Theorem~\ref{thm:mmd-null-alternative-asymptotics}
gives the per-group limit
\[
    N\widehat S_{\mathrm{pair}}
    \Rightarrow 2\sum_\ell\lambda_\ell(\xi_\ell^2-1),
\]
where \(\lambda_\ell\) are the eigenvalues of the \(P\)-centered
kernel operator on \(L^2(P)\) and the \(\xi_\ell\) are independent
standard normals. An empty spectrum gives zero. The same limit
holds for \(N\widehat S_{\mathrm{fc}}\) here: their difference
on that scale is \(2(C_{\mathrm{diag}}-C_{\mathrm{off}})\), the
difference of the matched-index and off-diagonal cross averages
times two. Both averages tend in probability to
\(\E k(Y_1,Z_1)\) for bounded \(k\), as shown in Chapter~\ref{chap:ipm-rkhs-mmd-energy}.
This agrees with the full-cross proof of
\cite[Theorem~12 and Appendix~B.1]{gretton_borgwardt_rasch_scholkopf_smola_2012}
after converting its total-size scale \(2N\) to \(N\).
It does not give the same finite-sample permutation distribution.

\paragraph{The squared plug-in has a different null centering.}
With the same \(D_i\), the exact relation is
\[
    N\widehat S_{\mathrm V}
    =\frac{N-1}{N}\,T_N+\frac1N\sum_i\|D_i\|_{\Hcal_k}^2 .
\]
For bounded \(k\) under \(P=Q\), the last term converges
by the scalar law of large numbers to
\(\E\|D_1\|^2=2(\E k(Y_1,Y_1)-\|m_P\|^2)\).
This constant is also exactly \(N\E\widehat S_{\mathrm V}\)
under the null, by Proposition~\ref{prop:mmd-unbiasedness}.
The squared plug-in therefore has a shifted null law on
the same scale. A spectral cutoff for a centered U-statistic
cannot simply be transferred to it.

\begin{example}[A diagonal contribution invisible to the integral operator]
\label{ex:ch9-diagonal-null-shift}
Take a nonatomic common law on Borel \([0,1]\) and
\(k(y,z)=\mathbf 1_{\{y=z\}}\). The population mean is zero
as in Chapter~\ref{chap:ipm-rkhs-mmd-energy}. The centered
kernel operator on \(L^2(P)\) is also zero, since \(P\) has
no atoms. Almost surely all \(2N\) sampled points are distinct.
The off-diagonal and cross entries are then all zero and each
within-group diagonal entry is one. Thus the two unbiased scores
are zero but \(N\widehat S_{\mathrm V}=2\). This is why the
diagonal expectation in the shift must not be replaced without
further hypotheses by a sum of eigenvalues.
\end{example}

\begin{proposition}[Exchangeability calibration principle]
\label{prop:ch9-exchangeability-calibration}
Let \(N\ge2\) and \(0<\alpha<1\). Under \(H_0:P=Q\),
assume the pooled observations
\[
    Y_1,\ldots,Y_N,Z_1,\ldots,Z_N
\]
are independent and identically distributed. For any measurable
real score on the ordered slots, reject when the observed score
strictly exceeds its \(1-\alpha\) empirical quantile over all slot
permutations counted with multiplicity (the first value with
cumulative mass at least \(1-\alpha\)). This test has finite-sample
level at most \(\alpha\). If the score is invariant under separate
reorderings of the two groups, the same quantile can be computed
over uniformly weighted \(N\)-element subsets of indices.
\end{proposition}

\begin{proof}
Apply the group argument in Proposition~\ref{prop:mmd-permutation-calibration}:
a uniformly moved observation vector has the null law, and at most
an \(\alpha\) fraction of orbit scores strictly exceed the cutoff.
For the reduction, each index subset has exactly \(N!N!\) orderings,
all with equal score under the asserted symmetry. The count is over
indices, even when values coincide. The full-cross and squared
plug-in scores have the symmetry; the paired score generally does not.
\end{proof}

For example, with two i.i.d.\ continuous observations per group take the statistic \(\mathbf 1\{Y_1>Y_2\}\). Representing every subset in ascending order gives zero scores, but comparing those scores to the statistic in its original order would reject with probability \(1/2\) for any \(0<\alpha<1/2\). Applying the same ordering rule to the observed vector and every permutation instead defines a different statistic.

\paragraph{Monte Carlo ranks and ties.}
Write \(\mathbf w\) for the ordered pooled data and \(T\) for
the score (for instance, \(T_N\)). For \(B\ge1\) independent
uniform slot permutations \(g_1,\ldots,g_B\), drawn with replacement
independently of the data, use the observed score as well:
\[
    p_{\mathrm{MC}}(\mathbf w)
      =\frac{1+\sum_{b=1}^B\mathbf 1\{T(g_b\mathbf w)\ge T(\mathbf w)\}}{B+1}.
\]
This is super-uniform under the null, even with ties;
see \cite[Theorem~2 and Section~3.4]{hemerik_goeman_2018_exact_permutations}.
To see why, independently draw a uniform \(g_0\) and replace
the observed data by \(g_0\mathbf w\), which has the same null law.
Conditional on the original data, \(g_0,g_1g_0,\ldots,g_Bg_0\)
are independent uniform elements of the group. The resulting
\(B+1\) scores are exchangeable. The weak descending rank
counts the entire tie block at its upper rank. For any fixed
score vector, at most \(\lfloor\alpha(B+1)\rfloor\) positions
can have weak rank that low, proving the level bound by
exchangeability. If all scores tie, \(p_{\mathrm{MC}}=1\);
with finite \(B\) the smallest possible value is \(1/(B+1)\).

\begin{proposition}[A consistency template for characteristic-kernel MMD tests]
\label{prop:mmd-consistency-template}
Assume \(k\) is bounded and characteristic on the class containing \(P\) and \(Q\). Let \(P\neq Q\), and suppose
\[
    \widehat S_{\mathrm{pair}}
    \xrightarrow{P}
    \MMD_k^2(P,Q).
\]
Consider a test of the form
\[
    \text{reject }H_0
    \quad\Longleftrightarrow\quad
    N\widehat S_{\mathrm{pair}}>c_{N,\alpha},
\]
where \(c_{N,\alpha}/N\to0\) in probability \emph{under the specified alternative}. Then the rejection probability tends to one under that alternative. For the exhaustive slot-permutation cutoff at fixed \(0<\alpha<1\), the required condition holds uniformly over data if \(k(y,y)\le\kappa^2\) for every \(y\).
\end{proposition}

\begin{proof}
Characteristicness gives
\[
    \Delta^2:=\MMD_k^2(P,Q)>0.
\]
By consistency of the estimator,
\[
    \Pr\{\widehat S_{\mathrm{pair}}>\Delta^2/2\}\to1.
\]
By the condition on the cutoff,
\[
    \Pr\{c_{N,\alpha}/N<\Delta^2/2\}\to1.
\]
On the intersection of these two events,
\[
    \widehat S_{\mathrm{pair}}>\frac{c_{N,\alpha}}{N},
\]
which is equivalent to rejection. Thus the power tends to one.

To bound the exhaustive cutoff, fix the pooled data \(\mathbf w\)
and let \(g\) be uniform on the slot group. For distinct pair
indices, all four terms of the core use distinct-slot evaluations
with the same permutation expectation, so \(\E_g T_N(g\mathbf w)=0\).
The feature differences in each permuted pair satisfy
\(\|D_i\|\le2\kappa\). The squared norm expansion gives
\[
    T_N(g\mathbf w)=\frac{\big\|\sum_iD_i\big\|^2-\sum_i\|D_i\|^2}{N-1}
    \ge-\frac{4\kappa^2N}{N-1}\ge-8\kappa^2 .
\]
Zero permutation mean then implies \(\E_g(T_N(g\mathbf w))_+\le8\kappa^2\).
If \(\kappa>0\), Markov's inequality gives \(c_{N,\alpha}\le8\kappa^2/\alpha\);
if \(\kappa=0\) the scores vanish. The bound applies to every data
set, including under the alternative. Boundedness also gives
estimator consistency by the variance decomposition in
Theorem~\ref{thm:mmd-null-alternative-asymptotics}, including when
\(h_1=0\). This yields consistency for the exhaustive test at fixed
\(\alpha\) and fixed alternative. It is not a rate for shrinking
alternatives or for a data-adaptive sequence of kernels.
\end{proof}

\begin{warning}[Calibration is part of the method]
The discrepancy, the estimator, the rescaled statistic, and the calibration rule are different mathematical objects. A proof that \(\MMD_k(P,Q)=0\) only when \(P=Q\) is an identifiability statement. It is not a Type I error guarantee and not a power theorem. Testing requires exchangeability, asymptotic null theory, bootstrap validity, or another calibration argument.
\end{warning}

\begin{warning}[Calibrate the rule that actually generated the score]
Suppose \(a(\mathbf w)\) selects a kernel, feature map, or test
location. The observed score is \(T_{a(\mathbf w)}(\mathbf w)\).
On a permuted vector \(g\mathbf w\), the same data-dependent rule
computes \(T_{a(g\mathbf w)}(g\mathbf w)\), not in general
\(T_{a(\mathbf w)}(g\mathbf w)\). Freezing the fitted choice is
valid if it was made using independent training data (condition on
training) or is invariant under slot permutations, as with a rule
that depends only on the unordered pool. Otherwise rerun selection
and scoring on every relabeling using the same decision rule.
Independent algorithmic randomness can be held fixed by conditioning
on it; this includes an independent draw of random features used
for the approximate score. Validity does not guarantee power.
See \cite[Section~2.1]{sutherland_tung_strathmann_de_etal_2017}
for training and testing on separate samples, and
\cite[Section~3]{jitkrittum_sutherland_gretton_2016}
for a different split-sample test based on selected features.
\end{warning}

\begin{example}[Equal marginals without slot exchangeability]
\label{ex:ch9-permutation-serial-failure}
Let \(U,V\) be independent fair bits. Set \(Y_i=U\) and \(Z_i=V\)
for \(1\le i\le N\). The series are independent of one another
and stationary, with equal one-time marginals, but each is constant
in time. Use the squared plug-in for \(k(y,z)=yz\) on \(\{0,1\}\),
so the score is the squared difference of the two group means.
If \(U=V\), all relabelings tie and \(p_{\ge}=1\).
If \(U\ne V\), the observed score is one. Of the
\(\binom{2N}{N}\) balanced index subsets, only the two that separate
all zeros from all ones give so large a score. Thus slot
permutation calibration would report \(p_{\ge}=2/\binom{2N}{N}\).
For \(N\ge4\), rejection at level \(0.05\) has probability \(1/2\)
under this marginal null. The failure is in the assumed symmetry
of the joint law, not in the kernel or the counting rule.
\end{example}

Dependent data require a calibration argument for their own sampling
law. The wild-bootstrap result of
\cite[Section~4.1, Proposition~1]{chwialkowski_sejdinovic_gretton_2014}
concerns its empirical squared-MMD V-statistic for independent series,
bounded Lipschitz kernels, polynomial \(\tau\)-decay, positive sample
proportions and the paper's prescribed bootstrap weights. It is an
asymptotic null result under those conditions, not a finite-sample
slot-permutation guarantee or a calibration theorem for the paired
U-statistic.

\section{Energy Distance as a Pairwise Statistic}

On Euclidean space, the energy distance can be written as
\[
    \mathcal E(P,Q)
    =
    2\E\|X-Y\|
    -\E\|X-X'\|
    -\E\|Y-Y'\|,
\]
where $X,X'\sim P$ and $Y,Y'\sim Q$ are mutually independent and both laws have finite first moments. The empirical versions replace expectations by pairwise averages. This makes energy distance computationally similar to MMD, with distances replacing kernels.

For a jointly measurable negative-type semimetric \(\rho\) and a
basepoint \(o\), suppose \(\int\rho(y,o)\,P(dy)\) and
\(\int\rho(y,o)\,Q(dy)\) are finite. Then the unrooted energy
for \(\rho\) is \(2\MMD_{k_o}^2(P,Q)\) with
\(k_o(y,z)=[\rho(y,o)+\rho(z,o)-\rho(y,z)]/2\)
\cite[Theorem~22]{sejdinovic_sriperumbudur_gretton_fukumizu_2013}.
The identity does not require separation by \(k_o\).
At the sample level Proposition~\ref{prop:empirical-energy-unbiased}
gives the factor two for matched formulas: plug-in with plug-in,
full-cross with full-cross, and paired with paired. A full-cross
energy score does not in general give twice the paired MMD used
in Definition~\ref{def:fixed-kernel-mmd-test}.

\section{Empirical Wasserstein by Sorting in One Dimension}

For \(1\le p<\infty\) and \(P,Q\in\mathcal P_p(\mathbb R)\), the
monotone coupling in Theorem~\ref{thm:one-dimensional-quantile-ot} gives
\[
    W_p^p(P,Q)=\int_0^1 |F_P^{-1}(t)-F_Q^{-1}(t)|^p\,dt.
\]
For two equally weighted empirical measures with the same sample
size, this becomes a sorting formula:
\[
    W_p^p(\widehat P_n,\widehat Q_n)
    =
    \frac1n\sum_{i=1}^n |X_{(i)}-Y_{(i)}|^p,
\]
where \(X_{(i)}\) and \(Y_{(i)}\) are order statistics. Unequal sample
sizes give different step widths; integrate on the common refinement
of the two quantile grids.

\begin{example}
Let \(X=(0,2,3)\) and \(Y=(1,1,4)\). Both samples are already in
nondecreasing order, including the repeated observation. Then
\[
    W_1(\widehat P_3,\widehat Q_3)
    =
    \frac{|0-1|+|2-1|+|3-4|}{3}
    =1.
\]
\end{example}

This example is one reason slicing is attractive: high-dimensional data can be projected to one dimension, where Wasserstein computations are cheap. But finitely many projections see only finitely many shadows of the distributions.

\section{Empirical Wasserstein in Higher Dimension}
\label{sec:empirical-wasserstein-rates}

An exact comparison of two empirical measures in Euclidean space
can be formulated as a finite transport problem. The statistical
question here is separate: how well does an empirical measure
approximate its generating law?

We measure this error by \(W_p(\widehat P_n,P)\) or by its
\(p\)-th power, the optimal cost with ground cost
\(\|x-y\|^p\). Rates for their expectations need not have
the same exponent.

\begin{theorem}[A conservative empirical Wasserstein rate]
\label{thm:empirical-wasserstein-moment-rate}
Let \(1\le p<\infty\), \(d\ge1\), and \(p<q<\infty\). Suppose
\(X_1,\ldots,X_n\) are i.i.d.\ with law \(P\) on Euclidean
\(\mathbb R^d\), \(\widehat P_n=n^{-1}\sum_{i=1}^n\delta_{X_i}\),
and \(M_q(P)=\int \|x\|^q\,P(dx)<\infty\).
Exclude \(q=2p\) when \(p\ge d/2\) and \(q=dp/(d-p)\) when
\(p<d/2\). There is a constant \(C\) depending only on \(p,d,q\)
such that for all \(n\ge1\),
\[
    \E W_p^p(\widehat P_n,P)
    \le C\,M_q(P)^{p/q}
    \bigl(g_{p,d}(n)+n^{-(q-p)/q}\bigr),
\]
where
\[
    g_{p,d}(n)=
    \begin{cases}
    n^{-1/2}, & p>d/2,\\
    n^{-1/2}\log(1+n), & p=d/2,\\
    n^{-p/d}, & p<d/2.
    \end{cases}
\]
If \(P\) is supported in a Euclidean ball of radius \(R\),
the expectation is at most \(C_{p,d} R^p g_{p,d}(n)\), using
the same three dimensional cases with no condition on \(q\).
\end{theorem}

\begin{proof}[Proof using the dyadic transport estimate]
We use the \(p\ge1\) part of the proof of Fournier and
Guillin \cite[Section~3]{fournier_guillin_2015}. Its cost \(T_p\)
is \(W_p^p\) in this range. The deterministic bound in
\cite[Lemmas~5--6]{fournier_guillin_2015} weights each cell's
absolute mass mismatch by its scale to power \(p\).
Inside a bounded cube, the plan matches common masses at the
finest scale and moves residual masses between cells at coarser
scales. On the annulus at radius of order \(2^j\), level \(\ell\)
has at most \(2^{d\ell}\) dyadic cells of diameter at most a
constant times \(2^{j-\ell}\).

For a cell \(A\), \(n\widehat P_n(A)\) is binomial. Its
mean and variance imply
\[
    \E|\widehat P_n(A)-P(A)|
    \leq
    \min\{2P(A),\sqrt{P(A)/n}\}.
\]
For a partition of a region of mass \(\epsilon\), Cauchy--Schwarz
bounds the summed mismatch by
\[
    \min\{2\epsilon,2^{d\ell/2}\sqrt{\epsilon/n}\}.
\]
On the unit cube the resulting weighted sum, up to constants, is
\[
    \sum_{\ell\ge0}2^{-p\ell}
       \min\{1,n^{-1/2}2^{d\ell/2}\}.
\]
Split at \(\lfloor(\log_2 n)/d\rfloor\). Before the split
the ratio is \(2^{d/2-p}\); the terms grow, stay flat, or decay
according to its size relative to one. After the split the
tail is geometric with first term of order \(n^{-p/d}\).
This gives the three \(g_{p,d}\) bounds. Rescaling a ball of
radius \(R\) into a bounded cube gives the compact-support estimate.

For the moment bound, \(M_q(P)=0\) is trivial; otherwise scale so
\(M_q(P)=1\). Markov's inequality bounds the \(j\)-th annulus mass
by a constant times \(2^{-qj}\), also allowing an inner bounded cube
at \(j=0\). Intersecting each annulus with its dyadic grid and applying
the same split within the annulus gives the following bound
(Fournier--Guillin, Eq.~(4) and Step~1). Put
\(s=\min\{1/2,p/d\}\) and let \(L(z)=\log(2+z)\) if \(p=d/2\)
and \(L(z)=1\) otherwise. With \(\epsilon_j=2^{-qj}\), the
expected cost is bounded, up to constants, by
\[
    \sum_{j\ge0}2^{pj}
      \min\{\epsilon_j,n^{-s}\epsilon_j^{1-s}L(n\epsilon_j)\}.
\]
Split at \(J=\lfloor(\log_2 n)/q\rfloor\). The contribution
for \(j>J\) is at most a constant times \(n^{-(q-p)/q}\).
For \(j\le J\), the exponential factor in the second term is
\(2^{\gamma j}\), where \(\gamma=p-q(1-s)\).
If \(\gamma<0\), the geometric sum is bounded, leaving
at most a constant times \(n^{-s}L(n)\).
If \(\gamma>0\), write \(j=J-k\). Then
\(L(n\epsilon_j)\) is bounded by a constant times \(1+k\)
and \(\sum_{k\ge0}2^{-\gamma k}(1+k)\) is finite.
The bound is therefore at most a constant times
\(n^{-s}2^{\gamma J}\le n^{-(q-p)/q}\).
The omitted moment threshold in each case is exactly \(\gamma=0\).
Undoing the scaling supplies \(M_q(P)^{p/q}\).
\end{proof}

\begin{remark}[Reading the rates]
By Jensen's inequality,
\(\E W_p\le(\E W_p^p)^{1/p}\): a bound of order \(n^{-1/2}\)
for the expected powered cost gives order \(n^{-1/(2p)}\) for
the expected distance. For \(W_1\) on the line, the
root-\(n\) bound follows on bounded support or under \(q>2\);
for \(1<q<2\) the tail term gives a slower upper rate. The
logarithm for \(p=d/2\) is part of an upper bound, not an exact
rate for every law.
The moment exclusions above follow the proof, not the
low-\(p\) exclusion printed in Theorem~1 of the author preprint.
\end{remark}

\begin{example}[One dimension versus ten dimensions]
Assume compact support and \(p=1\), so the tail term is absent. For \(d=1\), the theorem gives an \(n^{-1/2}\)-type rate for \(\E W_1(\widehat P_n,P)\). For \(d=10\), it gives an \(n^{-1/10}\)-type rate. Increasing \(n\) by a factor of \(1024\) improves \(n^{-1/2}\) by a factor of \(32\), but improves \(n^{-1/10}\) by only a factor of \(2\).
\end{example}

The displayed Euclidean bound uses ambient dimension. On
compact metric spaces, bounds based on the measure's covering
structure can instead use an effective dimension; see Weed
and Bach \cite[Theorem~1 and Propositions~5--6]{weed_bach_2019}.

\begin{proposition}[Finite support: root-\(n\) for the powered cost]
\label{prop:finite-support-wasserstein-moment-rate}
Let \(1\le p<\infty\) and suppose \(P\) is supported on a finite
set \(S\) of diameter at most \(R\). For the empirical law of an
i.i.d.\ size-\(n\) sample from \(P\),
\[
    W_p^p(\widehat P_n,P)
    \leq
    R^p\,\TV(\widehat P_n,P).
\]
Consequently \(\E W_p^p(\widehat P_n,P)=O(n^{-1/2})\), with a constant depending on \(S\), \(p\), and \(R\).
\end{proposition}

\begin{proof}
On a finite support, any unmatched mass can be moved by distance at most \(R\). Therefore
\[
    W_p^p(\widehat P_n,P)
    \leq
    R^p\sum_{s\in S}(\widehat P_n(s)-P(s))_+
    =
    R^p\,\TV(\widehat P_n,P).
\]
For each \(s\in S\),
\[
    \E|\widehat P_n(s)-P(s)|
    \leq
    \sqrt{P(s)(1-P(s))/n}.
\]
Since event TV is half the absolute sum on a finite set,
\[
    \E\TV(\widehat P_n,P)
    \le \frac{1}{2\sqrt n}\sum_{s\in S}\sqrt{P(s)(1-P(s))}.
\]
\end{proof}

\begin{proposition}[Uniform cube: lower bounds for empirical transport]
\label{prop:uniform-cube-empirical-wasserstein}
Let \(U\) be uniform on \([0,1]^d\), \(1\le p<\infty\),
and \(r_n=(2n)^{-1/d}/2\) for \(n\ge1\).
If a probability measure \(V\) is supported on at most \(n\) points,
then \(W_p^p(U,V)\ge r_n^p/2\).
If \(\widehat P_n,\widehat Q_n\) are the empirical laws of two
independent i.i.d.\ size-\(n\) samples from \(U\), then
\[
    \E W_p^p(\widehat P_n,\widehat Q_n)\ge r_n^p/2,\qquad
    \Pr\{W_p(\widehat P_n,\widehat Q_n)\ge r_n\,4^{-1/p}\}
      \ge 1-e^{-n/8}.
\]
In particular \(\E W_p(\widehat P_n,\widehat Q_n)\ge r_n/2\).
\end{proposition}

\begin{proof}
For a set \(S\) of at most \(n\) support points, its \(r_n\)-neighborhood
has volume within the unit cube at most \(n(2r_n)^d=1/2\):
each Euclidean ball is contained in a cube of side \(2r_n\).
Every coupling with a second marginal supported on \(S\) pays
at least \(r_n^p\) per unit of first-marginal mass farther than
\(r_n\) from \(S\). This proves the first assertion.

Now condition on the second sample and let \(N\) count the first
sample points farther than \(r_n\) from that support. The count
is binomial with success probability at least \(1/2\), by
independence and the same volume bound. The powered transport
cost is at least \(r_n^pN/n\). Its expectation and Hoeffding's
inequality \(\Pr\{N/n<1/4\mid\widehat Q_n\}\le e^{-n/8}\)
give the two-sample bounds. Taking the root in the pointwise
lower bound and using \((N/n)^{1/p}\ge N/n\) gives the
lower bound on the expected distance.
\end{proof}

The cube calculation is a support-based lower bound; the
one-sample form is also discussed by Fournier and Guillin
\cite[Section~1.2, example (c)]{fournier_guillin_2015}.
For \(d>2p\), the compact-support bound and
\((a+b)^p\le2^{p-1}(a^p+b^p)\) applied to the triangle inequality
give the matching two-sample upper order \(n^{-p/d}\) in expected
powered cost. The expected distance has matching order \(n^{-1/d}\).

\begin{warning}[Null magnitude is not a detection boundary]
The cube bound is for a particular null law and a particular statistic.
A point-mass null has exactly zero empirical distance. More generally,
for \(P,Q\in\mathcal P_p(\mathbb R^d)\), the metric gives
\[
    |W_p(\widehat P_n,\widehat Q_m)-W_p(P,Q)|
    \le W_p(\widehat P_n,P)+W_p(\widehat Q_m,Q).
\]
This controls estimation error from above. A lower bound on the
raw statistic under one null is not a lower bound on its standard
deviation or a statement about power. A detection claim also
requires a null calibration, a specified class of alternatives and
analysis of their rejection probabilities. For examples of
transport-based test constructions, see Ramdas, Garc\'ia Trillos,
and Cuturi \cite[Sections~2 and 4--5]{ramdas_garcia_cuturi_2015}.
\end{warning}

\subsection{Concentration of the Powered Empirical Cost}

The bounds above control the mean cost of replacing a population
law by an empirical law. A different question is how much the cost
fluctuates about that mean.

\begin{proposition}[Bounded-differences concentration]
\label{prop:ch9-bounded-differences-wasserstein}
Let \((Y,d)\) be a Polish metric space of diameter at most
\(R\in(0,\infty)\), let \(1\le p<\infty\), and let
\(Y_1,\ldots,Y_n\) be i.i.d.\ from \(P\in\Pcal(Y)\), \(n\ge1\).
For \(F=W_p^p(\widehat P_n,P)\) and \(t>0\),
\[
    \Pr\{|F-\E F|\ge t\}\le
       2\exp\!\left(-\frac{2nt^2}{R^{2p}}\right).
\]
For \(R=0\) the cost is identically zero. See also
Weed and Bach \cite[Proposition~20]{weed_bach_2019} for the
unit-diameter upper tail.
\end{proposition}

\begin{proof}
For two lists of observations, coupling entries with the same
index bounds their empirical \(W_p^p\) by the mean of the
coordinatewise \(p\)-th powers of their distances. The metric
triangle inequality therefore gives continuity, hence
measurability, of \(F\) on \(Y^n\).
Now replace one entry. In a coupling from the original list's
empirical law to \(P\), allocate each row of first-coordinate mass
equally among the labels that share its location. Each label then
has mass \(1/n\), including in the presence of repeated entries.
Move only the replaced label to its new location, keeping its
second-coordinate submeasure unchanged. This is a coupling for the
new empirical law and changes the cost by at most \(R^p/n\), since
both old and new point costs lie in \([0,R^p]\).
Taking the infimum over the original couplings and reversing the
replacement give a bounded-differences constant \(R^p/n\).
Indeed, in the Doob martingale obtained by revealing the draws
one by one, each centered increment has conditional range of
length at most \(R^p/n\): average over the remaining independent
draws while holding the revealed prefix fixed. Iterating the
conditional Hoeffding bound yields
\(\E e^{\lambda(F-\E F)}\le \exp(\lambda^2 R^{2p}/(8n))\).
Exponential Markov with \(\lambda=\pm 4nt/R^{2p}\) gives the
two one-sided bounds. This is the bounded-differences argument.
\end{proof}

The bound is dimension-free in terms of the diameter, but only
about \(\E F\), not about zero. In the cube example with
\(d\) the Euclidean dimension and \(d>2p\), the lower-bound scale
\(n^{-p/d}\) for \(\E F\) decreases more slowly than the
\(n^{-1/2}\) fluctuation scale in this bound for fixed dimension.
Nor is the proposition a concentration result for the rooted
statistic with the same rate and center.

\section{Sinkhorn: A Changed Target}

Product-relative KL regularization leads to Sinkhorn iterations; see Section~\ref{sec:sinkhorn-divergences} and \cite{cuturi_2013} for the finite computational setting. The debiased Sinkhorn divergence removes the raw regularized self-costs:
\[
    S_\varepsilon(P,Q)
      =
      \operatorname{OT}_\varepsilon(P,Q)
      -\frac12\operatorname{OT}_\varepsilon(P,P)
      -\frac12\operatorname{OT}_\varepsilon(Q,Q).
\]
Here each raw objective uses the product of its own marginals as
the KL reference. Removing the self-costs gives zero when both
arguments are identical; it is not an assertion of statistical
unbiasedness. Fix \(c=d^p\), \(1\le p<\infty\), on a bounded
metric space and let \(\widetilde S\) be the numerical estimate
from empirical laws \(\widehat P_n,\widehat Q_m\). If the desired
population target is exact transport, the error obeys
\[
\begin{aligned}
|\widetilde S-W_p^p(P,Q)|
&\le |\widetilde S-S_\varepsilon(\widehat P_n,\widehat Q_m)|\\
&\quad+|S_\varepsilon(\widehat P_n,\widehat Q_m)
          -S_\varepsilon(P,Q)|\\
&\quad+|S_\varepsilon(P,Q)-W_p^p(P,Q)|.
\end{aligned}
\]
These are numerical, sampling and regularization errors,
respectively. If the three empirical raw objectives have certified
absolute errors at most \(\eta_{PQ},\eta_{PP},\eta_{QQ}\), then
combining them in the displayed self-cost formula contributes
at most \(\eta_{PQ}+(\eta_{PP}+\eta_{QQ})/2\) to the first
term, before rounding in the subtraction itself.
If \(S_\varepsilon\) itself is the desired target, the last term
is not an error. Proposition~\ref{prop:sinkhorn-fixed-epsilon}
treats the middle term for fixed \(\varepsilon>0\) under compact
Euclidean support, smoothness and balanced sampling
\cite{genevay_chizat_bach_cuturi_peyre_2019}; its constant need
not remain bounded as \(\varepsilon\downarrow0\).
Proposition~\ref{prop:finite-entropic-limits} addresses the small
\(\varepsilon\) limit for fixed finite marginals; it does not
combine these two limits into a finite-sample tuning rule.

For a dense cross problem with \(n,m\) atoms, one pair of scaling
updates takes \(O(nm)\) arithmetic operations after setting up the
matrix. The self problems take \(O(n^2)\) and \(O(m^2)\) per sweep.
If the respective sweep counts are \(t_{PQ},t_{PP},t_{QQ}\), the
sweep work is \(O(t_{PQ}nm+t_{PP}n^2+t_{QQ}m^2)\), excluding setup
and certification. Neither this count nor a small marginal
residual alone certifies the three objective tolerances. On a
finite cost matrix \(C\), the ratio of the largest to the smallest
entry of \((e^{-C_{ij}/\varepsilon})_{ij}\) is
\(\exp((\max_{ij} C_{ij}-\min_{ij} C_{ij})/\varepsilon)\).
Small \(\varepsilon\) can thus create a wide dynamic range even
when each sweep remains inexpensive; log-domain arithmetic
mitigates underflow but is not an accuracy certificate.
Evaluating only the linear cost at the regularized plan, as in
Algorithm~1 of \cite{cuturi_2013}, reports yet another quantity,
not the full KL objective or the self-cost-corrected score.

\section{Variational f-Divergence Estimation}
\label{sec:ch9-variational-estimation}

Chapter~5 introduced Fenchel representations of \(f\)-divergences as population identities. In estimation, distinguish the true divergence, a restricted population lower bound, its empirical counterpart, and the value returned by an optimization algorithm. The empirical counterpart need not be a lower bound on the true divergence.

Let \(P,Q\in\Pcal(Y)\), assume \(P\ll Q\), and let \(f:[0,\infty)\to(-\infty,\infty]\) be a convex lower semicontinuous generator with \(f(1)=0\). Then
\[
    D_f(P\|Q)=\int f\!\left(\frac{dP}{dQ}\right)dQ.
\]
Let \(f^*(u)=\sup_{t\ge0}\{ut-f(t)\}\). For an admissible
real measurable critic \(\phi\), define
\[
    J_f(\phi;P,Q)
    =
    P\phi-Qf^*(\phi),
\]
where \(P\phi=\int\phi\,dP\) and \(Qf^*(\phi)=\int f^*(\phi)\,dQ\). As in Chapter~5, admissibility requires \(\phi\in L^1(P)\) and \(f^*(\phi)\in L^1(Q)\); in particular \(\phi(y)\in\operatorname{dom}f^*\) for \(Q\)-almost every \(y\).

\begin{definition}[Restricted and empirical variational targets]
\label{def:ch9-variational-targets}
Let \(\Phi\) be a nonempty class of admissible critics. For
sample evaluation use actual measurable functions taking values in
\(\operatorname{dom} f^*\) at every input, rather than equivalence
classes defined only almost everywhere. The restricted population
value is
\[
    D_{f,\Phi}(P,Q)
    =
    \sup_{\phi\in\Phi}J_f(\phi;P,Q).
\]
Write \(P_n,Q_m\) for the empirical laws of the independent i.i.d.\
groups at the start of the chapter. The empirical value is
\[
    \widehat D_{f,\Phi}(P_n,Q_m)
    =
    \sup_{\phi\in\Phi}\left\{P_n\phi-Q_mf^*(\phi)\right\}.
\]
The value \(\widetilde D\) of a returned feasible critic lies below
or at the empirical supremum. If an optimization bound \(\eta\ge0\)
is available for a finite empirical value, then
\[
    \widehat D_{f,\Phi}(P_n,Q_m)-\eta
    \leq
    \widetilde D
    \leq
    \widehat D_{f,\Phi}(P_n,Q_m).
\]
The lower inequality is an extra guarantee, not a property of
every numerical routine.
\end{definition}

By Proposition~\ref{prop:f-variational-measurable}, the supremum
over all admissible critics gives \(D_f(P\|Q)\), without assuming
attainment. Restriction gives
\[
    D_{f,\Phi}(P,Q)\leq D_f(P\|Q).
\]
For finite divergence, equality means that critics in \(\Phi\)
can approach the value arbitrarily closely, not that one attains it.
An admissible critic in \(\Phi\) satisfying the pointwise Fenchel
equality is sufficient. See
\cite[Section~II-A, Lemma~1]{nguyen_wainwright_jordan_2010}
and \cite[Section~2.2, Eq.~(4)]{nowozin_cseke_tomioka_2016}
for the restricted population bound; the former uses the opposite
orientation for the two laws in its generic \(f\)-divergence.

Fenchel's inequality also gives
\(\widehat D_{f,\Phi}(P_n,Q_m)\le D_f(P_n\|Q_m)\) on the
same empirical laws. For the part of \(P_n\) dominated by \(Q_m\),
integrate the pointwise Fenchel bound under \(Q_m\). For its singular
part use \(\phi\le f_\infty\), which follows by letting \(t\to\infty\)
in \(\phi\le(f(t)+f^*(\phi))/t\). These are the two terms of
Proposition~\ref{prop:f-divergence-singular-part}. The empirical
divergence can be infinite even when the population divergence
is finite. Neither this inequality nor numerical feasibility
gives a lower bound on \(D_f(P\|Q)\) without a statistical adjustment.

\begin{example}[An empirical value above population KL]
\label{ex:ch9-empirical-critic-overshoot}
Take \(P=Q=(1/2,1/2)\) on \(\{0,1\}\) and fix \(g=(2,1/2)\).
For the KL objective \(P\log g-Qg+1\), this critic has
population value \(-1/4\). Two independent samples of size four
give \(P_n=(3/4,1/4)\) and \(Q_m=(1/4,3/4)\) with probability
\(1/16\). On that event the same critic has value
\(\tfrac12\log 2+\tfrac18>0=D_f(P\|Q)\), even though both
empirical laws have full support. Since \(g=1\) has value zero
for every data set, the empirical maximum over these two fixed
critics is nonnegative and is strictly positive in expectation,
whereas their restricted population maximum is zero.
\end{example}

\begin{proposition}[Variational estimation error decomposition]
\label{prop:ch9-variational-error-decomposition}
Suppose the restricted population and empirical suprema are finite.
For each such data set,
\[
    \left|
      \widehat D_{f,\Phi}(P_n,Q_m)-D_{f,\Phi}(P,Q)
    \right|
    \leq
    \sup_{\phi\in\Phi}|(P_n-P)\phi|
    +
    \sup_{\phi\in\Phi}|(Q_m-Q)f^*(\phi)|.
\]
If also \(D_f(P\|Q)<\infty\) and
\(\widehat D_{f,\Phi}-\eta\leq\widetilde D\leq\widehat D_{f,\Phi}\), then
\[
    \left|D_f(P\|Q)-\widetilde D\right|
    \leq
    \underbrace{D_f(P\|Q)-D_{f,\Phi}(P,Q)}_{\text{critic approximation}}
    +
    \underbrace{\left|\widehat D_{f,\Phi}(P_n,Q_m)-D_{f,\Phi}(P,Q)\right|}_{\text{statistical error}}
    +
    \underbrace{\eta}_{\text{optimization error}} .
\]
\end{proposition}

\begin{proof}
For any two real-valued families \(a_\phi,b_\phi\) indexed by
the same nonempty \(\Phi\) with finite suprema,
\[
    \left|\sup_{\phi\in\Phi}a_\phi-\sup_{\phi\in\Phi}b_\phi\right|
    \leq
    \sup_{\phi\in\Phi}|a_\phi-b_\phi|.
\]
Apply this with
\[
    a_\phi=P_n\phi-Q_mf^*(\phi),
    \qquad
    b_\phi=P\phi-Qf^*(\phi),
\]
and then use the triangle inequality. For the second display, add
and subtract \(D_{f,\Phi}(P,Q)\) and \(\widehat D_{f,\Phi}\);
the first gap is nonnegative and the last lies in \([0,\eta]\).
\end{proof}

The inequality is pathwise. To use probabilities for an infinite
class, the suprema must be measurable (for instance, if a
countable subclass yields the same suprema). Pointwise
measurability of the critics alone does not ensure this.

\begin{proposition}[Finite critic concentration]
\label{prop:ch9-finite-critic-concentration}
Let \(\Phi\) be fixed and finite with \(L=|\Phi|\ge1\).
The two samples are i.i.d.\ within groups and independent
across groups, with \(n,m\ge1\). Suppose \(|\phi|\leq B\) and
\(|f^*(\phi)|\leq C\) pointwise for all \(\phi\in\Phi\), where
\(B,C\) are finite and nonnegative. For \(0<\delta<1\), with
probability at least \(1-\delta\),
\[
    \left|
      \widehat D_{f,\Phi}(P_n,Q_m)-D_{f,\Phi}(P,Q)
    \right|
    \leq
    B\sqrt{\frac{2\log(4L/\delta)}{n}}
    +
    C\sqrt{\frac{2\log(4L/\delta)}{m}}
    =: b_\delta .
\]
On the same event, a feasible empirical score \(\widetilde D\)
obeys \(\widetilde D-b_\delta\le D_f(P\|Q)\).
\end{proposition}

\begin{proof}
If \(B=0\) the \(P\)-side deviations are zero. Otherwise
Hoeffding's inequality for \(\phi(X_i)\in[-B,B]\) gives
\[
    \Pr\{|(P_n-P)\phi|>t\}
    \leq
    2\exp\!\left(-\frac{nt^2}{2B^2}\right).
\]
Taking a union bound over \(L\) critics and choosing
\[
    t=B\sqrt{\frac{2\log(4L/\delta)}{n}}
\]
makes the first supremum exceed \(t\) with probability at most
\(\delta/2\). The same argument for \(f^*(\phi)(Y_j)\in[-C,C]\)
gives the second term, with no deviation if \(C=0\). Intersect
the two events and apply
Proposition~\ref{prop:ch9-variational-error-decomposition}.
On this intersection,
\(\widetilde D\le\widehat D_{f,\Phi}\le D_{f,\Phi}(P,Q)+b_\delta\);
the population restriction gives the claimed lower confidence bound.
It does not require a certified optimization tolerance.
\end{proof}

The bound also holds conditionally for a class fitted on independent
training data when the hypotheses hold after conditioning. The
cardinality of a class chosen on the evaluation sample is not
enough: a single critic can be constructed to memorize those
observations (Exercise~\ref{ex:estimation:finite-critic-deviation}).

\begin{proposition}[KL density-ratio objective and attainment]
\label{prop:ch9-kl-ratio-attainment}
Let \(P\ll Q\) and \(r=dP/dQ\). With
\(f(t)=t\log t\), \(f(0)=0\), and \(f^*(u)=e^{u-1}\),
\[
    \KL(P\|Q)
    =
    \sup_{\phi}
    \left\{
      P\phi-Qe^{\phi-1}
    \right\}
    =
    \sup_{g>0}
    \left\{
      P\log g-Qg+1
    \right\},
\]
where \(\phi\) ranges over admissible real critics and \(g\)
over positive finite measurable functions with
\(\log g\in L^1(P)\) and \(g\in L^1(Q)\). A finite supremum
is attained in these unrestricted classes exactly when
\(r>0\) \(Q\)-almost surely. Then \(g=r\) and
\(\phi=1+\log r\) give the unique solutions up to \(Q\)-null
sets. If the supremum is infinite, every admissible value is finite.
\end{proposition}

\begin{proof}
The change of variables \(g=e^{\phi-1}\) preserves the
integrability conditions. The inequality at each point, including
at \(r=0\), is
\[
    r\log r-r\log g-r+g
    = r\log(r/g)-r+g \ge 0 ,
\]
where the terms involving \(r\log r\) or \(r\log(r/g)\) are
zero at \(r=0\).
Indeed, for \(r>0\) the right side is \(g\) times
\(s\log s-s+1\) at \(s=r/g\), whose unique minimum is zero at
one. For \(r=0\) the gap is \(g>0\). Integration and \(Qr=1\)
therefore give the upper bound on each admissible value.

For \(M\ge1\) take \(g_M=(r\vee M^{-1})\wedge M\). Each
\(g_M\) is admissible, and \(Qg_M\to1\) by domination by \(r+1\).
The positive and negative parts of \(\log g_M\) increase
separately to those of \(\log r\) \(P\)-almost surely, since
\(P\{r=0\}=0\). The limiting negative part is integrable under
\(P\): \(r(-\log r)\le 1/e\) when \(0<r\le1\). Thus
\(P\log g_M\to P\log r\), even when the latter is infinite.
This proves that no value is lost by requiring \(g>0\).

For finite KL, exact equality requires a zero \(Q\)-almost sure gap,
which holds only for \(g=r\). If \(r>0\) \(Q\)-almost surely,
\(Qr=1\) and the limiting log has finite absolute \(P\)-integral,
so \(r\) is admissible after modification on any \(Q\)-null set.
On a positive-\(Q\)-mass zero set for \(r\), a positive \(g\)
cannot attain equality. A restricted class can exclude \(r\)
even if the unrestricted problem attains its value.
\end{proof}

Nguyen, Wainwright, and Jordan
\cite[Section~II-B, Eqs.~(8)--(9)]{nguyen_wainwright_jordan_2010}
use the same ratio objective and estimate it over a chosen function
class. Its form does not imply that a class used in estimation
contains an equality critic. In the Chapter~\ref{chap:f-divergences}
boundary example \(P=(1,0)\), \(Q=(1/2,1/2)\), the
positive ratios \(g=(2,\epsilon)\) have values
\(\log 2-\epsilon/2\), approaching KL without attaining it.

\begin{warning}
Restricting to a nonempty subset of IPM witnesses keeps the form
\(\sup_{\phi\in\Phi}|P\phi-Q\phi|\). One can write this as a
signed supremum by taking the class together with its negatives.
In a variational \(f\)-divergence objective, the function
evaluated under \(Q\) is \(f^*(\phi)\), not \(\phi\); the restricted
objective need not be an IPM or even a nonnegative divergence.
\end{warning}

\begin{warning}[Domain and optimization]
For the unshifted reverse-KL generator \(f(t)=-\log t\) for
\(t>0\) and \(f(0)=+\infty\), the conjugate domain is
\((-\infty,0)\): maximizing \(ut+\log t\) gives
\(-1-\log(-u)\) for \(u<0\) and \(+\infty\) otherwise.
If \(f_a(t)=f(t)+a(t-1)\), the divergence is unchanged but
\(f_a^*(u)=a+f^*(u-a)\), with domain \((-\infty,a)\).
Choose an output activation for the actual conjugate in use;
\cite[Section~2.3 and Table~2]{nowozin_cseke_tomioka_2016} use
the unshifted reverse-KL convention. An activation enforces a
domain, not global optimization of the empirical objective.
\end{warning}

\section{Projection and Random-Feature Summaries}

Let \(P,Q\in\Pcal_p(\mathbb R^d)\), \(1\le p<\infty\),
let \(\sigma\) be uniform on the unit sphere, and write
\(P_\theta=(\theta^\top\cdot)_\#P\). As defined in
Section~\ref{sec:sliced-wasserstein}, \(\operatorname{SW}_p\)
is the \(p\)-th root of \(\int W_p^p(P_\theta,Q_\theta)\,d\sigma(\theta)\);
\(\operatorname{MSW}_p\) maximizes the rooted cost over directions.
For independent \(\theta_\ell\sim\sigma\), drawn independently
of the data, the finite-direction score
\[
    \frac1L\sum_{\ell=1}^L
        W_p^p(\widehat P_{n,\theta_\ell},\widehat Q_{m,\theta_\ell})
\]
is unbiased \emph{conditionally on the data} for the powered
sliced cost of the two empirical laws. Taking a root need not
preserve that property. The finite maximum of the rooted
directional costs, in contrast, is a lower bound on the
\emph{empirical} max-sliced distance. It is not in general a
lower bound on the population max-sliced distance. An \(h\)-net
controls the search gap via Proposition~\ref{prop:sliced-metric-contraction};
the conditional average-error bound of
Proposition~\ref{prop:sliced-monte-carlo} does not control that
gap. Neither approximation targets exact multivariate
\(W_p\) in general. For each dense direction, projection takes
\(O((n+m)d)\) work; sorting costs
\(O(n\log(1+n)+m\log(1+m))\) and the quantile sweep is linear.

For MMD, let \(z:Y\to\mathbb R^r\) be a bounded measurable feature
map, either fixed or independently drawn, and write
\(k_r(y,y')=z(y)^\top z(y')\).
The squared difference of empirical feature means exactly
computes the squared plug-in for \(k_r\). To compare it with
the original \(k\), one needs an approximation guarantee:
a uniform kernel error \(\sup_{y,y'}|k_r(y,y')-k(y,y')|\le b\)
over the common support gives a \(4b\) bound on the squared MMD
error, by bounding the two self terms and the doubled cross
term separately. The map need not be characteristic
(Proposition~\ref{prop:finite-feature-law-separation}).
For continuous real shift-invariant kernels on \(\mathbb R^d\)
with \(k(y,y)=1\), paired sine and cosine features are one
construction
\cite[Equation~(1)]{sutherland_schneider_2015}. Test-location
scores can instead target different feature moments
\cite[Section~3]{jitkrittum_sutherland_gretton_2016}.

\begin{table}[tbp]
\centering
\small
\setlength{\tabcolsep}{4pt}
\begin{tabular}{@{}>{\raggedright\arraybackslash}p{.16\linewidth}
  >{\raggedright\arraybackslash}p{.19\linewidth}
  >{\raggedright\arraybackslash}p{.17\linewidth}
  >{\raggedright\arraybackslash}p{.18\linewidth}
  >{\raggedright\arraybackslash}p{.21\linewidth}@{}}
\toprule
Population target & Sample score & Conditions & Calibration & Work per score\\
\midrule
\(\MMD_k^2\) & Dense full-cross or squared plug-in & Bounded
kernel; full-cross needs \(n,m\ge2\) & Relabel actual score under
exchangeability & \(O((n+m)^2)\) dense sum\\[3pt]
\(\MMD_{k_r}^2\) & Squared contrast of means & Common feature map
fixed independently of data & Conditional relabeling under
exchangeability & \(O((n+m)r)\) after features\\[3pt]
\(W_p^p\) & Empirical transport LP value & Common ground cost
\(d^p\); finite samples & Relabel actual score under
exchangeability & \(nm\) variables, \(n+m\) marginal
constraints; solver cost separate\\[3pt]
\(S_\varepsilon\) & Three regularized objectives & Fixed
\(\varepsilon\); numerical rule specified & Relabel actual
score under exchangeability & \(O(nm+n^2+m^2)\) for one dense
sweep per problem\\[3pt]
Powered sliced cost & Mean of \(L\) powered projected costs &
Independent uniform directions & Conditional relabeling under
exchangeability & \(L\) projections, sorts and sweeps\\[3pt]
Max-sliced distance & Max of \(L\) rooted projected costs &
Finite direction search & Repeat any label-dependent search &
\(L\) projections, sorts and sweeps for a fixed list\\
\bottomrule
\end{tabular}
\caption{Computational scores, their targets and example null
calibration rules. Counts omit repetitions for calibration
and, unless stated otherwise, solver setup and certification.}
\label{tab:ch9-computational-targets}
\end{table}

Table~\ref{tab:ch9-computational-targets} assumes one score
evaluation. Dense MMD can cache the Gram matrix using
\(O(n^2+m^2+nm)\) evaluations and storage, but caching only
removes repeated kernel evaluations, not the dense sums or the
number of permutations. For balanced groups of size \(N\),
exact relabeling has \(\binom{2N}{N}\) allocations for scores
invariant to order within each group. For features, accumulating
means needs \(O(r)\) working storage if vectors can be streamed;
computing \(r\) dense Fourier features on all observations in
\(\mathbb R^d\) takes \(O((n+m)rd)\). With only two group means
retained, there is in general insufficient information to
compute relabeled feature scores.

The calibration column is shorthand for the invariance
conditions of Section~\ref{sec:ch9-mmd-calibration}. In
particular, a numerical rule must be applied in the same way
to the observed and relabeled data. One can condition on
independently chosen directions or features; any label-dependent
tuning that is part of the statistic must be included in each
relabeling unless invariance is established another way.
Conditional projection concentration is not a testing
guarantee. Running time for evaluating a score and running time
for calibrating a test are different quantities.

\section{Federated Estimation}
\label{sec:ch9-federated-estimation}

In federated settings, clients retain their observations and exchange
summaries or updates. Client heterogeneity and communication
constraints motivate this design; see
\cite[Sections~1 and 3.5]{kairouz_etal_2021} and
\cite[Section~2 and Algorithm~1]{mcmahan_moore_ramadge_hampson_agueray_arcas_2017}
for federated learning. A federated discrepancy estimator should specify:
\begin{enumerate}[label=(\roman*)]
\item the client-level laws being compared;
\item the summary each client transmits;
\item the population target represented by the server-side aggregate;
\item the statistical error, communication cost, and privacy model.
\end{enumerate}

\begin{definition}[Finite-client mixture model]
Let \(j=1,\ldots,K\) index a fixed, nonempty set of clients.
Choose deterministic target weights \(\alpha_j\ge0\) with
\(\sum_{j=1}^K\alpha_j=1\). For client laws \(P_j,Q_j\in\Pcal(Y)\),
the population mixtures are
\[
    P_\alpha=\sum_{j=1}^K\alpha_jP_j,
    \qquad
    Q_\alpha=\sum_{j=1}^K\alpha_jQ_j.
\]
A mixture comparison targets \(D(P_\alpha,Q_\alpha)\); a
clientwise comparison may target \(\sum_j\alpha_j D(P_j,Q_j)\).
Pooling records with equal record weights generally gives client
weights proportional to the group-specific sample sizes, not to
\(\alpha_j\). These weights may even differ between the two groups.
\end{definition}

For the Hilbert-valued calculation, use one real positive-definite
kernel \(k\) with a common strongly measurable feature map
\(\psi:Y\to\Hcal_k\) and
\[
    k(y,y)=\|\psi(y)\|_{\Hcal_k}^2\leq\kappa^2
    \qquad\text{for all }y\in Y.
\]
Here \(m_R=\E_R\psi\) is the Bochner mean for a law \(R\).
At client \(j\), take i.i.d.\ observations \(X_{j,i}\) from \(P_j\)
and \(Z_{j,i}\) from \(Q_j\), with fixed sizes \(n_j,m_j\ge1\).
All \(2K\) sample groups are mutually independent. Write
\[
    \widehat m_{P_j}=\frac1{n_j}\sum_{i=1}^{n_j}\psi(X_{j,i}),
    \qquad
    \widehat m_{Q_j}=\frac1{m_j}\sum_{i=1}^{m_j}\psi(Z_{j,i}).
\]
If a shared feature map is drawn independently of the data,
the same calculation applies conditionally on the draw, for
the kernel generated by that map. It is not a statement that
the approximation equals the original kernel.

\begin{proposition}[Federated MMD from feature means]
\label{prop:ch9-federated-mmd-feature-means}
Define
\[
    \widehat\Delta_\alpha
    =
    \sum_{j=1}^K\alpha_j(\widehat m_{P_j}-\widehat m_{Q_j}),
    \qquad
    \Delta_\alpha
    =
    m_{P_\alpha}-m_{Q_\alpha}.
\]
Set \(\sigma_R^2=\E_R\|\psi-m_R\|_{\Hcal_k}^2\). Then the
vector contrast is unbiased and, writing \(V_\alpha\) for its
mean squared error,
\[
    \E\widehat\Delta_\alpha=\Delta_\alpha,\qquad
    V_\alpha=\sum_{j=1}^K\alpha_j^2
        \left(\frac{\sigma_{P_j}^2}{n_j}
                    +\frac{\sigma_{Q_j}^2}{m_j}\right).
\]
In particular \(\sigma_R^2\le\kappa^2\). The squared plug-in
has upward bias exactly \(V_\alpha\):
\[
    \E\|\widehat\Delta_\alpha\|_{\Hcal_k}^2
       =\MMD_k^2(P_\alpha,Q_\alpha)+V_\alpha .
\]
Its expected absolute error is at most \(4\kappa\sqrt{V_\alpha}\).
\end{proposition}

\begin{proof}
Linearity of the Bochner integral gives
\(m_{P_\alpha}=\sum_j\alpha_j m_{P_j}\) and the corresponding
identity for \(Q_\alpha\). The sample means are unbiased.
When expanding the norm of a sum of independent centered
Hilbert-valued variables, each cross inner product has expectation
zero by independence and integrability. Within each group this
gives the variance of the mean, \(\sigma_{P_j}^2/n_j\) or
\(\sigma_{Q_j}^2/m_j\); across the groups it gives \(V_\alpha\).
Also, \(\sigma_R^2=\E_R\|\psi\|^2-\|m_R\|^2\le\kappa^2\).

Expanding the square about \(\Delta_\alpha\) gives the bias
identity since the contrast error has mean zero. Both
\(\|\widehat\Delta_\alpha\|\) and \(\|\Delta_\alpha\|\) are
at most \(2\kappa\), so
\[
   \big|\|\widehat\Delta_\alpha\|^2-\|\Delta_\alpha\|^2\big|
      \le 4\kappa\|\widehat\Delta_\alpha-\Delta_\alpha\|.
\]
Cauchy--Schwarz gives the stated expected error bound.
\end{proof}

For a feature map with \(r\) real coordinates, each client can send
two local mean vectors or just their weighted contrast, which has
\(r\) coordinates when both groups use the same target weights.
The server sums the contrasts and computes the norm. These are
coordinate counts, not a bit complexity or privacy guarantee.
An exact mean element for a general infinite-dimensional RKHS need
not have a short representation; for a characteristic kernel it
determines its empirical law.

Put \(v_j=m_{P_j}-m_{Q_j}\). Squaring after aggregation is not
the same as aggregating squared norms:
\begin{equation}
\label{eq:ch9-client-mixture-mmd-gap}
    \sum_j\alpha_j\|v_j\|^2-\left\|\sum_j\alpha_jv_j\right\|^2
      =\frac12\sum_{j,\ell}\alpha_j\alpha_\ell\|v_j-v_\ell\|^2 .
\end{equation}
Expand the right side and use \(\sum_j\alpha_j=1\).
Equality holds precisely when the contrasts of all
positive-weight clients agree. A clientwise average of
unsquared norms is a third target; taking a square root after
averaging squared norms does not give that average in general.

\begin{example}[Mixture discrepancy can hide client shifts]
\label{ex:ch9-federated-cancellation}
Let \(K=2\), \(\alpha_1=\alpha_2=1/2\), and \(Y=\{0,1\}\). Set
\[
    P_1=\delta_0,\quad Q_1=\delta_1,
    \qquad
    P_2=\delta_1,\quad Q_2=\delta_0.
\]
The mixtures agree, but with \(k(y,z)=\mathbf 1_{\{y=z\}}\)
the squared MMD equals two at each client. The local feature
contrasts are negatives of one another, so the squared MMD
of the mixtures is zero.
\end{example}

\subsection{Permutation Groups Depend on the Null}

\begin{proposition}[Within-client randomization]
\label{prop:ch9-product-client-permutation}
Use the fixed-client independent sampling model above. Write
\(J_+=\{j:\alpha_j>0\}\) for the tested clients. Under the
clientwise null \(P_j=Q_j\) for every \(j\in J_+\), the joint data
law is invariant under the product group
\[
    G=\prod_{j\in J_+}\mathfrak S_{n_j+m_j},
\]
acting on the observation slots of each client separately.
For any real measurable score of those data, exhaustive calibration
on this product group has level at most \(\gamma\) at nominal
level \(0<\gamma<1\), using a strict quantile cutoff or the
weak-tail rank. The same level bound holds for the add-one rank
using fresh independent uniform draws from \(G\).
\end{proposition}

\begin{proof}
Under the null, the pooled observations within each tested client
are i.i.d., though their common law can differ between clients.
Independence across clients gives invariance under simultaneous
application of separate permutations. The group and rank arguments
in Section~\ref{sec:ch9-mmd-calibration} use only joint invariance,
so they apply to this group, with ties counted. A uniform element
of \(G\) consists of one independent uniform permutation per client.
If the score is unchanged by reordering either group inside each
client, the within-client factorial multiplicities are constant,
and a product of uniformly chosen index subsets suffices.
\end{proof}

The mixture null \(P_\alpha=Q_\alpha\) alone does not give this
invariance: in Example~\ref{ex:ch9-federated-cancellation}, swapping
labels within just one client changes even the deterministic observed
vector. Conversely, the clientwise null does not give invariance
under global slot permutations for fixed heterogeneous clients.
For example, take \(P_1=Q_1=\delta_0\) and \(P_2=Q_2=\delta_1\).
Exchanging one slot between clients changes the data law if the
client identities of the slots are fixed.

A different sampling design does allow ordinary permutation
calibration for the mixture null. For every observation, independently
draw a fresh client with probabilities \((\alpha_j)\), then draw
from that client's \(P_j\) or \(Q_j\) according to the group.
With conditionally independent draws and the client identities
ignored, each group's responses are i.i.d.\ from its mixture and
the two groups are independent. Under mixture equality, global
permutations of those responses are valid. This argument does not
apply to fixed client quotas or dependent draws within a client.

The integrated transportation test in
\cite[Equation~(2) and Section~4.3]{lin_chen_2025_distributed_itd}
illustrates an aggregate of local squared \(W_2\) scores and
within-client relabeling. The proposition above is for the stated
product-group and rank rules. It does not analyze the paper's
Monte Carlo procedure that resamples from finite lists of local
scores, or imply a privacy guarantee for those scores.

\begin{remark}[Other federated summaries]
Under shared projection directions and agreed histogram bins,
weighted bin masses can be added to recover mixture bin masses.
Quantiles are not additive: the average of the quantile functions
of \(\delta_0,\delta_2\) is constant at one, but the equally
weighted mixture quantile takes values zero and two. The
barycenter algorithms of Lin and Ruszczy\'nski send one score per
candidate site from each client; the coordinator sends selection
indicators back and local multipliers stay local. This updates a
subset of a prescribed dictionary, not continuous support coordinates
\cite[Section~3, Eqs.~(17)--(19)]{lin_ruszczynski_2025_federated_barycenter}
\cite[Algorithm~1]{lin_ruszczynski_2025_mlxor_barycenter}.
See Section~\ref{sec:wasserstein-barycenters} for the optimization
target. Gradients for shared divergence critics, in contrast,
depend on the current model parameters.
\end{remark}

\begin{warning}[Communication is not privacy]
Transmitting summaries instead of raw samples changes what is
sent; it does not by itself establish privacy. Secure aggregation
can hide individual reports from the coordinator under a stated
threat model while still revealing the sum. Differential privacy
instead constrains the distribution of the release under a
specified adjacency relation
(Section~\ref{sec:channels-privacy};
\cite[Sections~4.2.1--4.2.2]{kairouz_etal_2021}).
For example, if a deterministic vector sum takes different values on
adjacent data sets, the singleton event for one of those outputs
has probabilities one and zero. Secure transmission of that sum
does not make it pure differentially private.
\end{warning}

\section{Sampling Clients and Responses}
\label{sec:ch9-two-level-estimation}

For an average of row discrepancies, it matters whether the
reference law \(\mu\) is a fixed
weighted client list or a law from which clients are sampled.
In the fixed-list setting, only the within-client scores in
the weighted sum are random. With independent clients their
variance contributions carry squared weights. In a sampled-client
design there is also variation from which client inputs are drawn.
Different local sample sizes can produce different conditional
variances.

\begin{example}[Two levels of variance for squared MMD]
\label{ex:ch9-two-level-mmd-variance}
Use the bounded strongly measurable feature map above. Draw
\(C_1,\ldots,C_R\) independently from \(\mu\). Conditional on
the client inputs, draw independent sample blocks; each block
contains two independent i.i.d.\ groups from \(K(C_i),L(C_i)\)
of fixed sizes \(n,m\ge2\). Write
\(\theta(x)=\MMD_k^2(K(x),L(x))\).
The full-cross score \(U_i\) from block \(i\) has conditional
mean \(\theta(C_i)\) by Proposition~\ref{prop:mmd-unbiasedness}.
If \(v(x)\) is its conditional variance at input \(x\), the
average \(\bar U=R^{-1}\sum_i U_i\) satisfies
\[
    \E\bar U=\int\theta\,d\mu,\qquad
    \operatorname{Var}(\bar U)
      =\frac{\operatorname{Var}_{\mu}(\theta)}{R}
       +\frac{1}{R}\int v\,d\mu.
\]
The block pairs \((C_i,U_i)\) are i.i.d.; the formula is the
law of total variance for one block divided by \(R\).
The first term is client-input sampling variance; the second is
within-client estimation variance. This is unbiased estimation
of the integrated \emph{squared} MMD, not its square root
or the average unsquared MMD. A full-cross score can be negative.
\end{example}

The example requires repeated conditionally independent responses
for each client input. For continuous inputs with only one response
per input, local replication is generally unavailable. A method must
specify how it estimates the conditional laws or feature means
from nearby or otherwise related inputs, and what regularity makes
that approximation valid.

\section{Exercises}

\begin{exercise}[Squared plug-in MMD from Gram matrices]
\label{ex:estimation:mmd-gram-plugin}
Using Example~\ref{ex:ch9-mmd-gram-calculation}, verify positive
definiteness of the joint Gram matrix and compute
\(\widehat S_{\mathrm V}\) and the unsquared empirical MMD.
\end{exercise}

\begin{exercise}[Full-cross and paired MMD for the same data]
\label{ex:estimation:mmd-gram-unbiased}
Compute the two unbiased scores for the same Gram matrices.
Reorder only the second group and recompute. Explain why this
can affect one score but not the other.
\end{exercise}

\begin{exercise}[Null degeneracy and centering]
\label{ex:estimation:mmd-bernoulli-centring}
Take two independent i.i.d.\ samples of size \(N\) from the
same \(\operatorname{Bernoulli}(t)\) law on \(\{0,1\}\)
and use \(k(y,z)=yz\). Show that the paired first projection
vanishes. Find the nonzero eigenvalue of the centered operator
for \(0<t<1\), and give the \(N\)-scaled null limits of the
paired, full-cross and squared plug-in scores. Check the
endpoints \(t=0,1\).
\end{exercise}

\begin{exercise}[One-dimensional empirical Wasserstein]
\label{ex:estimation:quantile-and-replacement}
Compute \(W_p^p(\widehat P_3,\widehat Q_3)\) for
\(X=(0,2,3)\), \(Y=(1,1,4)\) and \(1\le p<\infty\).
For \(P=(\delta_0+\delta_R)/2\), \(R>0\), start with \(n\ge2\)
zeros, then replace one by \(R\). Compute the change in
\(W_p^p(\widehat P_n,P)\) and compare it with the constant
in Proposition~\ref{prop:ch9-bounded-differences-wasserstein}.
\end{exercise}

\begin{exercise}[Restricted variational divergence]
\label{ex:estimation:restricted-critic-certificate}
Show that restricting the admissible critic class in the Fenchel
representation of an \(f\)-divergence can only decrease the
population supremum. If a fitting algorithm returns
\(\widetilde D\le\widehat D_{f,\Phi}\) and
\(|\widehat D_{f,\Phi}-D_{f,\Phi}|\le b_\delta\) with probability
at least \(1-\delta\), give a lower confidence bound on \(D_f\).
Why is \(\widetilde D\) alone not generally such a bound?
\end{exercise}

\begin{exercise}[Sinkhorn target shift]
\label{ex:estimation:sinkhorn-target-and-tolerance}
On the two-point space \(\{0,1\}\) with unit distance and cost
\(c=d^p\), take \(P=\delta_0\), \(Q=(\delta_0+\delta_1)/2\).
Show \(S_\varepsilon(P,Q)<W_p^p(P,Q)\) for every
\(\varepsilon>0\). For an empirical computation, if the
three raw objective errors are bounded by a common \(\eta\),
how large can the numerical error in the debiased score be?
\end{exercise}

\begin{exercise}[Federated MMD]
\label{ex:estimation:federated-feature-summary}
Suppose clients share an independently generated feature map into
\(\mathbb R^r\) and the same target weights for the two groups.
Describe one message per client that suffices to compute the
mixture-level squared MMD plug-in for the realized feature kernel.
Which aggregate of squared norms would instead estimate a clientwise
target, and why can summing the messages before taking the norm miss it?
\end{exercise}

\begin{exercise}[Finite projections]
\label{ex:estimation:finite-projection-targets}
Let \(P=\delta_0\), \(Q=\delta_{(1,0)}\) in \(\mathbb R^2\),
and set \(p=2\). Compute the powered population sliced cost
and rooted max-sliced distance. Compare the expected rooted
score for one uniform direction with the population sliced
distance. What happens if the only direction searched is
\((0,1)\)? Identify which error terms remain in this example.
\end{exercise}

\begin{exercise}[Integrated-kernel sampling]
\label{ex:estimation:federated-two-level-sampling}
In Example~\ref{ex:ch9-two-level-mmd-variance}, derive the two
terms in the variance of the sampled-client estimator. Contrast this
with fixed clients and fixed weights using independent full-cross
scores. Why is the square root of the sampled-client average
not automatically an unbiased estimator of the rooted target?
\end{exercise}

\begin{exercise}[Reading empirical Wasserstein rates; computation; medium]
\label{ex:estimation:wasserstein-rate-regimes}
Under bounded support, give the chapter's upper bounds for
\(\E W_1(\widehat P_n,P)\) in dimensions \(1,2,5\).
For \(p=2\), give both the expected powered-cost bound
and the expected distance bound in dimensions \(1,4,5\).
What moment threshold is excluded when \(p=2,d=5\) for
the unbounded-support result?
\end{exercise}

\begin{exercise}[Finite-support Wasserstein rate; proof; medium]
\label{ex:estimation:wasserstein-finite-support}
Let \(P\) be supported on a finite set \(S\) with diameter at most \(R\). Prove that
\[
    W_p^p(\widehat P_n,P)\leq R^p\,\TV(\widehat P_n,P),
\]
and conclude that \(\E W_p^p(\widehat P_n,P)=O(n^{-1/2})\).
Give the corresponding upper bound on \(\E W_p(\widehat P_n,P)\)
and compute \(W_p^p(P,Q)\) exactly for two laws on the same two
points at distance \(R\).
\end{exercise}

\begin{exercise}[Two-sample Wasserstein null magnitude; proof; medium]
\label{ex:estimation:wasserstein-cube-null}
Take two independent samples of size \(n\) from the uniform law
on \([0,1]^d\), \(d\ge3\). Show that the expected \(W_1\) distance
between their empirical laws is of order \(n^{-1/d}\), and give
a lower bound of that order with probability at least
\(1-e^{-n/8}\). For the upper bound, use the population law
as a bridge. For the lower bound, condition on one sample and
count how many points of the other are far from it.
Give a null law on the same cube for which the statistic is
identically zero. Why does the uniform-cube bound not establish
a general detection boundary?
\end{exercise}

\begin{exercise}[Permutation exchangeability; proof; medium]
\label{ex:estimation:mmd-slot-permutation}
Explain why each balanced index subset has the same weight
under a uniform slot permutation, and why this does not suffice
for the paired statistic. For \(k(y,z)=yz\) on \(\{0,1,2,3\}\)
and \(N=2\), compute the exhaustive \(p_{\ge}\) for \(Y=(0,1)\),
\(Z=(2,3)\). Compare it to the six subsets with each group's order
inherited from the pooled vector \((0,1,2,3)\). If the observed
score and four randomly relabeled scores all tie, what is the
add-one \(p\)-value? What is the smallest possible value with
only four draws, and can a level-\(0.05\) test reject?
\end{exercise}

\begin{exercise}[Consistency threshold; proof; medium]
\label{ex:estimation:mmd-fixed-alternative-cutoff}
Explain why \(c_{N,\alpha}=O_P(1)\) under a fixed alternative is sufficient, but tightness only under the null is not. For the exhaustive calibration, derive the zero permutation mean directly from the four entries in the paired core and use the lower score bound to control the upper quantile.
\end{exercise}

\begin{exercise}[Adaptive kernel warning; concept; medium]
\label{ex:estimation:mmd-adaptive-calibration}
Suppose a practitioner searches a fixed finite bandwidth grid
on the full labeled data and reports the smallest exact permutation
\(p\)-value. Identify why the exchangeability argument for a fixed
bandwidth does not establish validity for this minimum. Write
a single score for the whole search and state how to calibrate
it over the orbit. Give a split-sample repair as an alternative.
\end{exercise}

\begin{exercise}[KL variational estimator; calculation; medium]
\label{ex:estimation:variational-kl-attainment}
For \(f(t)=t\log t\), derive \(f^*(u)=e^{u-1}\). Then show that the change of variables \(g=e^{\phi-1}\) transforms
\[
    \sup_\phi\{P\phi-Qe^{\phi-1}\}
\]
into \(\sup_{g>0}\{P\log g-Qg+1\}\) with the corresponding
integrability conditions. Derive the pointwise gap for \(P\ll Q\).
For \(P=(1,0)\) and \(Q=(1/2,1/2)\), compute it for \(g=(2,\epsilon)\),
and explain why every positive \(\epsilon\) falls short of KL.
Does \(r>0\) \(Q\)-almost surely ensure attainment in a given
bounded critic class?
\end{exercise}

\begin{exercise}[Finite critic concentration; proof; medium]
\label{ex:estimation:finite-critic-deviation}
Prove Proposition~\ref{prop:ch9-finite-critic-concentration},
including a zero envelope and the adjusted lower confidence bound.
To test the fixed-class assumption, take \(P=Q\) uniform on
\([0,1]\) and let \(g=2\) at the observed \(P\)-sample points
and \(g=1\) elsewhere. Compare the KL objective at the laws
and at the two independent empirical samples for this one
data-selected critic.
\end{exercise}

\begin{exercise}[Three variational-estimation errors; concept; medium]
\label{ex:estimation:variational-error-terms}
Explain the three terms in
Proposition~\ref{prop:ch9-variational-error-decomposition}.
Give a way to reduce each and one limitation. In
Example~\ref{ex:ch9-empirical-critic-overshoot}, let the solver
return the exact empirical maximum over \(g=1\) and \(g=(2,1/2)\).
On the stated sampling event, identify which term accounts
for the error.
\end{exercise}

\begin{exercise}[Federated MMD variance; proof; medium]
\label{ex:estimation:federated-mmd-variance}
Prove Proposition~\ref{prop:ch9-federated-mmd-feature-means}.
Explain why all cross terms vanish and why unbiasedness of
the vector does not imply unbiasedness of the squared norm.
Take two clients of weight \(1/2\), one observation from each
group at each client, and the common law
\(\operatorname{Bernoulli}(1/2)\) for all four observations,
with \(k(y,z)=yz\) on \(\{0,1\}\). Compute the expected
squared plug-in.
\end{exercise}

\begin{exercise}[Mixture versus client-level discrepancy; example; medium]
\label{ex:estimation:federated-null-and-permutation}
Derive \eqref{eq:ch9-client-mixture-mmd-gap} and evaluate
both sides in Example~\ref{ex:ch9-federated-cancellation}.
For the same two clients, take three observations in each group
at each client. Using the Kronecker kernel and the average of the
local squared plug-ins, compute the exhaustive weak-tail rank
under within-client permutations. Which null does that rank
calibrate? Why does the answer not contradict mixture equality?
\end{exercise}

\begin{exercise}[Federated summaries and privacy; concept; medium]
\label{ex:estimation:federated-summary-privacy}
For real scalar features, give adjacent fixed-size data sets
whose deterministic weighted aggregate feature means differ.
Specify adjacency and a measurable output event that disproves
pure differential privacy. Would secure aggregation that reveals
the same exact sum address this output-level failure?
\end{exercise}

\section{Further Reading}

For empirical MMD and i.i.d.\ two-sample tests, start with Gretton
et al.~\cite{gretton_borgwardt_rasch_scholkopf_smola_2012}. Hemerik
and Goeman \cite{hemerik_goeman_2018_exact_permutations} treat finite
group ranks; Chwialkowski et al.~\cite{chwialkowski_sejdinovic_gretton_2014}
treat wild-bootstrap calibration under dependence.
Jitkrittum et al.~\cite{jitkrittum_sutherland_gretton_2016} develop
feature-based tests; Sutherland et al.~\cite{sutherland_tung_strathmann_de_etal_2017}
study power-oriented kernel tuning.

For the energy--MMD identity, see Sejdinovic et
al.~\cite{sejdinovic_sriperumbudur_gretton_fukumizu_2013}.
For the related but different problem of testing independence
via distance covariance, see Sz\'ekely, Rizzo, and Bakirov
\cite{szekely_rizzo_bakirov_2007} and Janson \cite{janson_2019}.

For empirical Wasserstein rates, see Fournier and Guillin
\cite{fournier_guillin_2015} and Weed and Bach \cite{weed_bach_2019}.
For computational transport and the finite entropy-scaled plan, see
Peyre and Cuturi \cite{peyre_cuturi_2019} and Cuturi
\cite[Section~4]{cuturi_2013}, respectively. For sampling error at
fixed regularization, see Genevay et al.
\cite[Theorems~2--3]{genevay_chizat_bach_cuturi_peyre_2019}; for the
debiased population quantity, see Feydy et al.
\cite[Equation~(3) and Theorem~1]{feydy_sejourne_vialard_amari_trouvan_carlier_peyre_2019}.

For variational estimation see Nguyen, Wainwright, and Jordan
\cite[Section~II]{nguyen_wainwright_jordan_2010}. Sugiyama,
Suzuki, and Kanamori \cite[Section~1.3]{sugiyama_suzuki_kanamori_2012}
introduce several approaches to density-ratio fitting.
Nowozin, Cseke, and Tomioka \cite[Section~2]{nowozin_cseke_tomioka_2016}
use the population bound in generative modeling.

\section{Research Directions}

\begin{openquestion}[Calibration under learned witnesses]
How should one calibrate tests when the witness class, kernel, projection, or critic is selected adaptively from the data?
\end{openquestion}

\begin{openquestion}[Two-level conditional-system inference]
What finite-sample guarantees are possible when both the outer input distribution and the conditional laws must be estimated?
\end{openquestion}

\begin{openquestion}[Federated estimation]
Which discrepancies admit communication-efficient summaries with formal privacy guarantees and robustness to heterogeneous client distributions?
\end{openquestion}

%% file: chapters/chapter_10_applications.tex
\chapter{Applications Across Statistics and Machine Learning}
\label{chap:applications}

The previous chapters studied discrepancies as mathematical objects. This chapter asks how they are used. The main lesson is that a discrepancy is not an application by itself. An application also needs a data model, an estimator, a calibration rule or optimization procedure, and a decision about what the discrepancy is supposed to measure.

\section{Application Roles}

The same discrepancy can play different roles. For example, MMD can be a two-sample test statistic, a generative-model objective, a model-criticism score, or a federated summary based on feature means. Wasserstein distance can be a testing statistic, an ambiguity-set radius, a barycenter objective, or a dynamic-system perturbation measure.

\begin{definition}[Application role]
An application role is the mathematical function played by a discrepancy inside a procedure. Common roles include:
\begin{enumerate}[label=(\roman*)]
\item test statistic;
\item drift detector;
\item training objective;
\item evaluation score;
\item ambiguity-set radius;
\item aggregation or barycenter objective;
\item privacy-preserving summary;
\item fairness or group-difference diagnostic;
\item dynamic stability control.
\end{enumerate}
\end{definition}

\begin{warning}
Do not infer the role from the name of the discrepancy. ``Wasserstein'' may mean exact empirical OT, a WGAN critic loss, a barycenter objective, or a DRO ambiguity radius. These are different procedures.
\end{warning}

\section{Hypothesis Testing}

In two-sample testing, we observe samples from $P$ and $Q$ and test
\[
    H_0:P=Q
    \qquad\text{against}\qquad
    H_1:P\neq Q.
\]
A discrepancy suggests a statistic, but a test also needs
calibration. Take two independent groups, i.i.d.\ within each,
with at least two observations per group. For a fixed bounded
measurable positive-definite kernel \(k\), the full-cross
estimator of squared MMD \eqref{eq:mmd-full-cross} has zero
first-order projection under the common-law null: the
conditional contributions from the within-group and cross
terms cancel. This does not make the scaled null statistic
constant. The centered spectral limit depends on the estimator
and scaling; see Chapter~\ref{chap:estimation-computation} and
\cite[Lemma~6, Theorem~12 and Appendix~B.1]{gretton_borgwardt_rasch_scholkopf_smola_2012}.
For energy distance, use the matching powered statistic and
check the moments needed to transfer a limit law.

The i.i.d.\ null allows permutation calibration by pooled-slot
exchangeability. For the full-cross score, permutations
within a group leave the value unchanged, so it suffices to
reassign group memberships. Proposition~\ref{prop:ch9-exchangeability-calibration}
gives the tie and selection conditions. The dependent-series
wild bootstrap in
\cite[Section~4.1 and Proposition~1]{chwialkowski_sejdinovic_gretton_2014}
instead concerns its specified degenerate V-statistic and
dependence conditions; it is not an ordinary permutation test
or a generic bootstrap for unbiased MMD estimators.

Wasserstein testing is different. It compares empirical geometry. This can be valuable when geometric displacement is meaningful, but the empirical statistic can be dimension-sensitive and computationally costly \cite{ramdas_garcia_cuturi_2015}.

\begin{example}[Choosing a two-sample statistic]
If the data are high-dimensional images and a good feature representation is available, an MMD test in feature space may be practical. If the data are one-dimensional distributions of response times, a Kolmogorov, Cramer-von Mises, or one-dimensional Wasserstein statistic may be more interpretable. If the scientific question is geometric displacement, Wasserstein may be natural even if it is harder to estimate.
\end{example}

\section{Distribution Shift and Concept Drift}

Distribution shift detection asks whether new data differ from a reference distribution. A common strategy is:
\begin{enumerate}[label=(\roman*)]
\item choose a representation of the data;
\item compute a discrepancy between reference and current samples;
\item calibrate a threshold;
\item decide what action follows an alarm.
\end{enumerate}
The representation is part of the method. A shift that is invisible in the chosen features cannot be detected by a feature-space discrepancy.

Let \(P_0\) be a baseline law on a measurable observation space
\(S\), let \(P_j\) be the one-observation law in window \(j\),
and let \(\psi:S\to Z\) be a measurable representation. A
representation-level detector compares
\[
    \psi_\#P_0
    \qquad\text{and}\qquad
    \psi_\#P_j
\]
through an empirical statistic. Rabanser et al.\
\cite[Sections~3--4]{rabanser_gunnemann_lipton_2019} study
this design empirically using dimensionality reduction and
two-sample tests. The representation can be fixed before
monitoring, fitted on independent training data, or learned
as part of the test rule. In the last case calibration must
justify the actual fitting and testing procedure.

\begin{definition}[Fixed-window discrepancy detector]
Let \(X_1,\ldots,X_n\) be reference observations with one-point
law \(P_0\), and \(Y_1,\ldots,Y_m\) current-window observations
with one-point law \(P_j\). No joint sampling assumption follows
from these marginal statements. Let
\[
    \widehat\Delta_{n,m}
    =
    \widehat\Delta\bigl(\psi(X_1),\ldots,\psi(X_n);
        \psi(Y_1),\ldots,\psi(Y_m)\bigr)
\]
be a measurable statistic. With a threshold \(c_\alpha\), fixed
or generated by a specified measurable calibration rule, the
detector raises the alarm event
\[
    A_j=\{\widehat\Delta_{n,m}>c_\alpha\}.
\]
For a given null class \(\mathcal R_{0,j}\) of joint sampling
laws with \(P_j=P_0\), the rule is level-\(\alpha\) if
\[
    R(A_j)\leq\alpha\qquad\text{for every }R\in\mathcal R_{0,j}.
\]
The joint law includes any random reference sample or calibration
randomness. An unconditional guarantee with a sampled baseline
does not imply a conditional guarantee for each realized baseline.
\end{definition}

\begin{proposition}[One-shot calibration and repeated monitoring]
\label{prop:applications-shift-calibration}
Consider \(J\) scheduled windows and a single joint law \(R\)
for the whole run, including the reference data and any
algorithmic randomness. Let \(J_0(R)=\{j:P_j=P_0\text{ under }R\}\)
be the true-null window indices for the baseline comparison.
If the actual rules satisfy \(R(A_j)\leq\alpha_j\) for each
\(j\in J_0(R)\), then
\[
    R\!\left(\bigcup_{j\in J_0(R)} A_j\right)
    \leq \min\!\left\{1,\ \sum_{j\in J_0(R)}\alpha_j\right\}.
\]
Under the global no-change null, \(J_0(R)=\{1,\ldots,J\}\).
To guarantee control also under partial nulls, the per-window
premises must hold under each relevant \(R\), not only when
all windows are null.
\end{proposition}

\begin{proof}
Apply the union bound under the \emph{same} law \(R\) to the
alarm events in its true-null windows:
\[
    R\!\left(\bigcup_{j\in J_0(R)} A_j\right)
    \leq
    \sum_{j\in J_0(R)}R(A_j)
    \leq
    \sum_{j\in J_0(R)}\alpha_j .
\]
The probability is also at most one. Neither overlap between
windows nor reuse of reference observations requires independence
for this step. Their effect is on the validity of the premise,
not on the union bound.
\end{proof}

For instance, one valid permutation design uses an i.i.d.\
reference sample independent of the monitoring stream, i.i.d.\
observations \emph{within} each true-null window with law \(P_0\),
and fixed features or features fitted on independent training
data. The two groups are then exchangeable for each true-null
comparison (conditionally on independent training if used).
The same reference sample may appear in every comparison.
This is a marginal guarantee for the actual sampling design,
not coverage of arbitrary windows chosen after seeing the data.

\begin{example}[The same marginals do not validate calibration]
\label{ex:ch10-copied-window}
Use \(r\geq2\) binary observations in each group and alarm
when the absolute difference of sample means equals one.
Under two independent i.i.d.\ groups with a common
\(\operatorname{Bernoulli}(u)\) law, this has probability
\(2u^r(1-u)^r\leq 2^{1-2r}\), since the samples must be
constant at opposite values. Now let the reference remain
i.i.d.\ fair bits but fill the current window with \(r\)
copies of one independent fair bit. Every observation still
has the same marginal law. Given the current bit, the
reference is constant at the opposite value with probability
\(2^{-r}>2^{1-2r}\). The i.i.d.\ bound does not apply to this
no-marginal-change design.
\end{example}

\paragraph{Which law changed?}
Write \(U\) for features and \(V\) for labels. Covariate shift
changes the law of \(U\) but retains the conditional law of
\(V\) given \(U\) on relevant common inputs.
Label shift changes the law of \(V\) but retains the
class-conditional law of \(U\) given \(V\). Black-box shift
estimation for finite labels uses prediction summaries; the
identification argument requires source coverage of target
labels and an invertible population confusion matrix in addition
to stable class-conditionals
\cite[Assumptions~A.1--A.3 and Lemma~1]{lipton_wang_smola_2018}.
Changing the conditional law of \(V\) given \(U\) is a concept
shift, which need not change either marginal. For example, let
\(U\) be a fair bit and change \(V=U\) to \(V=1-U\). The joint
laws have disjoint supports, but neither an input-only nor a
label-only discrepancy sees the change.

Density ratios can be used for reweighting when the relevant
absolute continuity holds; see
\cite[Section~1.3]{sugiyama_suzuki_kanamori_2012}.
In a different approach for laws with densities, least-squares
density-difference estimation constructs a distribution comparison
score. The change-point experiments of
\cite[Section~4.2.2]{sugiyama_etal_2013_density_difference} illustrate that
score, not a general false-alarm guarantee for a dependent stream.

Forecast-path stability is a separate target from detecting a
change in law. Li et al.\
\cite[Sections~3.3 and~3.6]{li_etal_2026_forecast_stability}
separately measure point error and adjacent-date variation
within a forecast horizon. Their discrete total variation acts
on a numerical forecast sequence, not on probability laws.

\begin{example}[A representation can hide a shift]
Let \(S=\{-1,0,1\}\),
\(P_0=(\delta_0+\delta_{-1})/2\),
\(P_j=(\delta_0+\delta_1)/2\), and \(\psi(y)=y^2\).
The feature laws are both \(\operatorname{Bernoulli}(1/2)\),
so every diagonal-zero population discrepancy between them
vanishes. Empirical scores need not vanish. For example, the
full-cross squared MMD score with \(k(s,t)=st\) equals one
for \(n,m\ge2\)
if all reference features are zero and all current features
are one, an event of probability \(2^{-(n+m)}\) under independent
i.i.d.\ sampling. The transformed sample has the same joint
law as under a matched no-change design, so a rule using only
these features cannot distinguish the two designs.
\end{example}

\begin{warning}
Specify which observations form the baseline, how features
and thresholds are chosen, and whether the target is a fixed
window or the whole monitoring run. Updating a reference after
an earlier change can break the local guarantee for a later
true-null window or change the comparison target. An adaptive
or time-uniform guarantee requires its own argument.
\end{warning}

\section{Generative Model Evaluation}
\label{sec:applications-generative-evaluation}

Generative modeling uses discrepancies in two different roles: as training objectives and as evaluation scores. These roles should not be conflated. A training objective is optimized over model parameters, usually through an empirical and computationally restricted surrogate. An evaluation score is a diagnostic summary of a trained model, often computed in a representation space.

\begin{definition}[Generated law]
Let \(Z\) be a latent space, let \(\nu\in\mathcal P(Z)\) be a latent law, and let \(G_\theta:Z\to Y\) be a measurable generator indexed by \(\theta\in\Theta\). The generated law is
\[
    P_\theta=(G_\theta)_\#\nu\in\mathcal P(Y).
\]
Given a data law \(P_{\mathrm{data}}\), a population discrepancy objective has the form
\[
    \theta\mapsto \Delta(P_{\mathrm{data}},P_\theta).
\]
It is defined for those \(\theta\) for which both laws belong
to the domain of \(\Delta\). The loss actually optimized may
use empirical laws, a restricted witness class, a learned
feature representation, or an approximate solver.
\end{definition}

\subsection{Training: Which Objective Is Optimized?}

Wasserstein GANs use the Kantorovich--Rubinstein formula
as a training objective \cite[Sections~2--3]{arjovsky_chintala_bottou_2017}.
On a Polish metric space \(Y\), take
\(P_{\mathrm{data}},P_\theta\in\Pcal_1(Y)\).
Write \([f]_{\mathrm{Lip}}\) for the Lipschitz seminorm. Then
\[
    W_1(P_{\mathrm{data}},P_\theta)
    =
    \sup_{[f]_{\mathrm{Lip}}\leq 1}
    \{P_{\mathrm{data}}f-P_\theta f\}.
\]
Each witness is integrable by the first moments. Subtracting
a witness's value at a fixed base point bounds its growth
without changing the contrast. For a nonempty class
\(\mathcal F\subseteq\mathrm{Lip}_1(Y)\), the restricted
population objective satisfies
\[
    J_{\mathcal F}(P_{\mathrm{data}},P_\theta)
    =
    \sup_{f\in\mathcal F}
    \{P_{\mathrm{data}}f-P_\theta f\}
    \leq
    W_1(P_{\mathrm{data}},P_\theta),
\]
by inclusion of the classes. This signed objective need not
be nonnegative: on \(\{0,1\}\) with unit distance,
\(P=\delta_0\), \(Q=\delta_1\), and \(\mathcal F=\{y\mapsto y\}\)
give \(-1\). If \(\mathcal F\) is closed under negation, the
signed supremum agrees with the absolute-value IPM.

\paragraph{What the implemented loss certifies.}
The class-inclusion certificate uses an actual global
\(1\)-Lipschitz constraint and compares the same two laws.
Weight clipping in a fixed Lipschitz architecture may yield
a common Lipschitz bound, but does not generally set it to one
\cite[Section~3]{arjovsky_chintala_bottou_2017}.
A gradient penalty on random interpolants between real and
generated samples is a soft constraint on those inputs, not a
global Lipschitz certificate
\cite[Section~4, Eq.~(3)]{gulrajani_ahmed_arjovsky_dumoulin_courville_2017}.
Sampling, restricting the class, not optimizing it exactly,
and adding a penalty are different changes. For example, even
a globally admissible critic evaluated on empirical laws gives
a bound on their transport distance, not on the population
distance without a separate statistical argument.

MMD-based training and model criticism need a declared kernel
as well \cite[Sections~2--4]{sutherland_tung_strathmann_de_etal_2017}.
For a fixed bounded jointly measurable positive-definite kernel
\(k\), the law-level RKHS means from
Chapter~\ref{chap:ipm-rkhs-mmd-energy} give
\[
    \MMD_k(P_{\mathrm{data}},P_\theta)
    =
    \|m_{P_{\mathrm{data}}}-m_{P_\theta}\|_{\Hcal_k}.
\]
Characteristicness yields population separation on the
space where \(k\) is defined, not a calibration or power
guarantee for a finite sample. If a feature map is fitted as
part of the training objective, one may be optimizing over
both generator and critic
\cite[Sections~2--3]{binkowski_sutherland_arbel_gretton_2018}.
For testing with a learned kernel or representation, held-out
evaluation after independent training or a calibration that
accounts for the selection rule is needed; see
Section~\ref{sec:ch9-mmd-calibration}.

\subsection{Evaluation: What Does the Score Retain?}

\begin{definition}[Feature-space discrepancy]
Let \(\varphi:Y\to E\) be a measurable feature map and \(D\)
a discrepancy on a class \(\mathcal D\subseteq\Pcal(E)\).
On the induced domain
\(\mathcal A_\varphi=\{P\in\Pcal(Y):\varphi_\#P\in\mathcal D\}\),
define
\[
    \Delta_{\varphi,D}(P,Q)
    =
    D(\varphi_\#P,\varphi_\#Q).
\]
It compares the feature laws, not necessarily the original laws on \(Y\).
\end{definition}

\begin{proposition}[Feature scores identify only visible differences]
\label{prop:applications-feature-score-collapse}
Suppose \(D(R,R)=0\) on \(\mathcal D\) and take
\(P,Q\in\mathcal A_\varphi\).
\begin{enumerate}[label=(\roman*)]
\item If \(\varphi_\#P=\varphi_\#Q\), then \(\Delta_{\varphi,D}(P,Q)=0\).
\item If \(D\) separates laws on \(\mathcal D\), zero score is
equivalent to equality of feature laws. It implies \(P=Q\)
when \(P\mapsto\varphi_\#P\) is injective on \(\mathcal A_\varphi\).
\item If \(D\) is a metric, the induced score is a pseudometric
and gives a metric on the quotient by equality of feature laws.
\end{enumerate}
\end{proposition}

\begin{proof}
Substitute the two feature laws into the diagonal-zero and
separation properties to obtain (i) and (ii). For (iii),
symmetry and triangle follow by applying those properties of
\(D\) to the feature laws. Every equivalence class maps to a
unique feature law, and the quotient inherits exactly the
metric on this image.
\end{proof}

An injective Borel \(\varphi\) between standard Borel spaces
has Borel image and measurable inverse there (Lusin--Souslin;
see \cite[Theorem~3.9.11]{peterson_2020_operator_algebras}).
Applying that inverse to the feature law recovers the original
law. This sufficient condition concerns measurable recovery,
not numerical invertibility or preservation of geometry.

\begin{example}[Representation collapse]
If distinct inputs \(y,y'\) have the same feature value, then
\(\delta_y\) and \(\delta_{y'}\) have the same feature law.
Whenever that feature law is admitted, even a characteristic
feature-space kernel cannot distinguish these two original laws.
\end{example}

Fr\'echet Inception Distance (FID) makes a second reduction:
it replaces each feature law by a Gaussian with the same
first two moments
\cite[Section~3, Performance Measure]{heusel_ramsauer_unterthiner_nessler_hochreiter_2017}.
With a fixed Inception feature map into \(\mathbb R^d\),
suppose \(\varphi_\#P,\varphi_\#Q\) both have finite second
moments and write their means and covariances as
\((m_P,\Sigma_P),(m_Q,\Sigma_Q)\). The population score is
\[
    \operatorname{FID}_\varphi(P,Q)
    =
    \|m_P-m_Q\|_2^2
    +
    \operatorname{tr}\!\left(
        \Sigma_P+\Sigma_Q
        -2(\Sigma_P^{1/2}\Sigma_Q\Sigma_P^{1/2})^{1/2}
    \right),
\]
where the square roots are the symmetric positive-semidefinite
ones. No invertibility of either covariance is required.

\begin{proposition}[Gaussian transport behind FID]
\label{prop:applications-gaussian-fid}
For laws on \(\mathbb R^d\) with finite second moments,
the displayed Gaussian moment score (using the identity
feature map) is \(W_2^2\) between the Gaussians with the same
respective means and covariances. This holds for singular
covariances too. Compare
\cite[Section~3]{bhatia_jain_lim_2019_bures_wasserstein}
for the centered covariance formula.
\end{proposition}

\begin{proof}
Centering removes the squared difference of the means
from the expected squared cost, since the cross term with
the centered displacement has mean zero.
Write \(A,B\) for the two covariances. For positive definite
\(A,B\), the symmetric positive definite matrix
\[
    T=A^{-1/2}(A^{1/2}BA^{1/2})^{1/2}A^{-1/2}
\]
satisfies \(TAT=B\), so \(Y=TX\) couples the centered
Gaussians. To see optimality among all couplings, expand
\(\|T^{1/2}x-T^{-1/2}y\|^2\ge0\) to get
\[
    2x^\top y\le x^\top T x+y^\top T^{-1}y .
\]
The expectation of the right side depends only on the
marginals. Equality holds for the proposed coupling, which
therefore maximizes \(\E[X^\top Y]\) and minimizes the
squared transport cost. Its cross expectation is
\(\operatorname{tr}(TA)=\operatorname{tr}\bigl((A^{1/2}BA^{1/2})^{1/2}\bigr)\).
For singular covariances, add \(\varepsilon I_d\) to both.
Adding independent Gaussian noise couples each law with its
regularization at \(W_2\) distance at most \(\sqrt{d\varepsilon}\).
The metric triangle inequality controls the transport limit.
The symmetric square root is continuous on positive-semidefinite
matrices: along a convergent sequence of such matrices the roots
are bounded, and every subsequential limit is the unique
positive-semidefinite root of the limit. This gives the formula
as \(\varepsilon\downarrow0\).
\end{proof}

\begin{example}[Moment collapse and the effect of squaring]
On the feature line,
\(R=(\delta_{-1}+\delta_1)/2\) and \(S=N(0,1)\) are distinct,
but the Gaussian feature score is zero because both means
are zero and both variances are one. This loss of information
occurs \emph{after} fixing the feature space, even with the
identity map. A characteristic feature-space MMD separates
these two laws. Independently of that failure of separation,
three Gaussians with means \(0,1,2\) and common variance \(1\)
give squared scores \(4,1,1\), violating the triangle inequality.
The square root restores a metric on Gaussian laws, but
cannot restore separation on feature laws with identical moments.
\end{example}

\paragraph{Empirical evaluation.}
Replacing the feature moments by sample moments estimates the
Gaussian score, not transport between the original laws.
Unbiased moment estimates do not imply an unbiased score
\cite[Section~4 and Appendix~D]{binkowski_sutherland_arbel_gretton_2018};
Exercise~\ref{ex:applications:feature-collapse-and-fid}
computes a positive null expectation. Use the same feature
pipeline and comparable sample budgets for model comparisons,
holding the score protocol fixed or quantifying the effect of
selection. A raw FID value is not a calibrated test.

\paragraph{Different diagnoses.}
Precision and recall are useful when fidelity and coverage
can fail separately. On a finite alphabet, Sajjadi et al.\
\cite[Section~3, Definitions~1--2]{sajjadi_bachem_lucic_bousquet_gelly_2018}
report the attainable pairs \((\alpha,\beta)\in(0,1]^2\)
such that \(P\geq\beta\mu\) and \(Q\geq\alpha\mu\) as
measures for some common probability component \(\mu\), together
with \((0,0)\).
Kynk\"a\"anniemi et al.\
\cite[Section~2]{kynkaanniemi_karras_laine_lehtinen_aila_2019}
instead form unions of nearest-neighbor balls in feature space.
Their two empirical scores count what fraction of each sample
falls in the estimated region for the other sample. These are
different diagnostics, not two names for a scalar metric.
Bischoff et al.\ \cite[Section~2]{bischoff_franzen_etal_2024}
compare sliced Wasserstein, classifier two-sample tests, MMD,
and FID in model evaluation; a held-out classifier score
depends on the fitted rule and is not an intrinsic metric.
For sliced transport in a training objective, see
\cite[Section~3 and Algorithm~1]{deshpande_zhang_schwing_2018}.

\begin{warning}
A low empirical generative-model score does not imply that two probability laws are close in every scientifically relevant sense. The score depends on the representation, sample size, approximation class, optimization error, and the failure modes it is designed to detect. A defensible evaluation report should state the target law, the representation, the population discrepancy being approximated, the estimator, and the calibration or uncertainty quantification attached to the reported score.
\end{warning}

\section{Distributionally Robust Optimization}
\label{sec:applications-dro}

In distributionally robust optimization (DRO), an ambiguity
set specifies the laws against which a decision is to be
evaluated. A discrepancy radius is one way to define that set
\cite[Section~1]{rahimian_mehrotra_2019}.

\begin{definition}[Discrepancy ambiguity set and robust risk]
On a measurable space \((\mathcal Z,\mathcal S)\), let
\(\mathcal C\subseteq\Pcal(\mathcal Z)\) be the admissible
law class, \(P_0\in\mathcal C\) the nominal law, and
\(\Delta:\mathcal C^2\to[0,\infty]\) a discrepancy with
\(\Delta(P_0,P_0)=0\). For a finite \(\rho\geq0\), define
\[
    \mathcal{U}_\Delta(P_0,\rho)
    =
    \{Q\in\mathcal C:\Delta(Q,P_0)\leq \rho\}.
\]
Given a decision $\theta\in\Theta$ and a measurable loss $\ell_\theta:\mathcal{Z}\to\mathbb R$, the robust risk is
\[
    R_{\Delta,\rho}(\theta)
    =
    \sup_{Q\in\mathcal{U}_\Delta(P_0,\rho)}
    Q\ell_\theta,
\]
when those expectations are defined. The diagonal condition
puts \(P_0\) in the ball even at radius zero. The order
\(\Delta(Q,P_0)\) is part of its definition. The associated
decision problem minimizes \(R_{\Delta,\rho}\) over \(\theta\).
\end{definition}

A Wasserstein ball allows mass to move at a cost set by the
ground metric. An IPM ball restricts changes in the
expectations of its witnesses. An \(f\)-divergence ball scores
density-ratio changes and charges singular mass using the
generator's recession coefficient from
Chapter~\ref{chap:f-divergences}. For example, put
\(P_0=\delta_0\) and \(Q=(1-t)\delta_0+t\delta_1\) on
\(\{0,1\}\), with \(0<t<1\). In the orientation \(Q,P_0\),
TV charges \(t\), whereas \(\KL(Q\|P_0)=+\infty\).
Reversing KL gives \(\KL(P_0\|Q)=-\log(1-t)<\infty\).
A finite forward-KL ball therefore excludes this new
support, but an \(f\)-divergence ball need not do so.

\begin{proposition}[Robust-risk bounds from the defining discrepancy]
\label{prop:applications-dro-ipm-bound}
Use the admissible law class of the preceding definition.
Fix a loss \(\ell_\theta\).
\begin{enumerate}[label=(\roman*)]
\item Let \(\Delta_{\Fcal}\) be the absolute-value IPM of a
nonempty witness class \(\Fcal\), with each witness integrable
under all laws in \(\mathcal C\). If
\(\ell_\theta/c_\theta\in\Fcal\) for some \(c_\theta>0\), then
\[
    R_{\Delta_{\Fcal},\rho}(\theta)
    \leq
    P_0\ell_\theta+c_\theta\rho .
\]
\item Let \((\mathcal Z,d)\) be Polish,
\(\mathcal C\subseteq\Pcal_1(\mathcal Z)\), and \(\Delta=W_1\).
If \(\ell_\theta\) is \(L_\theta\)-Lipschitz, then
\[
    R_{W_1,\rho}(\theta)
    \leq
    P_0\ell_\theta+L_\theta\rho .
\]
\end{enumerate}
\end{proposition}

\begin{proof}
For (i), any $Q\in\mathcal{U}_{\Delta_{\Fcal}}(P_0,\rho)$ satisfies
\[
    Q\ell_\theta-P_0\ell_\theta
    =
    c_\theta\{Q(\ell_\theta/c_\theta)-P_0(\ell_\theta/c_\theta)\}
    \leq c_\theta\Delta_{\Fcal}(Q,P_0)
    \leq c_\theta\rho .
\]
Taking the supremum over \(Q\) gives the first claim. For (ii),
the Lipschitz bound controls the loss by a constant plus a
multiple of the distance to a base point, so both loss expectations
are finite by the first moments. The Kantorovich--Rubinstein
bound (Theorem~\ref{thm:kantorovich-rubinstein}) now gives
\[
    Q\ell_\theta-P_0\ell_\theta \leq L_\theta W_1(Q,P_0)\leq L_\theta\rho .
\]
\end{proof}

\begin{example}[A two-point total-variation ball]
Let $\mathcal{Z}=\{0,1\}$, let $P_0\{1\}=p$, and let $\ell(z)=z$. If $\Delta=\TV$ and $\rho\geq0$, then
\[
    \sup_{\TV(Q,P_0)\leq\rho}Q\ell
    =
    \min\{1,p+\rho\}.
\]
Indeed, writing $Q\{1\}=q$, the constraint is $|q-p|\leq\rho$, and the loss expectation is $q$. This example shows that an ambiguity radius is a concrete modeling allowance: here it is exactly the allowed upward perturbation of the success probability, truncated at one.
\end{example}

\subsection{A Transport Budget and Its Dual}

A continuous nonnegative transport cost need not define a
distance or vanish on the diagonal. In that more general
setting the budget can be infeasible, even when it is positive.

\begin{theorem}[Compact transport-DRO duality]
\label{thm:applications-transport-dro-duality}
Let \(\mathcal Z\) be nonempty compact metric, \(P_0\) a
Borel probability law on \(\mathcal Z\), and \(\ell:\mathcal Z
\to\mathbb R\) and \(c:\mathcal Z^2\to[0,\infty)\) continuous.
In \(c(z,z_0)\) the candidate coordinate is first and the
nominal coordinate is second. Define
\[
    C_c(Q,P_0)
    =
    \inf_{\pi\in\Pi(Q,P_0)}
    \int c(z,z_0)\,d\pi(z,z_0).
\]
For every finite \(\rho\geq0\),
\begin{equation}
    \sup_{\substack{Q\in\Pcal(\mathcal Z)\\C_c(Q,P_0)\leq \rho}} Q\ell
    =
    \inf_{\lambda\geq0}
    \left\{
        \lambda\rho+
        \int
        \max_{z\in\mathcal{Z}}\bigl(\ell(z)-\lambda c(z,z_0)\bigr)
        \,dP_0(z_0)
    \right\}.
    \label{eq:applications-compact-dro-dual}
\end{equation}
The ambiguity set is nonempty exactly when \(\rho\geq a_*\),
where
\[
    a_*=\int_{\mathcal Z}\min_{z\in\mathcal Z}c(z,z_0)\,P_0(dz_0).
\]
With \(\sup\varnothing=-\infty\), both sides are
\(-\infty\) below \(a_*\). At feasible budgets the primal
supremum is attained. The dual infimum is attained for
\(\rho>a_*\), but need not be at \(\rho=a_*\).
\end{theorem}

\begin{proof}
\emph{Reduce to cost and payoff.}
Let \(\Gamma=\{\pi\in\Pcal(\mathcal Z^2):
(\operatorname{pr}_2)_\#\pi=P_0\}\).
This set is convex, nonempty (it contains independent plans),
and weakly compact: the product space is compact and the
second-marginal constraint is weakly closed. Its image
\[
    S=\{(\pi c,\pi\ell):\pi\in\Gamma\}\subset\mathbb R^2,
\]
where \(\pi\ell=\int\ell(z)\,\pi(dz,dz_0)\), is compact and
convex because both coordinates are continuous and affine.
For fixed \(Q\), compactness of \(\Pi(Q,P_0)\) gives a plan
attaining \(C_c(Q,P_0)\). Thus the primal is exactly
\(V(\rho)=\sup\{b:(a,b)\in S,\ a\leq\rho\}\).
It is attained when feasible, and feasibility is equivalent to
\(\rho\geq\min_{(a,b)\in S} a\).

\emph{Evaluate the Lagrange envelope.}
For a continuous \(g:\mathcal Z^2\to\mathbb R\), let
\(h(z_0)=\max_z g(z,z_0)\). Uniform continuity on the compact
product gives continuity of \(h\). The inequality
\(\pi g\le P_0 h\) holds for all \(\pi\in\Gamma\).
To obtain the reverse bound on the supremum, fix a countable
dense sequence \((z_i)\) in \(\mathcal Z\). For each \(z_0\)
choose the first index with \(g(z_i,z_0)>h(z_0)-\eta\),
where \(\eta>0\). Continuity ensures an index exists; the
first-index rule is Borel since each of its level sets is a
finite intersection of measurable conditions. The resulting
graph coupling with \(P_0\) gives payoff at least
\(P_0 h-\eta\). Letting \(\eta\downarrow0\) gives
\(\sup_{\pi\in\Gamma}\pi g=P_0 h\).
Applying this to \(g=-c\) identifies \(\min_{(a,b)\in S}a=a_*\).
For \(g=\ell-\lambda c\) it identifies the objective on the
right of \eqref{eq:applications-compact-dro-dual} with
\[
    F_\rho(\lambda)=\lambda\rho+\max_{(a,b)\in S}(b-\lambda a).
\]

\emph{Compare the three budget regimes.}
For a feasible pair, \(b\leq F_\rho(\lambda)\) for all
\(\lambda\geq0\), so weak duality holds. When
\(\rho<a_*\), \(F_\rho(\lambda)\leq\max_{(a,b)\in S}b
+\lambda(\rho-a_*)\to-\infty\) as \(\lambda\to\infty\).
On \([a_*,\infty)\), \(V\) is finite, nondecreasing,
and concave: a mixture of optimal plans is feasible for the
mixture of their budgets. For \(\rho_j\downarrow a_*\),
compactness gives a convergent subsequence of maximizing
pairs, with limit \((a,b)\in S\), \(a\leq a_*\), and
\(b=\lim_j V(\rho_j)\leq V(a_*)\). Monotonicity supplies
the reverse inequality, so \(V\) is right-continuous at \(a_*\).

For \(\rho>a_*\), take
\(\lambda=\sup_{s>\rho}(V(s)-V(\rho))/(s-\rho)\).
The right secants are nonnegative by monotonicity, and by
concavity each is bounded above by any left secant from
\(t\in(a_*,\rho)\) to \(\rho\). This gives a finite
nonnegative supporting slope, above the right secants
and below the left ones. For every \((a,b)\in S\),
\(b\leq V(a)\leq V(\rho)+\lambda(a-\rho)\), where the
supporting inequality extends to \(a_*\) by the
right-continuity just proved. Hence \(F_\rho(\lambda)\leq
V(\rho)\), giving equality and dual attainment. Finally,
\(F_{a_*}(\lambda)\leq F_{a_*+\delta}(\lambda)\) for
\(\lambda\geq0\) and \(\delta>0\). Taking infima and
letting \(\delta\downarrow0\) gives the required upper bound
\(V(a_*)\), and weak duality supplies the reverse bound.
\end{proof}

\begin{example}[Zero budget without a finite dual price]
\label{ex:applications-zero-budget}
On \([0,1]\), let \(P_0=\delta_0\), \(\ell(z)=z\) and
\(c(z,z_0)=(z-z_0)^2\). At \(\rho=0\), only \(\delta_0\)
is feasible, so the robust value is zero. Every finite
\(\lambda\geq0\) gives \(\max_{0\le z\le1}(z-\lambda z^2)>0\):
take a sufficiently small positive \(z\). The supremum is
at most \(1/(4\lambda)\) for \(\lambda>0\) by completing
the square. The dual value is therefore zero but not attained.
\end{example}

The theorem is a compact, continuous case proved here,
with all candidate laws on \(\mathcal Z\) allowed. For the
broader transport model-risk framework, compare
\cite[Theorem~1 and Remark~1]{blanchet_murthy_2019}, which
uses nominal-first coordinates and a positive budget with
a different cost assumption. For Wasserstein strong duality
beyond the compact case at positive radius, see
\cite[Section~3.1]{gao_kleywegt_2016}; for finite convex
reformulations with an empirical nominal law and structured
losses, see \cite[Section~4]{esfahani_kuhn_2018}.

\begin{remark}[Cost budget, metric radius, and coverage]
For \(c=d^p\), \(p\geq1\), the cost budget \(\rho\)
corresponds to a \(W_p\) ball of radius \(\rho^{1/p}\).
This is separate from how the budget is chosen.
If the true future law \(P_*\) lies in a data-dependent
ambiguity set, the robust upper risk bounds \(P_*\ell_\theta\)
for every decision with defined expectations on that event.
To claim a confidence guarantee, one must establish the
coverage probability of the event. The optimization identity
by itself supplies no such probability. For a coverage theorem
under specific empirical Wasserstein sampling and tail conditions,
see \cite[Theorem~3.5]{esfahani_kuhn_2018}.
\end{remark}

\begin{warning}[A ball is not automatically tractable]
Writing down $\mathcal{U}_\Delta(P_0,\rho)$ does not by itself produce a computable optimization problem. On finite spaces, convex conjugacy can help dualize $f$-divergence constraints. Wasserstein balls lead to transport dual formulas under regularity assumptions, but empirical high-dimensional transport can still be expensive. A generic discrepancy ball may have no useful dual representation at all.
\end{warning}

A complementary approach evaluates a procedure in specified
operating conditions. In inventory-planning replays, Xu et al.\
\cite[Sections~5.1 and~5.2.2]{xu_etal_2026_planning_capability}
separate changes to executed orders from changes in replayed
operating cost, and vary lead time and capacity to examine
how the cost comparison changes. These are decision-level
replay results, not an ambiguity-set construction or a
coverage guarantee.

\section{Federated and Decentralized Learning}
\label{sec:applications-federated}

Federated learning keeps records at clients and communicates
summaries or model updates. See \cite[Sections~1 and~3.1]{kairouz_etal_2021}
for the setting and non-IID data, and
\cite[Section~2 and Algorithm~1]{mcmahan_moore_ramadge_hampson_agueray_arcas_2017}
for the distinct problem of aggregating model updates in FedAvg.
To compare populations, one must choose the target before
designing the messages.

Use the finite-client mixture model from
Section~\ref{sec:ch9-federated-estimation}, with common weights
\(\alpha_k\geq0\) summing to one and local laws \(P_k,Q_k\in\Pcal(Y)\).
Three targets are
\[
    \Delta(P_\alpha,Q_\alpha),
    \qquad
    \sum_{k:\alpha_k>0}\alpha_k\Delta(P_k,Q_k),
    \qquad
    \max_{1\leq k\leq K}\Delta(P_k,Q_k).
\]
The first compares pooled laws, the second averages local
discrepancy magnitudes, and the third scans all monitored
clients, including any whose mixture weight is zero.
The weights specify the target population: equal client weights
and equal record weights need not agree.

\begin{definition}[Exact federated summary for a target]
Fix an admissible class and a target \(T(P_1,Q_1,\ldots,P_K,Q_K)\).
Let client \(k\) send \(m_k=S_k(P_k,Q_k)\) and let \(R\) be
the information available after any aggregation of
\((m_1,\ldots,m_K)\). The scheme is exact for \(T\) if some
deterministic map \(A\) satisfies
\[
    A(R)=T(P_1,Q_1,\ldots,P_K,Q_K)
\]
for every admissible collection. Two collections with the
same retained information and different targets rule out
exact recovery. Substituting empirical laws for the local
laws can give an exact empirical calculation without giving
an exact population estimate.
\end{definition}

\begin{proposition}[What feature summaries identify]
\label{prop:applications-federated-additive-feature-summary}
Let \(\phi:Y\to\mathbb R^r\) be measurable and integrable under
all admitted laws. For the feature discrepancy
\(d_\phi(P,Q)=\|P\phi-Q\phi\|_2\), write
\(a_k=P_k\phi-Q_k\phi\) and \(\bar a=\sum_k\alpha_k a_k\).
Then
\[
    d_\phi(P_\alpha,Q_\alpha)=\|\bar a\|_2
    \leq\sum_k\alpha_k\|a_k\|_2 .
\]
The single vector \(\bar a\) determines the mixture feature
score, and the individual contrasts \(a_k\) determine all three
targets for \(d_\phi\). Suppose at least two weights are positive
and, for some \(y_0,y_1\) with \(\phi(y_0)\neq\phi(y_1)\), every
collection of laws supported on \(\{y_0,y_1\}\) is admissible.
Then neither the average nor the maximum of the local scores
is determined by \(\bar a\), or even by both pooled laws.
\end{proposition}

\begin{proof}
Linearity gives \(P_\alpha\phi-Q_\alpha\phi=\bar a\); the
bound is the triangle inequality. The individual contrasts
give the weighted sum of vectors, the weighted sum of
norms, and the maximum norm.

For the negative statement choose \(i,j\) with positive
weights, let \(a=\phi(y_1)-\phi(y_0)\neq0\), and put
\(t=\min(\alpha_i,\alpha_j)>0\). Set \(Q_i=P_j=\delta_{y_0}\).
Set \(P_i,Q_j\) to mixtures of \(\delta_{y_0}\) and
\(\delta_{y_1}\) with weights \(t/\alpha_i,t/\alpha_j\),
respectively, on \(\delta_{y_1}\). All other laws are
\(\delta_{y_0}\). Both pools equal
\(M=(1-t)\delta_{y_0}+t\delta_{y_1}\).
The local contrasts are \(ta/\alpha_i,-ta/\alpha_j\), and
zero elsewhere. Their weighted sum of norms is
\(2t\|a\|_2>0\), and their maximum norm is positive.
In a second collection take \(P_k=Q_k=M\) at every client.
Both pooled laws stay the same, but both local scores are zero.
\end{proof}

With just one positive weight, the weighted local score
equals the mixture score. For constant \(\phi\) all feature
scores vanish. Conversely, \(\bar a=0\) alone does not imply
that the pooled laws agree: with \(\phi(y)=y\), a point mass
at zero and an equally weighted mixture of point masses
at \(\pm1\) have the same mean. A characteristic kernel
separates laws on its domain, but its finite feature
approximation need not do so.

\begin{example}[Changing weights can look like drift]
\label{ex:applications-federated-composition}
On \(Y=\{0,1\}\), let \(P_1=Q_1=\delta_0\) and
\(P_2=Q_2=\delta_1\). With weights \((0.9,0.1)\) in the first
period and \((0.1,0.9)\) in the second, the pooled probabilities
of \(1\) are \(0.1\) and \(0.9\). Their TV distance is \(0.8\)
even though neither client changed. The pooled comparison
detects a change in composition. To isolate changes at fixed
composition, compare both periods using the same weights.
\end{example}

\subsection{Matching the Communication to the Target}

With shared features, clients can send empirical contrasts
computed using the two local sample sizes. A weighted sum with
the same declared weights for both groups gives the empirical
mixture contrast. Its squared norm is exactly squared MMD for
\(k_\phi(y,y')=\langle\phi(y),\phi(y')\rangle\) at those weighted
empirical laws. When \(\phi\) is used to approximate a different
kernel, there is also kernel approximation error. For sampling
error, bias of the squared norm, and calibration, see
Section~\ref{sec:ch9-federated-estimation}.

For a weighted average of local norms, each client can compute
its norm first and contribute one scalar to a weighted sum.
Projected histograms with shared directions and bins also pool
by adding weighted bin masses; averaging local quantiles does
not in general recover mixture quantiles. Table~\ref{tab:applications-federated-targets}
contrasts feature-summary schemes with two transport applications.

\begin{table}[tbp]
\centering
\small
\begin{tabular}{@{}>{\raggedright\arraybackslash}p{.25\linewidth}
                   >{\raggedright\arraybackslash}p{.32\linewidth}
                   >{\raggedright\arraybackslash}p{.34\linewidth}@{}}
\toprule
Target & Information used & Scope \\
\midrule
Mixture feature score & Common-weight sum of feature contrasts
& Exact for the finite feature map on the supplied laws. \\
Average or worst local feature score & Weighted sum of local norms, or their maximum, respectively
& Compute the norms locally before aggregating. \\
Clientwise transport test & Local squared \(W_2\) scores and lists from local relabelings
& Tests clientwise, not pooled, laws; validity depends on calibration. \\
Dictionary barycenter & Scores per candidate site and selected-site indicators
& Optimizes an output law rather than pooling client records. \\
\bottomrule
\end{tabular}
\caption{Federated targets and the information used to compute them. These messages do not specify a privacy mechanism.}
\label{tab:applications-federated-targets}
\end{table}

Lin and Chen \cite[Eq.~(2) and Section~4.3]{lin_chen_2025_distributed_itd}
sum weighted local squared \(W_2\) scores for matched clients
and calibrate using lists of locally relabeled scores. This
targets clientwise differences, not equality of the pooled
laws. The product-group result in
Proposition~\ref{prop:ch9-product-client-permutation}
explains the role of within-client exchangeability; it does
not certify that specific resampling-from-lists procedure.

In the barycenter algorithm of Lin and Ruszczy\'nski
\cite[Section~3, Eqs.~(17)--(19) and Algorithm~1]{lin_ruszczynski_2025_federated_barycenter},
each client reports one score per candidate site at the
current dual iterate. The server combines these scores and
returns site-selection indicators. The selected sites carry
equal masses and come from a prescribed finite dictionary
(Section~\ref{sec:wasserstein-barycenters}). These are
optimization-dependent messages, not feature moments.

Agnostic federated learning changes the objective by minimizing
worst-case model loss over allowed mixture weights on domains
such as clients or groups of clients
\cite[Section~2.2, Eq.~(1)]{mohri_sivek_suresh_2019}.
FedProx instead uses proximal local subproblems and accommodates
variable local work in heterogeneous systems
\cite[Section~3.2 and Algorithm~2]{li_sahu_talwalkar_smith_2020}.
Neither approach estimates the clientwise discrepancy in the proposition.

\begin{warning}
Communication, statistical accuracy, and privacy are separate.
Not sending raw records does not by itself give a formal
privacy guarantee. Chapter~\ref{chap:experiment-channel-operator}
treats privacy mechanisms as channels.
\end{warning}

\section{Privacy-Preserving Statistics}
\label{sec:applications-privacy}

A discrepancy can describe how a release mechanism changes
the sampling law or the accuracy of an estimator. Differential
privacy instead bounds the change in release law for every
pair of adjacent private inputs and every measurable output
event \cite[Definition~2.4]{dwork_roth_2014}.

\begin{definition}[Release and post-processing]
Let \((Y,\mathcal Y)\) and \((Z,\mathcal Z)\) be measurable
spaces, let \(\sim\) be a symmetric adjacency relation on
\(Y\), and let \(M:Y\to Z\) be a Markov kernel. If the
analyst receives the output of a further kernel \(A:Z\to W\)
with no access to the private input other than the draw
from \(M\), the final release channel is
\[
    (MA)(y,C)=\int_Z A(z,C)\,M(y,dz)
\]
for measurable \(C\) in the output space \(W\). A measurable
deterministic map is allowed as a special case.
\end{definition}

If \(M\) satisfies pure \(\varepsilon\)-privacy, so does \(MA\)
by Proposition~\ref{prop:privacy-post-processing}. The converse
does not hold: post-processing to a constant can make the
final release private even if \(M\) was not. This does not
protect against an observer who can also see the intermediate
output. The adjacency choice specifies what is protected;
a one-record local release and a release about an entire
database are different models.

\begin{proposition}[Privacy of a deterministic summary]
\label{prop:applications-deterministic-summary-not-private}
For measurable \(s:Y\to Z\), let \(M_s(y,\cdot)=\delta_{s(y)}\).
For any fixed \(0\leq\varepsilon<\infty\) and \(0\leq\delta<1\),
the event inequalities
\[
    M_s(y,B)\leq e^\varepsilon M_s(y',B)+\delta
    \qquad(y\sim y',\ B\in\mathcal Z)
\]
hold if and only if \(\delta_{s(y)}=\delta_{s(y')}\) as
probability laws for every adjacent pair. If \(\mathcal Z\)
separates points, as in a standard Borel space, this is
equivalent to \(s(y)=s(y')\) for every adjacent pair.
\end{proposition}

\begin{proof}
Equality of output laws gives the inequalities. If the laws
differ on a measurable event, one probability is one and the
other zero. Order the adjacent pair so that the first
probability is one, using symmetry of adjacency. The
inequality then requires \(1\leq\delta\), a contradiction.
If measurable events separate points, different output
points yield different Dirac laws.
\end{proof}

\begin{example}[An exact aggregate need not be differentially private]
Two clients hold binary records \(x_1,x_2\). Suppose an ideal
aggregation protocol hides each individual message and releases
only \(S=x_1+x_2\). Under adjacency that changes one record,
\((0,0)\) and \((1,0)\) are adjacent. The released event
\(\{S=0\}\) has probabilities one and zero. Even with perfect
confidentiality of the messages beyond the sum, the released
sum fails \((\varepsilon,\delta)\)-privacy for every finite
\(\varepsilon\) and \(\delta<1\).
\end{example}

Secure aggregation is meant to limit access to individual messages
under a specified threat model. It does not limit what the aggregate
itself can reveal in the differential privacy sense
\cite[Sections~4.2.1 and~4.2.2]{kairouz_etal_2021}.
Likewise, adding randomness does not by itself prove privacy
(for instance, releasing the record alongside an independent
coin still reveals the record). An analysis must name the
observer's release, the adjacency, and the privacy parameters.
For usefulness, it must also relate the released statistic
to its target. A statistic built from privatized observations
can estimate the original quantity if justified by a separate
utility or calibration argument; it need not target only the
privatized law.

\section{Fairness and Large-Model Evaluation}
\label{sec:applications-indexed-evaluation}

Group and benchmark comparisons often distinguish demographic
groups, tasks, languages or modalities. Fix a nonempty finite
index set \(\mathcal A\), an evaluation protocol, and a
comparable scalar score or loss. Let \(P_a,Q_a\in\Pcal(\mathbb R)\)
be the laws of that score at index \(a\) for the evaluated
model and a stated reference, respectively. The reference
might be another model evaluated under the same protocol or
a specified target law. These choices are substantive: a
small discrepancy from a baseline does not certify that the
baseline, or the evaluated model, satisfies a fairness criterion.

For a discrepancy \(\Delta\) finite on the pairs used below,
and weights \(w_a\geq0\) summing to one, define
\[
    \Delta_{\mathrm{avg}}(P,Q;w)=\sum_a w_a\Delta(P_a,Q_a),
    \qquad
    \Delta_{\mathrm{worst}}(P,Q)=\max_a\Delta(P_a,Q_a).
\]
Pairwise spread, \(\max_{a,b\in\mathcal A}\Delta(P_a,P_b)\),
answers a different question by comparing indices directly.
The maximum is over \emph{ordered} pairs; individual comparisons
are undirected only for a symmetric discrepancy.

\begin{proposition}[Sharp average and worst-index comparison]
\label{prop:applications-average-worst-gap}
For finite nonnegative scores \(d_a=\Delta(P_a,Q_a)\), put
\(w_{\min}=\min_{a\in\mathcal A}w_a\). Then
\[
    w_{\min}\Delta_{\mathrm{worst}}(P,Q)
    \leq \Delta_{\mathrm{avg}}(P,Q;w)
    \leq \Delta_{\mathrm{worst}}(P,Q).
\]
If \(w_{\min}>0\), the factor \(1/w_{\min}\) in the reverse
bound is optimal over nonnegative score vectors. If any
weight is zero, no finite reverse factor works over all
such vectors.
\end{proposition}

\begin{proof}
Every \(d_a\) is at most the maximum and the weights sum to
one, which gives the upper bound. A maximizing index
contributes at least \(w_{\min}\max_a d_a\) and the other
contributions are nonnegative. For sharpness take score one
at a minimum-weight index and zero elsewhere. Its average
is \(w_{\min}\) and its maximum is one. The same construction
at a zero-weight index yields average zero and maximum one.
\end{proof}

\begin{example}[A rare group and limited data]
Let the score be a binary failure indicator with reference
\(Q_a=\delta_0\). By the Bernoulli TV formula,
\(\TV(P_a,Q_a)=p_a\), the failure probability. If one group
has weight \(0.01\) and \(p_a=1\) while all others have
\(p_a=0\), the average is \(0.01\) but the maximum is one.
Estimating the maximum adds another difficulty. At a
prespecified group with \(n\) independent Bernoulli trials,
the probability of seeing no failures is \((1-p_a)^n\).
Thus the one-sided confidence limit after zero failures is
\(1-\gamma^{1/n}\) at confidence \(1-\gamma\): reporting
this limit when there are zero failures and one otherwise
has coverage at least \(1-\gamma\). For \(n=10\) and
\(\gamma=0.05\), the limit is about \(0.26\), not zero.
\end{example}

Use weights that answer the decision question, and report what
the reference encodes, how scores were obtained, and the uncertainty
at individual indices. Marginal coverage does not in general
carry over to all indices at once or to an index selected after
inspecting the data. For a fixed family, bounds with failure
probabilities at most \(\gamma/|\mathcal A|\) at each index
give simultaneous coverage by the union bound. A fixed benchmark
average is descriptive; extrapolation to a population of prompts
or deployment contexts requires a sampling model.

\subsection{What Benchmark Metrics Measure}

HELM evaluates different scenarios with several desiderata
rather than treating one number as a complete model profile
\cite[Sections~3--4 and Table~2]{liang_bommasani_lee_etal_2022}.
MMLU uses tasks across subjects and reports task-level variation
\cite[Sections~3--4]{hendrycks_burns_basart_etal_2021};
MMMU emphasizes disciplinary and image-type heterogeneity in
multimodal questions \cite[Section~3]{yue_ni_zhang_etal_2023}.
These are examples of benchmark design, not demonstrations that
a given discrepancy on the scores measures fairness.

The score itself can omit information before any aggregation.
Sun et al.\ distinguish a correct-to-incorrect answer flip
under an injected prompt from rubric-defined acknowledgment
of the injected content in the emitted trace
\cite[Sections~3--5 and Table~2]{sun2026accuracymeasuringbiasacknowledgment}.
The latter is an observable textual diagnostic for the
studied protocol, not evidence about unobserved reasoning.

A matched design can instead ask whether a model uses context
selectively. Sun et al.\ present the same question under clean,
misleading, correct, and irrelevant context conditions. Among
items answered correctly without added context, they measure
the fraction answered incorrectly under misleading context.
They separately report accuracy under helpful context, so a
model that ignores all added context is not judged by its low
flip rate alone
\cite[Sections~3.1--3.2, Eq.~(4)]{sun2026learningtrustselectivecontext}.

Predictive accuracy and structural validity can also be distinct
in discrete choice. Wang et al.\ add a correction to a fitted
multinomial logit using precomputed foundation-model predictions.
If those predictions are held fixed when the structural attributes
vary, the correction does not affect utility derivatives with
respect to those attributes, so it preserves their ratios where
defined. The guarantee need not hold when the auxiliary predictions
are recomputed at the perturbed inputs
\cite[Proposition~1 and Appendix~A.1]{wang2026embeddingfoundationmodelpredictions}.

An example outside foundation models is fraud screening:
Yan reports ROC AUC and Recall@5\%, the fraction of fraud
cases in the top \(5\%\) of transactions ranked by the score
\cite[Section~3 and Table~2]{yan2026temporal}. The two metrics
distinguish overall ranking from performance at a specified
review budget. This is a decision-specific evaluation example,
not a group fairness test.

\section{Transition Error and Fixed-Policy Evaluation}
\label{sec:applications-dynamic-evaluation}

A transition error affects the law of the next state. Its
effect on a value is determined by the continuation function
against which the error is tested, and by the states that
are visited. This section first evaluates two fixed Markov
reward models. The kernels can arise under a common fixed
Markov policy, but no policy is optimized in the TV bounds.

\subsection{Finite-Horizon Accumulation}

On a common nonempty measurable state space \((E,\mathcal E)\),
let \(K_t,L_t\) be transition kernels for \(0\leq t<T\).
Use the same bounded measurable stage rewards \(r_t\) and
terminal reward \(g\) in both models. Define bounded
measurable value functions by backward recursion:
\[
    V_T=\widetilde V_T=g,\qquad
    V_t=r_t+K_tV_{t+1},\qquad
    \widetilde V_t=r_t+L_t\widetilde V_{t+1},
\]
where \(K_tf(x)=\int f(y)K_t(x,dy)\), and similarly for \(L_t\).

\begin{proposition}[Finite-horizon transition-error propagation]
\label{prop:applications-finite-horizon-tv-propagation}
With the event-TV convention, set
\[
    e_s(x)=\TV(K_s(x,\cdot),L_s(x,\cdot)),\qquad
    \varepsilon_s=\sup_x e_s(x).
\]
Suppose \(\|r_s\|_\infty\leq b_s\) and \(\|g\|_\infty\leq b_T\),
and put \(B_t=\sum_{s=t}^T b_s\). Then
\[
    \|V_t-\widetilde V_t\|_\infty
    \leq \min\!\left\{2B_t,\,
         \sum_{s=t}^{T-1}\operatorname{osc}(V_{s+1})\varepsilon_s\right\}
    \leq \sum_{s=t}^{T-1}2B_{s+1}\varepsilon_s,
\]
where \(\operatorname{osc}(f)=\sup f-\inf f\).
If each \(e_s\) is measurable, and \(\nu_t\) is a probability
law with \(\nu_{s+1}=\nu_s L_s\) for \(s\geq t\), then
\[
    \int |V_t-\widetilde V_t|\,d\nu_t
    \leq \sum_{s=t}^{T-1}\operatorname{osc}(V_{s+1})
                           \int e_s\,d\nu_s .
\]
\end{proposition}

\begin{proof}
For bounded measurable \(f\), subtract the midpoint of
its range before applying the TV dual bound. The centered
function has sup norm at most \(\operatorname{osc}(f)/2\),
so \(|Pf-Qf|\leq\operatorname{osc}(f)\TV(P,Q)\).
Writing \(d_t=V_t-\widetilde V_t\), common rewards give
\[
    d_T=0,\qquad d_t=L_t d_{t+1}+(K_t-L_t)V_{t+1}.
\]
Taking absolute values gives a pointwise bound by
\(L_t|d_{t+1}|+\operatorname{osc}(V_{t+1})e_t\).
Take suprema and iterate, or integrate against \(\nu_t\)
and use \(\nu_t L_t=\nu_{t+1}\) at each step. The latter
uses measurability of the row errors; the supremum bound
does not. Backward induction bounds both value functions
by \(B_t\) in sup norm. This gives the cap \(2B_t\) and
\(\operatorname{osc}(V_{s+1})\leq 2B_{s+1}\).
\end{proof}

The averaged estimate weights each row by the visitation law
under \(L\) before the transition error. Interchanging the
roles gives a bound with \(K\) visits and \(\widetilde V\)
as continuation. As with the terminal-law bound of
Proposition~\ref{prop:visitation-terminal-tv}, measurability
of row TV holds when \(\mathcal E\) is countably generated.
An arbitrary reference measure need not control the visited
rows. For instance, if \(\nu_s\leq C_s\mu\), then
\(\int e_s\,d\nu_s\leq C_s\int e_s\,d\mu\); without such
control the reference can miss all the error.

\begin{example}[Small one-step error, large accumulated loss]
\label{ex:applications-absorbing-accumulation}
Take states \(0,1\), both absorbing under \(K\), and let \(L\)
move \(0\) to \(1\) with probability \(0<\varepsilon\leq1\)
at each step, keeping \(1\) absorbing. The largest row
TV is \(\varepsilon\). Start at \(0\), use \(r_t(x)=x\) and
\(g=0\). The \(K\)-reward is zero, whereas the \(L\)-chain
is at \(1\) at time \(s\) with probability
\(1-(1-\varepsilon)^s\). Thus
\[
    \widetilde V_0(0)-V_0(0)
      = \sum_{s=0}^{T-1}\bigl[1-(1-\varepsilon)^s\bigr]
      = T-\frac{1-(1-\varepsilon)^T}{\varepsilon}.
\]
With \(\varepsilon=1/T\) the one-step error tends to zero
but the gap is \(T(1-1/T)^T\), asymptotic to \(T/e\).
\end{example}

\subsection{Discounted Evaluation}

\begin{proposition}[Discounted transition perturbation]
\label{prop:applications-discounted-tv-propagation}
Let \(K,L\) be stationary Markov kernels on \(E\),
\(r\) a common bounded measurable reward, and \(0<\gamma<1\).
There are unique bounded measurable solutions to
\(V_K=r+\gamma KV_K\) and \(V_L=r+\gamma LV_L\).
For \(\varepsilon=\sup_x\TV(K(x,\cdot),L(x,\cdot))\),
\[
    \|V_K-V_L\|_\infty
      \leq \frac{\gamma\,\operatorname{osc}(V_L)}{1-\gamma}
             \,\varepsilon
      \leq \frac{\gamma\,\operatorname{osc}(r)}{(1-\gamma)^2}
             \,\varepsilon .
\]
In particular, \(\|r\|_\infty\leq R\) yields the numerator
\(2\gamma R\) in the second bound.
\end{proposition}

\begin{proof}
The bounded measurable functions are complete in sup norm:
uniform limits preserve boundedness and measurability. Markov
averaging has operator norm at most one, so each Bellman map
is a \(\gamma\)-contraction and has a unique fixed point.
Subtract the two equations and write
\[
    V_K-V_L=\gamma K(V_K-V_L)+\gamma(K-L)V_L.
\]
The centered TV bound from the finite-horizon proof yields
the first inequality after moving the contraction term to
the left. Since every \(Lf(x)\) belongs to the range interval
of \(f\), \(\operatorname{osc}(Lf)\leq\operatorname{osc}(f)\).
Subadditivity of oscillation applied to the equation for
\(V_L\) gives \((1-\gamma)\operatorname{osc}(V_L)
\leq \operatorname{osc}(r)\).
\end{proof}

\subsection{What Changes for Nonlinear Risk and Robust Control}

In nonlinear risk evaluation, a transition risk mapping
can replace the conditional expectation. The Markov form
and the backward recursion require structure: see Fan and
Ruszczy\'nski \cite[author version, Theorem~2.10 and Proposition~4.3]{fan_ruszczynski_2014}
for conditional time consistency and the additional Markov
property. The multikernels of \c{C}avu\c{s} and Ruszczy\'nski
\cite[author version, Sections~3--4]{cavus_ruszczynski_2012}
arise from a coherent representation under their assumptions,
not from an arbitrary nonlinear map. Continuous-time Markov
chains require separate conditions
\cite[Theorems~4.1 and~5.3]{dentcheva_ruszczynski_2017}.

For a concrete perturbation result, Lin and Ruszczy\'nski
\cite[author version, Section~4, Theorem~4.1]{lin_ruszczynski_2023_itd}
average the \(p\)-th powers of the row \(W_p\) errors under
the approximate forward marginals and take the \(p\)-th root.
Their estimate in the corresponding \(L^p\) norms uses two
separate controls. The law argument is \(W_p\)-Lipschitz at
the true continuation, and the continuation argument is
Lipschitz in \(L^p\) under each approximate transition law.
Both bounds are uniform over the states used at that stage.
The first controls the current approximation; the second
propagates the next-stage error. Neither follows simply
from choosing a Wasserstein discrepancy.
For the dissertation treatment, see
\cite[Sections~4.1--4.2 and Theorem~4.2.1]{lin_2024_phd_itd}.

\begin{warning}[Evaluation is not robust policy optimization]
Neither fixed-kernel bound optimizes a policy against an
adversary. A robust-control formulation must specify the policy
and information structure, who chooses the transition law and
when, and which choices are jointly admissible. Optimizing
independently over one-step ambiguity sets may change the
problem if transitions must share one uncertain model parameter
across states or times. The fixed-model estimates here do not
justify any such decomposition.
\end{warning}

\paragraph{What the applications have in common.}
The statistical target must match the decision. A pooled score can
be adequate for an aggregate prediction problem but miss large
groupwise differences. A worst-group score can reveal those
differences but be difficult to estimate for small groups.
Neither score alone certifies privacy or long-run stability.

\section{Exercises}

\begin{exercise}[Test-statistic design]
\label{ex:applications:test-statistic-design}
For each data setting, choose a plausible discrepancy and justify it: one-dimensional response times, high-dimensional image embeddings, and finite categorical outcomes. Name the law actually tested and one condition that would justify permutation calibration.
\end{exercise}

\begin{exercise}[Drift detector calibration]
\label{ex:applications:drift-calibration}
Prove Proposition~\ref{prop:applications-shift-calibration}.
Under global no change, compute the chance of at least one
alarm for \(J\) events of exact size \(\alpha\) when the events
are independent and when they are identical.
Then take the declared baseline to be \(\delta_0\) on
\(\{0,1\}\), with two one-observation windows. The second rule
reports an alarm whenever its observation differs from the
previous window, which it uses as a rolling reference.
Show that its global-null alarm probability is zero, and
construct a partial-null law under which the second window
certainly alarms despite having the declared baseline law.
\end{exercise}

\begin{exercise}[Generative evaluation caveats]
\label{ex:applications:feature-collapse-and-fid}
Prove Proposition~\ref{prop:applications-feature-score-collapse},
including its quotient claim. With the identity feature map,
compute the Gaussian feature score between
\(R=(\delta_{-1}+\delta_1)/2\) and \(S=N(0,1)\). In a separate
null experiment, draw two independent samples of size two
from \(R\). Using sample means and the \(n-1\) sample variances,
compute the expected plug-in FID. How does this example differ
from the failure of population separation for \(R,S\)?
\end{exercise}

\begin{exercise}[DRO mechanism]
\label{ex:applications:dro-budget-endpoints}
In Example~\ref{ex:applications-zero-budget}, compute the primal
value and a dual minimizer for \(0<\rho<1\). Then replace
\(c\) by \(1+c\). Find the new feasibility threshold and
describe what happens to the dual value and its attainment
below and at that threshold.
\end{exercise}

\begin{exercise}[Federated summaries]
\label{ex:applications:federated-common-weights}
Clients have samples of sizes \(n_k,m_k>0\) from the two groups.
Using a shared feature map, derive the messages and aggregation
that give squared MMD for the kernel of that map at the
common-weight empirical mixtures. In
Example~\ref{ex:applications-federated-composition} with
\(\phi(y)=y\), take \((n_1,n_2)=(9,1)\) and
\((m_1,m_2)=(1,9)\). Compute the squared score under separate
record pooling and under common client weights.
\end{exercise}

\begin{exercise}[Federated target selection]
\label{ex:applications:federated-target-recovery}
On \(\{0,1\}\) take \(\phi(y)=y\) and
\((\alpha_1,\alpha_2)=(1/4,3/4)\). Give two collections of
client laws with identical pooled laws but different weighted
average and maximum local feature scores. Compute all three
targets for each collection. Which quantities can the analyst
recover if the local contrasts are available? What would clients
send instead if the only target were the weighted average of
local magnitudes?
\end{exercise}

\begin{exercise}[Deterministic summary privacy]
\label{ex:applications:deterministic-release-events}
Take adjacent inputs \(0,1\), and let the summary output the
input label on the two-point space \(Z=\{0,1\}\).
Compare privacy with the trivial versus the discrete
\(\sigma\)-algebra on \(Z\). In the discrete case, what is
the event-TV distance between adjacent output laws? What
happens if only a constant post-processing is observed?
\end{exercise}

\begin{exercise}[Group fairness]
\label{ex:applications:indexed-weight-and-uncertainty}
Realize equality in the lower bound of
Proposition~\ref{prop:applications-average-worst-gap}
using Bernoulli failure laws and a zero-failure reference.
Then suppose the group indices are fixed in advance, with
\(n_a\geq1\) independent Bernoulli observations within each
group \(a\). If no failures are observed anywhere, derive a
simultaneous \(1-\gamma\) upper confidence bound for the
largest failure probability by allocating error equally
across groups. Specify what the procedure returns for a
group with at least one observed failure.
\end{exercise}

\begin{exercise}[Dynamic propagation]
\label{ex:applications:dynamic-growing-horizon}
In Example~\ref{ex:applications-absorbing-accumulation}, set
\(\varepsilon=c/T\) for fixed \(c>0\) and \(T>c\).
Compute the limiting value gap per stage as \(T\to\infty\).
Then fix \(T\geq2\) and compute the coefficient of
\(\varepsilon\) in the gap as \(\varepsilon\downarrow0\).
Explain what these two limits say about transition accuracy.
\end{exercise}

\begin{exercise}[Finite-horizon TV propagation]
\label{ex:applications:dynamic-visitation}
In Proposition~\ref{prop:applications-finite-horizon-tv-propagation},
derive the exact signed one-step identity after integrating against
\(\nu_t\), and use it to obtain the visitation estimate.
Then construct a one-step counterexample in which a fixed
reference gives zero averaged row error but the values at an
initial state differ. Where is boundedness used?
\end{exercise}

\begin{exercise}[Discounted TV perturbation]
\label{ex:applications:dynamic-discounted-absorbing}
For the two kernels in Example~\ref{ex:applications-absorbing-accumulation},
take \(r(x)=x\) and \(0<\gamma<1\). Solve for the bounded
discounted values and compare the exact error with the bound
using \(\operatorname{osc}(r)\) in
Proposition~\ref{prop:applications-discounted-tv-propagation}.
At fixed \(\gamma\), does the ratio tend to one as
\(\varepsilon\downarrow0\)?
\end{exercise}

\begin{exercise}[IPM robust-risk certificate]
\label{ex:applications:dro-ipm-tv-certificate}
Prove Proposition~\ref{prop:applications-dro-ipm-bound}(i).
For a bounded measurable loss \(\ell\), use the event-TV
normalization from Chapter~\ref{chap:classical-probability-metrics}
to replace \(c_\theta\) by
\(\operatorname{osc}(\ell)=\sup\ell-\inf\ell\) in the TV risk
certificate. Treat the constant-loss case and give a two-point
example in which the resulting bound is attained.
\end{exercise}

\begin{exercise}[Two-point TV ambiguity]
\label{ex:applications:dro-tv-and-asymmetric-cost}
Let $P_0\{1\}=p$ on $\{0,1\}$ and let $\ell(z)=z$. Compute
\[
    \sup_{\TV(Q,P_0)\leq\rho}Q\ell.
\]
What changes if the loss is $\ell(z)=1-z$?
For \(P_0=\delta_0\), compare the TV ball and the two KL
orientations at a candidate with \(Q\{1\}=t\in(0,1)\).
Then take \(\ell(z)=z\) again and use a transport cost with
zero diagonal and \(c(1,0)=2,\ c(0,1)=1\).
Compute the primal and dual transport values. How does
transposing this cost change the budget?
\end{exercise}

\section{Further Reading}

\emph{Testing and monitoring.} For squared MMD test statistics
see \cite[Lemma~6 and Sections~4--6]{gretton_borgwardt_rasch_scholkopf_smola_2012};
for transport-based tests see \cite[Sections~2--5]{ramdas_garcia_cuturi_2015}.
The dependent-data calibration in
\cite[Section~4.1]{chwialkowski_sejdinovic_gretton_2014} is a separate
sampling model. For empirical shift detection and label-shift
identification, see \cite[Sections~3--4]{rabanser_gunnemann_lipton_2019}
and \cite[Sections~3--4]{lipton_wang_smola_2018}, respectively.

\emph{Generative training and evaluation.} For critic training,
see \cite[Section~3]{arjovsky_chintala_bottou_2017} and
\cite[Section~4]{gulrajani_ahmed_arjovsky_dumoulin_courville_2017}.
For learned or optimized MMD objectives, see
\cite[Sections~2--4]{sutherland_tung_strathmann_de_etal_2017}
and \cite[Sections~2--4]{binkowski_sutherland_arbel_gretton_2018}.
The original feature-score protocol is in
\cite[Section~3]{heusel_ramsauer_unterthiner_nessler_hochreiter_2017}.
The two precision--recall constructions are
\cite[Section~3]{sajjadi_bachem_lucic_bousquet_gelly_2018} and
\cite[Section~2]{kynkaanniemi_karras_laine_lehtinen_aila_2019}.
See Section~\ref{sec:applications-generative-evaluation} for
separate reading on sliced transport training and comparison
of evaluation protocols.

For an overview of DRO, see Rahimian and Mehrotra \cite{rahimian_mehrotra_2019}.
For transport duality and worst-case laws, see Blanchet and Murthy
\cite[Theorem~1 and Remark~1]{blanchet_murthy_2019} and Gao and Kleywegt
\cite[Section~3.1]{gao_kleywegt_2016}. For calibration and finite
reformulations with empirical Wasserstein centers, see Mohajerin Esfahani
and Kuhn \cite[Theorem~3.5 and Section~4]{esfahani_kuhn_2018}.

For federated learning, see Kairouz et al. \cite{kairouz_etal_2021} and
McMahan et al. \cite{mcmahan_moore_ramadge_hampson_agueray_arcas_2017}.
For the distributed test and the dictionary barycenter applications, see
\cite{lin_chen_2025_distributed_itd,lin_ruszczynski_2025_federated_barycenter,lin_ruszczynski_2025_mlxor_barycenter}.
For evaluation beyond aggregate accuracy, compare trace-level
diagnostics \cite{sun2026accuracymeasuringbiasacknowledgment},
matched-context testing \cite{sun2026learningtrustselectivecontext},
and structural audits \cite{wang2026embeddingfoundationmodelpredictions}.

For particle-based kernel approximation and the dual subgradient
algorithm, see Lin and Ruszczy\'nski
\cite[author version, Section~5]{lin_ruszczynski_2023_itd}
\cite[Sections~2--4 and Algorithm~1]{lin_ruszczynski_2023_fast_dual_itd}.
The IISE proceedings paper
\cite[Section~4]{lin_ruszczynski_2024_iise_fbsde}
gives a numerical illustration for a decoupled forward--backward
stochastic differential equation, not a general convergence
theorem for coupled systems.

\section{Design Questions for Applications}

\paragraph{What does calibration need to repeat?}
If data are used to select a discrepancy or a representation,
include that selection in the calibration analysis. Under
the appropriate exchangeability assumptions, one can rerun
the full selection rule on each relabeling or hold an
independently trained representation fixed
(Section~\ref{sec:ch9-mmd-calibration}).

\paragraph{What does the server need to know?}
In a federated study, first decide between pooled and
client-level targets, then specify the retained messages and
the release mechanism. Neither recovering the target from the
messages nor limiting the message size proves privacy
(Sections~\ref{sec:applications-federated}
and~\ref{sec:applications-privacy}).

\paragraph{What can an average conceal?}
In an indexed evaluation, a weighted score answers a
question about a specified mix of tasks or groups. Report
which indices are underrepresented if the decision also
depends on worst-index performance, and state the uncertainty
in those scores (Section~\ref{sec:applications-indexed-evaluation}).

%% file: chapters/conclusion.tex
\chapter*{Conclusion: Choosing a Discrepancy}
\phantomsection
\addcontentsline{toc}{chapter}{Conclusion: Choosing a Discrepancy}

There is no universally strongest way to compare probability laws.
Total variation controls every event. On a Polish space it is
always one between an empirical law and its nonatomic source:
the finite sample support has probabilities one and zero. Wasserstein distance
respects transport geometry but requires a ground metric and
appropriate moment control. A kernel discrepancy can make
estimation and testing tractable, but the kernel determines what
the comparison can see. A density-ratio divergence may instead
detect a support mismatch that does not obstruct weak convergence.

\paragraph{Start with the guarantee.}
Specify the object and the conclusion the comparison is meant to
support: convergence of expectations, control of loss, evidence
against a null hypothesis, or stability of a dynamical system.
Then choose a discrepancy whose witnesses, coupling cost, or
information comparison can supply that conclusion under explicit
assumptions. The topology is part of that choice; it determines
which features of a law must converge and which may be ignored.

\paragraph{Separate the target from the procedure.}
A useful population discrepancy need not have a useful empirical
plug-in. A numerical surrogate may estimate a different target,
and an accurate estimate does not by itself calibrate a test.
Chapter~\ref{chap:estimation-computation} distinguishes these
steps; Chapter~\ref{chap:applications} shows why they matter in
testing, model evaluation, and robust decision-making.

\paragraph{Keep the index when it matters.}
Comparing pooled laws, averaging discrepancies within groups, and
controlling a worst-case group answer different questions. A
weighted comparison must name the population to which its weights
refer. If the rows are conditional versions rather than specified
models, that choice can determine whether the comparison is even
identified; see Section~\ref{sec:conditional-law-conventions}.
Experiments and operators introduce different guarantees. A
garbling compares decision information; a contraction bounds
what a fixed operator does to a perturbation. Neither replaces
an error bound for a particular value recursion. For those
distinctions, see Chapters~\ref{chap:experiment-channel-operator}
and \ref{chap:applications}.

The common habit is to specify what is compared, what the
comparison should control, and what the data can support.